\PassOptionsToPackage{svgnames}{xcolor}
\documentclass[reqno,11pt,a4paper]{amsart}

\usepackage{dsfont}
\usepackage{tikz}
\usetikzlibrary{decorations.pathmorphing}

\usepackage[all]{xy}
\usepackage{amsthm}
\usepackage{amssymb}
\usepackage{amsmath,amscd}
\usepackage{amsfonts}
\usepackage{mathrsfs}
\usepackage{threeparttable}
\usepackage{tikz}
\usetikzlibrary{decorations.markings}
\usepackage{lscape}
\usepackage{mathtools}
\usepackage[colorlinks=true,citecolor=blue,linkcolor=blue]{hyperref}
\usetikzlibrary{arrows.meta}
\usepackage{tikz-cd}
\usepackage{float}
\usepackage[justification=centering]{caption}
\usepackage{comment}
\usepackage{geometry,array} 
\usepackage[svgnames]{xcolor}
\usepackage[normalem]{ulem}

\def\cal{\mathcal}

\def\11{{1\kern-3.5pt 1}}
\def\mumu{{\mu\kern-4.2pt\mu}}

\def\boxtimes{\setbox0\hbox{$\Box$}\copy0\kern-\wd0\hbox{$\times$}}

\newcommand{\tcwang}[1]{\color{DarkViolet}{#1 } }

\newcommand{\dbackslash}{\mathbin{\backslash\!\backslash}}

\def\k{\mathds{k}}
\def\Hom{\operatorname {Hom}}
\def\id{\operatorname {id}}
\def\im{\operatorname {im}}
\def\rad{\operatorname {rad}}

\def\op{{\operatorname {op}}}
\def\gldim{\operatorname{gldim}}

\def\Aut{\operatorname{Aut}}

\def\val{\operatorname{val}}
\def\len{\operatorname{len}}
\def\cyc{\operatorname{cyc}}
\def\gtl{\operatorname{gtl}}
\def\mir{\operatorname{mir}}
\def\supp{\operatorname{supp}}
\def\per{\operatorname{\mathsf{per}}}

\def\sgn{\operatorname{sgn}}
\definecolor{arcblue}{RGB}{49,86,148}
\definecolor{arcyellow}{RGB}{238,184,31}
\definecolor{arcred}{RGB}{181,19,10}
\definecolor{arccyan}{RGB}{67,174,195}
\definecolor{arcgreen}{RGB}{76,176,88}
\definecolor{arcmagenta}{RGB}{214,43,163}
\definecolor{boundaryblue}{RGB}{47,82,143}

\newtheorem{lemma}{Lemma}[section]
\newtheorem{proposition}[lemma]{Proposition}
\newtheorem{theorem}[lemma]{Theorem}
\newtheorem{corollary}[lemma]{Corollary}

{
\newtheorem{claim}{Claim}

}

\theoremstyle{definition}

\newtheorem{example}[lemma]{Example}
\newtheorem{definition}[lemma]{\sl Definition}

\newtheorem*{question*}{Question}
\newtheorem{convention}[lemma]{\sl Convention}

\theoremstyle{remark}

\newtheorem{remark}[lemma]{Remark}

\begin{document}

\pagenumbering{arabic}

\title
{\textnormal{Marked combinatorial maps and locally gentle algebras}}

\author{Haigang Hu, Xiao-Chuang Wang, Yu Ye}





\address{\begin{minipage}{15.5cm}{Hu: School of Mathematical Sciences, University of Science and Technology of China, Hefei, Anhui 230026, CHINA}\end{minipage}}

\email{huhaigang@ustc.edu.cn; huhaigang\_phy@163.com} 

\address{\begin{minipage}{15.5cm}{Wang: School of Mathematical Sciences, University of Science and Technology of China, Hefei, Anhui 230026, CHINA}\end{minipage}}

\email{wxchuang@mail.ustc.edu.cn}

\address{\begin{minipage}{15.5cm}{Ye: School of Mathematical Sciences, Wu Wen-Tsun Key Laboratory of Mathematics, University of Science and Technology of China, Hefei, Anhui 230026, CHINA 
\\
and 
\\
Hefei National Laboratory, University of Science and Technology of China, Hefei 230088, CHINA}\end{minipage}}

\email{yeyu@ustc.edu.cn}







\begin{abstract} 
We introduce marked combinatorial maps as a generalization of (rooted) combinatorial maps and establish a one-to-one correspondence between the isomorphism classes of marked combinatorial maps and those of locally gentle algebras. By using this correspondence, 
we introduce the Koszul dual of a marked combinatorial map which is a generalization of the dual of a marked map. 
For gentle algebras, we give a combinatorial description of the indecomposable objects and the morphisms between them in the bounded derived category. We provide an algorithm for computing the Avella-Alaminos–Geiss invariant and the Arf invariant directly from graded marked combinatorial maps. As an application, we prove that every graded marked combinatorial map is topologically equivalent to its graded Koszul dual.
 
\end{abstract}

\maketitle

\thispagestyle{empty}

\tableofcontents

\section{Introduction} 


{\it Combinatorial maps} were first introduced informally by Edmonds for polyhedral surfaces \cite{E}, and then were studied extensively and rigorously by Jacques, Stahl, Tute, and many other researchers \cite{Ja, R, St, T}. 
A combinatorial map is
a  mathematical model used for the combinatorial representation and manipulation of the {\it topological map}, i.e., a graph embedded in an orientable surface.
It is defined by a triple $\mathcal{M} = (D, \zeta, \alpha)$ where $D$ is a set of darts, and $\zeta, \alpha$ are permutations on $D$ such that $\alpha$ is a fixed-point-free involution,
which together precisely describe the incidence and adjacency relations among 
vertices, edges, and faces. 
The study of combinatorial maps is an interesting area of combinatorics which has considerable impact on topological graph theory. 
Astonishing results about application of constellations (which is a generalization of combinatorial maps) in Riemann geometry show that this area still has many aspects worthy of our study \cite{LZ}. 
Besides, it provides a rigorous foundation for processing complex topology in computer graphics, geometric modeling, and image analysis. 

{\it Gentle algebras} were introduced by Assem, Happel and Skwr\'onski in the 1980s as a generalization of iterated tilted algebras of type $\mathbb{A} _n$ and $\tilde{\mathbb A}_n$ \cite{AH, AS}.
In recent years, gentle algebras have attracted much attention in the representation theory of associative algebras due to their nice homological properties.
Remarkably, gentle algebras connect closely to many areas of mathematics, e.g., Lie algebras \cite{HK}, cluster theory \cite{BZ}, homological mirror symmetry \cite{HKK,LP}, etc. 

Starting from the landmark work by Haiden, Katzarkov and Kontsevich \cite{HKK}, people realize the important relation between the Fukaya categories of graded surfaces and the perfect derived categories of graded (locally) gentle algebras. 
The concepts from geometry (e.g., winding numbers) have injected new vitality into the study of gentle algebras, and on the other hand, 
people can strictly study the objects in Fukaya categories through the tools of algebra (e.g., silting objects) \cite{JSW, LP, OPS}.

A {\it graded surfaces (with stops)} is a triple $(\Sigma, \Lambda, \mathcal{L})$, where $\Sigma$ is an connected orientable surface with boundary $\partial \Sigma$, $\Lambda \subset \partial \Sigma$ is a set of stops, and $\mathcal{L}$ is a line field on $\Sigma$.
In \cite{LP}, Lekili and Polishchuk construct an explicit bijection between the sets of graded surfaces $(\Sigma, \Lambda, \mathcal{L})$ 
and the sets of (homologically smooth) graded locally gentle algebras $A$, such that the perfect derived category $\per(A)$ is equivalent to the partially wrapped Fukaya category $\mathcal{W}(\Sigma, \Lambda, \mathcal{L})$.
They give a sufficient condition for two graded locally gentle algebras to be derived equivalent via the language of Fukaya categories: 
the winding numbers of simple closed curves and boundary components.  

In \cite{JSW, OPS}, Opper, Plamondon, Jin, Schroll and Zhang discover a remarkable connection:
Silting objects of a graded gentle algebra give rise to admissible dissections of the associated graded surface. Which helps them to prove that the winding numbers discussed in \cite{LP} are complete invariants of perfect derived categories (see Theorem \ref{thm-lp-jsw}).
Finally, the following excellent result was achieved through their joint efforts.

\begin{theorem}[\cite{JSW,LP}] \label{thm-intro-lp-jsw}
Let $A$ and $A'$ be two homologically smooth graded locally gentle algebras with associated graded surfaces $(\Sigma, \Lambda, \mathcal{L})$ and $(\Sigma', \Lambda', \mathcal{L}')$, respectively. Then $\per(A)$ and $\per(A')$ are triangle equivalent if and only if there exists an orientation preserving homeomorphism $\varphi: \Sigma \to \Sigma'$ such that $\varphi(\Lambda) = \Lambda'$ and $\varphi_*(\mathcal{L})$ is homotopic to $\mathcal{L}'$. 
\end{theorem}

We shall refer to the equivalence of graded surfaces
with stops described in Theorem~\ref{thm-intro-lp-jsw} as
\emph{topological equivalence} (see Section~\ref{subsec-topo-invariant} for
a combinatorial characterization).

The medium connecting a (graded) locally gentle algebra and a (graded) surface is a {\it (graded) ribbon graph}, since a locally gentle algebra is determined by a connected ribbon graph together with a ``marking function'' which assigns a vertex at most one half-edge incident to it. 

Motivated by the above relation, and the fact that combinatorial maps are essentially the same as connected ribbon graphs,
we introduce {\it marked (combinatorial) maps} and many related conceptions in Section \ref{section-marked-map}. 
A marked map $\mathcal{A} = (\mathcal{M}, \iota)$ is a combinatorial map $\mathcal{M} = (D, \zeta,\alpha)$ together with a marking function which assigns each cycle of $\zeta$ at most one dart incident to it, since cycles of $\zeta$ play the role of vertices in the ribbon graph.  
We show there is a one-to-one correspondence (Proposition \ref{prop-map-quiver})
\begin{equation} \label{equ-intro-bij}
\{\text{marked maps}\}/\cong\, \overset{1:1}{\longleftrightarrow} \{ \text{locally gentle algebras} \}/ \cong
\end{equation}
which restricts to
\begin{equation*} 
\{\text{fully-marked maps}\}/\cong\, \overset{1:1}{\longleftrightarrow} \{ \text{gentle algebras} \}/ \cong. 
\end{equation*}
In this paper, we would like to show:
$$
\text{\it Marked maps are effective tool in the study and calculation of (locally) gentle algebras.}
$$

We recall that a combinatorial map $\mathcal{M}$ describes a graph filling embedded into the ribbon surface $\mathbb{S}_{\mathcal{M}}$. Compare to that, a marked map $\mathcal{A} = (\mathcal{M}, \iota)$ describes a graph $\iota$-embedded into the ribbon surface $\mathbb{S}_{\mathcal{M}}$, where the additional marking function $\iota$ determines whether we pull the corresponding vertices onto the boundaries (Section \ref{subsec-iota-embed}). 
This $\iota$-embedding splits the ribbon surface $\mathbb{S}_{\mathcal{M}}$ into polygons and annulus in a maximal way respecting the vertices. 
Consider the the ribbon surface with $\iota$-embedded image of $\mathcal{M}$, denote by $\mathbb{S}_{|\mathcal{A}|}$, we 
may obtain a surface with stops together with an admissible dissection in the sense of \cite{JSW} 
by applying some operations on $\mathbb{S}_{|\mathcal{A}|}$ (Section \ref{subsub-surface-stop}). 
Actually, we have the following relations.
$$
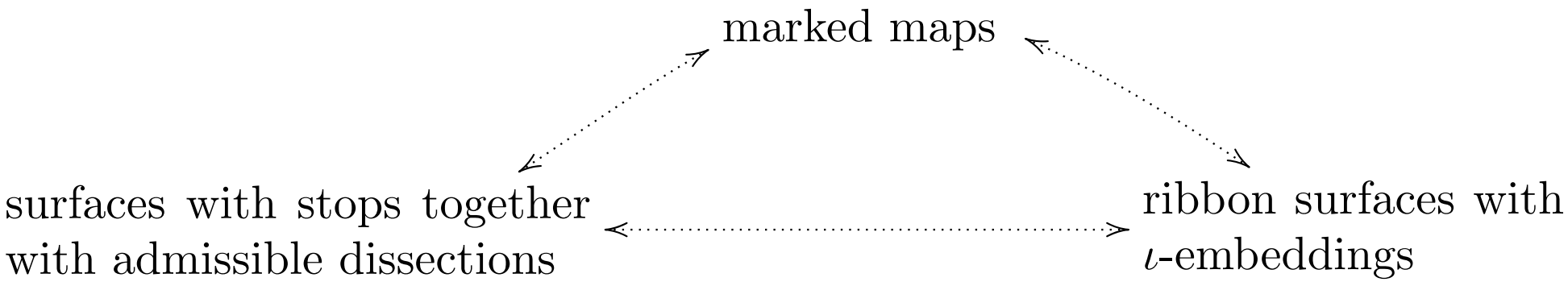
\xymatrix{
& \text{marked maps } \ar@{<..>}@(ul,dr)[dl] \ar@{<..>}@(ur,dr)[dr]\\
\parbox{12.5em}{surfaces with stops together with admissible dissections} \ar@{<..>}[rr]
& &  \parbox{9em}{ribbon surfaces with $\iota$-embeddings} 
}
$$
Thus for our convenience, we discuss ribbon surfaces instead of surfaces with stops. 

For a combinatorial map $\mathcal{M}$, the set of cycles $\cyc(\zeta^{-1}\alpha)$ and $\cyc(\zeta\alpha)$ describe the faces (annulus) and boundary components of the ribbon surface $\mathbb{S}_{\mathcal{M}}$. In the case of marked maps $\mathcal{A} = (\mathcal{M}, \iota)$, 
for a cycle $f \in \cyc(\zeta^{-1}\alpha)$, the number $\mathsf{n}^o(f)$ of darts belong to $\zeta^{-1}(\im\iota)$ and incident to $f$ describes how many polygons obtained by dividing the annulus  $f$ by the $\iota$-embedding;
and for a cycle $b \in \cyc(\zeta\alpha)$, the number $\mathsf{n}(b)$ of darts belong to $\im\iota$ and incident to $b$ describes how many vertices lying on $b$ (Section \ref{subsub-bound-point}).

Considering the importance of $\iota$, we introduce the dual marked map $\mathcal{A}^\star = (\mathcal{M}^\star, \iota^\star)$  which is a dual of a combinatorial map respecting the $\iota$-embedding. 
The dual of a marked map generalizes the concept of the dual of a combinatorial map in the following sense (see Section \ref{subsec-dual-is-generalization} for the geometric interpretation). 

\begin{theorem}[{Theorem \ref{thm-dual}}]
Let $\mathcal{A} = (\mathcal{M}, \iota)$ be a marked map, and $\mathcal{A}^\star = (\mathcal{M}^\star, \iota^\star)$ its dual. Then the following are equivalent.
\begin{itemize}
\item[(1)] $\mathcal{M}^\star = \mathcal{M}^*$ is exactly the dual combinatorial map of $\mathcal{M}$.
\item[(2)] $\mathsf{n}^o(f) \leq 1$ for each cycle $f$  in $\cyc(\zeta^{-1} \alpha)$.
\item[(3)] $\mathsf{n}(b) \leq 1$ for each cycle $b$ in $\cyc(\zeta \alpha)$.
\end{itemize}
\end{theorem}

Let $\mathcal{A}$ be a marked map and $A$ the associated locally gentle algebra. 
Recall that $A$ is a Koszul algebra, and its Koszul dual $A^!$ is defined to be the Yoneda algebra $\operatorname{Ext}_A(A_0,A_0)$ \cite{BVW}. 
Interestingly, we find that the marked map $\mathcal{A}^!$ corresponding to $A^!$ is isomorphic to the mirror reflection of $\mathcal{A}^\star$ (Proposition \ref{prop-kos-dual-map-alg}). 
Which indicates that
from the perspective of map theory (and graph theory), the Koszul dual is essentially the dual of a marked map.

In Theorem \ref{thm-intro-lp-jsw}, 
the homological smoothness of a locally gentle algebra $A$ is an important condition.
We give the sufficient and necessary conditions for locally gentle algebras to be homologically smooth by the language of maps. 

\begin{theorem}[{Theorem \ref{thm-main-gldim}}]
Let $\mathcal{A}$ be a marked map, and $A$ the associated locally gentle algebra.
Then the following are equivalent. 
\begin{itemize}
\item[(1)] $A$ is homologically smooth.
\item[(2)] There is no undivided face, i.e., $\mathsf{n}^o(f) = 0 $ for each cycle $f$ in $\cyc(\zeta^{-1}\alpha)$.
\item[(3)] There is no point-free boundary component, i.e., $\mathsf{n}(b) = 0 $ for each cycle $b$ in $\cyc(\zeta\alpha)$.
\end{itemize}
\end{theorem}

Thus it is valid to say a marked combinatorial map $\mathcal{A}$ {\it smooth} if it satisfies the condition (2) and (3) in above theorem. 

In Section \ref{section-derived-cat-gentle-alg}, we consider fully-marked maps $\mathcal{A}$ and the associated gentle algebras $A$. We use the language of maps to characterize the bounded derived category $\mathsf{D}^b(A)$ of $A\text{-mod}$. 
Especially, 
we show that {\it graded arcs} and {\it graded primitive loops} in $\mathcal{A}$ corresponding to string objects and band objects in $\mathsf{D}^b(A)$ (Theorem \ref{thm-indecomposable-derived-cat}), and the set of {\it standard angle set} from one graded arc (or graded primitive loop) to another constitute a basis of morphisms between the corresponding indecomposables in $\mathsf{D}^b(A)$ (Theorem \ref{thm-morphism-derived-cat}). Then by using the ungraded version of Theorem \ref{thm-intro-lp-jsw}, we show that for two marked diagrams, the associated gentle algebras are derived invariant if and only if $\#(D) = \#(D')$ (Theorem \ref{Thm-MCD}). 

A {\it graded marked map} is a marked map $\mathcal{A}$ together with a grading function $\eta: D \to \mathbb{Z}$, that is, 
$\eta (\zeta^{-1}(\im \iota))= 0$. 
It is direct to see that there is a bijection 
$$
\{\text{graded marked maps}\}/\cong \overset{1:1}{\longleftrightarrow} \{ \text{graded locally gentle algebras} \}/ \cong
$$
induced by the bijection in \ref{equ-intro-bij}. 
The grading $\eta$ corresponding to a line field on the ribbon surface $\mathbb{S}_{\mathcal{M}}$ (\cite{HKK, LP}).
In Section \ref{subsec-smooth-arc}, we define smooth arcs and loops, and show how to define (cyclic) winding numbers of smooth arcs and loops relative to the corresponding line field (which follows \cite{LP}).
Thus by the combinatorial version of Theorem \ref{thm-intro-lp-jsw} (see Theorem \ref{thm-lp-jsw}), we are able to give the complete invariants of perfect derived categories by the language of maps directly (see Section \ref{sec-graded-marked-map}).
The advantages of calculating winding numbers by using maps are:
\begin{enumerate}
\item Every homotopic class of curves (resp. closed curves) in the ribbon surface can be described by the arcs (resp. loops) in $\mathcal{A}$.
\item Boundary components of the associated graded surface are determined by the cycles in $\cyc(\zeta\alpha)$ and 
some certain cycles in $\cyc(\zeta)$ (see Section \ref{subsec-general-boundary}).
\item The algorithm for finding loops representing symplectic basis of the first homology group of the surface is handy. (We provide such an algorithm in Appendix \ref{sec-appendix-algorithm}.)
\end{enumerate}

As an application of marked maps, we study graded Koszul duality
in Section~6.3. A grading $\eta$ on a marked map $\mathcal A$
induces a grading $\eta^!$ on its Koszul dual $\mathcal A^!$,
under which the dual of an arrow of degree $d$ has degree $1-d$.
By comparing the winding numbers of boundary components and
simple closed curves, we show that $(\mathcal A,\eta)$ and
$(\mathcal A^!,\eta^!)$ are topologically equivalent
(Theorem~\ref{thm-arf-koszul-dual}). \\

\noindent{\bf Acknowledgment.}
H. Hu was supported by the National Natural Science Foundation of China (Nos.\,12501054 and 12371042). 
Y. Ye was partially supported by the National Key R\&D Program of China
(Nos.\,2024YFA1013802), the National Natural Science Foundation of China (No.\,12371042 and 12131015), and the Quantum Science and Technology-National Science and Technology Major Project (No.\,2021ZD0302902).

\section{Preliminaries}

In this paper, 
functions are composed from right to left, that is the composite of $f\colon  X \to Y$ and $g\colon Y \to Z$ is denoted by $g\circ f\colon X \to Z$.

Let $\sigma$ be a permutation on a finite set $S$. 
The cycle length of $\sigma$ is denoted by $\len(\sigma)$. 
Denote by $S/\langle \sigma \rangle$ the set of orbits, and $[s] \in S/\langle \sigma \rangle$ the orbit containing $s$. 
Write 
$
\sigma = \omega_1 \cdots \omega_n
$
in cycle notation which including $1$-cycles. 
Denote by $\cyc(\sigma) := \{\omega_1, \dots, \omega_n \}$ the complete set of cycles, and  
$$
\mathscr{O} : \cyc(\sigma) \to S/\langle \sigma \rangle
$$
the natural bijection. For a cycle $\omega \in \cyc(\sigma)$, we say $s \in S$ incident to it if $s \in \mathscr{O}(\omega)$. 
We will often use the following surjection 
$$
\pi_\sigma: S \to \cyc(\sigma), \ s \mapsto \mathscr{O}^{-1}([s]).
$$

\subsection{Graphs}

Recall that a {\it graph} is a pair $\Gamma = (V, E)$ where $V$ is a set of {\it vertices} (or {\it points}), and $E$ is a set of {\it edges} connecting pairs of vertices.
 In this paper, we always assume that a graph is finite and connected.  

An edge is composed of two half-edges, each incident to one of its endpoints.
In other words, a graph is a quadruple $\Gamma = (V,D,\mathbf{e}, \mathbf{a})$
where 
\begin{itemize}
        \item[(1)] $V$ is a set of vertices;
        \item[(2)] $D$ is a set of half-edges (or darts);
        \item[(3)] $\mathbf{e} \colon D \rightarrow V$ is a map assigning each half-edge an end vertex;
        \item[(4)] $\mathbf{a}\colon D \rightarrow D $ is a fixed-point-free involution,
        where for any $x$ in $D$, the
        unordered pair $\{x, \mathbf{a}(x) \}$ represents an edge joining the vertices $\mathbf{e}(x)$ and $\mathbf{e}(\mathbf{a}(x))$. 
\end{itemize}
 For $v \in V$, the number $\#(\mathbf{e}^{-1}(v))$ is called the {\it valency} of $v$ and denoted by $\val(v)$.

\subsubsection{Oriented edges and walks} \label{subsubsec-path}
For a graph $\Gamma = (V,D,\mathbf{e}, \mathbf{a})$, each edge $\{x, \mathbf{a}(x) \}$ has two possible orientations, 
say, the one starting from $\mathbf{e}(x)$ which is denoted by $(x\mathpunct{:}\mathbf{a}(x))$, and the other one starting from $\mathbf{e}(\mathbf{a}(x))$ which is  
denoted by $(\mathbf{a}(x)\mathpunct{:}x)$.  
For the oriented edge $\tau = (x \mathpunct{:} \mathbf{a}(x))$, we call $\mathbf{e}(x)$ its {\it source} and $\mathbf{e}(\mathbf{a}(x))$ its {\it target}, denoted by $s(\tau)$ and $t(\tau)$ respectively. 
We call $\tau^{-1} := (\mathbf{a}(x)\mathpunct{:}x)$ the inverse of $\tau$.


\begin{definition}
A {\it walk} in a graph $\Gamma$ is a sequence of oriented edges $\gamma = \tau_1 \cdots \tau_\ell$ such that $t(\tau_i)= s(\tau_{i+1})$ for $1 \leq i < \ell$. 
\end{definition}

\begin{definition} \label{defn-arc-com-map}
Let $\Gamma$ be a graph, and $\gamma = \tau_1 \cdots \tau_\ell$ a walk. Then
\begin{enumerate}
\item the integer $\ell$ is called the {\it length} of $p$, denoted by $\len(p)$;  
\item the source of $\gamma$ is $s(\gamma) = s(\tau_1)$, and target of $\gamma$ is $t(\gamma) = t(\tau_\ell)$;
\item the inverse of $\gamma$ is defined as $\gamma^{-1} = \tau_{\ell}^{-1} \cdots \tau_1^{-1}$;
\item $\gamma$ is {\it reduced} if $\tau_{i+1} \neq \tau_i^{-1}$ for $1 \leq i < \ell$;
\item $\gamma$ is {\it simple} if the vertices in $\{s(\tau_i) \mid 1 \leq i \leq \ell \}$ are pairwise distinct;
\item $\gamma$ is {\it closed} if $v = s(p) = t(p)$, and $v$ is called the {\it base point} of $\gamma$;
a closed walk  is {\it primitive} if it is not a proper power of another closed walk. 
\end{enumerate}
\end{definition}

\begin{remark}
(1) We assign each vertex $v \in V$ a {\it stationary walk} $e_v$, which has length $0$, and $s(e_v) = t(e_v) = v$ and $e_v^{-1} = e_v$. 


(2) A {\it spur} is a subsequence of the form $\tau \tau^{-1}$ in a walk. Thus a reduced walk is a walk without spurs. 
For a walk $\gamma$, we can obtain a reduced walk $\tilde{\gamma}$ by deleting all spurs iteratively. One can show that $\tilde{\gamma}$ is uniquely determined and called the {\it reduced form} of $\gamma$.  

(3) If $\gamma = \tau_1 \cdots \tau_\ell$ is a closed walk, then $\tau_{\ell-i+1} \cdots \tau_\ell \tau_1 \cdots \tau_{\ell-i}$ is also a closed walk, which is called the {\it $i$-th rotation} of $\gamma$. 
\end{remark}



The following is useful in the study of locally gentle algebras. 

\begin{definition}
A {\it generalized walk} of composition length $n$ in a graph $\Gamma$ is a sequence of non-stationary walks $\gamma_1 \cdots \gamma_n $ 
such that $s(\gamma_{i+1}) = t(\gamma_i)$ for $1 \leq i < n$.
Similarly, we define the inverses of generalized walks and reduced, (primitively) closed generalized walks and their rotations in the obvious way. 
We include stationary walks as trivial generalized walks. 
\end{definition}

For the set of (generalized) walks, we define $\sim^{-1}$ to be the equivalence relation by identifying walks with their inverses. For the set of closed (generalized) walks, we further define $\sim^{r}$ (resp. $\sim^{c}$) to be the equivalence relation by identifying closed (generalized) walks with their rotations (resp. rotations and inverses). 

\subsubsection{Ribbon graphs and quivers}

\begin{definition} \label{defn-arc-loop}
A \emph{ribbon graph} is a quintuple $(V, D,\mathbf{e},\mathbf{a},\sigma)$, where $\Gamma = (V, D,\mathbf{e},\mathbf{a})$ is a graph, and $\sigma$ defines a {\it cyclic ordering} on the set of half-edges attached to each vertex, 
say, $\sigma: D \to D$ is a permutation  whose orbits are exactly the sets ${\mathbf e}^{-1}(v)$, $v \in V$. 
\end{definition}  

\begin{definition}
Let $\Gamma$ be a ribbon graph. 
\begin{enumerate}
\item An {\it arc} is a reduced non-stationary walk.  
\item A {\it loop} $\gamma$ is a  closed non-stationary walk with all rotations being reduced. 
\end{enumerate}
\end{definition}

\begin{remark} \label{rem-loop-form}
Let $\Gamma$ be a ribbon graph, and $\gamma$ a closed walk. 
Deleting all spurs iteratively and cyclically, 
we obtain a reduced walk  $\gamma^o$.
If $\gamma^o$ is non-statnionary, then $\gamma^o$ is unique up to rotation, in which case will be called the {\it loop form} of $\gamma$. 
\end{remark}


A {\it directed graph} is a graph $\Gamma = (V,E)$
in which each edge is assigned an orientation. We may associate each directed graph an associative algebra, called the path algebra, which plays a crucial role in representation theory. It is convenient to introduce the following equivalent definition for directed graphs.

\begin{definition}
A {\it quiver} (directed graph) is a quadruple $Q = (Q_0, Q_1, s, t)$, where
\begin{enumerate}
\item $Q_0$ is the set of vertices;
\item $Q_1$ is the set of oriented edges, whose elements are called {\it arrows};
\item $s ,t : Q_1 \rightarrow Q_0$ are maps assigning each arrow its source and target respectively, which defines the orientations of arrows.
\end{enumerate}
\end{definition}

\begin{definition}
A {\it path} $p$ in a quiver is a sequence $a_1 \cdots a_n$ of arrows  such $t(a_i) = s(a_{i+1})$ for $1 \leq i < n$. 
\end{definition}


\begin{remark}
Consider the underlying graph $\Gamma$ of a quiver $Q$. Then for any oriented edge $\tau$ of $\Gamma$, either $\tau\in Q_1$ or $\tau^{-1} \in Q_1$. A path is a walk obtained by concatenation of composable arrows. A closed path in a quiver is simply called a {\it cycle}.
\end{remark}

\subsection{Combinatorial maps}

\subsubsection{Notions}


Recall the notion of combinatorial maps introduced by combinatorists \cite{LZ}, which is equivalent to the one of (connected) ribbon graphs.  

\begin{definition} \label{defn-qcm}
A {\it combinatorial map} is a triple $\mathcal{M} = (D, \zeta , \alpha)$, where $D$ is a 
non-empty finite set of {\it darts} (half-edges), and $\zeta$, $\alpha$ are permutations on $D$ such that 
\begin{enumerate}
\item $\alpha$ is a fixed-point-free involution;
\item the group $G = \langle \zeta, \alpha \rangle$ acts transitively on $D$. 
\end{enumerate}
\end{definition}


\begin{remark}
The notion of combinatorial maps is essentially equivalent to the notion of (connected) ribbon graphs,
where the last condition is equivalent to the connectedness of a ribbon graph. 
In fact, the following Table \ref{tab-mr} gives a dictionary between 
these two notions. 

\begin{table}[H]
\begin{threeparttable}
\caption{A dictionary between combinatorial maps and ribbon graphs.} \label{tab-mr}
\begin{tabular*}{0.6\linewidth} {@{\extracolsep{\fill}}ccc} \hline
$\mathcal{M} = (D, \zeta, \alpha)$ & & $(V , D, \mathbf{e}, \mathbf{a}, \sigma)$  \\\hline
$D$ &  & $D$ \\ 
$\cyc(\zeta)$ &  & $V$ \\ 
$\zeta: D \to D$ &  & $\sigma: D \to D$ \\ 
$\alpha: D \to D$ &  & $\mathbf{a}: D \to D$ \\ 
$\pi_\zeta: D \to \cyc(\zeta)$ &  & $\mathbf{e}: D \to V$ \\ 
\hline
\end{tabular*}
\end{threeparttable}
\end{table}
\end{remark}

Using the above dictionary together with Section~\ref{subsubsec-path}, we define vertices, oriented edges, walks, and related notions in the language of combinatorial maps; we shall freely use this language throughout the paper.

\begin{remark}
For a point $\vartheta \in \cyc(\zeta)$, the valency $\val(\vartheta)$ equals the cycle length of $\vartheta$.
\end{remark}


A morphism $\psi : (D, \zeta , \alpha) \to (D', \zeta' , \alpha')$ of combinatorial maps is a function $\psi: D \to D'$ such that $\zeta' \circ \psi = \psi \circ \zeta$, 
and $\alpha' \circ \psi = \psi \circ \alpha$. 

\begin{remark}
If  $\psi : (D, \zeta , \alpha) \to (D', \zeta' , \alpha')$ is a morphism of two combinatorial maps. Then for any $g \in G$, there is a $g ' \in G' $ such that 
$g' \circ \psi = \psi \circ g$. Thus there is an induced function
$
\psi_g: D/\langle g\rangle \to D'/\langle g'\rangle. 
$
\end{remark}

The following lemma is useful. 

\begin{lemma} \label{lem-1} 
Let $(D, \zeta ,\alpha)$ be a combinatorial map. Then for any dart $x \in D$. 
\begin{itemize} 
\item[(1)]  The darts $\alpha (x)$ and $\zeta ^{-1}(x)$ have the same $\alpha\zeta $-orbit. 
\item[(2)]  The darts $x $ and  $\alpha\zeta ^{-1}(x)$ have the same $\zeta \alpha$-orbit.
\end{itemize}
\end{lemma}
    
\begin{proof}
(1) follows from $\alpha \zeta  (\zeta ^{-1}(x))=\alpha(x)$, and (2) follows from 
$\zeta  \alpha (\alpha (\zeta ^{-1}(x))) = x$. 
\end{proof}

\subsubsection{Ribbon surfaces and filling embeddings}

As mentioned in \cite{OPS}, any combinatorial map can be embedded into the interior of a canonical oriented surface with boundary, called the {\it ribbon surface}, in such a way that the orientation of the surface is induced by the cyclic orderings of the ribbon graph. Whenever we deal with oriented surfaces in this paper, we will call 
$$
\text{\underline{{\bf counter-clockwise orientation} the positive orientation of the surface}.} 
$$

\begin{definition}[\cite{OPS}]
Let $\mathcal{M}$ be a combinatorial map. The ribbon surface $\mathbb{S}_\mathcal{M}$ is an oriented surface with boundary constructed by gluing polygons as follows.
\begin{itemize}
\item[(1)] For any vertex $\vartheta \in \cyc(\zeta)$ with valency $d \geq 1$, let $P_\vartheta$ be a positively oriented $2d$-gon.
\item[(2)] Following the permutation $\zeta$, label every other side of $P_\vartheta$ with the darts $x \in D$ such that $\pi_\zeta(x) = \vartheta $ in $\cyc(\zeta)$ counter-clockwisely.
\item[(3)] For any oriented edge $\tau = (x \mathpunct{:} \alpha(x))$, identify the side of $P_{s(\tau)}$ labelled $x$ with the side of 
$P_{t(\tau)}$ labelled $\alpha(x)$, respecting the orientations of the polygons.
\end{itemize}
\end{definition}

Denote by $\widehat{\mathbb{S}_\mathcal{M}}$ the closed surface obtained from $\mathbb{S}_\mathcal{M}$ by gluing an open disc to each of the boundary components of $\mathbb{S}_\mathcal{M}$. 
We can embed $\mathcal{M}$ in $\widehat{\mathbb{S}_\mathcal{M}}$ (as well as in $\mathbb{S}_\mathcal{M}$) as follows: 
the vertices of $\mathcal{M}$ are the centers of the polygons $P_\vartheta$, and the darts of $\mathcal{M}$ are lines joining the center of each $P_\vartheta$ to the middle of the side with the same label. By \cite[Corollary 2.2.11]{FL}, $\widehat{\mathbb{S}_\mathcal{M}}$ is, up to homeomorphism, the only closed surface $\mathbb{S}$ in which we can embed $\mathcal{M}$, preserving the cyclic ordering around each vertex, and such that the complement of the embedding of $\mathcal{M}$ in $\mathbb{S}$ is a disjoint union of discs (we say that $\mathcal{M}$ is filling for $\mathbb{S}$). Denote by $\widehat{\mathbb{S}_{|\mathcal{M}|}}$ (resp. $\mathbb{S}_{|\mathcal{M}|}$) the closed surface (resp. the ribbon surface) with the filling embedding of $\mathcal{M}$. 

\begin{remark}
In practice, we can first draw the polygons with embedding and then glue them together to get ${\mathbb{S}_{|\mathcal{M}|}}$. We will explain this in the following example (Figure \ref{fig-exasm}). 
\end{remark}

\begin{example} \label{exa-rs}
Let 
$$
\mathcal{M} = (D = \{1,2,3,4,5,6 \}, \zeta = (123)(45)(6), \alpha = (14)(25)(36)) 
$$
be a combinatorial map. Then the corresponding ribbon graph is depicted in Figure \ref{fig-exagra}, and the ribbon surface $\mathbb{S}_{\mathcal{M}}$ is an annulus, which is obtained by gluing $3$ polygons as in Figure \ref{fig-exasur}.  We also draw the picture $\mathbb{S}_{|\mathcal{M}|}$ in Figure \ref{fig-exasm}.
\begin{figure}[H]
	\centering
\begin{tikzpicture}[scale=1.1]   

\draw (0,0) circle (1.5);
\draw (1.5,0) to (3,0);

\filldraw[black] (3,0) circle (1.5pt);
\node[below] at (2.65, 0) {$6$};

\filldraw[black] (1.5,0) circle (1.5pt);
\node[left] at (1.4,0.5) {$1$};
\node[right] at (1.4,-0.5) {$2$};
\node[above] at (1.85, 0) {$3$};

\filldraw[black] (-1.5,0) circle (1.5pt);
\node[right] at (-1.4,-0.5) {$5$};
\node[left] at (-1.4,0.5) {$4$};

\end{tikzpicture}
\caption{The corresponding ribbon graph.} 
\label{fig-exagra}
\end{figure}
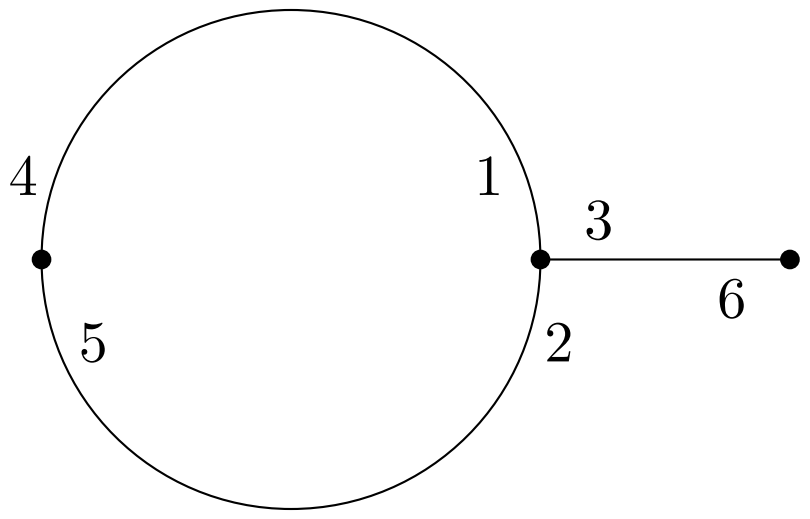
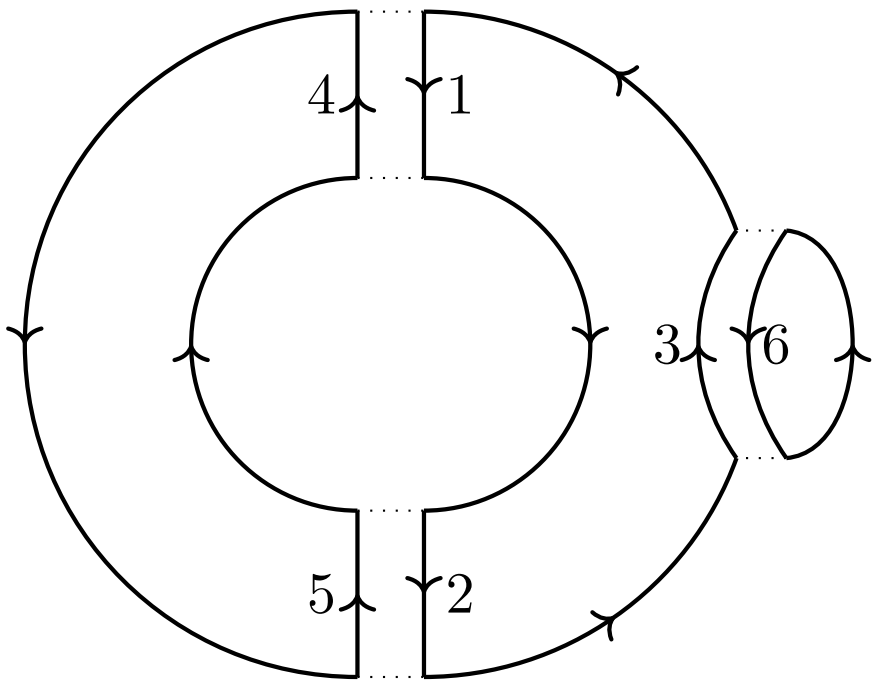
\begin{figure}[h]
	\centering
\begin{tikzpicture}[scale=1.1]   
\begin{scope}[thick, decoration={markings,mark=at position 0.5 with {\arrow{>}}}]

\draw[postaction={decorate}] (-0.1,2) arc (90:270:2);
\draw[postaction={decorate}] (-0.1,-1) arc (-90:-270:1);
\draw[postaction={decorate}] (-0.1,1) to (-0.1,2);
\draw[postaction={decorate}] (-0.1,-2) to (-0.1,-1);

\draw[postaction={decorate}] (0.3,1) arc (90:-90:1);
\draw[postaction={decorate}] (2.179,0.684) arc (20:90:2);
\draw[postaction={decorate}] (0.3,-2) arc (-90:-20:2);
\draw[postaction={decorate}] (0.3,2) to (0.3,1);
\draw[postaction={decorate}] (0.3,-1) to (0.3,-2);
\draw[postaction={decorate}] (2.179,-0.684) to[bend left=35] (2.179,0.684);

\draw[postaction={decorate}] (2.179+0.3,0.684) to[bend right=35] (2.179+0.3,-0.684);
\draw[postaction={decorate}] (2.179+0.3,-0.684) to[bend right=85] (2.179+0.3,0.684);

\draw[thin, dotted] (-0.1,2) to (0.3,2);
\draw[thin, dotted] (-0.1,1) to (0.3,1);
\draw[thin, dotted] (-0.1,-2) to (0.3,-2);
\draw[thin, dotted] (-0.1,-1) to (0.3,-1);
\draw[thin, dotted] (2.179+0.3,0.684) to (2.179,0.684);
\draw[thin, dotted] (2.179+0.3,-0.684) to (2.179,-0.684);

\node[right] at (0.3,1.5) {$1$};
\node[right] at (0.3,-1.5) {$2$};
\node[left] at (1.98,0) {$3$};
\node[left] at (-0.1,1.5) {$4$};
\node[left] at (-0.1,-1.5) {$5$};
\node[right] at (2.2,0) {$6$};


\end{scope}
\end{tikzpicture}
\caption{Obtain $\mathbb{S}_{\mathcal{M}}$ by gluing polygons.} 
\label{fig-exasur}
\end{figure}

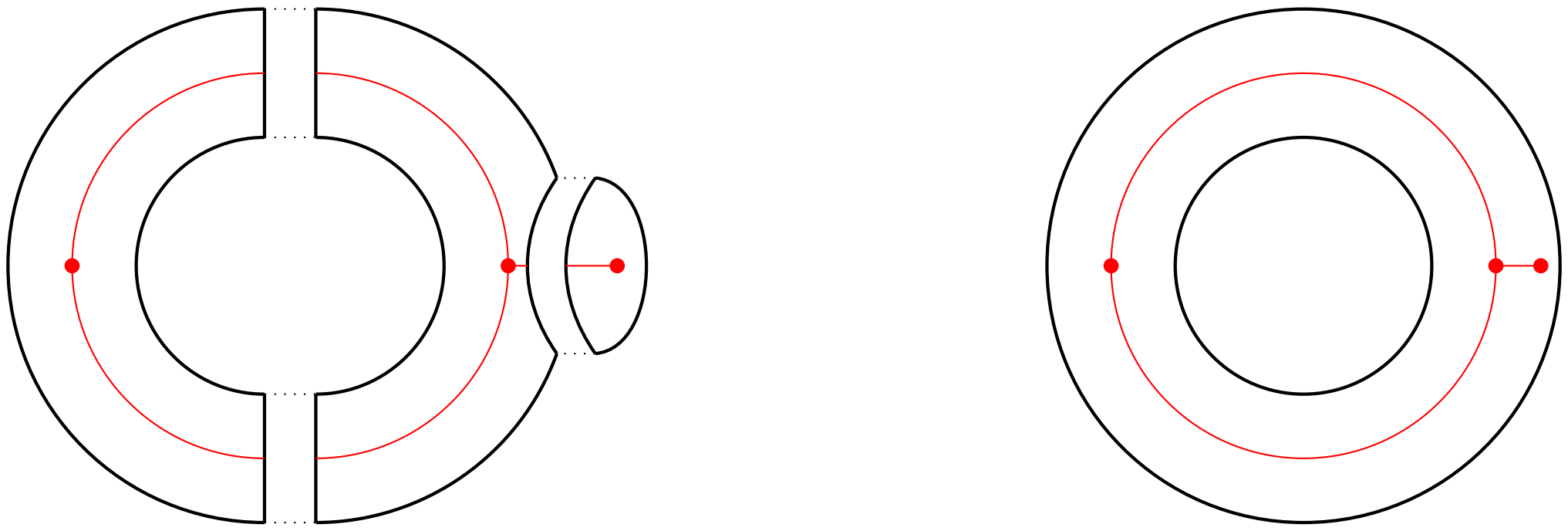
\begin{figure}[h]
	\centering
\begin{tikzpicture}[scale=1.1]   
\begin{scope}[decoration={markings,mark=at position 0.5 with {\arrow{>}}}]

\draw[thick] (-0.1,2) arc (90:270:2);
\draw[thick] (-0.1,-1) arc (-90:-270:1);
\draw[thick] (-0.1,1) to (-0.1,2);
\draw[thick] (-0.1,-2) to (-0.1,-1);

\draw[thick] (0.3,1) arc (90:-90:1);
\draw[thick] (2.179,0.684) arc (20:90:2);
\draw[thick] (0.3,-2) arc (-90:-20:2);
\draw[thick] (0.3,2) to (0.3,1);
\draw[thick] (0.3,-1) to (0.3,-2);
\draw[thick] (2.179,-0.684) to[bend left=35] (2.179,0.684);

\draw[thick] (2.179+0.3,0.684) to[bend right=35] (2.179+0.3,-0.684);
\draw[thick] (2.179+0.3,-0.684) to[bend right=85] (2.179+0.3,0.684);

\draw[thin, dotted] (-0.1,2) to (0.3,2);
\draw[thin, dotted] (-0.1,1) to (0.3,1);
\draw[thin, dotted] (-0.1,-2) to (0.3,-2);
\draw[thin, dotted] (-0.1,-1) to (0.3,-1);
\draw[thin, dotted] (2.179+0.3,0.684) to (2.179,0.684);
\draw[thin, dotted] (2.179+0.3,-0.684) to (2.179,-0.684);



\draw[red] (1.8,0) to (1.951,0);
\draw[red]  (2.25,0) to (2.65,0);
\draw[red] (0.3,1.5) arc (90:-90:1.5);
\draw[red] (-0.1,1.5) arc (90:270:1.5);

\filldraw[red] (-1.6,0) circle (1.5pt);
\filldraw[black,red] (1.8,0) circle (1.5pt);
\filldraw[red] (2.65,0) circle (1.5pt);


\draw[thick] (0+8,0) circle (2);
\draw[thick] (0+8,0) circle (1);
\draw[red] (0+8,0) circle (1.5);
\draw[red] (1+8.5,0) to (1.85+8,0);

\filldraw[red] (-1.5+8,0) circle (1.5pt);
\filldraw[red] (1.5+8,0) circle (1.5pt);
\filldraw[red] (1.85+8,0) circle (1.5pt);
\end{scope}
\end{tikzpicture}
\caption{$\mathbb{S}_{|\mathcal{M}|}$ (right) obtained by gluing polygons with embedding (left).} 
\label{fig-exasm}
\end{figure}
\end{example}

\subsubsection{Faces and boundary components}

A {\it face} of $\mathcal{M}$ is defined to be a face of $\widehat{\mathbb{S}_{|\mathcal{M}|}}$.
Since the surface $\widehat{\mathbb{S}_{|\mathcal{M}|}}$ is oriented, we can distinguish between left and right while moving along a line. We set up the following convention:

\begin{convention}
If we start at a vertex and move along a dart, then we write the label of the corresponding dart on its left-hand bank. A dart is said to be incident to a face if its label is inside this face.
\end{convention}

The faces of $\mathcal{M}$ may now be represented by a permutation on $D$, in which every face is represented as a cycle of the darts incident to it and taken in the counter-clockwise direction.

\begin{proposition}[{\cite[Proposition 1.3.16]{LZ}}]
The permutation representing the faces of a combinatorial map $\mathcal{M} = (D, \zeta, \alpha)$ is computed by the formula $\zeta^{-1}\alpha$.
\end{proposition}

There is a natural geometric interpretation of a cycle $f = (x_1, \dots, x_n)$ in $\cyc(\zeta^{-1} \alpha)$: Let $\vartheta = \pi_\zeta(x_1)$, there is an associated primitive closed walk
$$
\gamma_{f} = (x_1\mathpunct{:} \alpha(x_1)) \cdots (x_n\mathpunct{:} \alpha(x_n))
$$ 
based at $\vartheta$. 
The face corresponding to $f$ is the connected component of $\widehat{\mathbb{S}_{|\mathcal{M}|}}$ on the left-hand side when we moving along $\gamma_f$. 

\begin{remark}
For the cycle $f$ mentioned above, 
by choosing a different vertex $\vartheta' = \pi_{\zeta}(x_i)$, we may define another 
closed walk $\gamma'_f$ associated to $f$ (based at $\vartheta'$). However, in our paper, the base point is not important, thus we often omit the base point. 
\end{remark}

By the construction of ribbon surfaces, there is a natural bijection between the set of faces of $\mathcal{M}$ and the set of boundary components of  $\mathbb{S}_\mathcal{M}$ (\cite[Proposition 2.2.7]{FL}). Which implies that the boundary components of $\mathbb{S}_\mathcal{M}$ may also be represented by a permutation on $D$. In fact, for a face with associated cycle $f = (x_1, \dots, x_n)$ in $\cyc(\zeta^{-1} \alpha)$, the corresponding boundary component is orientation preserving homotopic to the inverse of $\gamma_f$:
$$
\gamma_f^{-1} = (\alpha(x_n)\mathpunct{:} x_n) \cdots (\alpha(x_1)\mathpunct{:} x_1)
$$
which corresponding to a cycle $(\alpha(x_n), \dots, \alpha(x_1))$ in $\cyc(\zeta \alpha)$. 

\begin{proposition}
The permutation representing the boundary components of $\mathbb{S}_{\mathcal{M}}$ is computed by the formula $\zeta \alpha$.
\end{proposition}

\begin{example}
Let $\mathcal{M}$ be the combinatorial map as defined in Example \ref{exa-rs}. Then
$$
\zeta^{-1}\alpha = (15)(2436), \ \zeta \alpha = (1536)(24). 
$$
Whose cycles are representing the faces of $\mathcal{M}$ and the boundary components of 
${\mathbb{S}_{\mathcal{M}}}$ respectively.  
\end{example}

\begin{definition}
For a combinatorial map $\mathcal{M} = (D, \zeta, \alpha)$,
\begin{itemize}
\item[(1)] a cycle $f$ in $\cyc(\zeta^{-1} \alpha)$ is called a {\it face};
\item[(2)] a cycle $b$ in $\cyc(\zeta \alpha)$ is called a {\it boundary component}. 
\end{itemize}
\end{definition}

\subsubsection{Genus}

The genus $g(\mathcal{M})$ is defined to be the genus of $\widehat{\mathbb{S}_{\mathcal{M}}}$ (as well as $\mathbb{S}_{\mathcal{M}}$), thus 
$$
\#(\cyc(\zeta)) - \#(\cyc(\alpha)) + \#(\cyc(\zeta^{-1}\alpha)) = 2-2g(\mathcal{M}). 
$$

\subsubsection{Dual combinatorial maps} \label{sec-dual-com-map}
We recall what is the dual of a combinatorial map $\mathcal{M}$ (respecting the filling embedding): We put a new vertex inside each face of $\widehat{\mathbb{S}_{|\mathcal{M}|}}$ (the center of the face). Then, for any edge of the original map, we draw a new edge which intersects it in its midpoint transversally, and which connects the centers of the two faces adjacent to this original edge. 

\begin{proposition}[{\cite[Section 1.5.4.3]{LZ}}]
For a combinatorial map $\mathcal{M} = (D, \zeta, \alpha)$, its dual is $\mathcal{M}^* := (D, \alpha \zeta, \alpha)$.
\end{proposition}

\subsubsection{Mirror reflection}

The {\it mirror reflection} of a combinatorial map $\mathcal{M} = (D, \zeta, \alpha)$ is defined to be $\operatorname{mir}(\mathcal{M}) = (D, \zeta^{-1}, \alpha)$.

\subsubsection{Fundamental groups}
Let $\mathcal{M}$ be a combinatorial map. 
We recall the result characterizing the fundamental group 
$\pi_1(\widehat{\mathbb{S}_{\mathcal{M}}}, \vartheta)$ by reduced closed walks in $\mathcal{M}$. 


For a point $\vartheta \in \cyc(\zeta)$, define $C_{\vartheta}$ to be the free group generated by reduced closed walks based at the point $\vartheta$. 
For a boundary component $b = (x_1, \dots, x_\ell) \in \cyc(\zeta\alpha)$, let 
$$
\gamma_b = (x_1 \mathpunct{:} \alpha(x_1)) \cdots (x_\ell \mathpunct{:} \alpha(x_\ell))
$$ 
be the associated closed walk.
Since $\mathcal{M}$ is connected (as a ribbon graph), there are walks $\gamma_1, \gamma_2$ such that $\gamma_1 \gamma_b \gamma_2$ is a closed walk based at $\vartheta$. 
Let $\tilde{\gamma}_b$ be the reduced form of $\gamma_1 \gamma_b \gamma_2$. 

\begin{definition}
The {\it fundamental group of $\mathcal{M}$ based at $\vartheta$ } is defined to be 
$$
\pi_1({\mathcal{M}}, \vartheta) := C_{\vartheta} / \langle \tilde{\gamma}_b \rangle_{b \in \cyc(\zeta\alpha)}. 
$$ 
\end{definition}

\begin{proposition}[{\cite[Theorem 2.4.3]{FL}}] \label{prop-fundamental-group-M-S}
$\pi_1({\mathcal{M}}, \vartheta) \cong \pi_1(\widehat{\mathbb{S}_{\mathcal{M}}}, \vartheta)$. 
\end{proposition}

\begin{remark}
Since \(\mathcal{M}\) is connected, the choice of base point is irrelevant. We therefore omit it and write \(\pi_1(\mathcal{M})\), taking its generators to be loops. We write \(H_1({\mathcal{M}})\) for the first homology group of \(\widehat{\mathbb{S}_{\mathcal{M}}}\), which is the abelianization of \(\pi_1(\mathcal{M})\).
\end{remark}

We may define the intersection form
$$
\langle?, ? \rangle_{\mathcal{M}} \colon H_1(\mathcal{M}) \times H_1(\mathcal{M}) \to \mathbb{Z}
$$
combinatorially. Specifically, if $\gamma,\delta$ are two loops. We may assume their intersections are vertices, otherwise, if they have common subarcs, we may contract the subarcs as mentioned in Appendix \ref{sec-appendix-algorithm}. Then it is enough to define intersection number $\langle \gamma, \delta \rangle_{\mathcal{M}}$ locally as in Section \ref{sec-max-chord-dia}.

\subsection{Locally gentle quivers and algebras}

In this paper all algebras considered are basic. 
All modules over algebras are left modules.

\subsubsection{Locally gentle quivers}


Let $Q = (Q_0, Q_1, s, t)$ be a quiver. 
Despite the ambiguity, we use $Q_\ell$ to denote the set of paths of length $\ell$ obtained by concatenating arrows. 





\begin{definition}
A pair $\mathcal{Q} = (Q,\mathbb{I})$ consisting of a finite quiver $Q$ and a subset $\mathbb{I} \subset Q_2$, is called a {\it locally gentle quiver} if it satisfies the following conditions.
\begin{itemize}
\item[(1)] The quiver $Q$ is connected, and $\#(s^{-1}(v) ), \#(t^{-1}(v)) \leq 2$ for every vertex $v \in Q_0$. 
\item[(2)] For every arrow $a \in Q_1$, there is at most one arrow $a_1 $ such that 
 $a a_1 \in  \mathbb{I}$, and at most  one arrow $a_2 $ such that
$a_2 a  \in \mathbb{I}$;
 and there is at most one arrow $a_3 $ such that 
 $a a_3 \notin \mathbb{I}$, and at most one arrow $a_4 $ such that 
 $a_4 a  \notin \mathbb{I}$.
\end{itemize}
\end{definition}

Two locally gentle quivers $\mathcal{Q} = (Q,\mathbb{I})$, $\mathcal{Q}' = (Q',\mathbb{I}')$ are said to be isomorphic if there is an isomorphism $\varphi = (\varphi_0, \varphi_1): Q \to Q'$ of quivers (i.e., $\varphi_0: Q_0 \to Q'_0$, $\varphi_1: Q_1 \to Q'_1$ are bijections satisfying $s' \circ \varphi_1 = \varphi_0 \circ s$, $t' \circ \varphi_1 = \varphi_0 \circ t$), such that the induced function
$$
{\varphi}_\mathbb{I} : \mathbb{I} \to \mathbb{I}', \ a_i a_j \mapsto \varphi_1(a_i) \varphi_1(a_j)
$$
is bijective. 


\begin{definition}
Let $\mathcal{Q}$ be a locally gentle quiver. 
\begin{enumerate}
\item A path $p = a_1 \cdots a_\ell \in Q_\ell$ is called a {\it (direct) permitted path} if $a_i a_{i+1} \notin \mathbb{I}$ for $1 \leq i < \ell$.
\item A path $p$ is called an {\it inverse permitted path} if $p^{-1}$ is a permitted path.
\item A permitted path $p$ is called is a {\it maximal permitted path} if it is a permitted path but neither $a p$ nor $p a$ is  permitted for all arrows $a$.
\end{enumerate}
In addition, if $v \in Q_0$ with $\#(s^{-1}(v)), \#(t^{-1}(v)) \leq 1$,
then we consider $e_v$ as a (trivial) maximal permitted path in the following cases:
\begin{itemize}
\item[(i)] either there are no arrows $a$ with $s(a) = v$ or there are no arrows $a$ with $t(a) = v$; 
\item[(ii)] we have arrows $a, b$ with $s(b) = v = t(a)$ and $ab \notin \mathbb{I}$. 
\end{itemize} 

\end{definition}

\begin{definition}
Let $\mathcal{Q}$ be a locally gentle quiver. We say a (primitive) cycle $c = a_1 \cdots a_\ell \in Q_\ell$ is a 
{\it (primitive) permitted cycle} if $a_i a_{i+1} \notin \mathbb{I}$ for $1 \leq i < \ell$ and $a_\ell a_1 \notin \mathbb{I}$.
\end{definition}

\begin{definition}
Let $\mathcal{Q}$ be a locally gentle quiver. 
We say a path $\tilde{p} = a_1 \cdots a_\ell \in Q_\ell$
\begin{enumerate}
\item is a {\it forbidden path} if $a_i a_{i+1} \in \mathbb{I}$ for $1 \leq i < \ell$;
\item is a {\it maximal forbidden path} if it is a forbidden path but neither $a \tilde{p}$ nor $\tilde{p} a$ is forbidden for all arrows $a$.
\end{enumerate}
In addition, if $v \in Q_0$ with $\#(s^{-1}(v)), \#(t^{-1}(v)) \leq 1$,
then we consider $e_v$ as a (trivial) maximal forbidden path in the following cases:
\begin{itemize}
\item[(i)] either there are no arrows $a$ with $s(a) = v$ or there are no arrows $a$ with $t(a) = v$; 
\item[(ii)] we have arrows $a, b$ with $s(b) = v = t(a)$ and $ab \in \mathbb{I}$. 
\end{itemize}
\end{definition}

We visualize a (maximal) forbidden path as following. 
$$ 
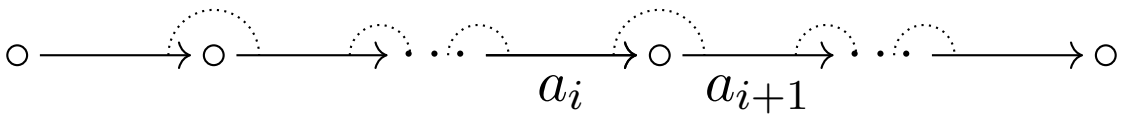
\begin{tikzpicture}
\draw (-2,0) circle[radius= 0.17 em];
\draw (-0.7,0) circle[radius= 0.17 em];
\draw (0.4,0) node[right] {$\cdots$};
\draw (2.25,0) circle[radius= 0.17 em];
\draw (3.35,0) node[right] {$\cdots$};
\draw (5.2,0) circle[radius= 0.17 em];

\draw (1.6,0) node[below] {$a_i$};
\draw (2.9,0) node[below] {$a_{i+1}$};

\draw[->] (-1.85, 0) --  (-0.85,0) ; 
\draw[->] (-0.55, 0) --  (0.45,0) ; 
\draw[->] (1.1, 0) --  (2.1,0) ; 
\draw[->] (1.1, 0) --  (2.1,0) ; 
\draw[->] (2.4, 0) --  (3.4,0) ; 
\draw[->] (4.05, 0) --  (5.05,0) ; 

\draw[densely dotted] (-1, 0) arc (180:0:0.3);
\draw[densely dotted] (0.2, 0) arc (180:0:0.2);
\draw[densely dotted] (0.85, 0) arc (180:0:0.2);
\draw[densely dotted] (1.945, 0) arc (180:0:0.3);
\draw[densely dotted] (3.15,0) arc (180:0:0.2);
\draw[densely dotted] (3.80,0) arc (180:0:0.2);
\end{tikzpicture}
$$

\begin{definition}
Let $\mathcal{Q}$ be a locally gentle quiver. We say a (primitive) cycle $\tilde{c} = a_1 \cdots a_\ell \in Q_\ell$ is a 
{\it (primitive) forbidden cycle} if $a_i a_{i+1} \in \mathbb{I}$ for $1 \leq i < \ell$ and $a_\ell a_1 \in \mathbb{I}$.
\end{definition}

We visualize a primitive forbidden cycle as following. 
$$
        
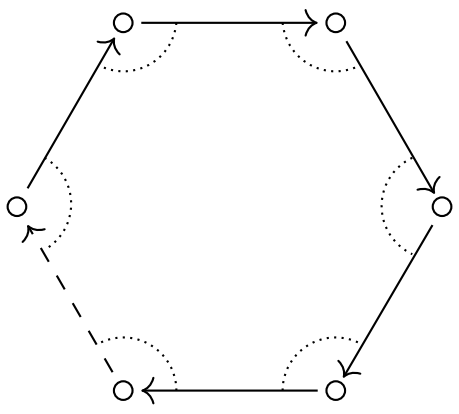
\begin{tikzpicture}[x=20, y=20, baseline=(current bounding box)]
            \draw[->] (-1.9, 0.173) --  (-1.08,1.5916) ; 
            \draw[->] (-0.83,1.73) -- (0.83, 1.73) ; 
            \draw[->] (1.1, 1.557) -- (1.93, 0.1211) ; 
            \draw[->] (1.91, -0.173) -- (1.07, -1.6089) ; 
            \draw[->] (0.83, -1.73) -- (-0.83, -1.73) ; 
            \draw[dashed,->] (-1.1, -1.557) -- (-1.9,-0.173) ; 
            \draw (-2,0) circle[radius= 0.16 em];
            \draw (-1,1.73) circle[radius= 0.16 em];
            \draw (1, 1.73) circle[radius= 0.16 em];
            \draw (2, 0) circle[radius= 0.16 em];
            \draw (1, -1.73) circle[radius= 0.16 em];
            \draw (-1, -1.73) circle[radius= 0.16 em];
            \draw[densely dotted] (-0.5, 1.73) arc (-5:-115:0.5);
            \draw[densely dotted] (0.5, 1.73) arc (-175:-65:0.5);
            \draw[densely dotted] (-0.5, -1.73) arc (0:120:0.5);
            \draw[densely dotted] (0.5, -1.73) arc (180:60:0.5);
            \draw[densely dotted] (1.72, 0.46) arc (115:245:0.5);
            \draw[densely dotted] (-1.74, 0.46) arc (60:-60:0.5);
        \end{tikzpicture}
        $$

Denote by $\mathfrak{m}(\mathcal{Q})$ and $\tilde{\mathfrak{m}}(\mathcal{Q})$ the sets of maximal permitted paths and maximal forbidden paths respectively, and define
\begin{align*}
{\mathfrak{c}}(\mathcal{Q}):=& \{ \text{primitive permitted cycles} \} / \sim^{r}, \\
\tilde{\mathfrak{c}}(\mathcal{Q}):=& \{ \text{primitive forbidden cycles} \} / \sim^{r}.
\end{align*}


\begin{remark}
Inclusion of the trivial case ensures that every vertex of $Q$ appears in exactly two paths in $\mathfrak{m}(\mathcal{Q}) \cup \mathfrak{c}(\mathcal{Q})$ and exactly two paths in $\tilde{\mathfrak{m}}(\mathcal{Q}) \cup \tilde{\mathfrak{c}}(\mathcal{Q})$. 
\end{remark}

\begin{lemma}[{\cite[Lemma 2.8]{FOZ}}] \label{rem-maxpath}
Let $\mathcal{Q}$ be a locally gentle quiver with $Q_1$ nonempty.
Each arrow either contained in a unique maximal permitted path of length $\geq 1$, or contained in a unique primitive permitted  cycle.
\end{lemma}

Dually, we have the following.

\begin{lemma}
Let $\mathcal{Q}$ be a locally gentle quiver with $Q_1$ nonempty.
Each arrow either contained in a unique maximal forbidden path of length $\geq 1$, or contained in a unique primitive forbidden  cycle.
\end{lemma}

\subsubsection{Locally gentle algebras}

For a quiver $Q$, we form its {\it path algebra} $\Bbbk Q$, whose basis is 
$$
\{p \in Q_\ell \mid \ell \geq 0\}
$$ 
and whose multiplication is given by concatenation of paths (from left to right). 

\begin{definition}
An algebra $A$ is called a {\it locally gentle algebra} if it is isomorphic to an algebra $\Bbbk Q/(\mathbb{I})$ where $\mathcal{Q} = (Q,\mathbb{I})$ is a locally gentle quiver. If in addition, $A$ is finite dimensional, then $A$ is called a {\it gentle algebra} and $\mathcal{Q}$ is called a {\it gentle quiver}. 
\end{definition}


The following lemma follows from Corollary \ref{cor-quiver-mono-rela}. 

\begin{lemma} \label{lem-hy}
There is a one-to-one correspondence
$$
\{\text{locally gentle quivers}\}/\cong\, \overset{1:1}{\longleftrightarrow} \{ \text{locally gentle algebras} \}/ \cong. 
$$
Which restricts to the following one-to-one correspondence
$$
\{\text{gentle quivers}\}/\cong\, \overset{1:1}{\longleftrightarrow} \{ \text{gentle algebras} \}/\cong.
$$
\end{lemma}

\subsubsection{Global dimension}

\begin{lemma}[\cite{AH}] \label{lem-gldim}
Let $\mathcal{Q} $ be a locally gentle quiver and $A=\k Q/(\mathbb{I})$. 
Then $\gldim A$ is finite if and only if $\tilde{\mathfrak{c}}(\mathcal{Q})$ is empty.
Moreover, if $\gldim A < \infty$, then it equals the maximal length of paths in $\tilde{\mathfrak{m}}({\mathcal{Q}})$. 
\end{lemma}

\subsubsection{Koszulness}

\begin{definition}[{\cite[Definition 1.2.1]{BVW}}]
A positively graded algebra $A = \bigoplus_{i \geq 0} A_i$ is called {\it Koszul} if $A_0$ is semisimple and if the graded left $A$-module $A_0$ admits a graded projective resolution 
$$
\xymatrix{
\cdots \ar[r] &P^i \ar[r] &\cdots \ar[r]  & P^1 \ar[r] & P^0 \ar[r] & A_0 \ar[r] & 0 
}
$$
such that each $P^i$ is generated by its component in degree $i$, i.e., $P^i = AP^{i}_i$.
\end{definition}

The Koszul dual $A^!$ of a Koszul algebra $A$ is defined to be the Yoneda algebra $\operatorname{Ext}_A(A_0,A_0)$ \cite{BVW}. It is well known that $A^!$ is again a Koszul algebra, and $(A^!)^!\cong A$ as graded algebras.

\begin{definition}
The {\it Koszul dual} of a locally gentle quiver $\mathcal{Q} = (Q, \mathbb{I})$ is the locally gentle quiver $\mathcal{Q}^! = (Q^!, \mathbb{I}^!)$ defined as follows.
\begin{itemize}
\item[(1)] The quiver $Q^!$ is defined to the opposite quiver of $Q$, that is, the quiver obtained from $Q$ by reversing all arrows.
\item[(2)] The subset $\mathbb{I}^! \subset (Q^!)_2$ is the opposite of the paths in $Q_2$ that do not appear in $\mathbb{I}$. 
\end{itemize} 
\end{definition}

\begin{proposition}[{\cite[Proposition 3.4]{BH}}] \label{prop-kos}
Let $\mathcal{Q}$ be a locally gentle quiver, and $A = \k Q/(\mathbb{I})$.
Then $A$ (with grading given by path lengths) is Koszul. The Koszul dual $A^!$ of $A$ is isomorphic to the locally gentle algebra $\k Q^!/(\mathbb{I}^!)$, where $\mathcal{Q}^! = (Q^!, \mathbb{I}^!)$ is the Koszul dual of $\mathcal{Q}$.
\end{proposition}

\section{Marked combinatorial maps} \label{section-marked-map}

\subsection{Definitions} \label{sub-defn-marked-map}

Let $\mathcal{M} = (D, \zeta , \alpha)$ be a combinatorial map. 
A function $\iota: V \to D$, where $V \subseteq  \cyc(\zeta)$,  is called a {\it marking function} associated to $V$ if $\pi_{\zeta} \circ \iota(\vartheta) = \vartheta$, for all $ \vartheta \in V$. 
\begin{enumerate}
\item Denoted by $\mathscr{I}: = \im \iota$; a dart in $\mathscr{I}$ is called an {\it initial dart}, and a dart in $\zeta^{-1}(\mathscr{I})$ is called a {\it terminal dart}. 
\item A vertex in $V$ is called a {\it boundary point}, and a vertex in $\cyc(\zeta) - V$ is called an {\it interior point}. 
\end{enumerate}

\begin{definition} \label{defn-marked-map}
A {\it marked combinatorial map} (marked map for short) is a pair $\mathcal{A} = (\mathcal{M}, \iota)$ where $\mathcal{M} = (D, \zeta, \alpha)$ is a combinatorial map, and 
$\iota: V \to D$ is a marking function associated to some subset $V \subseteq \cyc(\zeta)$. 
In addition, a marked map $\mathcal{A}$ is called {\it fully-marked} if $V = \cyc(\zeta)$.
\end{definition}

For convenience, we will also write a marked map $\mathcal{A}$ as a quadruple $\mathcal{A} = (D,\zeta, \alpha, \iota)$.

\begin{remark} 
The notion of marked maps is also a generalization of the notion of rooted combinatorial maps, each of which has exactly one initial dart.
\end{remark}

\begin{example}\label{exam-dia-1}
Let  
$$
\mathcal{M} = ( D = \{1, \dots, 6 \}, \zeta = (1)(23)(456), \alpha = (12)(34) (56) ),
$$
and define a marking function
$$
\iota: V = \{\pi_\zeta(1), \pi_\zeta(4) \} \to D, \ 
\pi_\zeta(1) \mapsto 1, \pi_\zeta(4) \mapsto 5. 
$$
Then $\mathcal{A} = (\mathcal{M},  \iota)$ is a marked map. 
\end{example}

\begin{convention}
For simplicity, we will hat the initial darts in the cycle notation of $\zeta$, so we may omit to define the marking function. For instance, we write the $\mathcal{A}$ in Example \ref{exam-dia-1} as 
$$
\mathcal{A} = (D = \{1, \dots, 6 \},  \zeta = ({\hat{1}})(23)({4}\hat{5}6), \alpha = (12)(34) (56) ).
$$
\end{convention}

A morphism $\psi: (D,\zeta, \alpha, \iota) \to (D',\zeta', \alpha', \iota')$ of marked maps is a morphism of combinatorial maps which compatible with the marking functions, i.e., we have the following commutative diagram
$$
\xymatrix{
V \ar[r]^-{\psi_{\zeta}|_{V}} \ar[d]_-{\iota} & V' \ar[d]^-{\iota'} \\
D \ar[r]^-{\psi} & D'.
}
$$
Where $\psi_\zeta: \cyc(\zeta) \to \cyc(\zeta')$ is the function induced by $\zeta' \circ \psi = \psi \circ \zeta$.

\begin{example}
A marked map is called {\it trivial} if it is isomorphic to the following marked map
$$
\mathcal{A} = (\{1,2\}, (\hat{1})(\hat{2}), (12)). 
$$
\end{example}

\begin{example}
Let 
$$
\mathcal{A} = (\{1, \dots, 6 \}, ({1}23)(\hat{4}5{6}) , (14) (25) (36)), 
$$
and
$$
\mathcal{A'} = (\{1, \dots, 6 \}, (\hat{1}23)(456) , (14)(25)(36))
$$
be two marked maps. 
Then the morphism $\psi : \mathcal{A} \to \mathcal{A}'$ defined by
$$
\psi: D \to  D', \ 1 \mapsto 4, 2 \mapsto 5, 3 \mapsto 6, 4 \mapsto 1, 5 \mapsto 2, 6 \mapsto 3,
$$
is an isomorphism. 
\end{example}

\subsubsection{Vertex sequences}

We will also use the language of sequences to characterize the vertices. 

\begin{definition}
Let $\mathcal{A}$ be a marked map, and $\mathbf{x} = x_1, \dots, x_\ell$ a sequence of darts. We say $\mathbf{x}$
\begin{itemize}
\item[(1)] is a  {\it maximal vertex sequence} if $(x_1, \dots, x_\ell) \in V$ is a boundary point such that $x_1 \in \mathscr{I}$. 
\item[(2)] is a  {\it cyclic vertex sequence} if $(x_1, \dots, x_\ell) \in \cyc (\zeta) - V$ is an interior point. We identify two cyclic
vertex sequences if they correspond to the same cycle. 
\end{itemize}
Denote by $\mathrm{MVS}(\mathcal{A})$ and $\mathrm{CVS}(\mathcal{A})$ the sets of maximal and cyclic vertex sequences respectively, and 
$\mathrm{VS}(\mathcal{A}) = \mathrm{MVS}(\mathcal{A}) \cup \mathrm{CVS}(\mathcal{A})$ the set of vertex sequences. 
\end{definition}

\begin{remark}
A maximal vertex sequence of length $1$ is a dart $x$ such that $x = \zeta(x) \in \mathscr{I}$. In this case, we say $x$ is an {\it isolated vertex dart}, and $\pi_\zeta(x)=(\hat{x})$ an {\it isolated boundary point}.
\end{remark}

\subsection{
\texorpdfstring{The $\iota$-embeddings}{The iota-embeddings}
} \label{subsec-iota-embed}

Let $\mathcal{A} = (\mathcal{M}, \iota)$ be a marked map, 
and $\mathbb{S}_{\mathcal{M}}$ the ribbon surface associated to $\mathcal{M}$.
By using the marking function $\iota: V \to D$, we can define an {\it $\iota$-embedding} of $\mathcal{M}$ in  $\mathbb{S}_{\mathcal{M}}$:
each boundary point $\vartheta \in V$ lies in the middle of the unlabelled side of $P_{\vartheta}$ between sides labeled $\zeta^{-1}(\iota(\vartheta))$ and $\iota(\vartheta)$  in the counter-clockwise orientation (which implies that $\vartheta$ lies in the boundary $\partial \mathbb{S}_{\mathcal{M}}$),
each interior point $\vartheta' \in \cyc(\zeta) - V$ is the center of the corresponding polygon $P_{\vartheta'}$, and the darts of $\mathcal{M}$ are lines joining the vertices to the middle of the side with the same label.
This embedding is unique up to homotopy relative to $\partial \mathbb{S}_{\mathcal{M}}$ (\cite[Proposition 1.6]{OPS}).
Denote by $\mathbb{S}_{|\mathcal{A}|}$ the ribbon surface with the $\iota$-embedding, and 
$\widehat{\mathbb{S}_{|\mathcal{A}|}}$ the surface with boundary obtained from $\mathbb{S}_{|\mathcal{A}|}$ by gluing an open disk to each boundary component without boundary points. 

\begin{remark}
Similar to $\mathbb{S}_{|\mathcal{M}|}$, we can first draw the polygons with embedding and then glue them together to get ${\mathbb{S}_{|\mathcal{A}|}}$ as in the following example.
\end{remark}

\begin{example} \label{exm-iota-embed}
Let
$$
\mathcal{A} = (\{1,2,3,4,5,6 \}, (123)(4\hat{5})(\hat{6}), (14)(25)(36)),
$$
be a marked map.
We draw $\mathbb{S}_{|\mathcal{A}|}$ in Figure \ref{fig-exaiemb} (compare to figures in Example \ref{exa-rs}),
and draw $\widehat{\mathbb{S}_{|\mathcal{A}|}}$ in Figure \ref{fig-exaiemb-2}. 

\begin{figure}[H]
	\centering
\begin{tikzpicture}[scale=1.1]   
\begin{scope}[decoration={markings,mark=at position 0.5 with {\arrow{>}}}]

\draw[thick] (-0.1,2) arc (90:270:2);
\draw[thick] (-0.1,-1) arc (-90:-270:1);
\draw[thick] (-0.1,1) to (-0.1,2);
\draw[thick] (-0.1,-2) to (-0.1,-1);

\draw[thick] (0.3,1) arc (90:-90:1);
\draw[thick] (2.179,0.684) arc (20:90:2);
\draw[thick] (0.3,-2) arc (-90:-20:2);
\draw[thick] (0.3,2) to (0.3,1);
\draw[thick] (0.3,-1) to (0.3,-2);
\draw[thick] (2.179,-0.684) to[bend left=35] (2.179,0.684);

\draw[thick] (2.179+0.3,0.684) to[bend right=35] (2.179+0.3,-0.684);
\draw[thick] (2.179+0.3,-0.684) to[bend right=85] (2.179+0.3,0.684);

\draw[thin, dotted] (-0.1,2) to (0.3,2);
\draw[thin, dotted] (-0.1,1) to (0.3,1);
\draw[thin, dotted] (-0.1,-2) to (0.3,-2);
\draw[thin, dotted] (-0.1,-1) to (0.3,-1);
\draw[thin, dotted] (2.179+0.3,0.684) to (2.179,0.684);
\draw[thin, dotted] (2.179+0.3,-0.684) to (2.179,-0.684);



\draw[red] (1.8,0) to (1.951,0);
\draw[red]  (2.25,0) to (2.88,0);
\draw[red] (0.3,1.5) arc (90:-90:1.5);
\draw[red] (-0.1,1.5) to[bend right=37] (-2.1,0);
\draw[red] (-0.1,-1.5) to[bend left=37] (-2.1,0);

\draw[red,fill=red] (-2.1,0) circle (1.6pt);
\filldraw[black,red] (1.8,0) circle (1.6pt);
\draw[red,fill=red] (2.88,0) circle (1.6pt);


\draw[thick] (0+8,0) circle (2);
\draw[thick] (0+8,0) circle (1);
\draw[red] (1.5+8,0) to (2+8,0);
\draw[red] (0+8,1.5) arc (90:-90:1.5);
\draw[red] (0+8,1.5) to[bend right=37] (-2+8,0);
\draw[red] (0+8,-1.5) to[bend left=37] (-2+8,0);

\node[left] at (-1.7+8,0.5) {\tiny $4$};
 \node[right] at (-1.85+8,-0.5) {\tiny $5$};
 \node[left] at (1.5+8,0.4) {\tiny $1$};
\node[right] at (1.45+8,0.15) {\tiny $3$};
\node[right] at (1.35+8,-0.4) {\tiny $2$};
\node[below] at (1.9+8,0) {\tiny $6$};

\draw[red,fill=red] (-2+8,0) circle (1.6pt);
\filldraw[black,red] (1.5+8,0) circle (1.6pt);
\draw[red, fill=red] (2+8,0) circle (1.6pt);
\end{scope}
\end{tikzpicture}
\caption{$\mathbb{S}_{|\mathcal{A}|}$ (right) obtained by gluing polygons with embedding (left). 
} 
\label{fig-exaiemb}
\end{figure}
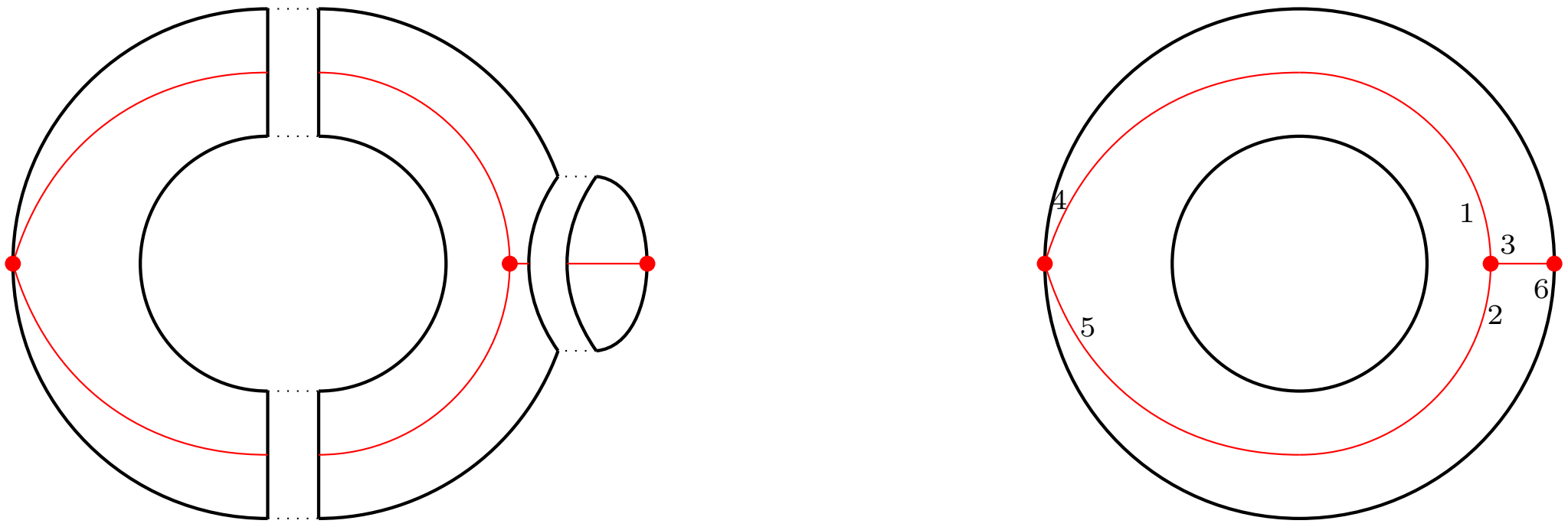

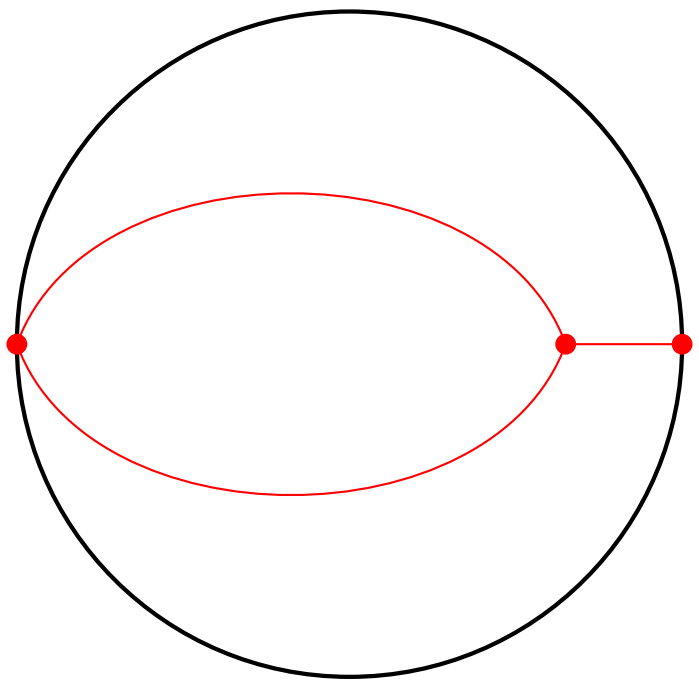
\begin{figure}[H]
	\centering
\begin{tikzpicture}[scale=1.1]   
\begin{scope}[decoration={markings,mark=at position 0.5 with {\arrow{>}}}]

\draw[thick] (0,0) circle (2);
\draw[red] (1.3,0) to (2,0);
\draw[red] (1.3,0) to[bend right=70] (-2,0);
\draw[red] (1.3,0) to[bend right=-70] (-2,0);

\draw[red,fill=red] (-2,0) circle (1.6pt);
\filldraw[black,red] (1.3,0) circle (1.6pt);
\draw[red, fill=red] (2,0) circle (1.6pt);
\end{scope}
\end{tikzpicture}
\caption{$\widehat{\mathbb{S}_{|\mathcal{A}|}}$, the surface with boundary obtained from  $\mathbb{S}_{|\mathcal{A}|}$.} 
\label{fig-exaiemb-2}
\end{figure}

\end{example}

\begin{remark}
If we cut the surface
$\widehat{\mathbb{S}_{|\mathcal{A}|}}$ along edges in $\mathcal{A}$ then the surface will split into polygons whose corners are vertices and whose sides are either edges or segments of the boundary. Note that for each polygon, all or all but one side must be edges (since this embedding is deformed by the filling embedding). If every side of the polygon is an edge then we call the polygon {\it closed}; if one side is a boundary segment  (called the {\it boundary side}) then we call the polygon {\it open}. 
\end{remark}

\subsubsection{Boundary points} \label{subsub-bound-point}
Let $\mathcal{A}$ be a marked map, $b = (x_1, \dots, x_n)$ a boundary component, and $f = (y_1, \dots, y_m)$ a face. 
Define
$$
\mathsf{n}(b) := \#\{ \text{initial darts incident to } b\},
$$
and
$$
\mathsf{n}^o(f) := \#\{ \text{terminal darts incident to } f \}.
$$

We say a boundary point $\vartheta \in V$ lying on $b$ if in the ribbon surface $\mathbb{S}_{|\mathcal{A}|}$ with $\iota$-embedding,  $\vartheta$ lying on the boundary component of $\partial \mathbb{S}_{|\mathcal{A}|}$ corresponding to $b$. 

Note that for a boundary point $\vartheta$ such that $\iota(\vartheta) = x$.
By the description of $\iota$-embedding in Section \ref{subsec-iota-embed}, 
the corresponding polygon with embedding is similar to the picture below. 
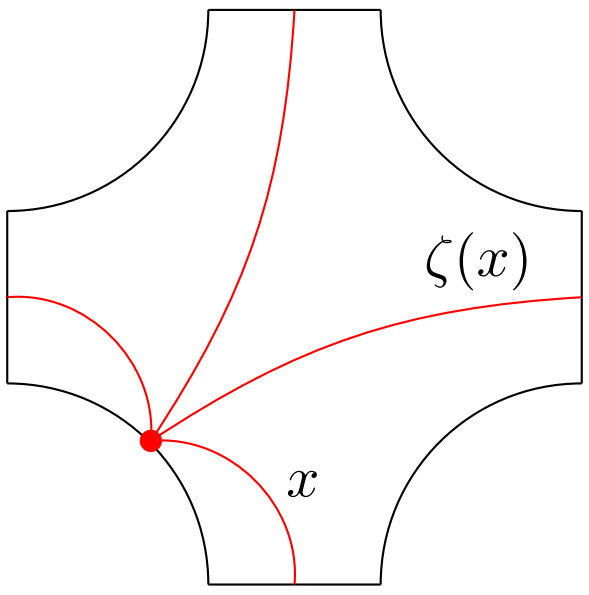
\begin{figure}[H]
	\centering
\begin{tikzpicture}[scale=1.9]   
\begin{scope}[decoration={markings,mark=at position 0.5 with {\arrow{>}}}]

\draw (-0.3,1) to (0.3,1);
\draw (-0.3,-1) to (0.3,-1);
\draw (-1,-0.3) to (-1,0.3);
\draw (1,-0.3) to (1,0.3);

\draw (0.3,1) to[bend left=-45] (1,0.3);
\draw (-0.3,1) to[bend left=45] (-1,0.3);
\draw (1,-0.3) to[bend left=-45] (0.3,-1);
\draw (-0.3,-1) to[bend left=-45] (-1,-0.3);

\draw[red] (-0.5,-0.5) to[bend left=+50] (0,-1);
\draw[red] (-0.5,-0.5) to[bend left=15] (1,0);
\draw[red] (-0.5,-0.5) to[bend left=-15] (0,1);
\draw[red] (-0.5,-0.5) to[bend left=-50] (-1,0);


\draw[red,fill=red] (-0.5,-0.5) circle (1pt);


\node[right] at (-0.1,-0.65) {$x$};
\node[right] at (0.38,0.125) {$\zeta(x)$};

\end{scope}
\end{tikzpicture}
\end{figure}
Thus we get the following result. 

\begin{lemma} \label{lem-bound-pt-lying-bound}
A boundary point $\vartheta$ lying on $b$ if and only if $\iota(\vartheta)$ incident to $b$. In particular, the number of boundary points lying on $b$ equals $\mathsf{n}(b)$. 
\end{lemma}

By above lemma, we will say $b$ is {\it point-free} if $\mathsf{n}(b) = 0$.

By similar reasoning, 
for $f$, if there are $k$ terminal darts $y_{i_1}, \dots, y_{i_k}$ incident to $f$, then the face (annulus) in $\mathbb{S}_{|\mathcal{M}|}$ 
corresponding to $f$ is divided into $k$ polygons in $\mathbb{S}_{|\mathcal{A}|}$ by pulling the vertices in $\{\pi_\zeta(y_{i_j})\} \subset V$ to boundaries.
Thus we will say $f$ is {\it undivided} if $\mathsf{n}^o(f) = 0$.

In addition to the reasons mentioned above, 
it turns out that the initial darts incident to $b$ and the terminal darts incident to $f$ are also very important in the subsequent discussion. 

\begin{convention}
We hat the initial darts in the cycle notation of $\zeta\alpha$, and underline the terminal darts in the cycle notation of $\zeta^{-1} \alpha$. For instance, for $\mathcal{A}$ in Example \ref{exm-iota-embed}, we write 
$$
\zeta^{-1}\alpha = (15)(2\underline{4}3 \underline{6}), \ \zeta \alpha = (1\hat{5}3\hat{6})(24). 
$$
\end{convention}

\subsubsection{Genus}

The genus of a marked map is defined to be $g(\mathcal{A}) = g(\mathcal{M})$.

\subsubsection{Surfaces with stops} \label{subsub-surface-stop}

For surfaces with stops, we refer to \cite{HKK, LP}. 
As we mentioned in the introduction, we can obtain
a surface with stops together with an embedding $\Sigma_{|\mathcal{A}|}$
by performing the following operations on $\mathbb{S}_{\mathcal{|\mathcal{A}|}}$:
\begin{enumerate}
\item Attach one boundary component to each interior point. 
\item For each boundary containing boundary points, insert additional points (called {\it stops}) so that the boundary points and stops alternate along the boundary.
\item For edges whose endpoints meet at a common vertex (note that every vertex now lies on some boundary component), move these endpoints along the boundary component to separate them, thereby eliminating intersections. We also require all endpoints do not touch stops during moving. 
\item Remove original vertices. 
\end{enumerate}
Write $\Lambda_\mathcal{A} \subset \partial \Sigma_{|\mathcal{A}|}$ as the set of stops on $\Sigma_{|\mathcal{A}|}$.
In this setting, a point-free boundary component is called a fully-stopped boundary component. 
We use $\Sigma_\mathcal{A}$ to denote the surface with boundary obtained from remove boundary points and edges in $\Sigma_{|\mathcal{A}|}$.

\begin{example} 
Consider the marked map $\mathcal{A}$ in Example \ref{exm-iota-embed}.
After performing the operations mentioned above on $\mathbb{S}_{|\mathcal{A}|}$ in  Figure \ref{fig-exaiemb}, we obtain $\Sigma_{|\mathcal{A}|}$
as depicted in Figure \ref{fig-embed-surface-stop}. 
\begin{figure}[H]
	\centering
\begin{tikzpicture}[scale=1.1]   
\begin{scope}[decoration={markings,mark=at position 0.5 with {\arrow{>}}}]


\draw[thick] (0,0) circle (2);
\draw[thick, blue] (-0.7,0) circle (0.5);
\draw[thick] (1.3,0) circle (0.35);
\draw[red] (1.65,0) to (2,0) ;
\draw[red] (1.3,0.35) to[bend right=50] (-1.92,0.55);
\draw[red] (1.3,-0.35) to[bend left=50] (-1.92,-0.55);

\draw[blue,fill=blue] (0,2) circle (1.6pt);
\draw[blue,fill=blue] (0,-2) circle (1.6pt);



\end{scope}
\end{tikzpicture}
\caption{$\Sigma_{|\mathcal{A}|}$. We use blue circles for stops, and blue boundary component for fully-stopped boundary component.} 
\label{fig-embed-surface-stop}
\end{figure}
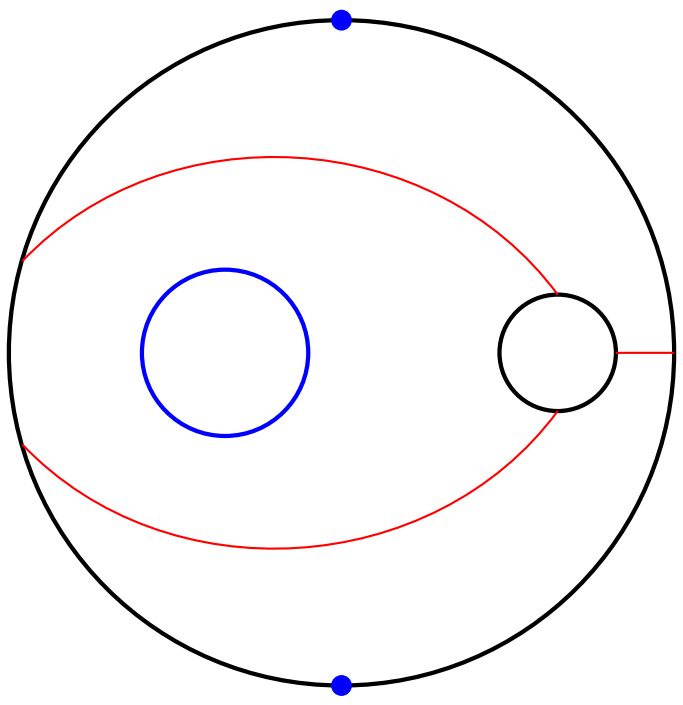
\end{example}

\subsection{Face and boundary sequences}

\begin{definition}
Let $\mathcal{A}$ be a marked map, and $\mathbf{x} = x_1, \dots, x_\ell$ a sequence of darts. We say $\mathbf{x}$
\begin{itemize}
\item[(1)] is a  {\it maximal face sequence} if 
\begin{itemize}
\item[(1a)] $\zeta^{-1} \alpha (x_i) = x_{i+1}$ for $1 \leq i < \ell$,  and 
\item[(1b)] $x_1, \zeta^{-1}\alpha(x_\ell) \in \zeta^{-1}(\mathscr{I})$,  and 
\item[(1c)] $x_j \notin \zeta^{-1}(\mathscr{I}),  \text{ for } 1 < j \leq \ell$; 
\end{itemize}
\item[(2)] is a  {\it maximal boundary sequence} if 
\begin{itemize}
\item[(2a)] $\zeta \alpha (x_i) = x_{i+1}$ for $1 \leq i < \ell$, and
\item[(2b)]  $x_1, \zeta \alpha (x_\ell) \in \mathscr{I}$, and
\item[(2c)] $x_j \notin \mathscr{I} \text{ for } 1 < j \leq \ell$;
\end{itemize}
\item[(3)] is a {\it cyclic face sequence} if $f = (x_1, \dots, x_\ell)$ is an undivided face. 
We identify two cyclic face sequences if they correspond to the same cycle in $\cyc(\zeta^{-1} \alpha)$;
\item[(4)] is a {\it cyclic boundary sequence} if $b = (x_1, \dots, x_\ell)$ is a point-free boundary component. We identify two cyclic boundary sequences if they correspond to the same cycle in $\cyc(\zeta\alpha)$. 
\end{itemize}
Denote by $\mathrm{MFS}(\mathcal{A})$ and $\mathrm{CFS}(\mathcal{A})$ (resp. $\mathrm{MBS}(\mathcal{A})$ and  $\mathrm{CBS}(\mathcal{A}))$, the sets of maximal and cyclic face sequences (resp. boundary sequences), respectively, and 
$$
\mathrm{FS}(\mathcal{A}): = \mathrm{MFS}(\mathcal{A}) \cup \mathrm{CFS}(\mathcal{A}) \quad (\text{resp. } \mathrm{BS}(\mathcal{A}): = \mathrm{MBS}(\mathcal{A}) \cup \mathrm{CBS}(\mathcal{A})) 
$$
the set of face sequences (resp. boundary sequences).
Moreover, $\len(\mathbf{x}) := \ell$ is called the length of the sequence $\mathbf{x}$. 
\end{definition}

\begin{remark}
In particular, a maximal face (resp. boundary) sequence of length $1$ is a dart $x$ such that $x, \zeta^{-1} \alpha(x) \in\zeta^{-1}( \mathscr{I})$ (resp. $x, \zeta\alpha(x) \in  \mathscr{I}$). In this case, we say $x$ is an {\it isolated face dart} (resp. {\it isolated boundary dart}). 
\end{remark}

For a sequence of darts $\mathbf{x} = x_1, \dots, x_\ell$, we define its reversed sequence 
$$
\mathbf{x}^{rev} = x_\ell, \dots, x_1. 
$$
For a permutation $\sigma$ on $D$, define a sequence 
$$
\sigma(\mathbf{x}) = \sigma(x_1), \dots, \sigma(x_\ell). 
$$
The following lemma is easy to check.

\begin{lemma} \label{lem-bij-theta}
The function
$$
\theta: \mathrm{FS}(\mathcal{A}) \to \mathrm{BS}(\mathcal{A}), \ \mathbf{x} \mapsto \alpha(\mathbf{x}^{rev})
$$
is a bijection such that $\theta(\mathrm{MFS}(\mathcal{A})) = \mathrm{MBS}(\mathcal{A})$ and 
$\theta(\mathrm{CFS}(\mathcal{A})) = \mathrm{CBS}(\mathcal{A})$. 
\end{lemma}

For a sequence $\mathbf{x} = x_1, \dots, x_\ell$ in $\mathrm{FS}(\mathcal{A})$ or $\mathrm{BS}(\mathcal{A})$,
write $w_{\mathbf{x}} = \{ x_1, \dots, x_\ell \}$. 

\begin{lemma} \label{lem-FS-partition}
The collection $\{w_{\mathbf{x}}\}_{\mathbf{x} \in \mathrm{FS}(\mathcal{A})}$ (resp. $\{w_{\mathbf{x}}\}_{\mathbf{x} \in \mathrm{BS}(\mathcal{A})}$) is a partition of $D$.
\end{lemma}

\begin{proof}
For $x \in D$, there are following four cases. 
$$
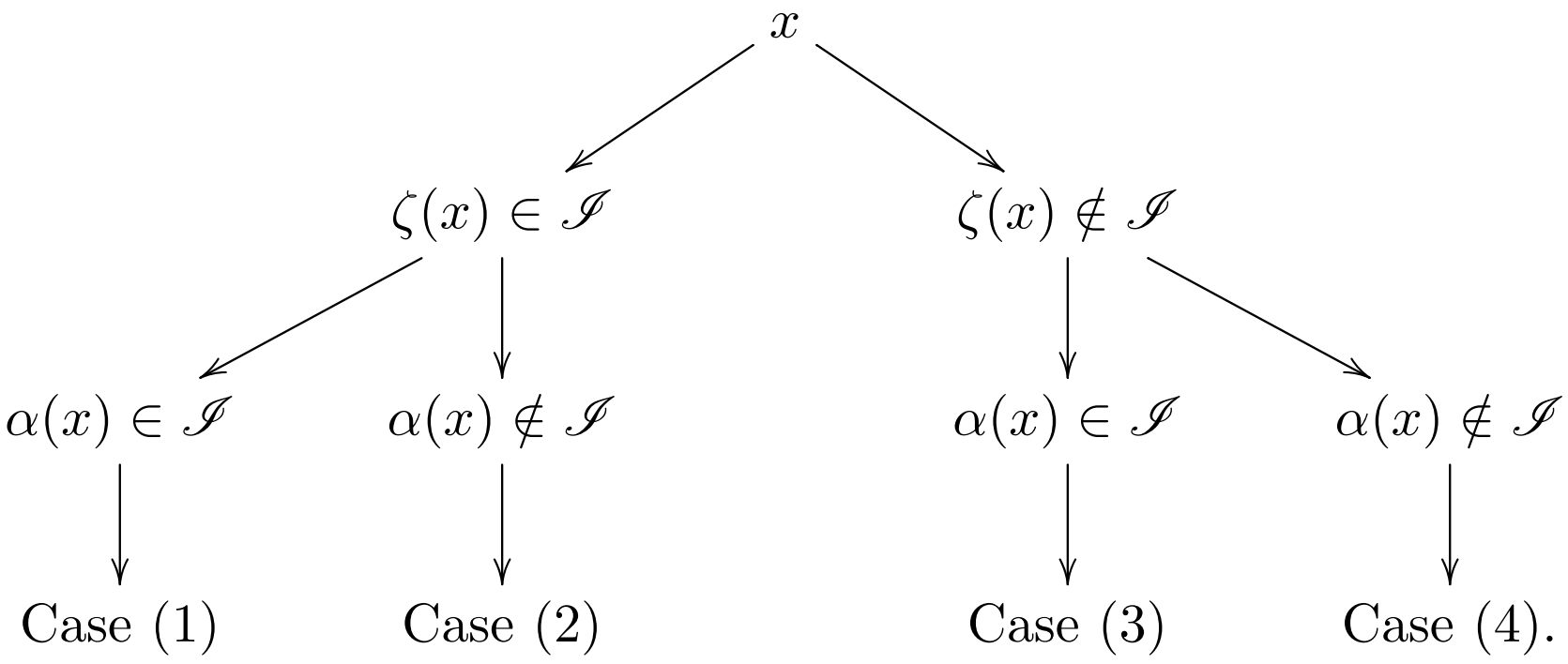
\xymatrix{
&& x \ar[dl] \ar[dr]&&\\
&\zeta(x) \in \mathscr{I} \ar[dl] \ar[d] &  &  \zeta(x) \notin\mathscr{I} \ar[dr] \ar[d]& \\
\alpha (x) \in \mathscr{I} \ar[d] & \alpha (x) \notin \mathscr{I} \ar[d] &  
& \alpha (x) \in \mathscr{I} \ar[d] & \alpha (x) \notin \mathscr{I} \ar[d] \\
\text{Case (1)} & \text{Case (2)}  & & \text{Case (3)}  & \text{Case (4)}.
}
$$
\begin{itemize}
\item[Case (1).] $x$ is an isolated face dart.
\item[Case (2).] $x$ is a starting dart in some maximal face sequence of length $\geq 2$. 
\item[Case (3).] $x$ is an ending dart in some maximal face sequence of length $\geq 2$.
\item[Case (4).] $x$ is a middle dart in some maximal or cyclic face sequence. \qedhere
\end{itemize}
\end{proof}

\subsection{Duality}
We introduce the dual marked maps.

Write $\mathrm{FS}(\mathcal{A}) = \{ \mathbf{x}_1, \dots, \mathbf{x}_n\}$.
Assign each sequence 
$$
\mathbf{x} = x_1, \dots, x_{\ell} \in \mathrm{FS}(\mathcal{A})
$$ 
a cyclic permutation $\vartheta_{\mathbf{x}} = (x_\ell, \dots, x_1)$.
Define
$\zeta^\star := \vartheta_{\mathbf{x}_n} \cdots \vartheta_{\mathbf{x}_1}$.
Then 
$
\{w_{\mathbf{x}}\}_{\mathbf{x} \in \mathrm{FS}(\mathcal{A})}
$
is a complete collection of $\zeta^\star$-orbits. 

\begin{lemma} \label{lem-dual-no-cyc}
$
\#(\cyc(\zeta^\star)) = \sum\limits_{f \in \cyc(\zeta^{-1} \alpha)} \max\{1, \mathsf{n}^o(f)\} = \sum\limits_{b \in \cyc(\zeta \alpha)} \max\{1, \mathsf{n}(b)\}.
$
\end{lemma}
\begin{proof}
For a  face
$f = (x_1, \dots, x_\ell)$.
If $f$ is undivided, then $f^{-1}$ is a cycle in $\cyc(\zeta^\star)$.
If 
$$
x_{k_1}, x_{k_2},\dots, x_{k_m} \in \zeta^{-1}(\mathscr{I})
$$
where $1 = k_1 < \cdots < k_m\leq \ell$, so that $\mathsf{n}^o(f) = m$. Then we have a collection of sequences
$$
X_f = \{ \mathbf{x}_1, \dots, \mathbf{x}_m \}
$$
where $\mathbf{x}_i = x_{k_i}, \dots, x_{k_{i+1}-1}$ for $i = 1, \dots, m-1$
and $\mathbf{x}_m = x_{k_m}, \dots, x_\ell$. 
Then each
$\mathbf{x} \in X_f$ is a maximal face sequence. Which induces $m$ cycles in $\cyc(\zeta^\star)$.
\end{proof}

\begin{lemma} \label{lem-act-trans}
If $\# (\cyc(\zeta^{-1} \alpha)) = 1$ and $\mathsf{n}^o(\zeta^{-1} \alpha) = 2$, then $G^\star = \langle \zeta^\star, \alpha \rangle$ acts transitively on $D$.
\end{lemma}

\begin{proof}
Since $\# (\cyc(\zeta^{-1} \alpha)) = 1$ and $\mathsf{n}^o(\zeta^{-1} \alpha) = 2$, 
we may write 
$$ 
\zeta^{-1} \alpha = (\underline{x_{1}}, \dots, \underline{x_{2}}, \dots),
$$ 
and thus we have exactly two maximal face sequences $\mathbf{x}_1$, $\mathbf{x}_2$ with initial darts $x_1, x_2$ respectively.
We prove the result by using induction on $n = \#(\cyc(\zeta))$. Note that $n \geq 2$.  

For the case $n = 2$.
Since $G = \langle \zeta, \alpha \rangle$ acts transitively on $D$, there are two different darts $a$ and $b$ which belong to different $\zeta$-orbits such that $\alpha(a)=b$. If $a$, $b$ do not belong to the same set $w_{\mathbf{x}_i}$ for $i \in \{ 1,2\}$, then $G^\star$ acts transitively on $D$, and thus we are done. Otherwise, we assume $a, b \in w_{\mathbf{x}_1}$.
Since $[a]\neq [b]$ in $D/\langle\zeta\rangle$, we consider contract $(a,b)$ in $\cal{M}$. That is 
let 
$$
\mathcal{M}' = \mathcal{M}/(a, b) = (D', \zeta', \alpha')
$$
(the contraction operation in appendix). Then $\#(\cyc(\zeta')) = 1$. Let $\mathbf{x}'_1$ be the sequence obtained by deleting $a,b$ in $\mathbf{x}_1$, and let $\mathbf{x}'_2 = \mathbf{x}_2$. Let $x'_1$, $x'_2 = x_2$ be the initial darts of $\mathbf{x}'_1$, $\mathbf{x}'_2$ respectively. 
We claim $G'^\star = \langle \zeta'^\star = \vartheta_{\mathbf{x}'_2} \vartheta_{\mathbf{x}'_1}, \alpha' \rangle$ acts transitively on $D'$. Otherwise, the restriction
$\alpha'|_{w_{\mathbf{x}'_i}}$ is a permutation on $w_{\mathbf{x}'_i}$ for $i = 1,2$, so that $|w_{\mathbf{x}'_1}|, |w_{\mathbf{x}'_2}| \geq 2$. Since $\#(\cyc(\zeta')) = 1$, in fact we have $|w_{\mathbf{x}'_1}|, |w_{\mathbf{x}'_2}| \geq 4$, otherwise, there are more than one $\zeta'$-orbit, contradiction. Hence, there are 
$x \in w_{\mathbf{x}'_1}$ and $y \in w_{\mathbf{x}'_2}$ such that at least one of the following two cases occurs.
\begin{itemize}
\item[(1)] $x \neq x'_1$ and $\zeta'(x) = y$;
\item[(2)] $y \neq x'_2$ and $\zeta'(y) = x$. 
\end{itemize}
But for the case (1),   
$$
\zeta'^{-1}\alpha' \alpha' (y) = \zeta'^{-1} (y) =  x.
$$
Since $x\neq x_1'$, the above equation implies that $x\in w_{\mathbf{x}'_2}$, which is a contradiction.
Similarly, the case (2) also induces a contradiction. Thus $G'^\star$ acts transitively on $D'$, so that $G^\star$ acts transitively on $D$.

Assume the result holds for cases $\leq n-1$, and consider the case $n >2$. Write
$$
\zeta = \zeta_1 \zeta_2 \cdots \zeta_n. 
$$
Since $\mathsf{n}^o(\zeta^{-1} \alpha) = 2$, there are exactly two vertices belong to $V$. Without loss of generality, we may assume $V = \{\zeta_1, \zeta_2\}$. Since $G$ acts transitively on $D$, we may assume there are $a \in \zeta_1$ and $b \in \zeta_i$ where $i > 2$, such that $\alpha(a) = b$. Then consider a new marked map
$$
\mathcal{A}' = (\mathcal{M}' = \mathcal{M}/(a,b), \iota') = (D', \zeta', \alpha', \iota')
$$
so that 
$$
\im \iota' = 
\begin{cases} \im \iota & \text{if } a \neq  \iota(\zeta_1) 
\\ \{ \zeta_1(a), \iota(\zeta_2)\} & \text{if } a =  \iota(\zeta_1) \end{cases}.
$$ 
Since $\#(\cyc\zeta') = n-1$, 
by assumption, the induced group $G'^\star$ acts transitively on $D'$. Which directly implies that $G^\star$ acts transitively on $D$. 
\end{proof}

\begin{theorem}
The group $G^\star = \langle \zeta^\star, \alpha \rangle$ acts transitively on $D$.
\end{theorem}

\begin{proof}
{\bf Step 1.} We show the result holds when $\#(\cyc(\zeta^{-1} \alpha)) = 1$.  

Let $f = \zeta^{-1} \alpha$. Use induction on $n = \mathsf{n}^o(f)$. 
The case for $n \leq 1$ is trivial, and the case $n = 2$ follows from Lemma \ref{lem-act-trans}. 

For the case $n>2$, by induction we can assume the claim holds for the cases $\leq n-1$.
Then we may write
$$
f = (\underline{x_{1}}, \dots, \underline{x_{2}}, \dots, \underline{x_{i}},  \dots, \underline{x_{n}}, \dots),
$$
and thus we have $n$ maximal face sequences
$$
\mathbf{x}_1, \mathbf{x}_2, \dots, \mathbf{x}_i, \dots, \mathbf{x}_n
$$ 
with initial darts $x_1, \dots, x_n$ respectively. 
On the other hand, we may define a new marking function so that the new set of terminal darts becomes
$$
\zeta^{-1}(\mathscr{I}) - \{x_{2}\}.
$$ 
From which we obtain $n-1$ maximal face sequences  (with respect to the new marking function)
$$
\mathbf{x}_{(1,2)},  \mathbf{x}_3, \dots, \mathbf{x}_i, \dots \mathbf{x}_n,
$$
where $\mathbf{x}_{(1,2)}$ is the concatenation of $\mathbf{x}_1$ and $\mathbf{x}_2$ (and hence a maximal face sequence with initial dart $x_1$). By assumption, 
$$
G^\star_{(1,2)} = \langle \zeta^\star_{(1,2)} = \vartheta_{\mathbf{x}_n} \cdots \vartheta_{\mathbf{x}_3} \vartheta_{\mathbf{x}_{(1,2)}}, \alpha \rangle
$$
acts transitively on $D$. Similarly, we may show the groups 
$$
G^\star_{(k-1,k)}, G^\star_{(n,1)}, \ k = 3, \dots, n
$$
induced by concatenations $\mathbf{x}_{(k-1,k)}, \mathbf{x}_{(n,1)}$ act transitively on $D$. Which proves our claim. 
 
{\bf Step 2.} Use induction on the number $m = \#(\cyc(\zeta^{-1}\alpha))$ of faces. In step 1, we showed the case for $m=1$.

For the case $m\geq2$, by induction we can assume the result holds for the cases $\leq m-1$.
Write
$$
\zeta^{-1} \alpha = f_1 f_2 \cdots f_m.
$$
If $\mathsf{n}^o(f_i)\leq 1$ for $1 \leq i \leq m$, then by the definition of $\zeta^\star$, we have $\zeta^\star=(\zeta^{-1}\alpha)^{-1}$. Since $G = \langle \zeta, \alpha \rangle$ acts transitively on $D$, hence $G^\star = \langle \zeta^\star, \alpha \rangle$ acts transitively on $D$. If there exists $i$ such that $\mathsf{n}^o(f_i)\geq 2$, without loss of generality, we may assume $i=1$. Let $n_1 = \mathsf{n}^o(f_1)$, $n_2 = \mathsf{n}^o(f_2)$, then $n_1\geq 2$ and $n_2\geq 0$. Write
\begin{align*} 
f_1 =& (\underline{x_{1}}, \dots, \underline{x_{2}}, \dots, \underline{x_{i}},  \dots, \underline{x_{n_1}}, \dots), \\
f_2 =& (\underline{y_{1}}, \dots, \underline{y_{2}}, \dots, \underline{y_{j}},  \dots, \underline{y_{n_2}}, \dots).
\end{align*} 
Which induce face sequences 
$$
\mathbf{x}_1, \dots, \mathbf{x}_{n_1}, \mathbf{y}_1, \dots, \mathbf{y}_{n_2}, 
$$
with initial darts $x_1, \dots, x_{n_1}, y_1, \dots, y_{n_2}$ respectively. 
Since $G$ acts transitively on $D$, without loss of generality, we may assume there are
$$
x \in w_{\mathbf{x}_1}, \ y \in w_{\mathbf{y}_1},
$$
such that $\alpha(x) = y$. 
Let 
$$
\mathcal{M}' = \mathcal{M} - (x,\alpha(x)) = (D', \zeta', \alpha')
$$ 
(the deletion operation in appendix), and we divide the remaining poof into 3 cases. 

Case (i): Both $x,y \notin \zeta^{-1}(\mathscr{I})$. That is $x \neq x_1$ and $y \neq y_1$. We obtain a new marked map 
$\mathcal{A}' = (\mathcal{M}', \iota')$ so that $\im \iota' = \mathscr{I}$, and 
$$
(\zeta')^{-1} \alpha' = f_{(1,2)} f_3 \dots f_m
$$
where
$$
f_{(1,2)} = (\underline{x_1}, \dots, f_1^{-1}(x), f_2(y), \dots, \underline{y_2}, \dots, \underline{y_{n_2}}, \dots, \underline{y_1}, \dots, f_2^{-1}(y), f_1(x), \dots, \underline{x_2}, \dots, \underline{x_{n_1}},\dots).
$$
It induces face sequences 
$$
\mathbf{x}'_1, \mathbf{x}_2, \dots, \mathbf{x}_{n_1}, \mathbf{y}'_1, \mathbf{y}_2, \dots, \mathbf{y}_{n_2}
$$
with initial darts $x_1, \dots, x_{n_1}, y_1, \dots, y_{n_2}$ respectively. 
Since $\#(\cyc(\zeta'^{-1}\alpha')) = m-1$, by assumption, the associated group $G'^\star$ acts transitively on $D$.
On the other hand, since
$$
w_{\mathbf{x}'_1} \cup w_{\mathbf{y}'_1} \cup \{x,y \} = w_{\mathbf{x}_1} \cup w_{\mathbf{y}_1}
$$
and $\alpha(x) = y$. It follows that $G^\star$ acts transitively on $D$. 

Case (ii): Exactly one of $x,y$ belongs to $\zeta^{-1}(\mathscr{I})$. We may assume $x = x_1$ and $y \neq y_1$. 
Since $\alpha(x) = y$, we have 
$$
f_2(y) = \zeta^{-1} \alpha (y) = \zeta^{-1}(x),
$$
so that $x$ and $f_2(y)$ are in the same $\zeta$ orbit. Thus we may define a new marking function $\iota'$ so that 
$$
\im \iota' = (\mathscr{I} - \{x\}) \bigcup \{ f_2(y) \}. 
$$
Then we obtain a new marked map $\mathcal{A}' = (\mathcal{M}', \iota')$ so that 
$$
\zeta'^{-1} \alpha' = f_{(1,2)} f_3 \dots f_m
$$
where
$$
f_{(1,2)} = (\underline{f_2(y)}, \dots, \underline{y_2}, \dots, \underline{y_{n_2}}, \dots, \underline{y_1}, \dots, f_2^{-1}(y), f_1(x), \dots, \underline{x_2}, \dots, \underline{x_{n_1}},\dots).
$$
It induces face sequences 
$$
\mathbf{x}'_1, \mathbf{x}_2, \dots, \mathbf{x}_{n_1}, \mathbf{y}'_1, \mathbf{y}_2, \dots, \mathbf{y}_{n_2}
$$
with initial darts $f_2(y), x_2, \dots, x_{n_1}, y_1, \dots, y_{n_2}$ respectively. 
Since $\#(\cyc(\zeta'^{-1}\alpha')) = m-1$, by assumption, the associated group $G'^\star$ acts transitively on $D$.
On the other hand, 
$$
w_{\mathbf{x}'_1} \cup w_{\mathbf{y}'_1} \cup \{x,y \} = w_{\mathbf{x}_1} \cup w_{\mathbf{y}_1}
$$
and $\alpha(x) = y$. It follows that $G^\star$ acts transitively on $D$. 

Case (iii): Both $x,y \in \zeta^{-1}(\mathscr{I})$. Thus $x = x_1$ and $y = y_1$. Similar to the case (ii), we may define a new marking function so that the face sequences induced  by $f_{(1,2)}$ are
$$
\mathbf{x}'_1, \mathbf{x}_2, \dots, \mathbf{x}_{n_1}, \mathbf{y}'_1, \mathbf{y}_2, \dots, \mathbf{y}_{n_2}
$$
with initial darts $f_2(y), x_2, \dots, x_{n_1}, f_1(x), y_2, \dots, y_{n_2}$ respectively. The rest follows similarly.  
\end{proof}

Thus $\mathcal{M}^\star = (D, \zeta^\star, \alpha)$ is a well-defined combinatorial map. Let
$$
V^\star = \{ \vartheta_{\mathbf{x}} \mid \mathbf{x} \in \mathrm{MFS}(\mathcal{A}) \},
$$
and define a marking function
$$
\iota^\star: V^\star \to D, \ \vartheta_{\mathbf{x}} \mapsto \text{the ending dart in the sequence }\mathbf{x}. 
$$

\begin{definition}
For a marked map $\mathcal{A}$, the {\it dual marked map} is defined to be 
$
\mathcal{A}^\star = (\mathcal{M}^\star, \iota^\star). 
$
\end{definition}

\begin{proposition} \label{prop-double-dual-id}
For a marked map $\mathcal{A}$, $(\mathcal{A}^\star)^\star = \mathcal{A}$. 
\end{proposition}

\begin{proof}
To prove the proposition, only need to show $\zeta=(\zeta^\star)^\star$ and $\iota=(\iota^\star)^\star$. Since each element in $\cyc(\zeta^\star)$ is given by an unique element of ${\rm FS}(\cal{A})$, our strategy is to begin the analysis by selecting an arbitrary face $f$ 
and then tracing the entire $\zeta^\star$-orbit
given by $f$. 
Here we mainly present the analysis for a face with terminal darts. In the case of a face without terminal darts, the argument is essentially the same and will not be repeated. 

Assume a face of $\cal{A}$ with terminal darts is
\[f=(\underline{x_{1,1}},\dots,x_{1,\ell_1}, \underline{x_{2,1}},\dots,x_{2,\ell_2},\dots,\underline{x_{t,1}},\dots,x_{t,\ell_t})\in\cyc(\zeta^{-1}\alpha).\]
These terminal darts indicate that there are $t$ cycles in $\cyc(\zeta)$:
\[(\widehat{\zeta(x_{1,1})},\dots,\zeta^{k_1}(x_{1,1}),x_{1,1}), \dots, (\widehat{\zeta(x_{t,1})},\dots,\zeta^{k_t}(x_{t,1}),x_{t,1}).\]
By the definition of $
\mathcal{A}^\star = (D,\zeta^\star,\alpha, \iota^\star) 
$, $f$ gives rise to the following cycles in $\cyc(\zeta^\star)$:
\[(\widehat{x}_{1,\ell_1},\cdots,x_{1,1}),(\widehat{x}_{2,\ell_2},\cdots,x_{2,1}),\dots,(\widehat{x}_{t,\ell_t},\cdots,x_{t,1}),\]
where the hats indicate that the corresponding elements  lie in $\im \iota^\star$. Furthermore, observe that 
\[
\begin{cases}
(\zeta^\star)^{-1}(x_{i,j})=x_{i,j+1}=\zeta^{-1}\alpha(x_{i,j}) & \text{ for } 1\leq i \leq t, 1\leq j\leq \ell_i-1\\
(\zeta^\star)^{-1}(x_{i,\ell_i})=x_{i,1} & \text{ for } 1\leq i \leq t
\end{cases}.
\]
Note that $\zeta^{-1}\alpha(x_{i,\ell_i})=x_{i+1,1}\in \zeta^{-1}(\mathscr{I})$ implies $x_{i,\ell_i}\in \alpha(\mathscr{I})$ for $i=1,\dots,t$. 

Assume a face $f'$ of $\cal{A}$ is an undivided face, that is 
\[f'=({y_{1,1}},\dots,y_{1,k_1})\in \cyc(\zeta^{-1}\alpha).\]
Then $f'$ gives rise to a cycle $(y_{1,k_1}, \dots, y_{1,1})\in \cyc(\zeta^\star)$. We have equations $(\zeta^\star)^{-1}(y_{1,j})=y_{1,j+1}=\zeta^{-1}\alpha(y_{1,j})$ for $1\leq j\leq k_1-1$, and $(\zeta^\star)^{-1}(y_{1,k_1})=y_{1,1}=\zeta^{-1}\alpha(y_{1,k_1})$. Note that $(\zeta^{-1}\alpha)(y_{1,j-1})=y_{1,j}\notin \zeta^{-1}(\mathscr{I})$, thus $y_{1,j-1}\notin \alpha(\mathscr{I})$ for any $j$.  

Combining these two kinds of faces, we get 
 $(\zeta^\star)^{-1}(x)=\zeta^{-1}\alpha(x)$ for any $x\notin\alpha(\mathscr{I})$. Which implies $(\zeta^\star)^{-1}\alpha(x)=\zeta^{-1}(x)$ for any $x\notin\mathscr{I}$.
With this formula we have for any $1\leq i\leq t$,
\[x_{i,1},\zeta^{-1}(x_{i,1}),\dots,\zeta^{-k_i}(x_{i,1})=\zeta(x_{i,1})\] is a part of $(\zeta^\star)^{-1}\alpha$-orbit. 
Moreover, we find that for $2\leq i\leq t$
\[(\zeta^\star)^{-1}\alpha(\zeta(x_{i,1}))=(\zeta^\star)^{-1}\alpha(\alpha(x_{i-1,\ell_{i-1}}))=(\zeta^\star)^{-1}(x_{i-1,\ell_{i-1}})=x_{i-1,1}, \text{ and } \]
\[(\zeta^\star)^{-1}\alpha(\zeta(x_{1,1}))=(\zeta^\star)^{-1}\alpha(\alpha(x_{t,\ell_{t}}))=(\zeta^\star)^{-1}(x_{t,\ell_{t}})=x_{t,1}.\]
Combine these two equations together, there is a cycle in $\cyc((\zeta^\star)^{-1}\alpha)$:
\[(\underline{x_{t,1}},\zeta^{k_t}(x_{t,1}),\dots,\zeta(x_{t,1}),\dots,\underline{x_{i,1}},\zeta^{k_i}(x_{i,1}),\dots,\zeta(x_{i,1}),\dots,\underline{x_{1,1}},\zeta^{k_1}(x_{1,1}),\dots,\zeta(x_{1,1})).\]
Again by the definition of dual marked map, the $(\zeta^\star)^{-1}\alpha$-orbit gives rise to some $(\zeta^\star)^\star$-orbits:
\[(\widehat{\zeta(x_{1,1})},\dots,\zeta^{k_1}(x_{1,1}),x_{1,1}), \dots, (\widehat{\zeta(x_{t,1})},\dots,\zeta^{k_t}(x_{t,1}),x_{t,1})\in \cyc((\zeta^\star)^\star),\]
which are as the same as the original $\zeta$-orbits of $\cal{A}$. Therefore, $(\mathcal{A}^\star)^\star = \mathcal{A}$.
\end{proof}

\begin{theorem} \label{thm-dual}
Let $\mathcal{A} = (\mathcal{M}, \iota)$ be a marked map, and $\mathcal{A}^\star = (\mathcal{M}^\star, \iota^\star)$ its dual marked map. Then the following are equivalent.
\begin{itemize}
\item[(1)] $\mathcal{M}^\star = \mathcal{M}^*$ is exactly the dual combinatorial map of $\mathcal{M}$.
\item[(2)] $\mathsf{n}^o(f) \leq 1$ for each face $f \in \cyc(\zeta^{-1} \alpha)$.
\item[(3)] $\mathsf{n}(b) \leq 1$ for each boundary component $b \in \cyc(\zeta \alpha)$.
\end{itemize}
\end{theorem}

\begin{proof}
$(1) \Rightarrow (2)$. Assume 
$$
\mathcal{M}^\star = \mathcal{M}^* = (D, \alpha \zeta, \alpha). 
$$ 
Then by Lemma \ref{lem-dual-no-cyc},
\begin{equation*} \label{equ-prop-mir-kos-dual}
\sum_{f \in \cyc(\zeta^{-1}\alpha)} \max\{1,\mathsf{n}^o(f)\} = 
\#(\cyc(\zeta^\star)) = \#(\cyc(\alpha\zeta)) = \#(\cyc(\zeta^{-1}\alpha)). 
\end{equation*}
Which implies that $\mathsf{n}^o(f) \leq 1$ for each face $f \in \cyc(\zeta^{-1} \alpha)$.

$(2) \Rightarrow (1)$. 
Write
$
\cyc(\zeta^{-1} \alpha) = \{f_1, \dots, f_n\}. 
$
Then $\mathsf{n}^o(f) \leq 1$ for each face $f \in \cyc(\zeta^{-1} \alpha)$ implies that 
$$
\zeta^\star = f_n^{-1} \cdots f_1^{-1} = (f_1 \cdots f_n)^{-1} = (\zeta^{-1} \alpha)^{-1} = \alpha \zeta. 
$$
Thus $\mathcal{M}^\star = \mathcal{M}^*$. 

$(2) \Leftrightarrow (3)$. Follows from Lemma \ref{lem-bij-theta}. 
\end{proof}

\begin{remark} \label{rem-dual-is-generalization}
If we regard a combinatorial map $\mathcal{M}$ as a marked map with trivial marking function. Then by Theorem \ref{thm-dual}, its dual marked map and dual combinatorial map coincide. Thus the notion of dual marked maps is a generalization of dual combinatorial maps. 
\end{remark}

\subsubsection{A geometric interpretation} \label{subsec-dual-is-generalization}
Recall that the dual of a graph depending on how it embedded into a surface. For a combinatorial map $\mathcal{M}$, we embed it into the ribbon surface ${\mathbb{S}_\mathcal{M}}$ and get a closed surface $\widehat{\mathbb{S}_{|\mathcal{M}|}}$ with filling embedding. Then we have its dual by drawing its dual graph on $\widehat{\mathbb{S}_{|\mathcal{M}|}}$ as mentioned in Section \ref{sec-dual-com-map}. 

In our case, we embed a marked map $\mathcal{A}=(\mathcal{M},\iota)$ into the ribbon surface ${\mathbb{S}_\mathcal{M}}$ by additional information provided by the marking function $\iota$, and get a surface with boundary $\widehat{{\mathbb{S}_{|\mathcal{A}|}}}$ with the $\iota$-embedding. Then we have the dual of $\mathcal{A}$ by drawing dual graph in $\widehat{{\mathbb{S}_{|\mathcal{A}|}}}$: Put one new vertex (interior point) inside each closed polygon (the center of the polygon); insert one new boundary point on the boundary side of each open polygon.
Then, for any edge of the original map, we draw a new edge which intersects it in its midpoint transversally, and which connects the vertices of the two polygons adjacent to this original edge.

\begin{example}
Let $\mathcal{A}$ be the marked map in Example \ref{exm-iota-embed}. Since 
$
\zeta^{-1}\alpha = (15)(2\underline{4}3 \underline{6}),
$
we have two maximal face sequences: $\underline{4}3, \underline{6}2$, and one cyclic face sequence: $15$, which corresponding to two open polygons and one closed polygon in $\widehat{\mathbb{S}_{|\mathcal{A}|}}$, respectively. Its dual is 
$$
\mathcal{A}^\star = (\{1,\dots,6\}, (15)(\hat{3}4)(\hat{2}6), (14)(25)(36)). 
$$
We draw $\widehat{\mathbb{S}_{|\mathcal{A}|}}$ and $\widehat{\mathbb{S}_{|\mathcal{A}^\star|}}$ together in Figure \ref{fig-exam-dual-1}. 
\begin{figure}[H]
	\centering
\begin{tikzpicture}[scale=1.1]   
\begin{scope}[decoration={markings,mark=at position 0.5 with {\arrow{>}}}]
\draw[thick] (0,0) circle (2);
\draw[red] (1.3,0) to (2,0);
\draw[red] (1.3,0) to[bend right=70] (-2,0);
\draw[red] (1.3,0) to[bend right=-70] (-2,0);
\draw[red,fill=red] (-2,0) circle (1.6pt);
\filldraw[black,red] (1.3,0) circle (1.6pt);
\draw[red, fill=red] (2,0) circle (1.6pt);

\draw[cyan] (0,2) to[bend right=8] (-0.35,0);
\draw[cyan] (0,-2) to[bend right=-8] (-0.35,0);
\draw[cyan] (0,2) to[bend right=-37] (1.65,0);
\draw[cyan] (0,-2) to[bend right=37] (1.65,0);
\draw[cyan,fill=white] (0,2) circle (1.6pt);
\draw[cyan,fill=white] (0,-2) circle (1.6pt);
\draw[cyan,fill=white] (-0.35,0) circle (1.6pt);

\end{scope}
\end{tikzpicture}
\caption{$\widehat{\mathbb{S}_{|\mathcal{A}|}}$ (red circle, red line) and $\widehat{\mathbb{S}_{|\mathcal{A}^\star|}}$ (hollow cyan circle, cyan line).
} 
\label{fig-exam-dual-1}
\end{figure}
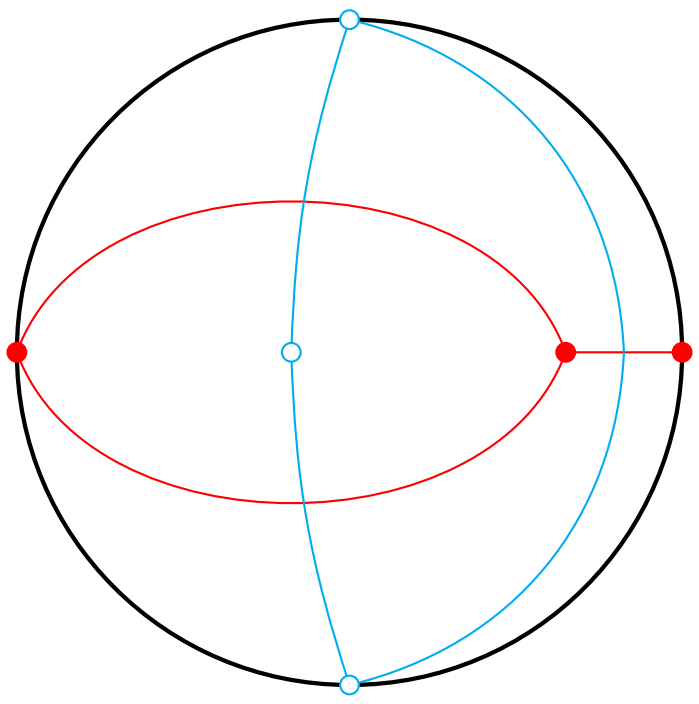
\end{example}

\subsection{Mirror reflection}

The notion of the mirror reflection of a combinatorial map can be easily generalized to the case of marked maps.

For a marked map $\mathcal{A}$, its {\it mirror} is defined to be 
$$
\mir(\mathcal{A}) = (\mir(\mathcal{M}), \mir(\iota)) = (D, \zeta^{-1}, \alpha, \mir(\iota))
$$
where $\mir(\iota): = \zeta^{-1} \circ \iota$. Clearly, $\mir(\mir(\mathcal{A})) = \mathcal{A}$. 

\begin{proposition} \label{prop-comm-dual-mir}
$\mir(\mathcal{A}^\star) \cong\mir(\mathcal{A})^\star$ given by $x\mapsto \alpha(x)$. 
\end{proposition}

\begin{proof}
We follow the same strategy employed in proof of Proposition \ref{prop-double-dual-id}. At first, consider $\mir(\cal{A}^\star)=(D,(\zeta^\star)^{-1},\alpha,\mir(\iota^\star))$.
Follow the notations as in the proof of Proposition \ref{prop-double-dual-id}, assume a face of $\cal{A}$ is
\[f=(\underline{x_{1,1}},\dots,x_{1,\ell_1}, \underline{x_{2,1}},\dots,x_{2,\ell_2},\dots,\underline{x_{t,1}},\dots,x_{t,\ell_t})\in\cyc(\zeta^{-1}\alpha).\]
As showed before, $f$ give rise to some cycles in $\cyc(\zeta^\star)$. Furthermore, there are some corresponding cycles in $\cyc((\zeta^\star)^{-1}):$
\[(\widehat{x}_{1,1},\cdots,x_{1,\ell_1}),(\widehat{x}_{2,1},\cdots,x_{2,\ell_2}),\cdots,(\widehat{x}_{t,1},\cdots,x_{t,\ell_t})\]
where $x_{i,1}\in \im(\mir(\iota^\star))$ are initial darts of $\mir(\cal{A}^\star)$ for $1\leq i\leq t$. On the other hand,
consider $\mir(\cal{A})^\star$, we have $\mir(\cal{A})=(D,\zeta^{-1},\alpha,\zeta^{-1}\circ \iota)$. There is a face of $\mir(\cal{A})$ given by $f$:
\[\alpha f^{-1} \alpha=(\underline{\alpha(x_{t,\ell_t})},\dots,\alpha(x_{t,1}),\dots,\underline{\alpha(x_{1,\ell_1})},\dots,\alpha(x_{1,1}))\in\cyc((\zeta^{-1})^{-1}\alpha)\]
where $\alpha(x_{i,\ell_i})$ are terminal darts of $\mir(\cal{A})$ for $1\leq i\leq t$. The reason is that 
$$
(\zeta^{-1})^{-1}(\im (\zeta^{-1}\circ \iota))=\im \iota,
$$
and $\{\alpha(x_{1,\ell_1}),\dots,\alpha(x_{t,\ell_t})\}=\{\zeta(x_{1,1}),\dots,\zeta(x_{t,1})\}\subseteq \im \iota$. The face $\alpha f^{-1}\alpha$ will give rise to some cycles in $\cyc(((\zeta)^{-1})^\star):$
\[(\widehat{\alpha(x_{1,1})},\cdots,\alpha(x_{1,\ell_1})),(\widehat{\alpha(x_{2,1})},\cdots,\alpha(x_{2,\ell_2})),\cdots,(\widehat{\alpha(x_{t,1})},\cdots,\alpha(x_{t,\ell_t})).\]
Hence, each face $f$ of $\cal{A}$
determines an isomorphism between the $(\zeta^\star)^{-1}$-orbits in $\mir(\cal{A}^\star)$ associated with $f$ and the $(\zeta^{-1})^\star$-orbits in $\mir(\cal{A})^\star$ associated with the same face. Since every
$\zeta^\star$-orbit is given by a unique element of ${\rm FS}(\cal{A})$, there is an isomorphism: 
\[\mir (\cal{A}^\star)\rightarrow \mir(\cal{A})^\star, x\mapsto \alpha(x).\qedhere\]
\end{proof}

\subsection{Smooth arcs and winding numbers} \label{subsec-smooth-arc}
 
An arc represents a piecewise smooth curve joined by vertices in the ribbon surface. 
In order to define the {\it winding number} of an arc relative to vertices later,  we introduce associated smooth arcs on $\Sigma_{\mathcal{A}}$. 

We define a partial order $\prec$ on $D$ by 
$
x \prec y
$
if and only if 
there is an initial dart $z$ with $\val(\pi_\zeta(z))=\ell$, and there is a pair of positive integers $(n_1, n_2)$ where $0 \leq n_1 < n_2 \leq \ell-1$
such that $\zeta^{n_1} (z) = x$ and $\zeta^{n_2}(z) = y$.

Let $\gamma = \tau_1 \tau_2$ be an arc of length $2$ where $\tau_1 = (\alpha(x) \mathpunct{:} x), \tau_2 = (y \mathpunct{:} \alpha(y))$ passing through the vertex $\vartheta$, i.e., 
$$
\vartheta = \pi_{\zeta}(x) = \pi_{\zeta}(y). 
$$  
We can smooth $\gamma$ around $\vartheta$ as described in the following.

(Case 1) $\vartheta \in V$ is a boundary point, then exactly one of the following occurs.
\begin{itemize}
\item[(1a)] $x \prec y$, in which we say  $\tau_2$ is a {\it left boundary successor} of $\tau_1$ and denoted by $\tau_1 \xrightarrow{b} \tau_2$. Then we can smooth the arc $\gamma$ near the intersection point so that locally $\vartheta$ sits at the left side of $\gamma$. 

\item[(1b)] $y \prec x$ , in which we say  $\tau_2$ is a {\it right boundary successor} of $\tau_1$ and denoted by $\tau_1 \xrightarrow[b]{} \tau_2$. Then we can smooth the arc $\gamma$ near the intersection point so that locally $\vartheta$ sits at the right side of $\gamma$. 
\end{itemize}

\begin{figure}[H]
\centering
\begin{tikzpicture}[scale=0.58]
\begin{scope}[decoration={markings,mark=at position 0.6 with {\arrow{>}}}]
\draw[thick, red, postaction={decorate}]  (0,0) to[bend left=5] (2,2);
\draw[thick, blue, postaction={decorate}] (2.5,-1.7) to[bend left=10] (0,0);
\draw[thick, orange, looseness=1.5, postaction={decorate}] (2.5,-1.7) to[bend left=50] (2,2);
\draw (-1.5,1.5) arc (90:-90:1.5);
\node[left, red] at (2,2.5) {$\tau_2$};
\node[left, blue] at (2.2,-2) {$\tau_1$};
\filldraw[black] (0,0) circle (3pt) node[anchor=east]{$\vartheta$};
\draw[thick, blue, postaction={decorate}]  (2+10,2) to[bend right=5] (0+10,0);
\draw[thick, red, postaction={decorate}] (0+10,0) to[bend right=10] (2.5+10,-1.7);
\draw[thick, orange, looseness=1.5, postaction={decorate}] (2+10,2) to[bend right=50] (2.5+10,-1.7);
\draw (-1.5+10,1.5) arc (90:-90:1.5);
\node[left, blue] at (2+10,2.5) {$\tau_1$};
\node[left, red] at (2+10.2,-2) {$\tau_2$};
\filldraw[black] (0+10,0) circle (3pt) node[anchor=east]{$\vartheta$};
\end{scope}
\end{tikzpicture}
	\caption{Smoothing arcs in Case 1. Where left is the Case (1a), and right is the Case (1b).}
\label{fig-smooth-arcs-case-1}
\end{figure}
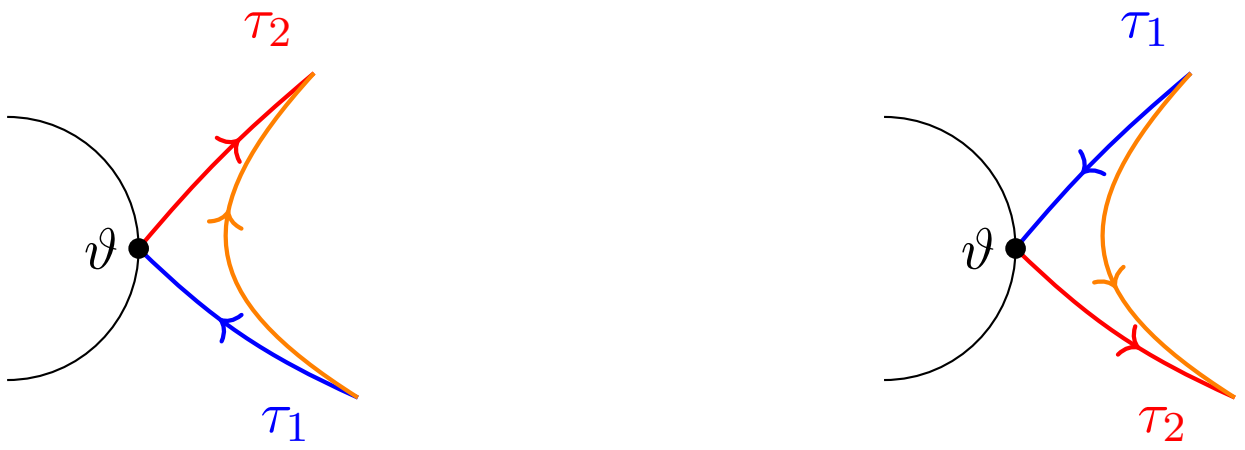

In Case (1a), the vertex subsequence associated to the smoothness of $\gamma$ is the sequence $\mathbf{v}=x,\zeta(x),\dots,\zeta^{-1}(y)$; and in Case (1b), the vertex subsequence associated to the smoothness of $\gamma$ is the sequence $\mathbf{v}'=y,\zeta(y),\dots,\zeta^{-1}(x)$.

(Case 2) $\vartheta$ is an interior point (which represents a boundary component without stops in $\Sigma_{\mathcal{A}}$). Then we have the following two kinds of choices to smooth $\gamma$.
\begin{itemize}
    \item [(2a)] Smoothing $\gamma$ near the intersection point so that locally $\vartheta$ sits at the left side of the new line. Note that the new smooth curve may wind \(n\) times counterclockwise around this interior point. Denote the new curve as $(\gamma,+n+1)$. 
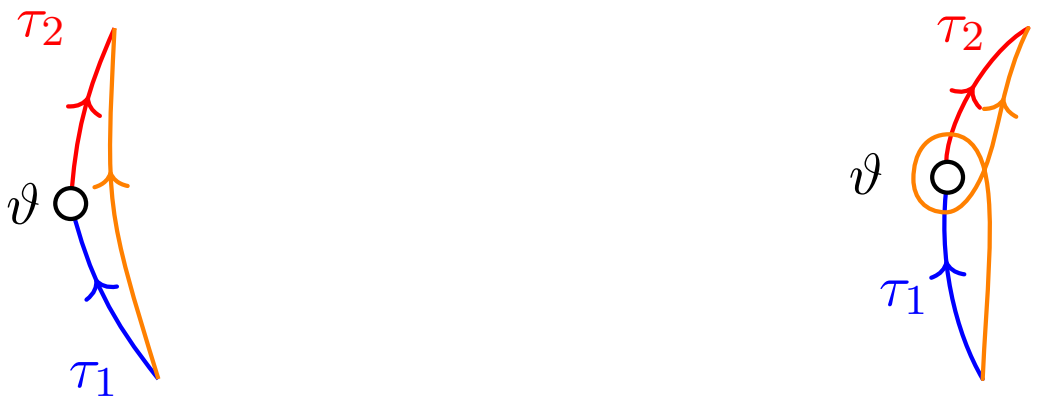
\begin{figure}[H]
\centering
\begin{tikzpicture}[
    scale=0.58, thick, line cap=round, line join=round,
    directed/.style={
        decoration={markings,mark=at position #1 with {\arrow{>}}},
        postaction={decorate}
    }
]
    \begin{scope}[
        line cap=butt, line join=miter,
        decoration={markings,mark=at position 0.6 with {\arrow{>}}}
    ]
        \draw[thick,red,postaction={decorate}] (0,0) to[bend left=10] (0.5,2);
        \draw[thick,blue,postaction={decorate}] (1,-2) to[bend left=12] (0,0);
        \draw[thick,orange,looseness=1.3,postaction={decorate}] (1,-2) to[bend left=10] (0.5,2);
        \draw[thick,fill=white] (0,0) circle (5pt);
        \node[left,red] at (0.2,2) {$\tau_2$};
        \node[left,blue] at (0.8,-2) {$\tau_1$};
        \node[left] at (-0.1,0) {$\vartheta$};
    \end{scope}

    \begin{scope}[shift={(10,0.30)}]
        \coordinate (V) at (0,0);
        \coordinate (A) at (0.40,-2.30);
        \coordinate (B) at (0.92,1.70);
        \coordinate (X) at (0.42,0.085);

        \draw[blue, directed=0.60] (A)
            .. controls (0.10,-1.79) and (-0.13,-0.94) .. (V);
        \draw[red, directed=0.55] (V)
            .. controls (-0.12,0.47) and (0.43,1.43) .. (B);

        \draw[orange, directed=0.875] (A)
            .. controls (0.44,-1.39) and (0.55,-0.43) .. (X)
            .. controls (0.35,0.36) and (0.21,0.49) .. (0.015,0.49)
            .. controls (-0.25,0.49) and (-0.39,0.27) .. (-0.39,-0.02)
            .. controls (-0.39,-0.24) and (-0.25,-0.40) .. (-0.02,-0.40)
            .. controls (0.18,-0.40) and (0.34,-0.115) .. (X)
            .. controls (0.61,0.56) and (0.605,1.065) .. (B);

        \draw[fill=white] (V) circle (5pt);
        \node[left] at (-0.49,0.04) {$\vartheta$};
        \node[left,blue] at (0.04,-1.37) {$\tau_1$};
        \node[left,red] at (0.69,1.64) {$\tau_2$};
    \end{scope}
\end{tikzpicture}
\caption{Smoothing arcs in Case (2a). Where left is  $(\gamma,+1)$, and right is $(\gamma,+2)$.}
\end{figure}
    
    \item [(2b)] Smoothing $\gamma$ near the intersection point so that locally $\vartheta$ sits at the right side of the new line. Note that the new smooth curve may wind \(n\) times clockwise around this interior point. Denote the new curve as $(\gamma,-n-1)$. 
\end{itemize}

\begin{figure}[H]
\centering
\begin{tikzpicture}[
    scale=0.58, thick, line cap=round, line join=round,
    directed/.style={
        decoration={markings,mark=at position #1 with {\arrow{>}}},
        postaction={decorate}
    }
]
    \begin{scope}[
        line cap=butt, line join=miter,
        decoration={markings,mark=at position 0.6 with {\arrow{>}}}
    ]
        \draw[thick,red,postaction={decorate}] (0,0) to[bend left=10] (0.5,2);
        \draw[thick,blue,postaction={decorate}] (1,-2) to[bend left=12] (0,0);
        \draw[thick,orange,looseness=1.5,postaction={decorate}] (1,-2) to[bend left=50] (0.5,2);
        \draw[thick,fill=white] (0,0) circle (5pt);
        \node[right,red] at (0.5,2) {$\tau_2$};
        \node[right,blue] at (1.1,-2) {$\tau_1$};
        \node[right] at (0.1,0) {$\vartheta$};
    \end{scope}

    \begin{scope}[shift={(9,0.30)}]
        \coordinate (V) at (0,0);
        \coordinate (A) at (0.30,-2.30);
        \coordinate (B) at (0.85,1.70);
        \coordinate (X) at (-0.50,-0.16);

        \draw[blue, directed=0.60] (A)
            .. controls (-0.04,-1.91) and (-0.16,-0.84) .. (V);
        \draw[red, directed=0.60] (V)
            .. controls (0.05,0.57) and (0.34,1.32) .. (B);

        \draw[orange, directed=0.83] (A)
            .. controls (-0.65,-1.68) and (-0.725,-0.76) .. (X)
            .. controls (-0.36,0.213) and (-0.27,0.39) .. (-0.02,0.39)
            .. controls (0.215,0.39) and (0.38,0.21) .. (0.38,-0.05)
            .. controls (0.38,-0.30) and (0.185,-0.40) .. (-0.055,-0.40)
            .. controls (-0.28,-0.40) and (-0.43,-0.35) .. (X)
            .. controls (-0.87,0.845) and (0.25,1.47) .. (B);

        \draw[fill=white] (V) circle (5pt);
        \node[right] at (0.41,0.04) {$\vartheta$};
        \node[right,blue] at (0.04,-1.46) {$\tau_1$};
        \node[right,red] at (0.81,1.45) {$\tau_2$};
    \end{scope}
\end{tikzpicture}
\caption{Smoothing arcs in Case (2b). Where left is  $(\gamma,-1)$, and right is $(\gamma,-2)$.}
\end{figure}
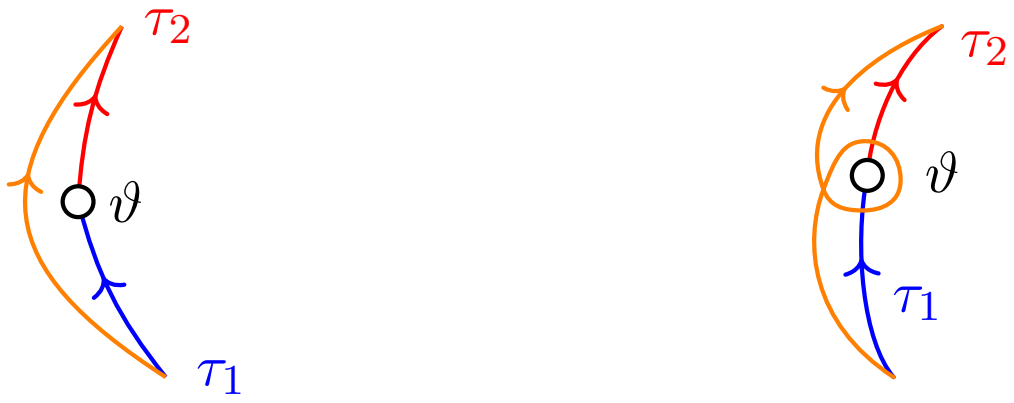
In Case (2a), the vertex subsequence associated to the $n$-positive smoothness of $\gamma$ is the sequence 
$$\mathbf{v}=x,\zeta(x),\dots,\zeta^{-1}(y),y,\dots,\zeta^{-1}(y), \dots, y,\dots,\zeta^{-1}(y),$$ 
where the cyclic vertex sequence $y,\dots,\zeta^{-1}(y)$ corresponding to the interior point $\vartheta=\pi_\zeta(y)$ appears $n-1$ times in $\mathbf{v}$. In Case (2b), the vertex subsequence associated to the $n$-negative smoothness of $\gamma$ is the sequence 
$$\mathbf{v}'=y,\zeta(y),\dots,\zeta^{-1}(x),x,\dots,\zeta^{-1}(x),\dots,x,\dots,\zeta^{-1}(x) ,$$
where the cyclic vertex sequence $x,\dots,\zeta^{-1}(x)$ corresponding to the interior point $\vartheta=\pi_\zeta(x)$ appears $n-1$ times in $\mathbf{v}'$.

\begin{remark}
In the Case 1, how to smoothing the arc $\gamma$ is detemined by the relation of $x$ and $y$. Thus actually there is nothing new in the view of combinatorics.
\end{remark}

\begin{definition}
Let $\gamma = \tau_1 \tau_2$ be an arc of length $2$ where $\vartheta = t(\tau_1) = s(\tau_2)$.
\begin{itemize}
\item[(1)] If $\vartheta \in V$ is a boundary point, the associated {\it smooth arc} of length $2$ is just ${\gamma}$.
\item[(2)] If $\vartheta$ is an interior point, i.e., $\vartheta \notin V$. Then the {\it $n$- positive  smooth arc} of length $2$ associated to $\gamma$ is the pair $(\gamma, +n)$ (which indicates the (2a) case), and the {\it $n$- negative smooth arc} of length $2$ associated to $\gamma$ is the pair $(\gamma, -n)$ (which indicates the (2b) case) where $n\geq 1$. Moreover, the inverse of $(\gamma,+n)$ is $(\gamma^{-1},-n)$, and the inverse of $(\gamma,-n)$ is $(\gamma^{-1},+n)$. 
\end{itemize}
\end{definition}

\begin{definition}
We say a smooth arc $\gamma$ is \emph{simple} if the vertices in $\{s(\tau_i)\mid 1\leq i\leq \ell \}$ are pairwise distinct, and there is no pair of consecutive terms $\tau_i\tau_{i+1}$ in $\gamma^2$ (with indices taken modulo $n$) such that $t(\tau_i)$ is an interior point, and $\tau_i\tau_{i+1}$ is either a $+m$ positive or $-m$ negative smooth arc of length $2$ for some $m\geq 2$.
\end{definition}

\begin{remark}
We remind the reader that the term simple is used here in a different sense from that in the Definition \ref{defn-arc-com-map}. Here we refer to a simple smooth arc of \(\cal A\) (which representing a simple smooth curve on $\Sigma_{\cal A}$), whereas in the earlier definition we referred to a simple arc of \(\cal M\) (which representing a simple curve on $\mathbb{S}_{\cal M}$).
\end{remark}

Naturally, we can smooth an arc $\gamma$  (resp. a loop $\gamma^o$) of length $n \geq 2$ by smoothing every subarc of $\gamma$ of length $2$ (resp. every subarc of $(\gamma^o)^2$ of length $2$). We can also define their inverses
in the obvious way.

\begin{remark} \label{rem-smooth-arc-is-arc}
(1) If $\mathcal{A}$ is fully-marked so that every vertex is a boundary point, then the set of smooth arcs is just the set of arcs. 

(2)For practical reason, we still regard and write a smooth arc as an arc $\gamma = \tau_1 \cdots \tau_n$ if there is no confusion. Actually, we introduce smooth arcs merely for well-definedness of {\it winding numbers} nearby interior points. 
Thus readers just need to keep in mind that when we consider arcs passing through an interior point, there are two different choices for defining winding numbers nearby the point. 
\end{remark}

\subsubsection{Grading functions}

\begin{definition}
Let $\mathcal{A} = (D, \zeta, \alpha, \iota)$ be a marked map.
\begin{itemize}
\item[(1)] A {\it grading function }  on $\mathcal{A}$ is a function 
$
\eta: D \to \mathbb{Z}
$
such that $\eta(\zeta^{-1}(\mathscr{I})) = \{ 0 \}$. 
\item[(2)] A {\it graded marked map} is a pair $(\mathcal{A}, \eta)$ where $\mathcal{A}$ is a marked map and $\eta$ is a grading function on $\mathcal{A}$. 
\end{itemize}
\end{definition}

An isomorphism of graded marked maps is defined in the natural way. 

The {\it trivial grading function} is the function 
$$
\eta_0 : D \to \mathbb{Z}, \ x \mapsto 0. 
$$

Recall that we have the following important sets of sequences: 
\begin{itemize}
\item[(1)] sets of maximal and cyclic vertex sequences, and
\item[(2)] sets of maximal and cyclic face (boundary) sequences.
\end{itemize}
We define degrees for sequences $\mathbf{x} = x_1, \dots, x_\ell$ in above sets by using $\eta$: If $\mathbf{x}$ is (a subsequence of) a vertex sequence,  or $\mathbf{x}$ is a face sequence, its degree is defined to be 
$$
|\mathbf{x}| = \sum_{i=1}^{\ell} \eta(x_i).
$$
If $\mathbf{x}$ is a boundary sequence, its degree is defined to be 
$$
|\mathbf{x}| = \sum_{i=1}^\ell \eta(\alpha(x_i)).
$$ 
Where $\alpha$ in above equation is induced by $\theta$ in Lemma \ref{lem-bij-theta}.

\subsubsection{Winding numbers}

\begin{definition} \label{defn-winding-number}
Let $(\mathcal{A},\eta)$ be a graded marked map. 
Let ${\gamma} = \tau_1\tau_2$ be a smooth arc where $\tau_1 = (\alpha(x)\mathpunct{:} x)$ and $\tau_2 = (y\mathpunct{:}\alpha(y))$ passing through the vertex $\vartheta$. We define the {\it winding number} of ${\gamma}$ relative to $\eta$ as
$$
w_\eta({\gamma}) = 
\begin{cases} 
|\mathbf{v}|
 - 1 
& \text{if }  \tau_1 \xrightarrow[]{b} \tau_{2} \text{ or } \gamma = (\gamma,+n) \\
-|\mathbf{v}'|
+ 1 
& \text{if }  \tau_1 \xrightarrow[b]{} \tau_{2} \text{ or } \gamma = (\gamma,-n)
\end{cases},
$$
where $\mathbf{v}$ (resp. $\mathbf{v}'$) is the vertex subsequence associated to the smoothness of $\gamma$, and $n\geq 1$.  
\end{definition}

\begin{remark} \label{subsec-geo-inter-winding-number}
Let $(\mathcal{A},\eta)$ be a graded marked map, and $\Sigma_{\mathcal{A}}$ the surface with boundary mentioned in Section \ref{subsub-surface-stop}.
Then the grading function $\eta$ on a marked map $\mathcal{A}$ corresponding to a line field $\mathcal{L}$ on $\Sigma_{\mathcal{A}}$. The following explanation follows from \cite{LP}:
Consider a (positive) smooth arc $\gamma$ of length $2$ (see Figure \ref{fig-winding-number-positive-smooth-arc}). We imagine it starts from the dart $\alpha(x)$, then smoothly change direction when it touch the dart $x$, then passing through darts $\zeta(x), \dots, \zeta^{n_1-1}(x)$  where $\zeta^{n_1}(x)=y$,
then smoothly change direction when it touch $y$ so that it ends at the dart $\alpha(y)$. The darts $x, \zeta(x), \dots, \zeta^{n_1-1}(x), y$ it passing through
transversally yield the winding number $\sum_{i=0}^{n_1-1}  \eta(\zeta^i(x))$. When the arc changes direction (from facing $\vartheta$ to deviating from $\vartheta$), the vertex $\vartheta$ lies on its left, which contributes a winding number of $-1$. Thus the winding number of $\gamma$ is $\sum_{i=0}^{n_1-1}  \eta(\zeta^i(x)) - 1$, as defined in Definition \ref{defn-winding-number}. The other cases are similar. 
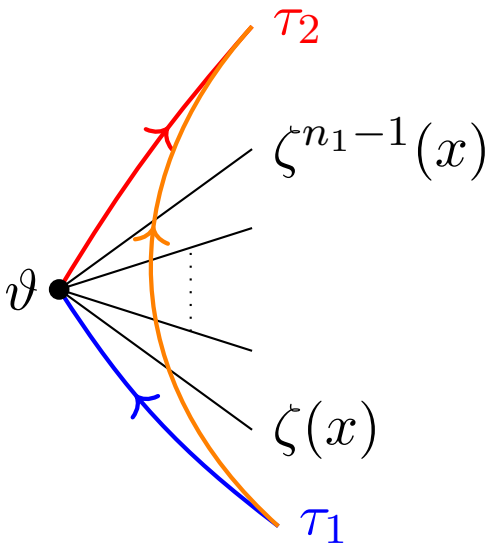
\begin{figure}[H]
\centering
\begin{tikzpicture}[scale=0.58]
\begin{scope}[decoration={markings,mark=at position 0.6 with {\arrow{>}}}]
\draw[thick, red, postaction={decorate}]  (0,0) to[bend left=5] (2.2,3);
\draw[thick, blue, postaction={decorate}] (2.5,-2.7) to[bend left=10] (0,0); 
\draw (0,0) to (2.2,-1.6);
\draw (0,0) to (2.2,-0.7);
\draw (0,0) to (2.2,0.7);
\draw (0,0) to (2.2,1.6);
\draw[dotted] (1.5,-0.48) to (1.5,0.48);
\draw[thick, orange, looseness=1.1, postaction={decorate}] (2.5,-2.7) to[bend left=45] (2.2,3);
\node[right, red] at (2.2,3) {$\tau_2$};
\node[right, blue] at (2.5,-2.7) {$\tau_1$};
\node[right] at (2.2,-1.6) {$\zeta(x)$};
\node[right] at (2.2,1.6) {$\zeta^{n_1-1}(x)$};
\filldraw[black] (0,0) circle (3pt) node[anchor=east]{$\vartheta$};
\end{scope}
\end{tikzpicture}
	\caption{The winding number of a (positive) smooth arc ${\gamma} = \tau_1\tau_2$ where $\tau_1 = (\alpha(x)\mathpunct{:} x)$ and $\tau_2 = (y\mathpunct{:}\alpha(y))$.}
\label{fig-winding-number-positive-smooth-arc}
\end{figure}
\end{remark}

\begin{remark}
We may also think $\eta(x)$ assigns a degree to the oriented angle positively from $x$ to $\zeta(x)$. 
\end{remark}

The {\it winding number} of a smooth arc $\gamma = \tau_1 \cdots \tau_n$ of length $n\geq2$ (relative to $\eta$) is defined as 
$$
w_\eta(\gamma) = \sum_{i=1}^{n-1} w_\eta(\tau_i\tau_{i+1}). 
$$
If $\gamma$ is a smooth loop, we define the {\it cyclic winding number} of $\gamma = \tau_1 \cdots \tau_n$ (relative to $\eta$) by
$$
w_\eta^c(\gamma) = w_\eta (\gamma) +  w_\eta(\tau_n\tau_{1}). 
$$

The following lemma is obvious. 

\begin{lemma}
Let $(\mathcal{A},\eta)$ be a graded marked map and let $\gamma$ be a smooth arc or a loop, then 
$$
w_\eta(\gamma^{-1}) = -w_\eta(\gamma), \text{ or } w_\eta^c(\gamma^{-1}) = -w^c_\eta(\gamma).
$$
\end{lemma}

\subsubsection{Smooth boundary (pseudo-)loops} \label{subsubsec-smooth-boundary-loop}
Let $b = (x_1, \dots, x_n)$ be a boundary component.
Define oriented edges $\tau_{(b,i)} = (x_i \mathpunct{:} \alpha(x_i))$ for $1 \leq i \leq n$,
and let 
$$
\gamma_b = \tau_{(b,1)} \cdots \tau_{(b,n)}
$$ 
be the primitive closed walk (based at $\pi_{\zeta}(x_1)$) associated to $b$.
We assign a {\it smooth boundary pseudo-loop} $\widetilde{\gamma_b}$ to $\gamma_b$ as following:
Let $p = \tau_1 \tau_2$ be a subwalk of $(\gamma_b)^2$ of length $2$, and $\vartheta = t(\tau_1)$. 
\begin{itemize}
\item[(a1)] If $p$ is an arc and $\vartheta$ is a boundary point, we smooth $p$ in the canonical way.
\item[(a2)] If $p$ is an arc and $\vartheta$ is an interior point, we smooth $p$ to be a $1$- positive smooth arc.
\item[(b1)] If $p$ is not reduced, i.e., $\tau_1 = \tau_2^{-1}$, and $\vartheta$ is a boundary point.
Then we assign a line $l$ as follows: $l$ moving along $\tau_1$ until it approach the vertex $\vartheta$ arbitrarily closely, then it reverses direction (making a U-turn at that point) and returns along $\tau_2$. We further require that, at the moment of reversal, the vertex $\vartheta$ lies to the right of the line. In this case, the winding number is defined to be $1$.
\item[(b2)] If $p$ is not reduced, and $\vartheta$ is an interior point.
Then we assign a line $l$ as follows: $l$ moving along $\tau_1$ until it approach the vertex $\vartheta$ very close, then it makes one complete counterclockwise rotation around $\vartheta$ and then returns along $\tau_2$.
In this case, the winding number is defined to be $\eta(y) - 1$ where $\tau_1 = (x \mathpunct{:}y)$.
\end{itemize}

The cyclic winding number $w^c(\widetilde{\gamma_b})$ can be defined in the natural way. 
If $\gamma_b$ has a loop form $\gamma^o_b$, we obtain a {\it smooth boundary loop} $\widetilde{\gamma^o_b}$ by above procedures (a1) and (a2). 


\begin{remark}
Since for $\gamma_b$ and $\gamma_b^o$, the associated smooth boundary (pseudo-)loops $\widetilde{\gamma_b}$ and $\widetilde{\gamma_b^o}$ are settled, we often write
$\widetilde{\gamma_b} = \gamma_b$ and $\widetilde{\gamma_b^o} = \gamma^o_b$ for convenience. 
\end{remark}

\subsubsection{Smooth closed curves around interior points} \label{subsubsec-additional-smooth-curve}
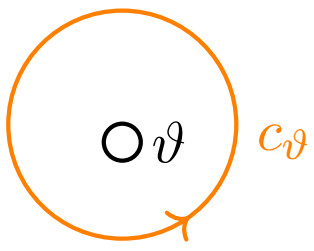
\begin{figure}[H]
\centering
\begin{tikzpicture}[scale=0.58]
\begin{scope}[decoration={markings,mark=at position 0.6 with {\arrow{>}}}]

\draw[thick, orange, postaction={decorate}] (0+10,1.5) arc (-270:90:1.3);
\draw[thick] (0+10,0) circle (6pt);
\node[right] at (0+10.1,0) {$\vartheta$};
\node[right, orange] at (1.3+10,0) {$c_\vartheta$};
\end{scope}
\end{tikzpicture}
	\caption{
    The $1$-positive smooth closed curve on $\Sigma_{\mathcal{A}}$ associated to an interior point.
    }
\label{fig-positive-smooth-cruve-vertex}
\end{figure}

In order to completely describe the line field on $\Sigma_{\mathcal{A}}$ defined by a grading $\eta$, we need some more additional smooth curves (see Section \ref{subsec-topo-invariant}). 
For an interior point $\vartheta \in \cyc(\zeta) - V$, the associated $n$-positive smooth closed curve  $(c_\vartheta,+n)$ on $\Sigma_{\mathcal{A}}$ is a smooth closed curve circle around the boundary component (induced by $\vartheta$)  $n$-times  positively (see Figure \ref{fig-positive-smooth-cruve-vertex}). Similarly, we define $n$-negative smooth (closed) curve $(c_\vartheta,-n)$ associated to $\vartheta$ in the obvious way. 

By the definition of smooth closed curve $c_\vartheta$ related to an interior point $\vartheta$, and use the description of winding numbers described in Section \ref{subsec-geo-inter-winding-number},  it is natural to define the cyclic winding number of $c_\vartheta$ as
$$
w^c_\eta(c_\vartheta) = 
\begin{cases} 
n|\mathbf{y}| & \text{ if }  c_\vartheta = (c_\vartheta,+n), \\
-n|\mathbf{y}| & \text{ if } c_\vartheta = (c_\vartheta,-n),
\end{cases}
$$
where $\mathbf{y}$ is a cyclic vertex sequence corresponding to the interior point $\vartheta$. 

Let $p_1 = \tau_{1,1}\cdots \tau_{1,i_1}(\tau_{1,i_1})^{-1}\cdots (\tau_{1,1})^{-1}, \dots, p_m = \tau_{m,1}\cdots \tau_{m,i_m}(\tau_{m,i_m})^{-1}\cdots (\tau_{m,1})^{-1}$ be subwalks of $\gamma_b\tau_{(b,1)}$ of length $\geq 2$ such that each $p_i$ is not reduced.
Let $S_{\gamma_b} \subset \{ (j,\ell)\mid 1\leq j\leq m, 1\leq \ell\leq i_j\}$ such that $t(\tau_i)$ is an interior point for $i \in S_{\gamma_b}$.

\begin{lemma} \label{lem-winding-number-pseudo-loop-and-loop}
Keep notations as above, then $w^c_\eta({\gamma_b}) = w^c_\eta({\gamma^o_b}) -( \sum\limits_{i \in S_{\gamma_b}} w_\eta^c(t(\tau_i)) + 2)$.
\end{lemma}

\begin{proof}
To prove the Lemma, it suffices to work locally and verify the corresponding equality in each of the following two cases. 

\textbf{(Case 1)} The local configuration of the first case is as shown below.
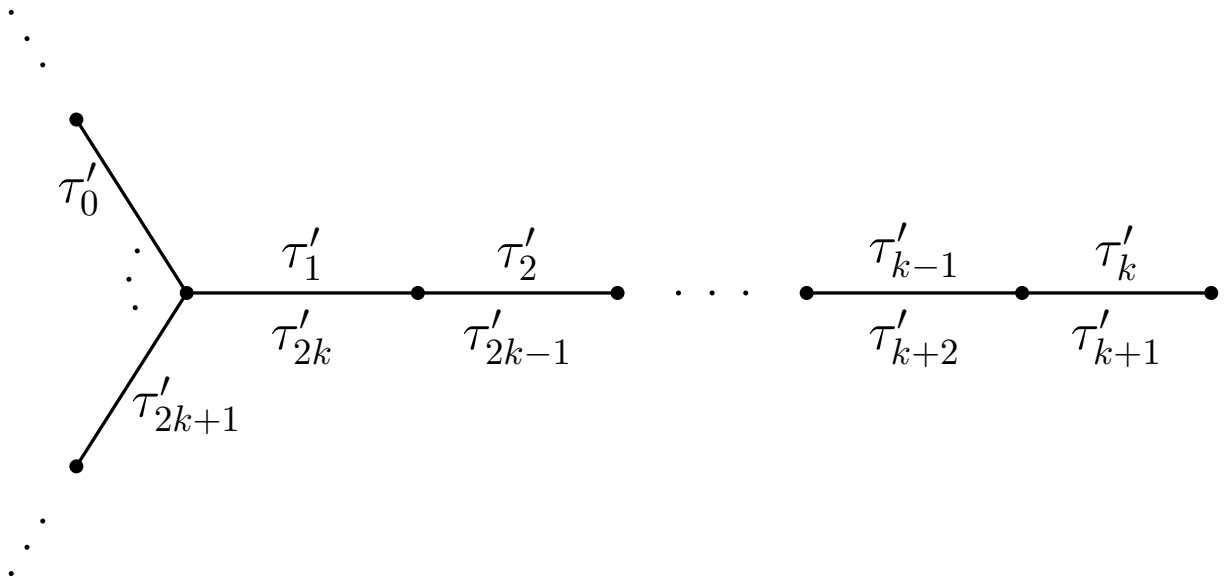
\begin{figure}[H]
\centering
\resizebox{0.5\linewidth}{!}{%
\begin{tikzpicture}[
    x=1cm, y=1cm, line width=.9pt, line cap=round,
    every node/.style={font=\Large, inner sep=1pt},
    upper label/.style={midway, above=2pt},
    lower label/.style={midway, below=3pt}
]
  \coordinate (fork)  at (0,0);
  \coordinate (upper) at (-1.05,1.65);
  \coordinate (lower) at (-1.05,-1.65);
  \coordinate (a) at (2.20,0);
  \coordinate (b) at (4.10,0);
  \coordinate (c) at (5.90,0);
  \coordinate (d) at (7.95,0);
  \coordinate (e) at (9.75,0);

  \draw (fork) -- node[pos=.60,left=4pt]  {$\tau'_0$}     (upper);
  \draw (fork) -- node[pos=.65,right=3pt] {$\tau'_{2k+1}$} (lower);

  \draw (fork)
    -- node[upper label] {$\tau'_1$} node[lower label] {$\tau'_{2k}$}   (a)
    -- node[upper label] {$\tau'_2$} node[lower label] {$\tau'_{2k-1}$} (b);
  \draw (c)
    -- node[upper label] {$\tau'_{k-1}$} node[lower label] {$\tau'_{k+2}$} (d)
    -- node[upper label] {$\tau'_k$}     node[lower label] {$\tau'_{k+1}$} (e);

  \foreach \v in {upper,lower,fork,a,b,c,d,e}
    \fill (\v) circle[radius=1.9pt];

  \foreach \x/\y in {
    -1.37/2.17, -1.52/2.42, -1.67/2.67,
    -1.37/-2.17, -1.52/-2.42, -1.67/-2.67,
    -.47/.40, -.55/.13, -.49/-.14,
    4.68/0, 5.00/0, 5.32/0}
    \fill (\x,\y) circle[radius=.68pt];
\end{tikzpicture}}
\end{figure}
That is, let $\gamma' = \tau'_0 \tau'_1\tau_2' \cdots \tau_k'\tau_{k+1}'\cdots \tau_{2k-1}'\tau'_{2k} \tau'_{2k+1}$ be a subwalk of $\gamma_b \tau_{(b,1)}$ such that $\tau'_{i} = (\tau'_{2k+1-i})^{-1}$ for $1 \leq i \leq k$,
and write $\tau_i' = (y_i \mathpunct{:} z_i)$ for $0 \leq i \leq 2k+1$. Observing that
\[\zeta(z_i)=y_{i+1},\quad \zeta(y_{i+1})=\zeta(z_{2k-i})=y_{2k-i+1}=z_i \text{ for } 1\leq i\leq k-1,\]
and $\zeta(z_k)=y_{k+1}=z_k$.
Thus $(z_1,y_{2}),\cdots, (z_{k-1},y_k),(z_k)\in \cyc(\zeta).$ Let $S = \{i_1, \dots, i_{k_1}\} \subset \{1, \dots, k-1 \}$ such that $\pi_\zeta(z_{i})$ is an interior point for each $i \in S$. We have
\begin{align*}
 w_\eta(\gamma')&=w_\eta(\tau'_0 \tau'_1\tau_2' \cdots \tau_k'\tau_{k+1}'\cdots \tau_{2k-1}'\tau'_{2k} \tau'_{2k+1}) \\
 &=w_\eta(\tau_0'\tau_1')+\sum_{i=1}^{k-1}w_\eta(\tau_i'\tau_{i+1}')+w_\eta(\tau_k'\tau_{k+1}')+\sum_{i=1}^{k-1}w_\eta(\tau_{k+i}'\tau_{k+i+1}')
 +w_\eta(\tau_{2k}'\tau_{2k+1}').
\end{align*}

At first, for $1\leq i\leq k-1$, since
\begin{align*}
   w_\eta(\tau_i'\tau_{i+1}')+w_\eta(\tau_{2k-i}'\tau_{2k-i+1}')
   &=w_\eta(\tau_i'\tau_{i+1}')+w_\eta((\tau_{i+1}')^{-1}(\tau_{i}')^{-1})\\
   &=w_\eta((y_i\mathpunct{:}z_i)(y_{i+1}\mathpunct{:}z_{i+1}))+w_\eta((z_{i+1}\mathpunct{:}y_{i+1})(z_{i}\mathpunct{:}y_{i})).
\end{align*}
Thus, if $(z_i,y_{i+1})\in \cyc(\zeta)$ is a boundary point,  
$w_\eta(\tau_i'\tau_{i+1}')+w_\eta(\tau_{2k-i}'\tau_{2k-i+1}')=0.$
Otherwise, $(z_i,y_{i+1})\in \cyc(\zeta)$ is an interior point, then
\[w_\eta(\tau_i'\tau_{i+1}')+w_\eta(\tau_{2k-i}'\tau_{2k-i+1}')=\eta(z_i)-1+\eta(y_{i+1})-1=-(w_\eta^c((z_i,y_{i+1}))+2).\]
Therefore, 
\[\sum_{i=1}^{k-1}w_\eta(\tau_i'\tau_{i+1}')+\sum_{i=1}^{k-1}w_\eta(\tau_{k+i}'\tau_{k+i+1}')=-\sum_{i\in S}(w_\eta^c((z_i,y_{i+1}))+2).\]

Next, since 
\[\zeta(z_0)=y_1, \quad \zeta(y_1)=\zeta(z_{2k})=y_{2k+1}.\]
Thus $(\cdots,z_0,y_1,y_{2k+1},\cdots)\in \cyc(\zeta)$.
We compare $w_\eta(\tau_0'\tau_1')+w_\eta(\tau_{2k}'\tau_{2k+1}')$ with $w_\eta(\tau_0'\tau_{2k+1}')$ in the following two cases. 
\begin{itemize}
    \item [(1)] If $y_1, y_{2k+1}\notin \mathscr{I}$, then 
    \begin{align*}
w_\eta(\tau_0'\tau_1')+w_\eta(\tau_{2k}'\tau_{2k+1}')&= w_\eta((y_0\mathpunct{:}z_0)(y_{1}\mathpunct{:}z_{1}))+w_\eta((y_{2k}\mathpunct{:}z_{2k})(y_{2k+1}\mathpunct{:}z_{2k+1}))\\
       &=\eta(z_0)-1+\eta(y_1)-1\\
       &=w_\eta(\tau_0'\tau_{2k+1}')-1.
    \end{align*}
    \item [(2)] If $y_1\in \mathscr{I}$ or $y_{2k+1}\in \mathscr{I}$, by direct calculation, 
    \[w_\eta(\tau_0'\tau_1')+w_\eta(\tau_{2k}'\tau_{2k+1}')=w_\eta(\tau_0'\tau_{2k+1}')-1.\]
\end{itemize}

Finally, we consider $w_\eta(\tau_k'\tau_{k+1}')$.
If $(z_k)\in\cyc(\zeta)$ is a boundary point, since $\tau_k'=(\tau_{k+1}')^{-1}$, by the definition we have $w_\eta(\tau_k'\tau_{k+1}')=1$. And under this condition, 
\begin{align*}
w_\eta(\gamma')&=w_\eta(\tau_0'\tau_{2k+1}')-1-\sum_{i\in S}(w_\eta^c((z_i,y_{i+1}))+2)+1\\
&=w_\eta(\tau_0'\tau_{2k+1}')-\sum_{i\in S}(w_\eta^c((z_i,y_{i+1}))+2).
\end{align*}
Otherwise, $(z_k)\in\cyc(\zeta)$ is an interior point, then 
\[w_\eta(\tau_k'\tau_{k+1}')=\eta(z_k)-1=-(w_\eta^c((z_k))+1).\]
And under this condition,
\begin{align*}
w_\eta(\gamma')&=w_\eta(\tau_0'\tau_{2k+1}')-1-\sum_{i\in S}(w_\eta^c((z_i,y_{i+1}))+2)-(w_\eta^c((z_k))+1)\\
&=w_\eta(\tau_0'\tau_{2k+1}')-\sum_{i\in S}(w_\eta^c((z_i,y_{i+1}))+2)-(w_\eta^c((z_k))+2).
\end{align*}
Which indicates the equation stated in the lemma holds in (\textbf{Case 1}).

\textbf{(Case 2)} The local configuration of the second case is as shown below.
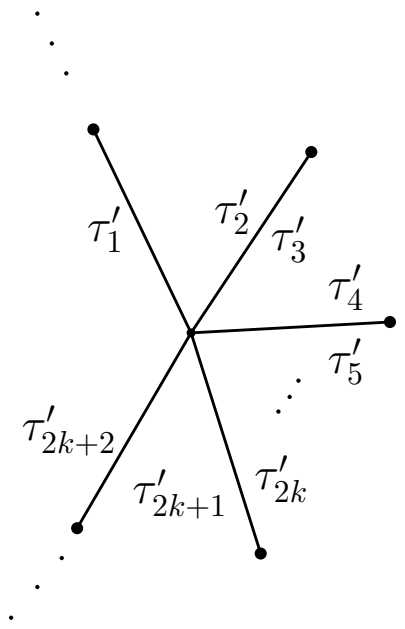
\begin{center}
\resizebox{0.16\linewidth}{!}{%
\begin{tikzpicture}[
    x=1cm, y=1cm, line width=.9pt, line cap=round,
    every node/.style={font=\Large, inner sep=1pt}
]
  \coordinate (O)  at (0,0);
  \coordinate (NW) at (-1.08,2.25);
  \coordinate (NE) at (1.33,2.00);
  \coordinate (E)  at (2.20,.12);
  \coordinate (SE) at (.77,-2.44);
  \coordinate (SW) at (-1.26,-2.16);

  \draw (O) -- node[pos=.51,left=4pt]  {$\tau'_1$} (NW);
  \draw (O) -- node[pos=.67,left=5pt]  {$\tau'_2$}
               node[pos=.52,right=4pt] {$\tau'_3$} (NE);
  \draw (O) -- node[pos=.78,above=3pt] {$\tau'_4$}
               node[pos=.78,below=3pt] {$\tau'_5$} (E);
  \draw (O) -- node[pos=.66,right=4pt] {$\tau'_{2k}$}
               node[pos=.73,left=3pt]  {$\tau'_{2k+1}$} (SE);
  \draw (O) -- node[pos=.50,left=4pt]  {$\tau'_{2k+2}$} (SW);

  \fill (O) circle[radius=1.4pt];
  \foreach \v in {NW,NE,E,SE,SW}
    \fill (\v) circle[radius=1.9pt];

  \foreach \x/\y in {
      -1.38/2.87, -1.54/3.20, -1.70/3.53,
      -1.43/-2.49, -1.70/-2.81, -1.99/-3.15}
    \fill (\x,\y) circle[radius=.68pt];

  \foreach \a in {-24,-33,-42}
    \fill (\a:1.3) circle[radius=.68pt];
\end{tikzpicture}%
}
\end{center}

That is, let $\gamma' = \tau'_1 \tau'_2\tau_3' \cdots \tau_{2k}'\tau'_{2k+1} \tau'_{2k+2}$ be a subwalk of $\gamma_b \tau_{(b,1)}$ such that $\tau'_{2i} = (\tau'_{2i+1})^{-1}$ for $1 \leq i \leq k$,
and write $\tau_i' = (y_i \mathpunct{:} z_i)$ for $1 \leq i \leq 2k+2$. 
Observing that 
\[\zeta(z_{2i})=\zeta\alpha(y_{2i})=y_{2i+1}=z_{2i} \text{ for any } 1\leq i \leq k.\]
That means $(z_2), (z_4),\dots,(z_{2k})\in \cyc(\zeta)$.
Let $S_1 = \{i_1, \dots, i_{k_1}\} \subset \{1, \dots, k \}$ such that $(z_{2i})$ is an interior point for each $i \in S_1$, and let $S_2 = \{j_1, \dots, j_{k_2}\} \subset \{1, \dots, k \}$ such that $(z_{2j})$ is a boundary point for each $j \in S_2$. Then by the definition we given above, 
\[
\sum_{j \in S_2} w_\eta(\tau'_{2j} \tau'_{2j+1}) = k_2 = k - k_1.
\]
To prove the lemma, it suffices to show that 
\begin{equation}\label{eq: boundary}
w_\eta(\gamma') = w_\eta(\tau'_1\tau'_{2k+2}) - \sum_{i \in S_1} (w_\eta^c((z_{2i})) +2).  \end{equation}
Where $w_\eta(\tau_{2i}'\tau_{2i+1}')=-w_\eta^c((z_{2i}))-1$ for any $i\in S_1$. Thus this is  equivalent to showing that 
\[w_\eta(\gamma') = w_\eta(\tau'_1\tau'_{2k+2})+ \sum_{i \in S_1}w_\eta(\tau_{2i}'\tau_{2i+1}')-k_1.\]

Note that $\zeta(z_1)=\zeta\alpha(y_1)=y_2=z_3$, by a straightforward induction, we obtain $\zeta^j(z_1) = y_{2j}$ for $1 \leq j \leq k+1$. Which indicates that \[(\cdots, z_1, y_2,y_4,\cdots,y_{2k},y_{2k+2},\cdots)\in \cyc(\zeta).\]
Let 
$
Y = \{ y_2, y_4 \dots, y_{2k+2} \}.
$
Thus there are two cases we need to discuss. 

(i) If $Y \cap \mathscr{I} = \emptyset$, then
\begin{align*}
w_\eta(\gamma') =& \sum_{0 \leq j \leq k} w_\eta(\tau'_{2j+1} \tau'_{2j+2}) + \sum_{i \in S_1} w_\eta(\tau'_{2i} \tau'_{2i+1}) + k_2\\
=& w_\eta(\tau'_1 \tau'_2) + \sum_{1\leq j \leq k} w_\eta((\tau'_{2j})^{-1}\tau'_{2j+2}) + \sum_{i \in S_1} w_\eta(\tau'_{2i}\tau'_{2i+1}) + k_2 \\
=& \eta(z_1) - 1 + \sum_{1 \leq j \leq k} (\eta(y_{2j}) - 1) + \sum_{i \in S_1} w_\eta(\tau'_{2i}\tau'_{2i+1}) + k_2 \\
=& \eta(z_1)+\sum_{1 \leq j \leq k} \eta(y_{2j}) - 1+ \sum_{i \in S_1} w_\eta(\tau'_{2i} \tau'_{2i+1})  - k_1.
\end{align*}
On the other hand, $Y \cap \mathscr{I} = \emptyset$ implies  $z_1\prec y_{2k+2}$, thus
\[w_\eta(\tau'_1 \tau'_{2k+2})=\eta(z_1) + \sum_{1 \leq j \leq k} \eta(y_{2j}) - 1.\]
Hence, the equation (\ref{eq: boundary}) holds.

(ii) If $Y \cap \mathscr{I} = \{y_{2k_0}\}$ for some  $1\leq k_0\leq k+1$. At first, we consider $k_0> 1$, that is,
\[(\cdots, z_1, y_2,y_4,\cdots,\widehat{y_{2k_0}},\cdots,y_{2k},y_{2k+2},\cdots)\in \cyc(\zeta).\]
Then,
\begin{align*}
w_\eta(\gamma') =& \sum_{0 \leq j \leq k} w_\eta(\tau'_{2j+1} \tau'_{2j+2}) + \sum_{i \in S_1} w_\eta(\tau'_{2i} \tau'_{2i+1}) + k_2\\
=& w_\eta(\tau'_1 \tau'_2) + w_\eta((\tau'_{2k_0-2})^{-1}\tau'_{2k_0}) 
+ \sum_{\substack{1 \leq j \leq k, \\ j \neq k_0-1}}
w_\eta((\tau'_{2j})^{-1}\tau'_{2j+2})  
+\sum_{i \in S_1} w_\eta(\tau'_{2i} \tau'_{2i+1}) + k_2\\
=& \eta(z_1) - 1 +  w_\eta((\tau'_{2k_0-2})^{-1}\tau'_{2k_0}) 
+ \sum_{\substack{1 \leq j \leq k, \\ j \neq k_0-1}} (\eta(y_{2j}) -1)
+\sum_{i \in S_1} w_\eta(\tau'_{2i} \tau'_{2i+1}) + k_2\\
=&\eta(z_1)  +  w_\eta((\tau'_{2k_0-2})^{-1}\tau'_{2k_0}) 
+ \sum_{\substack{1 \leq j \leq k, \\ j \neq k_0-1}} \eta(y_{2j}) 
+\sum_{i \in S_1} w_\eta(\tau'_{2i} \tau'_{2i+1}) - k_1.
\end{align*}
On the other hand, since $y_{2k_0}\prec y_{2k+2}\prec z_1 \prec  y_{2k_0-2}$, thus we have 
\[w_\eta(\tau'_1 \tau'_{2k+2})=\eta(z_1)  +  w_\eta((\tau'_{2k_0-2})^{-1}\tau'_{2k_0}) 
+ \sum_{\substack{1 \leq j \leq k, \\ j \neq k_0-1}} \eta(y_{2j}).\]
Therefore, the equation (\ref{eq: boundary}) holds.

The last possible case is $k_0= 1$, we have
\begin{align*}
w_\eta(\gamma') =& \sum_{0 \leq j \leq k} w_\eta(\tau'_{2j+1} \tau'_{2j+2}) + \sum_{i \in S_1} w_\eta(\tau'_{2i} \tau'_{2i+1}) + k_2\\
=& w_\eta(\tau'_1 \tau'_2) 
+ \sum_{\substack{1 \leq j \leq k}}
w_\eta((\tau'_{2j})^{-1}\tau'_{2j+2})  
+\sum_{i \in S_1} w_\eta(\tau'_{2i} \tau'_{2i+1}) + k_2\\
=& w_\eta(\tau'_1 \tau'_2)  
+ \sum_{\substack{1 \leq j \leq k}} \eta(y_{2j}) 
+\sum_{i \in S_1} w_\eta(\tau'_{2i} \tau'_{2i+1}) - k_1\\
=&w_\eta(\tau'_1\tau_{2k+2}')
+\sum_{i \in S_1} w_\eta(\tau'_{2i} \tau'_{2i+1}) - k_1,
\end{align*}
where the last equation holds since $y_2\prec y_{2k+2}\prec z_1$.
\end{proof}

\begin{example} \label{exm-boundary-loop}
Let
$$
\mathcal{A} = (\{1,\dots,10 \}, (1,2,3,4)(\hat{5},6,7)(\hat{8})(9)(10)), (1,7)(2,5)(3,8)(4,9)(6,10)).
$$
Then $\zeta\alpha = (1,\hat{5},3,\hat{8},4,9)(2,6,10,7)$, and thus we have two boundary components:
$$
b_1 = (1,\hat{5},3,\hat{8},4,9), \ b_2 = (2,6,10,7).
$$
Consider $b_1$, we have a closed walk 
$$
\gamma_{b_1} = (1\mathpunct{:}7)(5\mathpunct{:}2)(3\mathpunct{:}8)(8\mathpunct{:}3)(4\mathpunct{:}9)(9\mathpunct{:}4)
$$ 
which has a loop form
$
\gamma^o_{b_1} = (1\mathpunct{:}7)(5\mathpunct{:}2).
$
View $\gamma_{b_1}$ and $\gamma^o_{b_1}$ as smooth boundary (pseudo-)loops, then by direct calculation, we have
\begin{align*}
w^c_\eta(\gamma_{b_1}) =& -\eta(5) - \eta(6) + 1 + \eta(2) - 1 + 1 +  \eta(3) - 1 + \eta(9) - 1  +\eta(4) - 1\\
=& \left(-\eta(5) - \eta(6) + \eta(2) + \eta(3) + \eta(4)\right) + \eta(9)  -2 \\
=& w^c_\eta(\gamma^o_{b_1}) + w_\eta((4\mathpunct{:}9)(9\mathpunct{:}4)) - 1\\
=&w^c_\eta(\gamma^o_{b_1}) -(w_\eta^c((9))+2). 
\end{align*}
We draw the ribbon surface $\mathbb{S}_{|\mathcal{A}|}$ with $\iota$-embedding in Figure \ref{fig-exam-boundary-loop-1}, and draw smooth boundary (pseudo-)loops $\widetilde{\gamma_{b_1}}$ and $\widetilde{\gamma^o_{b_1}}$ (together with boundary points) on $\Sigma_{\mathcal{A}}$ in Figure \ref{fig-exam-boundary-loop-2}.
\begin{figure}[H]
	\centering
\begin{tikzpicture}[scale=1.1]   
\begin{scope}[decoration={markings,mark=at position 0.5 with {\arrow{>}}}]

\draw[thick] (0,0) circle (2);
\draw[thick] (0,0) circle (0.5);
\draw[red] (1,0) to (2,0);
\draw[red] (-2,0) to (-1,0);
\draw[red] (1,0) to[bend right=15] (1.35,0.9);

\draw[red,fill=red] (-2,0) circle (1.6pt);
\filldraw[black,red] (1,0) circle (1.6pt);
\filldraw[red] (-1,0) circle (1.6pt);
\filldraw[red] (1.35,0.9) circle (1.6pt);
\draw[red, fill=red] (2,0) circle (1.6pt);

\draw[red] (-0.5,0) ellipse [x radius=1.49, y radius=0.88];

\node[left] at (0.9,0.35) {\small{$1$}};
\node[below] at (1,-0.2) {\small{$2$}};
\node at (1.4,0.15) {\small{$3$}};
\node at (1.1,0.4) {\small{$4$}};
\node at (1.8,-0.15) {\small{$8$}};
\node at (1.48,0.7) {\small{$9$}};
\node at (-1.21,-0.15) {\small{$10$}};
\node at (-1.67,-0.35) {\small{$5$}};
\node at (-1.65,0.15) {\small{$6$}};
\node at (-1.75,0.54) {\small{$7$}};

\end{scope}
\end{tikzpicture}
\caption{$\mathbb{S}_{|\mathcal{A}|}$. 
} 
\label{fig-exam-boundary-loop-1}
\end{figure}

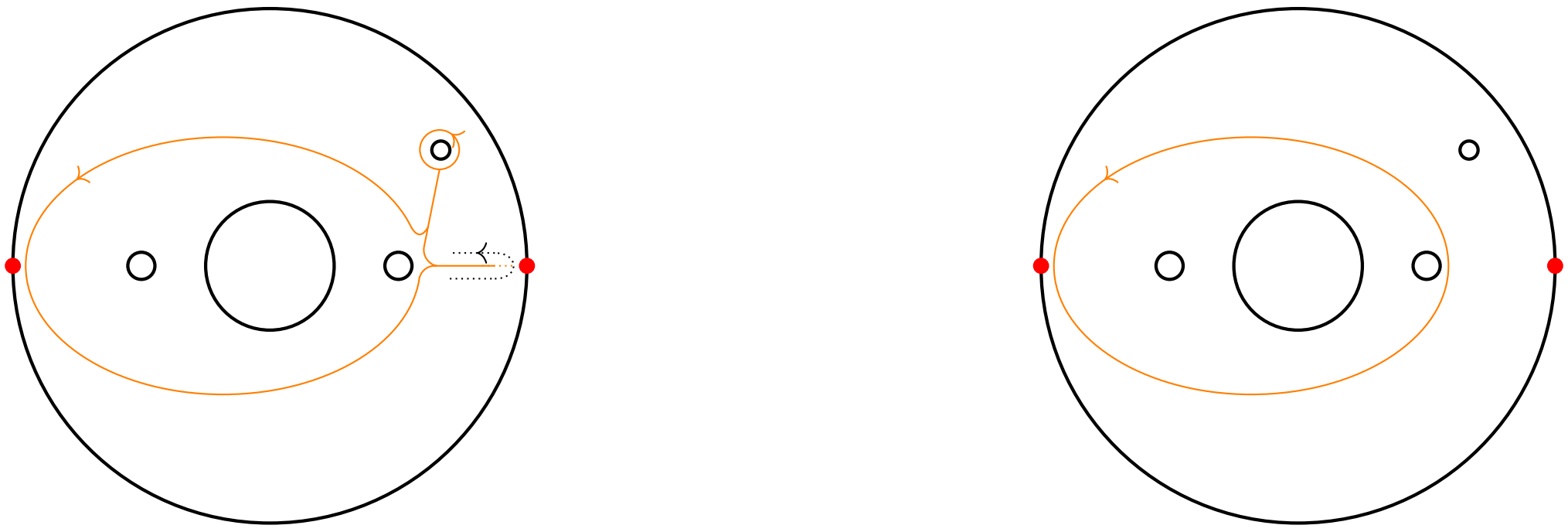
\begin{figure}[H]
	\centering
\begin{tikzpicture}[scale=1.1]   
\begin{scope}[decoration={markings,mark=at position 0.4 with {\arrow{>}}}]

\draw[thick] (0,0) circle (2);
\draw[thick] (0,0) circle (0.5);
\draw[orange] (1.16,0) to (1.75,0);
\draw[densely dotted, orange] (1.65,0) to (1.91,0);
\draw[densely dotted] (1.4,-0.1) to (1.75,-0.1);
\draw[densely dotted, postaction={decorate}] (1.75,0.1) to (1.4,0.1);
\draw[densely dotted, looseness=2.5] (1.75,-0.1) to[bend right=90] (1.75,0.1);
\draw[orange] (1.17,0) to (1.32,0.75);
\draw[orange, postaction={decorate}] (1.32,0.75) arc (-90:270:0.153);

\draw[orange, postaction={decorate}] (-0.365,0) ellipse [x radius=1.535, y radius=1];

\draw[white, fill=white] (1.19,-0.02) circle (0.07);
\draw[white, fill=white] (1.165,0.074) circle (0.066);
\draw[white, fill=white] (1.04,0.18) circle (0.12);

\draw[orange,looseness=0.95] (1.29, 0) to[bend left=40] (1.198,0.14); 
\draw[orange] (1.163,-0.095) to[bend left=40.5] (1.3, 0); 
\draw[orange, looseness=1.7] (1.23,0.3) to[bend left=60] (1.1,0.3);

\draw[red,fill=red] (-2,0) circle (1.6pt);
\draw[thick] (1,0) circle (3pt);
\draw[thick] (-1,0) circle (3pt);
\draw[thick] (1.33,0.9) circle (2pt);
\draw[red, fill=red] (2,0) circle (1.6pt);

\draw[thick] (0+8,0) circle (2);
\draw[thick] (0+8,0) circle (0.5);
\draw[orange, postaction={decorate}] (-0.365+8,0) ellipse [x radius=1.535, y radius=1];

\draw[red,fill=red] (-2+8,0) circle (1.6pt);
\draw[thick] (1+8,0) circle (3pt);
\draw[thick] (-1+8,0) circle (3pt);
\draw[thick] (1.33+8,0.9) circle (2pt);
\draw[red, fill=red] (2+8,0) circle (1.6pt);

\end{scope}
\end{tikzpicture}
\caption{$\widetilde{\gamma_{b_1}}$ (left) and $\widetilde{\gamma^o_{b_1}}$ (right) together with boundary points on $\Sigma_{\mathcal{A}}$. 
} 
\label{fig-exam-boundary-loop-2}
\end{figure}
\end{example}

A closed walk $\gamma_b$ associated to a boundary component does not have a loop form if and only if $\gamma_b$ is null-homotopic on the ribbon surface $\mathbb{S}_{\mathcal{M}}$, which is equivalent to say $\mathcal{M}$ is a tree (as a ribbon graph) by Proposition \ref{prop-fundamental-group-M-S}.

\begin{lemma}
For any boundary component $b$, and
any closed walk $\gamma_b$ associated to $b$, $\gamma_b$ does not have a loop form if and only if $\mathcal{M}$ is a tree (as a ribbon graph). 
\end{lemma}




\begin{remark}
If we consider a fully-marked map $\mathcal{A}$ such that $\mathcal{M}$ is not a tree, then every vertex is a boundary point, and for every boundary component $b$, an associated closed walk $\gamma_b$ has a loop form $\gamma^o_b$. By Lemma \ref{lem-winding-number-pseudo-loop-and-loop}, we have $w^c_\eta(\gamma_b) = w^c_\eta(\gamma^o_b)$. As illustrated as in Example \ref{exm-boundary-loop}, the calculation of $w^c_\eta(\gamma^o_b)$ is usually easier than the calculation of $w^c_\eta(\gamma_b)$.
\end{remark}

\section{Locally gentle algebras via the language of maps}\label{Sec-lga}

\subsection{A bijection}

Let $\mathcal{A} = (D, \zeta, \alpha, \iota: V \to D)$ be a marked map.
Define sets
\begin{align*}
Q_0 : =  \cyc(\alpha), \ 
Q_1: = \{ a_x \mid x \in D - \zeta^{-1} (\mathscr{I}) \},
\end{align*}
and functions
$$
s: Q_1 \to Q_0, \ a_x \mapsto \pi_\alpha(x), \ 
t: Q_1 \to Q_0, \ a_x \mapsto \pi_\alpha(\zeta(x)).
$$
Let 
$
\mathbb{I} = \{ a_x a_y \mid \zeta(x) = \alpha(y) \}. 
$
Then $\Phi(\mathcal{A}) := (Q = (Q_0,Q_1,s,t), \mathbb{I})$ is a locally gentle quiver. 
Moreover,  if $\psi: \mathcal{A} \to \mathcal{A'}$ is an isomorphism of marked maps. Let   
$$
\psi_\alpha: Q_0 = \cyc(\alpha) \to \cyc(\alpha') = Q_0',
$$
which is induced by the relation $\alpha' \circ \psi = \psi \circ \alpha$, and define
$$
\tilde{\psi}: Q_1 \to Q_1', \ a_x \mapsto a'_{\psi(x)}.
$$
Then $(\psi_\alpha, \tilde{\psi}): \Phi(\mathcal{A}) \to \Phi(\mathcal{A}')$ is an isomorphism of locally gentle quivers. Thus 
$$
\Phi: \{\text{marked maps}\}/\cong \ \to \{ \text{locally gentle quivers} \}/\cong, \ \mathcal{A} \mapsto \Phi(\mathcal{A})
$$ 
is a well defined function. 

\begin{proposition} \label{prop-map-quiver}
The function $\Phi$ is bijective. 
\end{proposition}

\begin{proof}
We define a function 
$$
\Psi: \{ \text{locally gentle quivers} \}/\cong \ \to \{\text{marked maps}\}/\cong.
$$
Which is the inverse of $\Phi$. 

Let $\mathcal{Q} = (Q = (Q_0, Q_1, s,t), \mathbb{I})$ be a locally gentle quiver. 
Let
$
\mathfrak{m}  = \{p_1, \dots, p_n\}
$
be the set of maximal permitted paths, and $\mathfrak{c}= \{ c_1, \dots, c_{m} \}$ the set of primitive permitted cycles. 

For each $p_i = a_1\cdots a_\ell \in \mathfrak{m}$, define
$$
D_{p_i} = \left\{ x^i_{s(a_1)}, \dots, x^i_{s(a_\ell)}, x^i_{t(a_\ell)} \right\}, 
$$
and $\zeta_{p_i} = ( x^i_{s(a_1)}, \dots, x^i_{s(a_\ell)}, x^i_{t(a_\ell)})$ a permutation on $D_{p_i}$. Note that if  $p_i = e_v$ is a trivial maximal permitted path, then $D_{p_i} = \left\{ x^i_{v} \right\}$.
For each $c_j =  a_1 \cdots a_k \in \mathfrak{c}$, define
$$
D_{c_j} = \left\{ y^j_{s(a_1)}, \dots, y^j_{s(a_k)} \right\},
$$
and $\zeta_{c_j} = ( y^j_{s(a_1)},\dots, y^j_{s(a_k)})$ a permutation on $D_{c_j}$. 

Let 
$$
D = \bigcup_{p_i \in \mathfrak{m}} D_{p_i} \bigcup_{c_j \in {\mathfrak{c}} } D_{c_j}, 
$$
and $\zeta = \zeta_{p_1} \cdots \zeta_{p_n} \zeta_{c_1} \cdots \zeta_{c_{m}}$ a permutation on $D$. Then define a fixed-point free involution $\alpha$ on $D$ by permuting two elements in $D$ if they have the same subscripts. Let
$$
V = \left.\left\{ \zeta_{p_i} \in \cyc(\zeta) \right| p_i \in \mathfrak{m} \right\},
$$
and define a function
$$
\iota : V \to D, \ \zeta_{p_i} \mapsto x^i_{s(p_i)}. 
$$
Then $\Psi(\mathcal{Q}) = (D,\zeta,\alpha,\iota)$ is a marked map. 

If $\varphi = (\varphi_0,\varphi_1) : \mathcal{Q} \to \mathcal{Q}'$ is an isomorphism of locally gentle quivers. Then there are induced bijections
\begin{align*}
\phi_1 : \mathfrak{m} \to \mathfrak{m'}, \ 
\begin{cases} 
p_i = a_1 \cdots a_\ell
\mapsto p'_{\phi_1(i)} = \varphi_1(a_1) \cdots \varphi_1(a_\ell) & \text{if } p_i \text{ is nontrivial }\\  
p_i = e_v \mapsto p'_{\phi_1(i)} = e_{\varphi_0(v)} & \text{if } p_i \text{ is trivial }
\end{cases}, 
\end{align*}
and
\begin{align*}
\phi_2 : {\mathfrak{c}} \to  {\mathfrak{c}}', \  c_j = a_1 \cdots a_k 
\mapsto c'_{\phi_2(j)} = \varphi_1(a_1) \cdots \varphi_1(a_k).
\end{align*}
Then the morphism $\psi : \Psi(\mathcal{Q}) \to \Psi(\mathcal{Q}')$ defined by
$$
\psi: D \to D', \ \begin{cases}
x^{i}_{v} \mapsto {x'}^{\phi_1(i)}_{\varphi_0(v)} & \text{for }  x^{i}_{v} \in \bigcup\limits_{p_i \in \mathfrak{m}} D_{p_i} \\
y^{j}_{v} \mapsto {y'}^{\phi_2(j)}_{\varphi_0(v)} & \text{for }  y^{j}_{v} \in \bigcup\limits_{c_j \in {\mathfrak{c}} } D_{c_j}
\end{cases},
$$
is an isomorphism of marked maps. Thus $\Psi$ is well defined. 

It is a routine to check that $\Psi \circ \Phi (\mathcal{A}) = \mathcal{A}$ and $\Phi \circ \Psi(\mathcal{Q}) = \mathcal{Q}$. 
\end{proof}

\begin{corollary}\label{Coro:bije-permitted}
There are bijections
\begin{align*}
\mathrm{msp}_{\mathrm{V}}: \mathrm{MVS}(\mathcal{A}) \to {\mathfrak{m}}(\mathcal{Q}), \ 
\mathrm{csp}_{\mathrm{V}}: \mathrm{CVS}(\mathcal{A}) \to {\mathfrak{c}}(\mathcal{Q}).
\end{align*}
\end{corollary}

\begin{proof}
The function $\mathrm{msp}_{\mathrm{V}}$ is defined to be
$$
\mathrm{msp}_{\mathrm{V}}: \mathrm{MVS}(\mathcal{A}) \to {\mathfrak{m}}(\mathcal{Q}), \ 
\mathbf{x} = x_1, \dots, x_\ell \mapsto \begin{cases} p = a_{x_1} \cdots a_{x_{\ell-1}} & \text{if } \len(\mathbf{x}) \geq 2\\ e_{\pi_\alpha(x_1)} & \text{if } \len(\mathbf{x}) = 1 \end{cases}, 
$$
and the function $\mathrm{csp}_{\mathrm{V}}$ is defined to be
\begin{equation*}
\mathrm{csp}_{\mathrm{V}}: \mathrm{CVS}(\mathcal{A}) \to {\mathfrak{c}}(\mathcal{Q}), \ \mathbf{x} = x_1, \dots, x_\ell \mapsto c = a_{x_1} \cdots a_{x_\ell}.  \qedhere
\end{equation*}
\end{proof}

Combining with Lemma \ref{lem-hy}, we have the following result. 

\begin{corollary} \label{cor-bij-makmap-gtlalg}
There is a one-to-one correspondence
$$
\{\text{marked maps}\}/\cong\, \overset{1:1}{\longleftrightarrow} \{ \text{locally gentle algebras} \}/ \cong. 
$$
Which restricts to the following one-to-one correspondence
$$
\{\text{fully-marked maps}\}/\cong\, \overset{1:1}{\longleftrightarrow} \{ \text{gentle algebras} \}/\cong.
$$
\end{corollary}

For a marked map $\mathcal{A}$, we denote $\gtl \mathcal{A}$ to be the corresponding locally gentle algebra. 

\begin{corollary}
For a marked map $\mathcal{A}$, we have
$$
(\gtl \mathcal{A})^{\op} \cong \gtl (\mir(\mathcal{A})).
$$
\end{corollary}

\subsubsection{Graded locally gentle algebras}

A {\it graded locally gentle algebra} is a $\mathbb{Z}$-graded locally gentle algebra by assigning each arrow $a$ a degree $|a| \in \mathbb{Z}$.

For a marked map $\mathcal{A}$ and its associated locally gentle algebra $A = \gtl \mathcal{A}$. Note that arrows $a_x$ of $A$ are labelled by darts $x \in D - \zeta^{-1}(\mathscr{I})$. 
If $\eta$ is a grading function on $\mathcal{A}$, then we may assign each arrow $a_x$ of $\gtl \mathcal{A}$ a degree $|a_x| = \eta(x)$. Conversely, If $A$ is a graded locally gentle algebra, we may define a grading function on $\mathcal{A}$. Thus follows from Corollary \ref{cor-bij-makmap-gtlalg}, 
there is a one-to-one correspondence
$$
\{\text{graded marked maps}\}/\cong\, \overset{1:1}{\longleftrightarrow} \{ \text{graded locally gentle algebras} \}/ \cong. 
$$

We also view a graded locally gentle algebra $A$ as a dg algebra with zero differential. 
Define \(\mathcal{D}(A)\) to be the derived category  of dg left \(A\)-modules. Write \(\mathsf{per}(A)\) for the {\it perfect derived category} of $A$, i.e., the full subcategory of \(\mathcal{D}(A)\) consisting of perfect dg $A$-modules, and
write \(\mathcal{D}_{fd}(A)\) for the {\it finite-dimensional cohomology derived category} of $A$, i.e., the full subcategory of \(\mathcal{D}(A)\) consisting of dg $A$-modules with finite-dimensional total cohomology.



\subsection{Global dimension}

\subsubsection{Forbidden paths}

Let $\mathcal{A}$ be a marked map, and $\mathcal{Q} = \Phi(\mathcal{A})$. 
Let $x_1, \dots, x_n$ be a sequence of darts in $D$, 
and $a_{x_i}$ the corresponding arrow in $\mathcal{Q}$ if $x_i \notin \zeta^{-1}(\mathscr{I})$. 
We show the following results about forbidden paths in $\mathcal{Q}$. 

\begin{lemma}\label{lem-2}  
The following are equivalent. 
\begin{itemize}
\item[(1)] $\tilde{c} = a_{x_1} \cdots a_{x_n}$ is a primitive forbidden  cycle in $\mathcal{Q}$. 
\item[(2)] $f = (x_n,\dots, x_1)$ is an undivided face. 
\end{itemize}
\end{lemma}

\begin{proof}
By the construction of $\Phi(\mathcal{A})$. 
A path $\tilde{c} = a_{x_1}\cdots a_{x_n}$ is a primitive forbidden  cycle in $\mathcal{Q}$ if and only if the following statements hold.
\begin{itemize}
\item[(i)] $x_i \in D- \zeta^{-1}(\mathscr{I})$ for $1 \leq i \leq n$. 
\item[(ii)] $\zeta(x_n)$ and  $x_1$  lying in the same $\alpha$-orbit, $\zeta(x_i)$ and $x_{i+1}$ lying in the same $\alpha$-orbit for $1\leq i < n$.
\item[(iii)] $x_1, \dots, x_n$ are all distinct. 
\item[(iv)] $\zeta(x_{n}) \neq x_{1}$,  and $\zeta(x_i) \neq x_{i+1}$ for $1\leq i < n$.
\end{itemize}
The third and last conditions in above also imply $\alpha \zeta(x_n) = x_1$, and $\alpha \zeta(x_i) = x_{i+1}$ for $1\leq i < n$. 
Thus the condition (1) is equivalent to say $f = (x_n,\dots, x_1)$ is a cycle in $\cyc(\zeta^{-1}\alpha)$ such that $\mathsf{n}^o(f) = 0$. 
\end{proof}

\begin{lemma} \label{lem-3} 
The following are equivalent. 
\begin{itemize}
\item[(1)] $\tilde{p} = a_{x_1}\cdots a_{x_n}$ is a maximal forbidden path in $\mathcal{Q}$.
\item[(2)] The sequence $x_1, \dots, x_n$ satisfies the conditions: 
$$
x_i \notin \zeta^{-1}(\mathscr{I}) \text{ for } 1 \leq i \leq n, \alpha\zeta(x_i) = x_{i+1} \text{ for }1 \leq i < n, \text{ and }\alpha(x_1), \zeta \alpha \zeta(x_n) \in \mathscr{I}.
$$ 
\end{itemize}
\end{lemma}

\begin{proof}
Similar to the proof in  Lemma \ref{lem-2}, we know a path $\tilde{p} = a_{x_1}\cdots a_{x_n}$ is a forbidden path if and only if $x_i \notin \zeta^{-1}(\mathscr{I})$ for $1 \leq i \leq n$, and $\alpha\zeta(x_i) = x_{i+1}$ for $1 \leq i < n$. 

We then show that a forbidden path $\tilde{p} = a_{x_1}\cdots a_{x_n}$ is left maximal if and only if $\alpha(x_1) \in \mathscr{I}$. The case for $\tilde{p}$ is right maximal if and only if 
$\zeta\alpha\zeta(x_n) \in  \mathscr{I}$ is similar. 

By the construction of $\Phi(\mathcal{A})$, an arrow $a_x$ is labeled by $x \in D - \zeta^{-1}(\mathscr{I})$ so that $\zeta(x) \notin \mathscr{I}$. 
A path $p = a_x a_y$ of length $2$ belongs to $\mathbb{I}$ if and only if $\zeta(x)$ and $y$ lying in the same $\alpha$-orbit, and $\zeta(x) = \alpha(y)$. 

If $\alpha({x_1}) \in \mathscr{I}$, then there is no arrow $a_x$ such that $\zeta(x) = \alpha(x_1)$.  Thus there is no arrow $a_x$ such that $a_x\tilde{p}$ is a forbidden path. 
Conversely, if $\alpha({x_1}) \notin \mathscr{I}$. Let $y = \zeta^{-1} (\alpha(x_1))$. Then $a_y$ is a well defined arrow such that $a_y \tilde{p}$ is a forbidden path. 
\end{proof}

Consider $\tilde{\mathfrak{m}}(\mathcal{Q})$ and $\tilde{\mathfrak{c}}(\mathcal{Q})$ the sets of maximal forbidden paths and primitive forbidden  cycles. 

\begin{lemma} \label{lem-delta}
There are bijections 
\begin{align*}
\mathrm{msp}_{\mathrm{F}}: \mathrm{MFS}(\mathcal{A}) \to \tilde{\mathfrak{m}}(\mathcal{Q}), \ 
\mathrm{csp}_{\mathrm{F}}: \mathrm{CFS}(\mathcal{A}) \to \tilde{\mathfrak{c}}(\mathcal{Q}).
\end{align*}
Moreover, if $\mathbf{x} \in \mathrm{MFS}(\mathcal{A})$, then $\len(\mathbf{x}) = \len(\mathrm{msp}_{\mathrm{F}}(\mathbf{x})) + 1$.
\end{lemma}

\begin{proof}
The function $\mathrm{msp}_{\mathrm{F}}$ is defined to be
$$
\mathrm{msp}_{\mathrm{F}}: \mathrm{MFS}(\mathcal{A}) \to \tilde{\mathfrak{m}}(\mathcal{Q}), \ \mathbf{x} = x_1, \dots, x_\ell \mapsto 
\begin{cases} \tilde{p} = a_{x_\ell} \cdots a_{x_2} & \text{if } \len(\mathbf{x}) \geq 2 \\ e_{\pi_\alpha(x_1)} & \text{if } \len(\mathbf{x}) = 1\end{cases},
$$
and the function $\mathrm{csp}_{\mathrm{F}}$ is defined to be
\begin{equation*}
\mathrm{csp}_{\mathrm{F}}: \mathrm{CFS}(\mathcal{A}) \to \tilde{\mathfrak{c}}(\mathcal{Q}), \ \mathbf{x} = x_1, \dots, x_\ell \mapsto \tilde{c} = a_{x_\ell} \cdots a_{x_1}. 
\end{equation*}
The rest follows from Lemma \ref{lem-2} and Lemma \ref{lem-3}. 
\end{proof}


\begin{remark}\label{Rmk:beji-forbidden} 
Similarly, we may define bijections 
\begin{align*}
\mathrm{msp}_{\mathrm{B}}: \mathrm{MBS}(\mathcal{A}) \to \tilde{\mathfrak{m}}(\mathcal{Q}), \
\mathrm{csp}_{\mathrm{B}}: \mathrm{CBS}(\mathcal{A}) \to \tilde{\mathfrak{c}}(\mathcal{Q}), 
\end{align*}
such that the following diagrams commute
$$
\xymatrix{
\mathrm{MFS}(\mathcal{A}) \ar[r]^-{\theta} \ar[d]_-{\mathrm{msp}_{\mathrm{F}}}
& \mathrm{MBS}(\mathcal{A}) \ar[ld]^-{\mathrm{msp}_{\mathrm{B}}} \\
\tilde{\mathfrak{m}}(\mathcal{Q})
}
\qquad
\xymatrix{
\mathrm{CFS}(\mathcal{A}) \ar[r]^-{\theta} \ar[d]_-{\mathrm{csp}_{\mathrm{F}}}
& \mathrm{CBS}(\mathcal{A}) \ar[ld]^-{\mathrm{csp}_{\mathrm{B}}} \\
\tilde{\mathfrak{c}}(\mathcal{Q})
}
$$
where $\theta$ is the function defined in Lemma \ref{lem-bij-theta}. 
\end{remark}

\subsubsection{Smooth marked maps}

\begin{theorem}\label{thm-main-gldim}
Let $\mathcal{A}$ be a marked map, and $A = \gtl \mathcal{A}$.
Then the following are equivalent. 
\begin{itemize}
\item[(1)] The global dimension $\gldim A  < \infty$.
\item[(2)] There is no undivided face. 
\item[(3)] There is no point-free boundary component. 
\end{itemize}
Moreover, if $\gldim A  < \infty$, then 
\begin{align*}
\gldim A &= \max \{ \ell = \len(\mathbf{x}) \mid \mathbf{x} \in \mathrm{MFS}(\mathcal{A}) \} - 1 \\
&= \max \{ \ell = \len(\mathbf{x}) \mid \mathbf{x} \in \mathrm{MBS}(\mathcal{A}) \} - 1.
\end{align*}
\end{theorem}

\begin{proof}
Follows from Lemma \ref{lem-gldim}, Lemma \ref{lem-2}, and Lemma \ref{lem-delta}. 
\end{proof}  

We say a marked map $\mathcal{A}$ is {\it smooth} if it satisfies the equivalent conditions (2) and (3) in the above theorem.
 In addition, we say a marked map is {\it regular} if it is fully-marked and smooth.

\begin{example} \label{exm-1}
Let 
$$
\mathcal{A} = (\{ 1, \dots ,6\} , \zeta = (\hat{1}23)({4}56), \alpha = (15)(26)(34))
$$
and
$$
\mathcal{A}' = (\{ 1, \dots, 8\} , \zeta' = (\hat{1}23)(\hat{4}56)(7)(\hat{8}), \alpha' = (15)(24)(37)(68))
$$
be two marked maps, and $A = \gtl \mathcal{A}$, $A' = \gtl \mathcal{A}'$.
Since 
\begin{align*}
 \zeta  \alpha = (\hat{1}6352{4}), \ \zeta' \alpha' = (\hat{1}6\hat{8}\hat{4}37)(25). 
\end{align*}
By Theorem \ref{thm-main-gldim}, we have $\gldim A < \infty$, and $\gldim A' = \infty$. Moreover, for $\mathcal{A}$, there is exactly one maximal boundary sequence: 163524, which has length $6$. Thus $\gldim A = 5$. 
\end{example}


\subsection{Koszul duality} \label{subsec-koszul-dual}

\begin{definition}
For a marked map $\mathcal{A}$, its {\it Koszul dual} is defined to be 
$$
\mathcal{A}^! = \mir(\mathcal{A}^\star)
= :(\cal M^!, \iota^!).
$$
\end{definition}

By Proposition~\ref{prop-comm-dual-mir} and Proposition~\ref{prop-double-dual-id}, we have $(\mathcal{A}^!)^! \cong \mathcal{A}$ by $x \mapsto \alpha(x)$.

\begin{example} \label{exm-kos-dual-1}
Consider the marked map $\mathcal{A}$ in Example \ref{exm-1}:
$$
\mathcal{A} = (\{ 1, \dots ,6\}, (\hat{1}23)({4}56), (15)(26)(34)).
$$
Then $\zeta^{-1} \alpha = (1425\underline{3}6)$, and there is exactly one maximal face sequence: $361425$. Thus
$$
\mathcal{A}^\star = (\{ 1, \dots ,6\}, (\hat{5}24163), (15)(26)(34)),
$$
so that
$$
\mathcal{A}^! = \mir(\mathcal{A}^\star) = (\{ 1, \dots ,6\}, (\hat{3}61425), (15)(26)(34)). 
$$
\end{example} 

\begin{proposition} \label{prop-kos-dual-map-alg}
For a marked map $\mathcal{A}$, $(\gtl \mathcal{A})^! \cong \gtl(\mathcal{A}^!)$.
\end{proposition}

\begin{proof}
By Proposition \ref{prop-kos} and Lemma \ref{lem-delta}, $\gtl(\cal{A}^!)=\gtl(\mir(\cal{A}^\star))\cong (\gtl(\cal{A}^\star))^{op}=(\gtl \cal{A})^!$.
\end{proof}

\begin{remark}
By Theorem \ref{thm-dual} and Remark \ref{rem-dual-is-generalization}, from the perspective of graph theory, the notion of Koszul duals is essentially a generalization of dual combinatorial maps. 
\end{remark}

\begin{remark} \label{rem-koszul-dual-direct}
In practice, by using boundary sequences in $\mathrm{BS}(\mathcal{A}) = \{ \mathbf{x}_1, \dots, \mathbf{x}_n\}$, we can construct a marked map, denoted 
$$
\mathcal{A}^\dagger = (D, \zeta^\dagger, \alpha, \iota^\dagger) = : (\cal M^\dagger, \iota^\dagger)
$$ 
and called the {\it direct model} of the Koszul dual, following the same procedure as in the construction of $\mathcal{A}^\star$, such that $\mathcal{A}^\dagger$ is isomorphic to $\mathcal{A}^!$:
Assign each sequence 
$
\mathbf{x} = x_1, \dots, x_{\ell} \in \mathrm{BS}(\mathcal{A})
$ 
a cyclic permutation $\vartheta_{\mathbf{x}} = (x_{\ell}, \dots, x_1)$.
Define
$\zeta^\dagger := \vartheta_{\mathbf{x}_n} \cdots \vartheta_{\mathbf{x}_1}$.
Let
$
V^\dagger := \{ \vartheta_{\mathbf{x}} \}_{\mathbf{x} \in \mathrm{MBS}(\mathcal{A})},
$
and define a function
$$
\iota^\dagger: V^\dagger \to D, \ \vartheta_{\mathbf{x}} \mapsto \text{the ending dart in the sequence } \mathbf{x}. 
$$
Then 
$
\mathcal{A}^\dagger \to \mathcal{A}^!, \ x \mapsto \alpha(x)
$
is an isomorphism, and $(\mathcal{A}^!)^! = (\mathcal{A}^\dagger)^\dagger$. This construction is more direct than the definition of $\mathcal{A}^!$.  
\end{remark}

\begin{example} 
Consider the marked map $\mathcal{A}$ in Example~\ref{exm-1}.
Then $\mathcal{A}$ has exactly one maximal boundary sequence: 163524. The direct model $\mathcal{A}^\dagger$ is 
$$
\mathcal{A}^\dagger = (\{ 1, \dots ,6\} , (\hat{4}25361), (15)(26)(34)).
$$
(It is isomorphic to $\mathcal{A}^!$ computed in Example~\ref{exm-kos-dual-1}, the isomorphism being $x \mapsto \alpha(x)$.)
\end{example} 

\begin{example} 
Let
$$
\mathcal{A} = (\{1, 2,3, 4 \}, (\hat{1}23)(\hat{4}), (13)(24)).
$$
Then $\zeta \alpha= (\hat{1})(2\hat{4}3)$. We have two maximal boundary sequences: $1, 432$. Thus 
$$
\mathcal{A}^\dagger = (\{1, 2,3, 4 \}, (\hat{1})(\hat{2}34), (13)(24))
$$
which is isomorphic to $\mathcal{A}$. 
\end{example} 

\begin{example}
Let 
$$
\mathcal{A} = (\{1, \dots,8 \}, (\hat{1}23)(4\hat{5}6)({7}8), (16)(27)(34)(58)).
$$
Then $\zeta \alpha  = (\hat{1}4)(286)(3\hat{5}7)$. 
Then we have two maximal boundary sequences: $14, 573$, and one cyclic boundary sequence: 286. Thus
$$
\mathcal{A}^\dagger = (\{1, \dots, 8 \}, (\hat{4}1)(\hat{3}75)(682), (16)(27)(34)(58)).
$$
\end{example}

\begin{corollary} \label{cor-A-regular-iff-dual-regular}
Let $\mathcal{A}$ be a marked map, and $A = \gtl \mathcal{A}$.
\begin{itemize}
\item[(1)] $A$ is finite dimensional if and only if $\mathcal{A}$ is fully-marked if and only if $\mathcal{A}^!$ is smooth. 
\item[(2)] $\gldim A < \infty$ if and only if $\mathcal{A}$ is smooth if and only if $\mathcal{A}^!$ is fully-marked. 
\item[(3)] $A$ is finite dimensional and $\gldim A < \infty$ if and only if $\mathcal{A}$ is regular if and only if $\mathcal{A}^!$ is regular. 
\end{itemize}
\end{corollary}

\section{Derived categories of gentle algebras via the language of maps} \label{section-derived-cat-gentle-alg}

In this section, $\mathcal{A}$ is a fully-marked map, $\mathcal{Q}= (Q, \mathbb{I})$ is the associated gentle quiver, and $A = \Bbbk Q/(\mathbb{I})$ is the corresponding gentle algebra.
As mentioned in Remark \ref{rem-smooth-arc-is-arc}, for a fully-marked map $\mathcal{A}$, the set of smooth arcs is the same as the set of arcs. Thus we omit the term smooth in the following of this section. We also regard $\mathcal{A}$ as a graded marked map with the trivial grading $\eta_0$, and omit the symbol $\eta_0$ when we discuss the (cyclic) winding numbers.

For a gentle algebra $A$, the bounded derived category $\mathsf{D}^b(A)$ of the category $A\text{-mod}$ of finitely generated left $A$-modules is well studied, especially the indecomposables and their morphisms  \cite{ALP,BM}. We would like to use marked maps to characterize $\mathsf{D}^b(A)$.  


\subsection{Indecomposables}


We first recall homotopy strings and bands in $A$, which are useful for characterizing indecomposables in $\mathsf{D}^b(A)$.

\begin{definition}{\rm
A {\it string}  is a reduced walk $\rho$ such that no subword of $\rho$ or $\rho^{-1}$ is in $\mathbb{I}$. 
}
\end{definition}

\begin{definition}{\rm
A {\it homotopy string} is a  (possibly trivial) generalized walk $\rho = \rho_1 \cdots \rho_n$ where each $\rho_i$ is either a permitted path $p$ or an inverse permitted path $p^{-1}$ satisfying 
$$
\begin{cases}
\rho_i \rho_{i+1} \in I & \text{if } \rho_i, \rho_{i+1} \text{ are permitted paths}, \\
\rho_{i+1}^{-1} \rho_i^{-1} \in I & \text{if } \rho_i, \rho_{i+1} \text{ are inverse permitted paths}, \\
\rho_i \rho_{i+1} \text{ is a string} & \text{otherwise},
\end{cases}
$$
where $I = (\mathbb{I}) \subset \Bbbk Q$.
}
\end{definition}

We define the {\it sign} of a permitted path $\rho$ as $\sgn(\rho) = 1$, and the {\it sign} of a inverse permitted path $\rho'$ as 
$\sgn(\rho') = -1$.  

\begin{definition}
Let $\rho = \rho_1 \cdots \rho_n$ be a homotopy string, write $s_0=s(\rho_1), s_i=t(\rho_i)$ for $i=1,\dots,n$.
\begin{itemize}
\item[(1)] The {\it winding number} of $\rho$ is defined as
$$
w(\rho) = \sum_{i=1}^n -\sgn(\rho_i).
$$ 
\item[(2)] 
A function $\mu : \{ s_i\mid 0\leq i \leq n\} \to \mathbb{Z}$
is called a {\it grading} on $\rho$ if 
$$
\mu(s_{i+1}) = \mu(s_i) + \sgn(\rho_{i+1}) \text{ for } 0\leq i <n.
$$
\item[(3)] A {\it graded homotopy string} is a pair $(\rho, \mu)$ where $\rho$ is a homotopy string, and $\mu$ is a grading on $\rho$. 
\end{itemize}
Moreover, we define $w^{\times}(\rho) = \min\{0, -w(\rho_1), \dots, -w(\rho_1\cdots \rho_m), \dots, -w(\rho)  \}.$
\end{definition}

\begin{definition}{\rm
A {\it homotopy band} is a  non-trivial homotopy string $\rho = \rho_1 \cdots \rho_n$ such that 
\begin{itemize}
\item[(i)] $\rho^2$ is a homotopy string, so that $\rho$ is closed;
\item[(ii)] $\rho$ is primitive; 
\item[(iii)] $w(\rho) = 0$. 
\end{itemize}
}
\end{definition}

Recall that $\tilde{\mathfrak{c}}(\mathcal{Q})$ is the set of primitive forbidden cycles (up to rotation). Define
$$
Q_c = \{a \in Q_1 \mid \text{there are } a_1, \dots, a_m \in Q_1 \text{ s.t. } a a_1 \cdots a_m \in \tilde{\mathfrak{c}}(\mathcal{Q})\}. 
$$

\begin{definition}{\rm 
A nontrivial homotopy string $\rho = \rho_1 \cdots \rho_n$ is called 
\begin{itemize}
\item[(1)] {\it left resolvable} if there is $a \in Q_c$ such that $a \rho$ is a homotopy string, and $w^{\times}(\rho) = 0$. We shall say $\rho$ is left resolvable by $a$, 
\item[(2)] {\it primary left resolvable} if $\rho$ is left resolvable, and $\rho_1 \in Q_c$ implies that $\rho_2 \cdots \rho_n$ is not left resolvable,
\item[(3)] {\it right resolvable} if there is $a \in Q_c$ such that $\rho a^{-1}$ is a homotopy string, and $w^{\times}(\rho) = -w(\rho)$. We shall say $\rho$ is right resolvable by $a$, 
\item[(4)] {\it primary right resolvable} if $\rho$ is right resolvable, and $\rho_n^{-1} \in Q_c$ implies that $\rho_1 \cdots \rho_{n-1}$ is not right resolvable. 
\end{itemize}
}
\end{definition}

If $\rho$ is left (resp. right) resolvable by $a$, the gentleness of $\mathcal{Q}$ ensures that $a$ is the unique arrow by which $\rho$ is left (resp. right) resolvable.  

Let $\rho$ be a homotopy string. 
If $\rho$ is left resolvable by $a_m$ which sits in some primitive forbidden cycle $a_1 \cdots a_m$. We define the {\it left infinite homotopy string}
\[{^\infty \rho} = \cdots a_m a_1 \cdots a_{m-1} a_m\rho.\]
Analogously, if $\rho$ is right resolvable by $a_m$ which sits in some primitive forbidden cycle $a_1 \cdots a_m$. We define the {\it right infinite homotopy string}
\[\rho^\infty = \rho a_m^{-1} a_{m-1}^{-1} \cdots a_1^{-1}a_{m}^{-1} \cdots.\]
We also define the two-sided version of the above notions.

\begin{remark}
(1) To distinguish homotopy strings from infinite homotopy strings, we will often call a homotopy string as a {\it finite homotopy string}.

(2) The inverse of a left infinite homotopy string is a right infinite homotopy string, and vice verse.
\end{remark}

Similarly, we define {\it graded homotopy bands} and {\it graded infinite homotopy strings}.

\begin{remark}
Let $\rho$ be a (finite or infinite) homotopy string or a homotopy band.
If $\mu$ is a grading on $\rho$, then for any $k \in \mathbb{Z}$, the function 
$$
\mu[k]: \{ s_i \} \to \mathbb{Z}, \, s_i \mapsto \mu(s_i) + k 
$$
is also a grading on $\rho$.  
\end{remark}

Denote by  $\mathsf{st}_2(A)$ the set of two-sided (left and right) infinite homotopy strings,
and 
$$
\mathsf{st}_1(A) := \{\text{one-sided (left or right) infinite homotopy strings} \} - \mathsf{st}_2(A). 
$$ 
Define sets
\begin{align*}
\mathsf{St}(A) := \{ \text{finite homotopy strings}\} / \sim^{-1}, \
\mathsf{Ba}(A) := \{ \text{homotopy bands}\} / \sim^{c}, \
\end{align*}
and
\begin{align*}
{\mathsf{St}_1}(A) := \mathsf{st}_1(A)/ 
\sim^{-1}, \ 
\mathsf{St}_2(A) :=  \mathsf{st}_2(A) / 
\sim^{-1}. 
\end{align*}

\begin{theorem}[{\cite{BM}}] \label{thm-cite-indecomposables-D(A)}
$$
\operatorname{ind} \mathsf{D}^b(A) \xleftrightarrow{1:1} 
(\mathsf{St}(A) \times \mathbb{Z}) \sqcup (\mathsf{Ba}(A) \times \operatorname{ind} \Bbbk[x] \times \mathbb{Z}) \sqcup ({\mathsf{St}_1}(A) \times \mathbb{Z})
\sqcup  ({\mathsf{St}_2}(A) \times \mathbb{Z}). 
$$
\end{theorem}

Actually, we regard $\mathsf{St}(A) \times \mathbb{Z}$ 
(resp. ${\mathsf{St}_1}(A) \times \mathbb{Z}$ or ${\mathsf{St}_2}(A) \times \mathbb{Z}$) as the set of graded finite (resp. infinite) homotopy strings, and $\mathsf{Ba}(A) \times \mathbb{Z}$ the set of graded homotopy bands. The indecomposable object in $\mathsf{D}^b(A)$ corresponding to a graded (finite or infinite) homotopy string is called a {\it string objects}, and the indecomposable object in $\mathsf{D}^b(A)$ corresponding to a graded homotopy band (together with some object in $\operatorname{ind} \Bbbk[x]$) is called a {\it band object}. 


\subsection{Arcs}

\subsubsection{Infinite arcs}

Let $b$ be a boundary component . Then there is a primitive closed walk $\gamma_b$ (based at some vertex) associated to $b$.

\begin{lemma} \label{lem-point-free-primitive-loop}
Keep notations as above. If $b$ is point-free, then $\gamma_b$ is a primitive loop. 
\end{lemma}

\begin{proof}
Write $b = (x_1, \dots, x_n)$, and assume $b$ is point free. Then we may write
$
\gamma_b = \tau_1 \cdots \tau_n 
$
where $\tau_i = (x_i \mathpunct{:} \alpha(x_i))$ for $1 \leq i \leq n$. 
Without loss of generality, it suffices to check that $\tau_1 \neq \tau_2^{-1}$. 
If $\tau_1 = \tau_2^{-1}$, then $\zeta\alpha(x_1) = \alpha(x_1) = x_2$ which implies that the cycle $\pi_\zeta(x_2)$ has length $1$. Moreover, since $\mathcal{A}$ is fully-marked, $x_2 \in \mathscr{I}$ is an initial dart. Which is a contradiction. 
\end{proof}


For an arc $\gamma=\tau_1\cdots \tau_n$ of length $\geq 2$,  define 
$$
w^{\times}(\gamma) = \min\{0, -w(\tau_1\tau_2), \dots, -w(\tau_1\cdots \tau_m), \dots, -w(\gamma)\}.
$$ 
Note that $w^{\times}(\gamma) = w^{\times}(\Lambda(\gamma))$ by Lemma \ref{lem-arc-string}. 

\begin{definition}
An arc $\gamma = \tau_1 \cdots \tau_n$ of length $\geq 2$ is called 
\begin{itemize}
\item[(a)] {\it left extendable} if there is a loop $\gamma_b = \tau_{(b,1)} \cdots \tau_{(b,m)}$ associated to a point-free boundary component $b$ such that $\tau_{(b,1)} = \tau_1$, and $w^\times(\gamma) = 0$. We shall say $\gamma$ is left extendable by $\gamma_b$ or by $\tau_{(b,m)}$.  
\item[(b)] {\it right extendable} if there is a loop $\gamma_b = \tau_{(b,1)} \cdots \tau_{(b,m)}$ associated to a point-free boundary component $b$ such that $\tau_{(b,1)}^{-1} = \tau_{n}$, and $w^\times(\gamma) = -w(\gamma)$. We shall say $\gamma$ is right extendable by $\gamma_b$ or by $\tau_{(b,m)}$.
\end{itemize}
\end{definition}

For an arc $\gamma$ left (resp. right) extendable by $\gamma_b$, we can extend it to a {\it left infinite arc positively (resp. right infinite arc negatively) circle around $b$}:
$$
{^\infty}\gamma = \gamma_b^\infty \gamma = \cdots \gamma_b \cdots \gamma_b \gamma 
\quad 
(resp. \, \gamma^{-\infty} = \gamma  \gamma_b^{-\infty}  = \gamma  {\gamma_b}^{-1} \cdots {\gamma_b}^{-1} \cdots). 
$$
We say $\gamma$ is {\it primary left (resp. right) extendable} if $\gamma'$ is another left (resp. right) extendable arc so that ${^{\infty}}\gamma  = {^{\infty}}\gamma' $ (resp. $\gamma^{-\infty}  = (\gamma')^{-\infty}  $), then $\len(\gamma) \leq \len(\gamma')$.
Similarly, we define the two-sided version of above notions.

\begin{remark}
(1) To distinguish arcs from infinite arcs, we will often call an arc as a {\it finite arc}.

(2) The inverse of a left infinite arc is a right infinite arc, and vice verse.
\end{remark}

\subsubsection{Graded arcs and loops}

\begin{definition}
Let $\mathcal{A}$ be a fully-marked map, $\gamma = \tau_1 \cdots  \tau_n$ an arc, and $\mu: \{\tau_i \} \to \mathbb{Z}$ a function.
\begin{itemize}
\item[(1)] $\mu$ is called a {\it grading} on $\gamma$ if
$$
\mu(\tau_{i+1}) = \mu(\tau_i) - w(\tau_i \tau_{i+1})
$$
for $1 \leq i < n$. 
\item[(2)] A {\it graded arc} is a pair $(\gamma, \mu)$ where $\gamma$ is an arc and $\mu$ is a grading. 
\end{itemize}
If in addition $\gamma$ is a loop.
\begin{itemize}
\item[$(1')$] $\mu$ is called a {\it cyclic grading} on $\gamma$ if $\mu$ is a grading on both $\gamma$ and $\tau_n \tau_1$.
\item[$(2')$] A {\it graded loop} is a pair $(\gamma,\mu)$ where $\gamma$ is a loop and $\mu$ is a cyclic grading. 
\end{itemize}
We also define the {\it graded infinite arcs} in the obvious way. 
\end{definition}


\begin{remark}
Let $\gamma$ be an (finite or infinite) arc or a loop.
\begin{itemize}
\item[(i)] If $\mu$ is a grading on $\gamma$, then for any $k \in \mathbb{Z}$, the function 
$$
\mu[k]: \{ \tau_i \} \to \mathbb{Z}, \, \tau_i \mapsto \mu(\tau_i) + k 
$$
is also a grading on $\gamma$. 
\item[(ii)] If $\gamma$ is a finite or infinite arc, then there always exists a grading $\mu$ on $\gamma$, and its winding number is $w(\gamma) = \mu(\tau_1) - \mu(\tau_n)$. 
\item[(iii)] If $\gamma$ is a loop, then there may not exist a grading on $\gamma$. We say $\gamma$ is {\it gradable} if its cyclic winding number is zero (which is necessary and sufficient for the existence of a grading on $\gamma$).
\end{itemize}
\end{remark}

\subsection{The main result about indecomposbales}

Consider the fully-marked map $\mathcal{A}$. 
Let $\tau_1 \tau_2$ be an arc of length $2$, where 
$\tau_1 = (\alpha(x_1)\mathpunct{:}x_1)$ and $\tau_2 = (x_2\mathpunct{:} \alpha(x_2))$. Define 
$$
\Lambda(\tau_1\tau_2) = \begin{cases}
a_{x_1} a_{\zeta(x_1)} \cdots a_{\zeta^{-1}(x_2)} & \text{if } x_1  \prec x_2 \\
a^{-1}_{\zeta^{-1}(x_1)} \cdots a^{-1}_{\zeta(x_2)} a^{-1}_{x_2} & \text{if } x_2  \prec x_1
\end{cases}.
$$
Then $\Lambda(\tau_1\tau_2)$ is a permitted path if $x_1  \prec x_2$, and $\Lambda(\tau_1\tau_2)$ is an inverse permitted path if $x_2  \prec x_1$.
We extend this function to all finite arcs
$$
\Lambda: \{\text{finite arcs in }\mathcal{A} \} \to \{\text{generalized walks in } \mathcal{Q} \}
$$
by 
$$
\Lambda(\gamma) = \begin{cases}
e_{\pi_\alpha(x)} & \text{if } \gamma = (x\mathpunct{:} y) \text{ is an oriented edge} \\
\Lambda(\tau_1\tau_2) \cdots \Lambda(\tau_{n-1}\tau_n) &
\text{if } \gamma = \tau_1 \cdots \tau_n \text{ has length} \geq 2 
\end{cases}.
$$

\begin{lemma} \label{lem-arc-string}
For any arc $\gamma$, $\Lambda(\gamma)$ is a homotopy string. Moreover, if $\gamma$ is of length $\geq 2$, then $w(\gamma) = w(\Lambda(\gamma))$.
\end{lemma}

\begin{proof}
The cases for $\gamma$ of length $1,2$ are trivial. Thus we consider $\gamma$ is of length $\geq 3$, and let $\rho_i = \Lambda(\tau_i, \tau_{i+1})$. 
Let 
$$
\tau_i = (x_i\mathpunct{:} y_i), \ \tau_{i+1} = (x_{i+1}\mathpunct{:} y_{i+1}), \ \tau_{i+2} = (x_{i+2}\mathpunct{:} y_{i+2}). 
$$

If $y_i \prec x_{i+1}$ and $y_{i+1} \prec x_{i+2}$, then $\rho_i$, $\rho_{i+1}$ are permitted paths. Since $\alpha(x_{i+1}) = y_{i+1}$, we have $a_{\zeta^{-1}(x_{i+1})} a_{y_{i+1}} \in \mathbb{I}$, so that $\rho_i \rho_{i+1} \in I$. The case for $ x_{i+1}\prec y_i$ and $ x_{i+2}\prec y_{i+1}$ is similar. 

If $y_i \prec x_{i+1}$ and $x_{i+2}\prec y_{i+1}$, then $\rho_i$ is a permitted path and $\rho_{i+1}$ is an inverse permitted path. Since $\alpha(x_{i+1}) = y_{i+1}$, $\zeta^{-1}(x_{i+1}) \neq \zeta^{-1}(y_{i+1})$, so that $\rho_i \rho_{i+1}$ is a string. The case for  
$ x_{i+1}\prec y_i$ and $y_{i+1} \prec x_{i+2}$ is similar. 

The moreover part follows from the definitions of winding numbers of arcs and homotopoy strings respectively. 
\end{proof}

Since $\Lambda$ induces a one-to-one correspondence 
$$
\{\text{arcs of length}\geq 2 \text{ in } \mathcal{A}\} \xleftrightarrow{1:1} \{\text{nontrivial homotopy strings in } A \},
$$
and 
$\Lambda(\gamma^{-1}) = \Lambda(\gamma)^{-1}$. 
Define
$$
\mathsf{Arc}(\mathcal{A}) := \{ \text{finite arcs in }\mathcal{A}\}/\sim^{-1}.$$ We have the following result. 

\begin{proposition} \label{prop-1:1-finite-arc}
There is a one-to-one correspondence 
$$
\mathsf{Arc}(\mathcal{A})  \xleftrightarrow{1:1} \mathsf{St}(A).
$$
\end{proposition}

The following lemma is easy to check. 

\begin{lemma} \label{lem-loop-closed-string}
If $\gamma = \tau_1 \cdots \tau_n$ is a loop of length $\geq 2$, then $\rho = \Lambda(\gamma \tau_1)$ is a closed homotopy string such that $\rho^2$ is a homotopy string. Moreover, for any integer $m \geq 1$, we have $\Lambda(\gamma^m \tau_1) = (\Lambda(\gamma\tau_1))^m$.
\end{lemma}

\begin{lemma} \label{lem-closed-string-loop-primitive}
If $\rho = \rho_1 \cdots \rho_n$ is a closed homotopy string such that $\rho^2$ is a homotopy string, then there is a loop $\gamma^o = \tau_1 \cdots \tau_n$ such that $\rho = \Lambda (\gamma^o \tau_1)$. Moreover, $\rho$ is primitive if and only if $\gamma^o$ is primitive. 
\end{lemma}

\begin{proof}
Let $\tau_1, \dots, \tau_{n+1}$ be oriented edges such that $\Lambda(\tau_i \tau_{i+1}) = \rho_i$ for $1 \leq i \leq n$. 
Consider $\rho^2$, we have 
\begin{align*}
   \rho^2=(\rho_1\cdots \rho_{n})^2=\Lambda(\tau_1\tau_2)\cdots \Lambda(\tau_{n}\tau_{n+1})\Lambda(\tau_1\tau_2)\cdots \Lambda(\tau_{n}\tau_{n+1}).
\end{align*}
Since the restriction of $\Lambda$ to the set of arcs of length $\geq 2$
is bijective, $\rho^2$ is a homotopy string if and only if the right hand side in the above equation can be written as $\Lambda(\gamma')$ for some arc $\gamma'$. Which can occur only when $\tau_1 = \tau_{n+1}$. Thus $\gamma^o$ is a loop. 

If $\gamma^o$ is not primitive, then $\rho$ is also not primitive by Lemma \ref{lem-loop-closed-string}. 
Conversely, if $\rho$ is not primitive, then there is $n > k \geq 1$ such that $\tilde{\rho} = \rho_1 \cdots \rho_k$ is closed and
$\rho = (\tilde{\rho})^m$ for some $m\geq 2$. Then $\tilde{\gamma} = \tau_1 \cdots \tau_{k+1}$ is the unique arc such that $\Lambda(\tilde{\gamma}) = \tilde{\rho}$. Thus ${\tilde{\gamma}}^o = \tau_1 \cdots \tau_k$ is a loop since $(\tilde{\rho})^2$ is a homotopy string, and we have 
$$
\Lambda(\gamma^o \tau_1) = \rho = (\tilde{\rho})^m = \Lambda({\tilde{\gamma}}^o \tau_1)^m = \Lambda(({\tilde{\gamma}}^o)^m \tau_1)
$$
where the last equation follows from Lemma \ref{lem-loop-closed-string}. Thus $\gamma^o = ({\tilde{\gamma}}^o)^m$ is not primitive. 
\end{proof}

\begin{lemma} \label{lem-band-gradable-primitive-loop}
For an arc $\gamma = \tau_1 \cdots \tau_{n+1}$ of length $n+1 \geq 3$,
$\Lambda(\gamma)$ is a homotopy band if and only if $\gamma^o = \tau_1 \cdots \tau_n$ is a gradable primitive  loop and $\tau_1 = \tau_{n+1}$.
\end{lemma}

\begin{proof}
Let $\rho = \Lambda(\gamma)$. 
As mentioned in the proof of Lemma \ref{lem-closed-string-loop-primitive}, 
$\rho^2$ is a homotopy string if and only if  $\tau_1 = \tau_{n+1}$.
Suppose that $\tau_1 = \tau_{n+1}$, so that $\gamma^o$ is a loop and $\rho^2$ is a homotopy string. 
By Lemma \ref{lem-closed-string-loop-primitive}, $\gamma^o$ is primitive if and only if $\rho$ is primitive.
At last, we have 
\begin{align*}
w^c(\gamma^o)=w(\gamma^o)+w(\tau_n\tau_1)
=w(\gamma)
= w(\rho). 
\end{align*}
Where the last equation follows from Lemma \ref{lem-arc-string}. Thus the result follows. 
\end{proof}


For a loop $\gamma = \tau_1 \cdots \tau_n$ of length $\geq 2$, define $\Lambda^o(\gamma) = \Lambda(\gamma \tau_1)$. 
Then the above lemma implies the following result. 

\begin{corollary} \label{cor-1:1-gradable-primitive-arc-homotopy-band}
There is a one-to-one correspondence 
$$
\Lambda^o: \{\text{gradable primitive loops in }\mathcal{A} \} \xleftrightarrow{1:1} 
\{\text{homotopy bands in } A \}.
$$
\end{corollary}



Assume $b = (x_1, \dots, x_m)$ is a point-free boundary component. Define darts $y_i = \alpha(x_i)$ and oriented edges $\tau_{(b,i)} = (x_i \mathpunct{:} y_i)$ for $1 \leq i \leq m$, and let $\mathbf{x}_b = x_1,\dots, x_m$ be the  associated cyclic boundary sequence.
By Lemma \ref{lem-point-free-primitive-loop}, the induced closed walk
$
\gamma_b = \tau_{(b,1)} \cdots \tau_{(b,m)}
$
is a primitive loop. 
Then 
\begin{align*}
\rho_b =&  \mathrm{csp}_{\mathrm{B}}(\mathbf{x}_b) = a_{y_1} \cdots a_{y_{m-1}}a_{y_m} = \Lambda(\tau_{(b,1)}\tau_{(b,2)}) \cdots \Lambda(\tau_{(b,m-1)}\tau_{(b,m)}) \Lambda(\tau_{(b,m)} \tau_{(b,1)}) \\
=& \Lambda(\gamma_b \tau_{(b,1)}) = \Lambda^o(\gamma_b)
\end{align*}
is a primitive forbidden cycle by Lemma \ref{lem-delta} and Remark \ref{Rmk:beji-forbidden}, and a primitive closed homotopy string. 
The above discussion can be conclude into the following commutative diagram.
$$
\xymatrix{
b \ar[d] \ar[r] & \gamma_b \ar[d]^-{\Lambda^o} \\
\mathbf{x}_b \ar[r]_-{\mathrm{csp}_{\mathrm{B}}} & \rho_b.
}
$$

\begin{lemma} \label{lem-left-extendable-resolvable}
Keep notations as above. Let $\gamma$ be an arc of length $\geq 2$, and $\rho = \Lambda(\gamma)$ a homotopy string. Then $\gamma$ is left extendable by $\tau_{(b,m)}$ if and only if $\rho$ is left resolvable by $a_{y_m}$.
Moreover, $\gamma$ is primary left extendable if and only if $\rho$ is primary left resolvable. 
\end{lemma}

\begin{proof}
Write $\gamma = \tau_1 \cdots \tau_n$, and $\rho = \rho_1 \cdots \rho_{n-1}$ where $\rho_i = \Lambda(\tau_i\tau_{i+1})$ for $1 \leq i \leq n-1$. Note that we have $w^\times(\gamma)=w^\times(\rho)$.

($\Rightarrow$) If $\gamma$ is left extendable by $\tau_{(b,m)}$, then $\tau_1=\tau_{(b,1)}$. Thus $\tau_{(b,m)} \gamma$ is an arc, so that 
\[\Lambda(\tau_{(b,m)} \gamma)=\Lambda(\tau_{(b,m)}\tau_{(b,1)})\Lambda( \gamma)=a_{y_m}\rho\]
is a homotopy string. 
Thus $\rho$ is a  homotopy string left resolvable by $a_{y_{m}}$.

($\Leftarrow$) If $\rho$ is left resolvable by $a_{y_m}$, then $a_{y_m}\rho$ is a homotopy string. Then 
$
\Lambda^{-1}(a_{y_m}\rho) = \tau_{(b,m)} \gamma
$
by the bijectivity of $\Lambda$. Which implies that $\tau_1 = \tau_{(b,1)}$. Thus $\gamma$ is left extendable by $\tau_{(b,m)}$. 

For the moreover part. Assume $\gamma$ is left extendable by $\tau_{(b,m)}$ and primary left extendable. 
If $\rho_1\in Q_c$, then $a_{y_m}\rho_1=a_{y_m}\Lambda(\tau_{(b,1)}\tau_2)$ is a homotopy string. Which implies 
that $\Lambda(\tau_{(b,1)}\tau_2)=a_{y_1}$, so that  $\tau_2=\tau_{(b,2)}$. 
Consider the arc $\tau_2\cdots \tau_n$ which has length $n-1$, we have
\[\gamma_b^\infty\gamma=(\gamma_b')^\infty(\tau_2\cdots \tau_n)\]
where $\gamma_b'=\tau_{(b,2)} \cdots \tau_{(b,m)}\tau_{(b,1)}$ is the $(m-1)$-th rotation  of $\gamma_b$.
Then the assumption that $\gamma$ is primary left extendable implies that $w^\times(\tau_2 \cdots \tau_n) < 0$.
Thus $w^\times(\Lambda(\tau_2\cdots \tau_n))<0$, which indicates that $\rho_2\cdots \rho_{n-1}$
is not left resolvable.

Then we assume $\rho$ is left resolvable by $a_{y_m}$ and primary left resolvable. 
If $\gamma' = \tau'_1 \cdots \tau'_k$ is another left extendable arc  such that ${^{\infty}}\gamma  = {^{\infty}}\gamma'$ and $\len(\gamma') < \len(\gamma)$. Then 
$$
{^{\infty}}\gamma = (\gamma_b)^\infty \gamma = (\gamma'_b)^\infty \gamma'
$$
where $\gamma'_b$ is some rotation of $\gamma_b$ so that its first oriented edge coincides with the first oriented edge of $\gamma'$. It follows that 
$$
\tau_i = 
\begin{cases} 
\tau_{(b,i)} & \text{for } 1 \leq i \leq n-k \\ 
\tau'_{i - n + k} & \text{for } n-k < i \leq n
\end{cases}.
$$ 
Thus $\rho_i = \Lambda(\tau_i\tau_{i+1}) = \Lambda(\tau_{(b,i)} \tau_{(b,i+1)}) = a_{y_i} \in Q_c$ for $1 \leq i < n-k$, and 
$$
0 \geq w^\times(\rho_2 \cdots \rho_{n-1})  \geq 
w^\times(\rho_{n-k+1} \cdots \rho_{n-1}) =
w^\times(\Lambda(\tau_{n-k+1} \cdots \tau_n)) = w^\times(\gamma') = 0. 
$$
Which contradicts that $\rho$ is primary left resolvable. 
\end{proof}

The above lemma indicates $\Lambda$ induces a one-to-one correspondence 
$$
\{\text{primary left extendable arcs in } \mathcal{A}\} \xleftrightarrow{1:1} \{\text{primary left resolvable homotopy strings in } A \}.
$$
Let $\gamma$ be an arc left extendable by $\gamma_b$, so that $\gamma^\infty_b \gamma$ is a left infinite arc. By Lemma \ref{lem-left-extendable-resolvable}, the homotopy string $\rho = \Lambda(\gamma)$ is left resolvable, so that $\rho^\infty_b \rho$ is a left infinite homotopy string, where $\rho_b = \Lambda^o(\gamma_b)$. Define $\Lambda^\infty(\gamma^\infty_b \gamma) = \rho_b^\infty \rho$.
Since every left infinite homotopy string corresponds to a unique primary
left resolvable homotopy string, and every left infinite arc corresponds to
a unique primary left extendable arc, combining this with above bijection, we obtain
 the following result.

\begin{corollary} \label{cor-1:1-infinite-arc-string}
There is a one-to-one correspondence 
$$
\Lambda^\infty: \{\text{left infinite arcs in } \mathcal{A} \} 
\xleftrightarrow{1:1}
\{\text{left infinite homotopy strings in } A \}. 
$$
\end{corollary}

The right and two-sided version of Lemma \ref{lem-left-extendable-resolvable} and Corollary \ref{cor-1:1-infinite-arc-string} can be proved similarly.

Denote by $\mathsf{arc}_2(\mathcal{A})$ the set of two-sided (left and right) infinite arcs, and 
$$
\mathsf{arc}(\mathcal{A})_1 := \{ \text{one-sided (left or right) infinite arcs in } \mathcal{A}\} - \mathsf{arc}_2(\mathcal{A}).
$$
Define sets
$$
\mathsf{Lo}(\mathcal{A}): = \{ \text{gradable primitive loops in }\mathcal{A}\}/\sim^{c},
$$
and
$$
\mathsf{Arc}_1(\mathcal{A}): = \mathsf{arc}(\mathcal{A})_1 / \sim^{-1}, \ 
\mathsf{Arc}_2(\mathcal{A}): = \mathsf{arc}(\mathcal{A})_2 / \sim^{-1}. 
$$
The following follows from Corollary \ref{cor-1:1-gradable-primitive-arc-homotopy-band} and Corollary \ref{cor-1:1-infinite-arc-string}.

\begin{proposition} \label{prop-1:1-loop-infinite-arc}
We have the following one-to-one correspondences
\begin{align*}
\mathsf{Lo}(\mathcal{A}) \xleftrightarrow{1:1} \mathsf{Ba}(A), \ 
\mathsf{Arc}_1(\mathcal{A}) \xleftrightarrow{1:1} \mathsf{St}_1(A), \
\mathsf{Arc}_2(\mathcal{A}) \xleftrightarrow{1:1} \mathsf{St}_2(A).
\end{align*}
\end{proposition}

The graded versions of Proposition \ref{prop-1:1-finite-arc} and Proposition \ref{prop-1:1-loop-infinite-arc} are clear. For example, for a graded finite arc $(\gamma, \mu)$,  there is a unique graded finite homotopy string $(\rho, \nu)$ induced by $\Lambda$ since $w(\gamma) = w(\rho)$ by Lemma \ref{lem-arc-string}. 
Thus by combining with Theorem \ref{thm-cite-indecomposables-D(A)}, we obtain the following main result. 

\begin{theorem} \label{thm-indecomposable-derived-cat}
Let $A$ be a gentle algebra, and $\mathcal{A}$ the associated fully-marked map.
\begin{itemize}
\item[(1)] The isomorphism classes of the indecomposable string objects in $\mathsf{D}^b(A)$ are in bijection with graded (finite or infinite) arcs. 
\item[(2)] The isomorphism classes of indecomposable band objects in $\mathsf{D}^b(A)$ are in bijection with pairs $((\gamma, \mu),M)$, where $(\gamma,\mu)$ is a graded primitive loop and $M$ is an isomorphism class of indecomposable $\Bbbk[x]$-modules. 
\end{itemize}
\end{theorem}


\subsection{Morphisms}

\subsubsection{Standard basis}

We first recall the results in \cite{ALP}. 

Let $(\rho, \mu)$ and $(\rho', \mu')$ be two graded homotopy strings or bands. Let $X_{(\rho, \mu)}$ and $X_{(\rho', \mu')}$ be the associated indecomposable objects in $\mathsf{D}^b(A)$. For the rest, we consider $\rho$ and $\rho'$ up to inverse: this means that whenever we are comparing $\rho$ and $\rho'$, we also need to compare $\rho^{-1}$ and $\rho'$ in order to obtain all morphisms. 

\begin{theorem}
A $\Bbbk$-basis of the space of morphism in $\Hom_{\mathsf{D}^b (A)} (X_{(\rho, \mu)}, X_{(\rho', \mu')})$ is given by all graph maps, quasi-graph maps, singleton single maps and singleton double maps. 
\end{theorem}

\begin{definition}
The basis described in above theorem will be called the standard basis.
\end{definition}

\subsubsection{Graph maps} Assume that $\rho$ and $\rho'$ have a maximal subword in common, say $\rho_i\rho_{i+1}\cdots \rho_j$ and $\rho_i'\rho'_{i+1}\cdots \rho_j'$, with each $\rho_k$ equal to $\rho'_k$ for $i\leq k \leq j$. We also allow this subword to be a trivial homotopy string.
Consider the following left endpoint conditions.

(LG1) Either the paths $\rho_{i-1}$ and $\rho_{i-1}'$ are both permitted paths and there exists a non-stationary path $p$ such that $p\rho_{i-1}'=\rho_{i-1}$, or they are both inverse permitted paths and there exists a non-stationary path $p$ such that $\rho_{i-1}'=p^{-1}\rho_{i-1}.$

(LG2) $\rho_{i-1}$ is either zero or inverse permitted path, and $\rho_{i-1}'$ is either zero or permitted path.

If both homotopy strings continue infinitely to the left, we have an additional left endpoint condition:

(LG$\infty$) the maximal subword is a left infinite homotopy string.

There are dual right endpoint conditions, (RG1), (RG2) and (RG$\infty$), respectively.

If the gradings $\mu$ and $\mu'$ agree on the common subwords, that is, $\mu(s(\rho_k))=\mu'(s(\rho_k'))$ for each $i\leq k \leq j$, and one of (LG1), (LG2) or (LG$\infty$) holds, and one of (RG1), (RG2) or (RG$\infty$) holds, then one can construct a morphism from $X_{(\rho, \mu)}$ to $X_{(\rho', \mu')}$ called a {\it graph map}.

\subsubsection{Quasi-graph maps} Keep the above notations and assumption on a maximal common subword of $\rho$ and $\rho'$. If none of the conditions (LG1), (LG2), (LG$\infty$), (RG1), (RG2) and (RG$\infty$) hold, but the following conditions holds
\[ \mu(s(\rho_k))=\mu'[1](s(\rho_k)) \text{ for all paths } \rho_k \text{ belong to the maximal subword. } \]
then one can construct a morphism from $X_{(\rho, \mu)}$ to $X_{(\rho', \mu')}[1]$ called a {\it quasi-graph map}.

\subsubsection{Singleton single maps}
Suppose the morphism from 
$X_{(\rho, \mu)}$ to $X_{(\rho', \mu')}$ has one non-zero component, that is,
we are in the following situation:
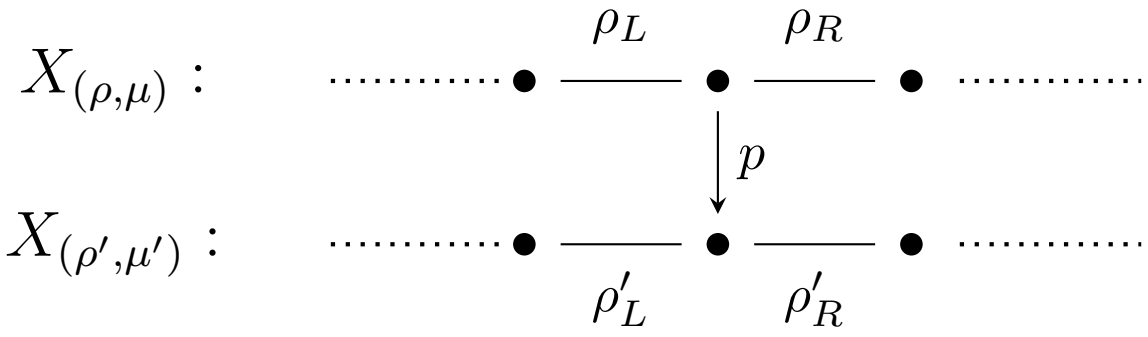
\begin{center}
\begin{tikzpicture}[
    scale=0.8,
    every node/.style={font=\large},
    dot/.style={circle, fill=black, inner sep=1.5pt}
]

\node at (0,0) {$X_{(\rho,\mu)}:$};

\draw[dotted, thick] (1.8,0) -- (3.2,0);
\draw[dotted, thick] (7.0,0) -- (8.5,0);

\node[dot] at (3.4,0) {};
\node[dot] at (5.0,0) {};
\node[dot] at (6.6,0) {};

\draw (3.7,0) -- (4.7,0);
\draw (5.3,0) -- (6.3,0);

\node at (4.2,0.45) {\small$\rho_L$};
\node at (5.8,0.45) {\small$\rho_R$};

\node at (0,-1.35) {$X_{(\rho',\mu')}:$};

\draw[dotted, thick] (1.8,-1.35) -- (3.2,-1.35);
\draw[dotted, thick] (7.0,-1.35) -- (8.5,-1.35);

\node[dot] at (3.4,-1.35) {};
\node[dot] at (5.0,-1.35) {};
\node[dot] at (6.6,-1.35) {};

\draw (3.7,-1.35) -- (4.7,-1.35);
\draw (5.3,-1.35) -- (6.3,-1.35);

\node at (4.2,-1.8) {\small$\rho_L'$};
\node at (5.8,-1.8) {\small$\rho_R'$};

\draw[->, >=stealth] (5.0,-0.25) -- (5.0,-1.1)
    node[midway, right] {\small$p$};


\end{tikzpicture}
\end{center}
 where $p$ is a non-stationary path.
Consider the following conditions:
 
 (L1) If $\rho_L$ is a permitted path, then $\rho_Lp\in {I}$.

 (L2) If $\rho_L'$ is an inverse permitted path, then $p\rho_L'\in {I}$.

 (R1) If $\rho_R$ is an inverse permitted path, then $\rho_Rp\in {I}$.

 (R2) If $\rho_R'$ is a permitted path, then $p\rho_R'\in {I}$.
\\ Where $I = (\mathbb{I}) \subset \Bbbk Q$. 
 If $\mu(s(p))=\mu'(t(p))$, and conditions (L1), (L2), (R1) and (R2) are statisfied, then $p$ induces a morphism from 
$X_{(\rho, \mu)}$ to $X_{(\rho', \mu')}$ called a {\it single map}. 

Assume $p$ induces a single map from 
$X_{(\rho, \mu)}$ to $X_{(\rho', \mu')}$, moreover, if  $\rho$ and $\rho'$ satisfy the following conditions:
\begin{itemize}
    \item[(1)] $\rho_R$ is zero or is a permitted path of the form $pp_R$, where $p_R$ is a permitted path;
    \item[(2)] $\rho_L'$ is zero or is a permitted path of the form $p_Lp$, where $p_L$ is a permitted path;
    \item[(3)] $p$ is neither a subword of $\rho_L$ nor a subword of $\rho_R'$. 
\end{itemize}
 Then  $p$ induces a morphism from 
$X_{(\rho, \mu)}$ to $X_{(\rho', \mu')}$ called a {\it singleton single map}. 

Following the notation in \cite{ALP}, a singleton single map corresponds to one of the following unfolded diagrams (up to inverting one of the homotopy strings):
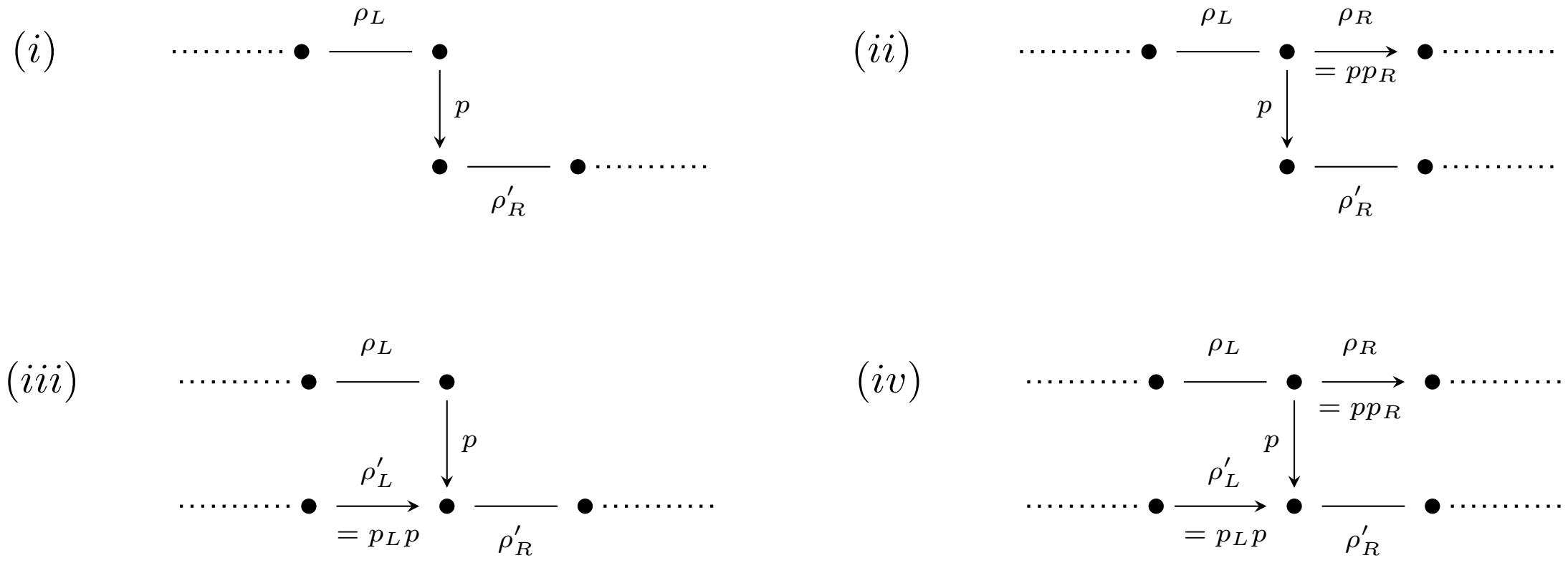
\begin{figure}[H]
\centering
\begin{tikzpicture}[
scale=0.85,
    x=1cm,
    y=1cm,
    dot/.style={
        circle,
        fill=black,
        minimum size=4pt,
        inner sep=0pt
    },
    every node/.style={font=\normalsize}
]


\node at (0,0) {$(i)$};

\draw[dotted, thick] (1.5,0) -- (2.7,0);

\node[dot] (a1) at (2.9,0) {};
\node[dot] (a2) at (4.4,0) {};

\draw (3.2,0) -- (4.1,0);

\node at (3.65,0.38) {\tiny$\rho_L$};

\draw[->, >=stealth]
    (4.4,-0.2) -- (4.4,-1.05)
    node[midway, right] {\tiny $p$};

\node[dot] (b1) at (4.4,-1.25) {};
\node[dot] (b2) at (5.9,-1.25) {};

\draw (4.7,-1.25) -- (5.6,-1.25);

\node at (5.15,-1.62) {\tiny $\rho_R'$};

\draw[dotted, thick] (6.1,-1.25) -- (7.3,-1.25);


\node at (9.2,0) {$(ii)$};

\draw[dotted, thick] (10.7,0) -- (11.9,0);

\draw[dotted, thick] (15.3,0) -- (16.5,0);  

\node[dot] (c1) at (12.1,0) {};
\node[dot] (c2) at (13.6,0) {};
\node[dot] (c3) at (15.1,0) {};

\draw (12.4,0) -- (13.3,0);

\node at (12.85,0.38) {\tiny $\rho_{L}$};


    \draw[->, >=stealth] (13.9,0) -- (14.8,0)
    node[midway, below] {\tiny $=pp_R$};
\node at (14.35,0.38) {\tiny $\rho_R$};

\draw[->, >=stealth]
    (13.6,-0.2) -- (13.6,-1.05)
    node[midway, left] {\tiny $p$};

\node[dot] (d1) at (13.6,-1.25) {};
\node[dot] (d2) at (15.1,-1.25) {};

\draw (13.9,-1.25) -- (14.8,-1.25);

\node at (14.35,-1.62) {\tiny $\rho_R'$};

\draw[dotted, thick] (15.3,-1.25) -- (16.5,-1.25);

\end{tikzpicture}
\par
\vspace{2\intextsep}
    \begin{tikzpicture}[
    scale=0.85, x=1cm,
    y=1cm,
    dot/.style={
        circle,
        fill=black,
        minimum size=4pt,
        inner sep=0pt
    }
]


\node at (0,0) {$(iii)$};

\draw[dotted, thick] (1.5,0) -- (2.7,0);

\node[dot] at (2.9,0) {};
\node[dot] at (4.4,0) {};

\draw (3.2,0) -- (4.1,0);

\node at (3.65,0.38) {\tiny $\rho_L$};

\draw[->, >=stealth]
    (4.4,-0.2) -- (4.4,-1.15)
    node[midway, right] {\tiny $p$};

\draw[dotted, thick] (1.5,-1.35) -- (2.7,-1.35);

\node[dot] at (2.9,-1.35) {};
\node[dot] at (4.4,-1.35) {};
\node[dot] at (5.9,-1.35) {};

\draw[->, >=stealth]
    (3.2,-1.35) -- (4.1,-1.35);

\node at (3.65,-0.98) {\tiny$\rho_L'$};

\node at (3.65,-1.70) {\tiny$=p_Lp$};

\draw (4.7,-1.35) -- (5.6,-1.35);

\node at (5.15,-1.72) {\tiny $\rho_{R}'$};
\draw[dotted, thick] (6.1,-1.35) -- (7.3,-1.35);


\node at (9.2,0) {$(iv)$};

\draw[dotted, thick] (10.7,0) -- (11.9,0);
\draw[dotted, thick] (15.3,0) -- (16.5,0);

\node[dot] at (12.1,0) {};
\node[dot] at (13.6,0) {};
\node[dot] at (15.1,0) {};

\draw (12.4,0) -- (13.3,0);

\node at (12.85,0.38) {\tiny $\rho_{L}$};

\draw[->, >=stealth]
    (13.9,0) -- (14.8,0);

\node at (14.32,0.38) {\tiny $\rho_R$};
\node at (14.32,-0.32) {\tiny $=pp_R$};

\draw[->, >=stealth]
    (13.6,-0.2) -- (13.6,-1.15)
    node[midway, left] {\tiny$p$};

\draw[dotted, thick] (10.7,-1.35) -- (11.9,-1.35);

\node[dot] at (12.1,-1.35) {};
\node[dot] at (13.6,-1.35) {};
\node[dot] at (15.1,-1.35) {};

\draw[->, >=stealth]
    (12.3,-1.35) -- (13.3,-1.35);

\node at (12.85,-0.98) {\tiny$\rho_L'$};

\node at (12.85,-1.70) {\tiny$=p_Lp$};

\draw (13.9,-1.35) -- (14.8,-1.35);

\node at (14.35,-1.72) 
{\tiny$\rho_R'$};
\draw[dotted, thick] (15.3,-1.35) -- (16.5,-1.35);
\end{tikzpicture}
\caption{Four diagrams of singleton single maps}
\label{Fig-Single diagram}
\end{figure}

\subsubsection{Singleton double maps}
Suppose the morphism from 
$X_{(\rho, \mu)}$ to $X_{(\rho', \mu')}$ has two non-zero component $p$ and $q$, and satisfies $\rho_iq=p\rho_j'$, that is,
we are in the following situation:

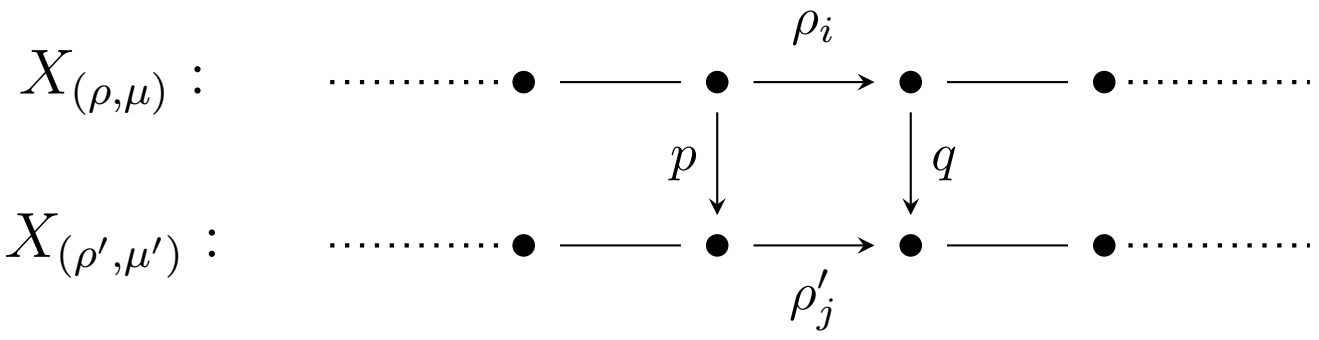
\begin{center}
\begin{tikzpicture}[
    scale=0.8,
    every node/.style={font=\large},
    dot/.style={circle, fill=black, inner sep=1.5pt}
]

\node at (0,0) {$X_{(\rho,\mu)}:$};

\draw[dotted, thick] (1.8,0) -- (3.2,0);
\draw[dotted, thick] (8.4,0) -- (9.9,0);

\node[dot] at (3.4,0) {};
\node[dot] at (5.0,0) {};
\node[dot] at (6.6,0) {};
\node[dot] at (8.2,0) {};

\draw (3.7,0) -- (4.7,0);
\draw (6.9,0) -- (7.9,0);

\node at (5.8,0.45) {\small$\rho_i$};

\draw[->, >=stealth]
    (5.3,0) -- (6.3,0);

\node at (0,-1.35) {$X_{(\rho',\mu')}:$};

\draw[dotted, thick] (1.8,-1.35) -- (3.2,-1.35);
\draw[dotted, thick] (8.4,-1.35) -- (9.9,-1.35);

\node[dot] at (3.4,-1.35) {};
\node[dot] at (5.0,-1.35) {};
\node[dot] at (6.6,-1.35) {};
\node[dot] at (8.2,-1.35) {};

\draw (3.7,-1.35) -- (4.7,-1.35);
\draw (6.9,-1.35) -- (7.9,-1.35);

\node at (5.8,-1.8) {\small$\rho_j'$};
\draw[->, >=stealth]
    (5.3,-1.35) -- (6.3,-1.35);

\draw[->, >=stealth] (5.0,-0.25) -- (5.0,-1.1)
    node[midway, left] {\small$p$};
    \draw[->, >=stealth] (6.6,-0.25) -- (6.6,-1.1)
    node[midway, right] {\small$q$};


\end{tikzpicture}
\end{center}

If $\mu(s(\rho_i))=\mu'(s(\rho_j'))$, $\mu(t(\rho_i))=\mu'(t(\rho_j'))$, and (L1) and (L2) hold for $p$, and (R1) and (R2) hold for $q$, then 
$p$ and $q$ induces a morphism from 
$X_{(\rho, \mu)}$ to $X_{(\rho', \mu')}$ called a {\it double map}. 

Moreover, if there exists a non-stationary permitted path $r$ such that $\rho_i=pr$ and $\rho_j'=rq$, with $p$ and $q$ permitted paths, then $p$ and $q$ induces a morphism from 
$X_{(\rho, \mu)}$ to $X_{(\rho', \mu')}$ called a {\it singleton double map}.

\subsection{Admissible oriented angles}

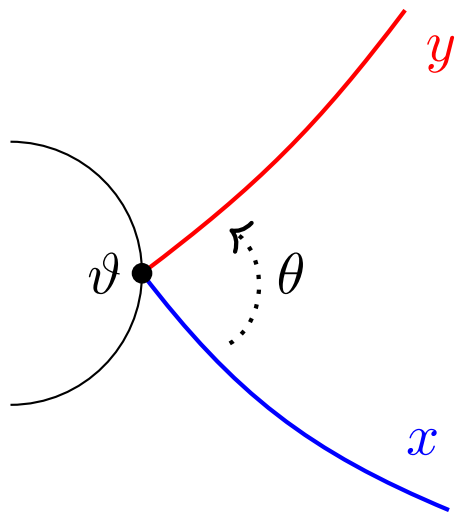
\begin{figure}[H]
\centering
\begin{tikzpicture}[scale=0.58]
\begin{scope}[decoration={markings,mark=at position 0.6 with {\arrow{>}}}]
\draw[thick, red]  (0,0) to[bend right=8] (3,3);
\draw[thick, blue] (3.5,-2.7) to[bend left=15] (0,0);
\draw (-1.5,1.5) arc (90:-90:1.5);
\draw[thick, dotted, ->] (1,-0.8) to[bend right=60] (1,0.5);
\node[right, red] at (3,2.5) {$y$};
\node[above, blue] at (3.2,-2.3) {$x$};
\node[right] at (1.3,0) {$\theta$};
\filldraw[black] (0,0) circle (3pt) node[anchor=east]{$\vartheta$};
\end{scope}
\end{tikzpicture}
	\caption{An oriented angle $\theta$ from $\tau$ to $\tau'$.}
\label{fig-oriented-angle}
\end{figure}

Let $(\gamma,\mu)$ and $(\gamma', \mu')$ be two graded (finite or infinite) arcs or loops. 
Assume $\gamma$ and $\gamma'$ intersect at a boundary point $\vartheta$, then there are 
oriented edges $\tau$ and $\tau'$ belongs to $\gamma$ and $\gamma'$ respectively and intersect at $\vartheta$. 
If 
\begin{itemize}
\item[(1)] $\mu(\tau) = \mu'(\tau')$;
\item[(2)] $x \prec y$, where $x$ and $y$ are the darts belong to $\tau$ and $\tau'$ respectively and incident to $\vartheta$.
\end{itemize}
Then the oriented angle $\theta$ from $\tau$ to $\tau'$ is called an {\it admissible oriented angle from $\gamma$ to $\gamma'$} (See Figure \ref{fig-oriented-angle}). We mention that an admissible oriented angle may be zero. 
For the rest, we consider $\gamma$ and $\gamma'$ up to inverse. 

We then discuss some specific cases of oriented admissible angles. 
Note that if $\gamma$ and $\gamma'$ have intersections, then locally, an intersection may be a point or a line segment.

\subsubsection{Line segments}

Assume $\gamma$ and $\gamma'$ have a line segment intersection. Which is to say, they have a maximal common subarc $\nu$. We define graph angles and quasi-graph angles in the following. 

{\bf Graph angles and quasi-graph angles.} 

\begin{figure}[H]
\centering
\begin{tikzpicture}[scale=0.5]
\begin{scope}[decoration={markings,mark=at position 0.6 with {\arrow{>}}}]

\draw[thick, red, postaction={decorate}]   (3,3) to[bend left=8] (0,0);
\draw[thick, blue, postaction={decorate}] (3.5,-2.7) to[bend left=15] (0,0);
\draw[thick, postaction={decorate}] (0,0) to[bend right=3] (0,2.8);
\draw (-1.5,1.5) arc (90:-90:1.5);
\node[right, red] at (3,2.5) {$y$};
\node[above, blue] at (3.2,-2.3) {$x$};
\node[right] at (0,2.8) {$z$};
\filldraw[black] (0,0) circle (3pt) node[anchor=east]{$\vartheta$};
\draw[thick, red, postaction={decorate}]   (3+10,3) to[bend left=8] (0+10,0);
\draw[thick, blue, postaction={decorate}] (3.5+10,-2.7) to[bend left=15] (0+10,0);
\draw[thick, postaction={decorate}] (0+10,0) to[bend left=3] (0+10,-2.8);
\draw (-1.5+10,1.5) arc (90:-90:1.5);
\node[right, red] at (3+10,2.5) {$y$};
\node[above, blue] at (3.2+10,-2.3) {$x$};
\node[right] at (0+10,-2.8) {$z$};
\filldraw[black] (0+10,0) circle (3pt) node[anchor=east]{$\vartheta$};
\draw[thick, blue, postaction={decorate}]   (3+20,3) to[bend left=8] (0+20,0);
\draw[thick, red, postaction={decorate}] (3.5+20,-2.7) to[bend left=15] (0+20,0);
\draw[thick, postaction={decorate}] (0+20,0) to (3+20,0);
\draw (-1.5+20,1.5) arc (90:-90:1.5);
\node[right, blue] at (3+20,2.5) {$x$};
\node[above, red] at (3.2+20,-2.3) {$y$};
\node[right] at (3+20,0) {$z$};
\filldraw[black] (0+20,0) circle (3pt) node[anchor=east]{$\vartheta$};

\end{scope}
\end{tikzpicture}
	\caption{Condition (LGA1) for the intersection.}
\label{fig-LGA1}
\end{figure}
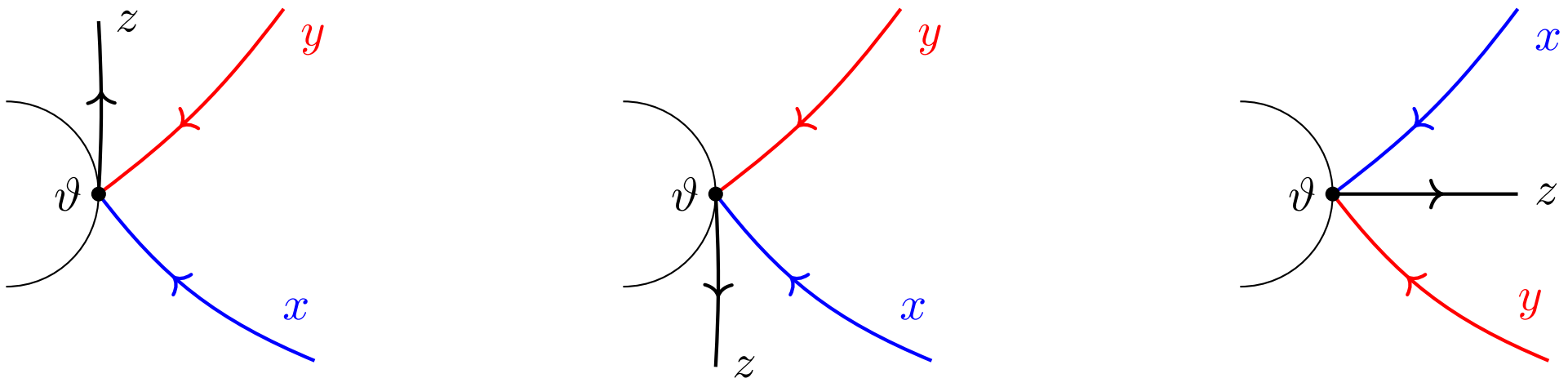

We say the intersection satisfies condition (LGA$\infty$) if $\nu$ is a left infinite arc. 
If $\nu = \nu_1 \cdots \nu_k \cdots$ is not a left infinite arc. We define the following conditions.
\begin{itemize}
\item[(LGA1)] We have $\gamma = \cdots \tau_i \nu \cdots$ and  $\gamma' = \cdots \tau'_j \nu \cdots$ with $\tau_i = (\alpha(x) \mathpunct{:}x)$ and $\tau'_j = (\alpha(y) \mathpunct{:}y)$, and the oriented edges $\tau_i$, $\tau'_j$, $\nu_1 = (z \mathpunct{:}\alpha(z))$ intersect at the boundary point 
$$
\vartheta = \pi_{\zeta} (x) = \pi_{\zeta} (y) = \pi_{\zeta} (z)
$$ 
such that one of the following holds
$$
x\prec y \prec z, \ z \prec x \prec y, \ y\prec z \prec x.
$$
See Figure \ref{fig-LGA1} for the illustration. 
\item[(LGA2)] At least one of $\gamma$, $\gamma'$ starts with $\nu_1$. 
\end{itemize}

Similarly, we define conditions (RGA$\infty$), (RGA1), (RGA2) for the intersection.

\begin{definition}
We say there is a {\it graph angle} from $(\gamma,\eta)$ to $(\gamma', \eta')$ if one of (LGA$\infty$), (LGA1), (LGA2) holds, and one of (RGA$\infty$), (RGA1), (RGA2) holds and the following condition holds
$$
\mu(\nu_i) = \mu'(\nu_i) \text{ for all oriented edges $\nu_i$ belong to the maximal common subarc $\nu$.} 
$$
\end{definition}

\begin{remark}
Actually, a graph angle is a sequence of admissible oriented angles (including zero) induced by the maximal common subarc. 
\end{remark}

The following is actually not a sequence of admissible oriented angles. 

\begin{definition}
We say there is a {\it quasi-graph angle} $(\gamma,\mu)$ to $(\gamma', \mu')$ if none of (LGA$\infty$), (LGA1), (LGA2), (RGA$\infty$), (RGA1), (RGA2) hold, but 
the following condition holds
$$
\mu(\nu_i) = \mu'[1](\nu_i) \text{ for all oriented edges $\nu_i$ belong to the maximal common subarc $\nu$.} 
$$
\end{definition}

\subsubsection{Points}

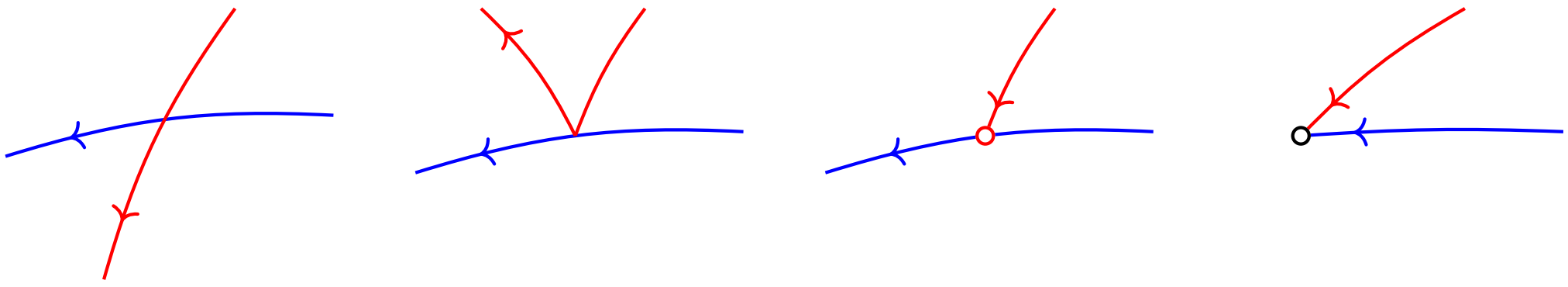
\begin{figure}[H]
\centering
\begin{tikzpicture}[scale=0.7]
\begin{scope}[decoration={markings,mark=at position 0.8 with {\arrow{>}}}]

\draw[thick, blue, postaction={decorate}] (2-5,0.5) to[bend right=10] (-2-5,0);
\draw[thick, red, postaction={decorate}] (0.8-5,1.8) to[bend right=10] (-0.8-5,-1.5);
\draw[thick, blue, postaction={decorate}] (2,0.5-0.2) to[bend right=10] (-2,0-0.2);
\draw[thick, red] (0.8,1.8) to[bend right=8] (-0.05,0.45-0.2);
\draw[thick, red, postaction={decorate}] (-0.05,0.45-0.2) to[bend right=10] (-1.2,1.8);
\draw[thick, blue, postaction={decorate}] (2+5,0.5-0.2) to[bend right=10] (-2+5,0-0.2);
\draw[thick, red, postaction={decorate}] (0.8+5,1.8) to[bend right=8] (-0.05+5,0.45-0.2);
\filldraw[thick, white] (-0.05+5,0.45-0.2) circle (0.1cm);
\draw[thick, red] (-0.05+5,0.45-0.2) circle (0.1cm);
\draw[thick, blue, postaction={decorate}] (2+10,0.5-0.2) to[bend right=3] (-1.2+10,0.45-0.2);
\draw[thick, red, postaction={decorate}] (0.8+10,1.8) to[bend right=8] (-1.2+10,0.45-0.2);
\filldraw[thick, white] (-1.2+10,0.45-0.2) circle (0.1cm);
\draw[thick] (-1.2+10,0.45-0.2) circle (0.1cm);

\end{scope}
\end{tikzpicture}
	\caption{The $4$ types when the intersection is a point (up to invert one of them).
	Where the red hollow circle is an end point of the red one, and the black hollow circle is an end point of both.} 
\label{fig-4-types-intersection-point}
\end{figure}

There are four types of intersections (up to invert one of them) when the intersection is locally a point $\vartheta$ which we depict in the Figure \ref{fig-4-types-intersection-point}. 

For the rest discussion, we alway assume the intersection point $\vartheta$ is a boundary point, $x, x_1, x_2$ are darts belong to $\gamma$ and incident to $\vartheta$, and $y, y_1, y_2$ are darts belong to $\gamma'$ and incident to $\vartheta$. 
We define singleton double angles and singleton single angles in the following. 

{\bf Singleton double angles.} Which only occur in the case of Type $1$.

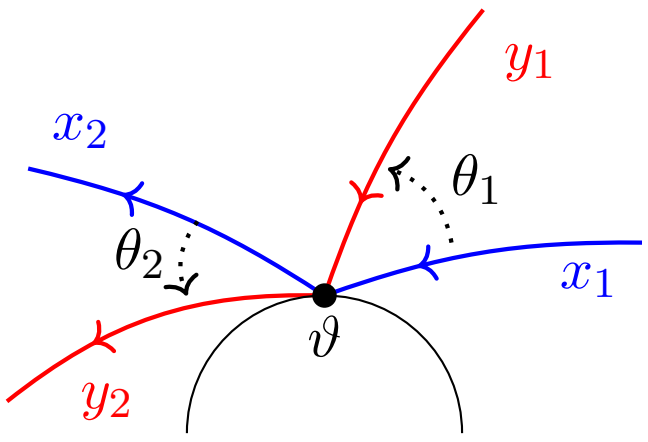
\begin{figure}[H]
\centering
\begin{tikzpicture}[scale=0.7]
\begin{scope}[decoration={markings,mark=at position 0.7 with {\arrow{>}}}]

\draw[thick, blue, postaction={decorate}] (3,0.5) to[bend right=10] (0,0);
\draw[thick, blue, postaction={decorate}] (0,0) to[bend right=10] (-2.8,1.2);
\draw[thick, red, postaction={decorate}] (1.5,2.7) to[bend right=10] (0,0);
\draw[thick, red, postaction={decorate}] (0,0) to[bend right=20] (-3,-1);
\draw[thick, dotted, ->] (1.2,0.5) to[bend right=30] (0.6,1.2);
\draw[thick, dotted, ->] (-1.2,0.7) to[bend right=30] (-1.3,0);

\node[below, blue] at (2.5,0.5) {$x_1$};
\node[above, blue] at (-2.3,1.2) {$x_2$};
\node[right, red] at (1.5,2.2) {$y_1$};
\node[right, red] at (-2.5,-1) {$y_2$};
\node[right] at (1,1.1) {$\theta_1$};
\node[left] at (-1.3,0.4) {$\theta_2$};

\draw (-1.3,-1.3) arc (180:0:1.3);
\filldraw[black] (0,0) circle (3pt) node[anchor=north]{$\vartheta$};


\end{scope}
\end{tikzpicture}
	\caption{Singleton double angle.} 
\label{fig-single-double-angle}
\end{figure}

Assume subarcs $\tau_1 \tau_2 = (\alpha(x_1)\mathpunct{:}x_1) (x_2\mathpunct{:}\alpha(x_2))$ and 
$\tau'_1\tau'_2 = (\alpha(y_1)\mathpunct{:}y_1) (y_2\mathpunct{:}\alpha(y_2))$ of $\gamma$ and $\gamma'$ intersect at the boundary point 
$$
\vartheta = \pi_{\zeta}(x_1) = \pi_{\zeta}(x_2) = \pi_{\zeta}(y_1) = \pi_{\zeta}(y_2).
$$
If the four darts $x_1, x_2, y_1, y_2$ incident to $\vartheta$ satisfying $x_1 \prec y_1 \prec x_2 \prec y_2$, and 
$$
\mu(\tau_1) = \mu'(\tau'_1), \ \mu(\tau_2) = \mu'(\tau'_2), 
$$
then the pair $(\theta_1, \theta_2)$ of induced admissible oriented angles is called a {\it singleton double angle} from $(\gamma,\mu)$ to $(\gamma',\mu')$ (see Figure \ref{fig-single-double-angle}).

{\bf Singleton single angles.} Which occur in all $4$ types. We omit the orientation in the following figures for convenience.

(Type I)
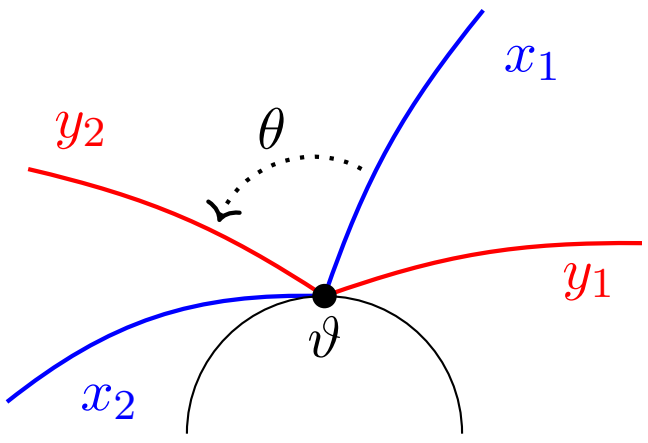
\begin{figure}[H]
\centering
\begin{tikzpicture}[scale=0.7]
\begin{scope}[decoration={markings,mark=at position 0.7 with {\arrow{>}}}]

\draw[thick, red] (3,0.5) to[bend right=10] (0,0);
\draw[thick, red] (0,0) to[bend right=10] (-2.8,1.2);
\draw[thick, blue] (1.5,2.7) to[bend right=10] (0,0);
\draw[thick, blue] (0,0) to[bend right=20] (-3,-1);
\draw[thick, dotted, ->] (0.35,1.2) to[bend right=50] (-1,0.7);

\node[below, red] at (2.5,0.5) {$y_1$};
\node[above, red] at (-2.3,1.2) {$y_2$};
\node[right, blue] at (1.5,2.2) {$x_1$};
\node[right, blue] at (-2.5,-1) {$x_2$};
\node[above] at (-0.5,1.2) {$\theta$};

\draw (-1.3,-1.3) arc (180:0:1.3);
\filldraw[black] (0,0) circle (3pt) node[anchor=north]{$\vartheta$};

\end{scope}
\end{tikzpicture}
	\caption{Singleton single angle of type I-1.} 
\label{fig-singleton-single-angle-I}
\end{figure}

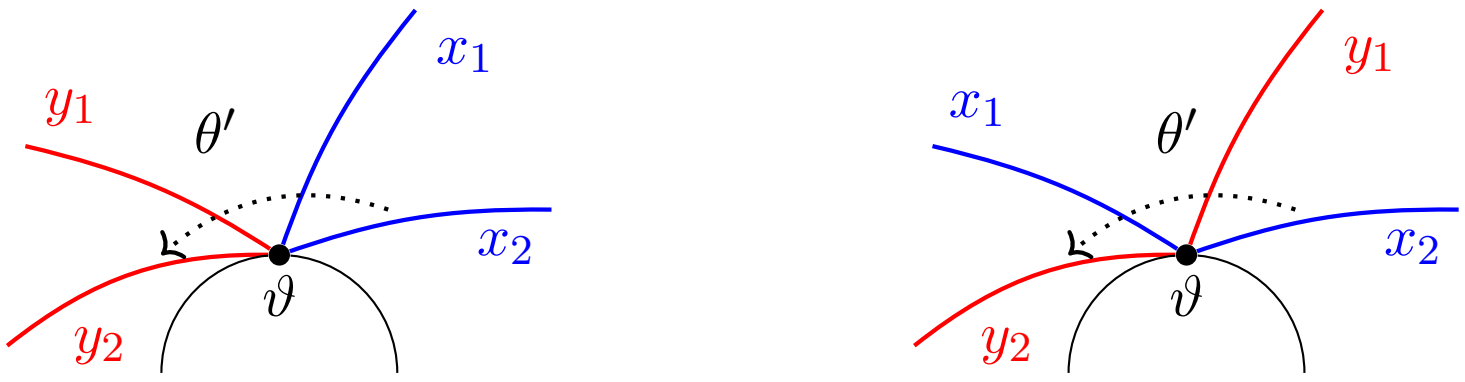
\begin{figure}[H]
\centering
\begin{tikzpicture}[scale=0.6]
\begin{scope}[decoration={markings,mark=at position 0.7 with {\arrow{>}}}]

\draw[thick, red] (0,0) to[bend right=10] (-2.8,1.2);
\draw[thick, blue] (3,0.5) to[bend right=10] (0,0);
\draw[thick, blue] (1.5,2.7) to[bend right=10] (0,0);
\draw[thick, red] (0,0) to[bend right=20] (-3,-1);
\draw[thick, dotted, ->] (1.2,0.5) to[bend right=30] (-1.3,0);

\node[below, blue] at (2.5,0.5) {$x_2$};
\node[above, red] at (-2.3,1.2) {$y_1$};
\node[right, blue] at (1.5,2.2) {$x_1$};
\node[right, red] at (-2.5,-1) {$y_2$};
\node[above] at (-0.7,0.9) {$\theta'$};

\draw (-1.3,-1.3) arc (180:0:1.3);
\filldraw[thick, white] (0,0) circle (0.1cm);

\filldraw[black] (0,0) circle (3pt) node[anchor=north]{$\vartheta$};


\draw[thick, blue] (3+10,0.5) to[bend right=10] (0+10,0);
\draw[thick, blue] (0+10,0) to[bend right=10] (-2.8+10,1.2);
\draw[thick, red] (1.5+10,2.7) to[bend right=10] (0+10,0);
\draw[thick, red] (0+10,0) to[bend right=20] (-3+10,-1);
\draw[thick, dotted, ->] (1.2+10,0.5) to[bend right=30] (-1.3+10,0);

\node[below, blue] at (2.5+10,0.5) {$x_2$};
\node[above, blue] at (-2.3+10,1.2) {$x_1$};
\node[right, red] at (1.5+10,2.2) {$y_1$};
\node[right, red] at (-2.5+10,-1) {$y_2$};
\node[above] at (-0.1+10,0.9) {$\theta'$};

\draw (-1.3+10,-1.3) arc (180:0:1.3);
\filldraw[thick, white] (0+10,0) circle (0.1cm);
\filldraw[black] (0+10,0) circle (3pt) node[anchor=north]{$\vartheta$};

\end{scope}
\end{tikzpicture}
	\caption{Singleton single angle of type I-2.} 
\end{figure}

Assume subarcs $\tau_1 \tau_2 = (\alpha(x_1)\mathpunct{:}x_1) (x_2\mathpunct{:}\alpha(x_2))$ and 
$\tau'_1\tau'_2 = (\alpha(y_1)\mathpunct{:}y_1) (y_2\mathpunct{:}\alpha(y_2))$ of $\gamma$ and $\gamma'$ intersect at the boundary point 
$$
\vartheta = \pi_{\zeta}(x_1) = \pi_{\zeta}(x_2) = \pi_{\zeta}(y_1) = \pi_{\zeta}(y_2).
$$
Then
\begin{itemize}
\item[(I.1)] if $y_1 \prec x_1 \prec y_2 \prec x_2$ and $\mu(\tau_1) = \mu'(\tau'_2)$, then the induced admissible oriented angle $\theta$ is called a {\it singleton single angle of type I-1} from $(\gamma,\mu)$ to $(\gamma',\mu')$;
\item[(I.2)] if $x_2 \prec x_1 \prec y_2$,  $x_2 \prec y_1 \prec y_2$, $\mu(\tau_2) = \mu'(\tau'_2)$, and $\tau_2$ and $\tau_2'$ are the ending oriented edges of $\gamma$,$\gamma'$, respectively, then the induced admissible oriented angle $\theta'$ is called a {\it singleton single angle of type I-2} from $(\gamma,\mu)$ to $(\gamma',\mu')$.
\end{itemize}

(Type II)
\begin{figure}[H]
\centering
\begin{tikzpicture}[scale=0.6]
\begin{scope}[decoration={markings,mark=at position 0.8 with {\arrow{>}}}]

\draw[thick, blue] (3,0.5) to[bend right=10] (0,0);
\draw[thick, red] (0,0) to[bend right=10] (-2.8,1.2);
\draw[thick, red] (1.5,2.7) to[bend right=10] (0,0);
\draw[thick, blue] (0,0) to[bend right=20] (-3,-1);
\draw[thick, dotted, ->] (1.15,0.5) to[bend right=35] (-1.2,0.75);

\node[below, blue] at (2.5,0.5) {$x_1$};
\node[above, red] at (-2.3,1.2) {$y_2$};
\node[right, red] at (1.5,2.2) {$y_1$};
\node[right, blue] at (-2.5,-1) {$x_2$};
\node[right] at (-0.5,1.5) {$\theta$};

\draw (-1.3,-1.3) arc (180:0:1.3);
\filldraw[black] (0,0) circle (3pt) node[anchor=north]{$\vartheta$};

\draw[thick, red] (3+10,0.5) to[bend right=10] (0+10,0);
\draw[thick, blue] (0+10,0) to[bend right=10] (-2.8+10,1.2);
\draw[thick, blue] (1.5+10,2.7) to[bend right=10] (0+10,0);
\draw[thick, red] (0+10,0) to[bend right=20] (-3+10,-1);
\draw[thick, dotted, ->] (0.3+10,1) to[bend right=30] (-1.8+10,-0.1);

\node[below, red] at (2.5+10,0.5) {$y_1$};
\node[above, blue] at (-2.3+10,1.2) {$x_2$};
\node[right, blue] at (1.5+10,2.2) {$x_1$};
\node[right, red] at (-2.5+10,-1) {$y_2$};
\node[left] at (-0.5+10,1.3) {$\theta'$};

\draw (-1.3+10,-1.3) arc (180:0:1.3);
\filldraw[black] (0+10,0) circle (3pt) node[anchor=north]{$\vartheta$};

\end{scope}
\end{tikzpicture}
	\caption{Singleton single angle of type II-1(left) and type II-2(right).} 
\label{fig-singleton-single-angle-II}
\end{figure}
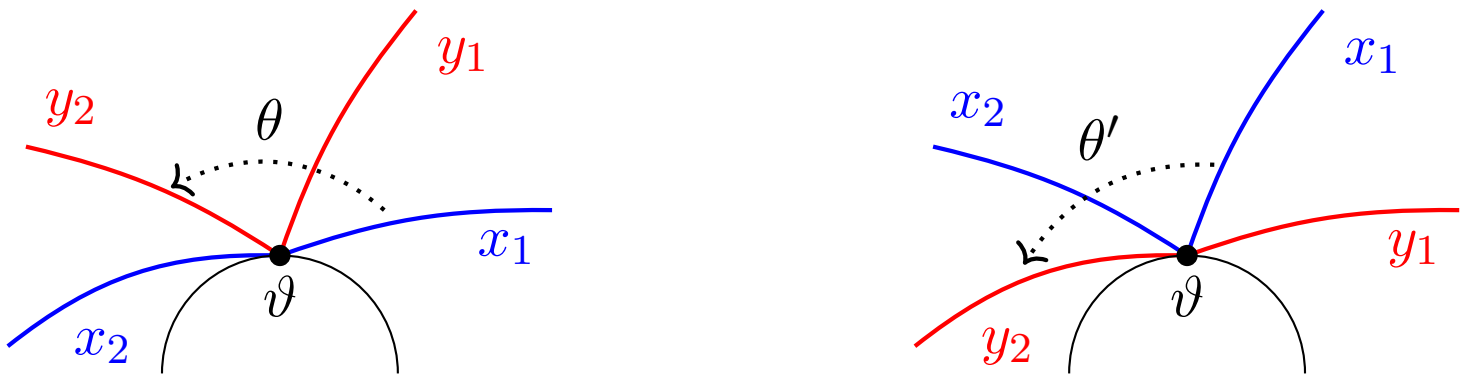
Assume subarcs $\tau_1 \tau_2 = (\alpha(x_1)\mathpunct{:}x_1) (x_2\mathpunct{:}\alpha(x_2))$ and 
$\tau'_1\tau'_2 = (\alpha(y_1)\mathpunct{:}y_1) (y_2\mathpunct{:}\alpha(y_2))$ of $\gamma$ and $\gamma'$ intersect at the boundary point 
$$
\vartheta = \pi_{\zeta}(x_1) = \pi_{\zeta}(x_2) = \pi_{\zeta}(y_1) = \pi_{\zeta}(y_2).
$$
Then
 
\begin{itemize}
\item[(II.1)] if $x_1 \prec y_1 \prec y_2 \prec x_2$, $\mu(\tau_1) = \mu'(\tau'_2)$, and $\tau_2'$ is the ending oriented edge of $\gamma'$, the induced admissible oriented angle $\theta$ is called a {\it singleton single angle of type II-1} from $(\gamma,\mu)$ to $(\gamma',\mu')$;
\item[(II.2)] if $y_1 \prec x_1 \prec x_2 \prec y_2$, $\mu(\tau_1) = \mu'(\tau'_2)$, and $\tau_1$ is the starting oriented edge of $\gamma$, the induced admissible oriented angle $\theta'$ is called a {\it singleton single angle of type II-2} from $(\gamma,\mu)$ to $(\gamma',\mu')$.
\end{itemize}

(Type III)
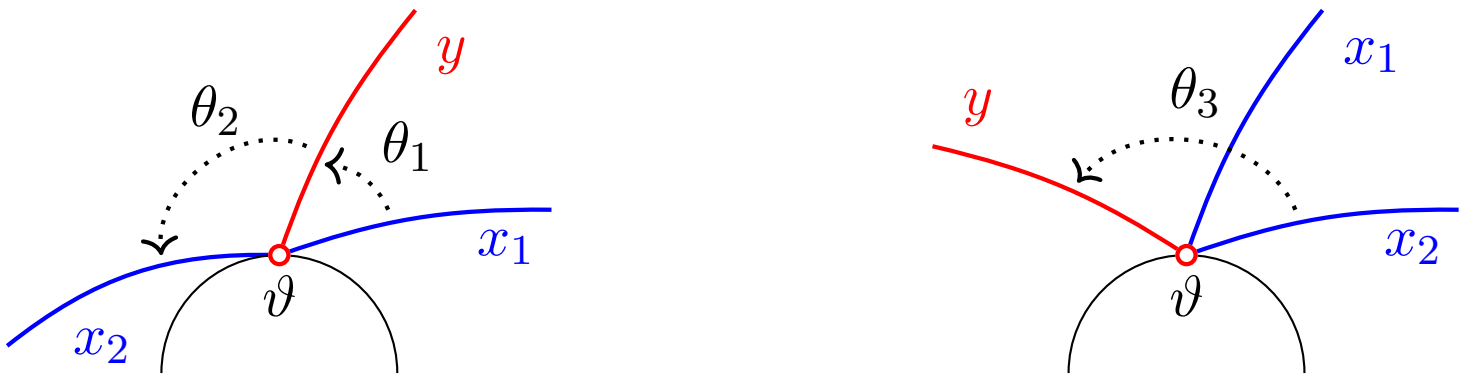
\begin{figure}[H]
\centering
\begin{tikzpicture}[scale=0.6]
\begin{scope}[decoration={markings,mark=at position 0.8 with {\arrow{>}}}]

\draw[thick, blue] (3,0.5) to[bend right=10] (0,0);
\draw[thick, red] (1.5,2.7) to[bend right=10] (0,0);
\draw[thick, blue] (0,0) to[bend right=20] (-3,-1);
\draw[thick, dotted, ->] (1.2,0.5) to[bend right=30] (0.5,1);
\draw[thick, dotted, ->] (0.3,1.2) to[bend right=60] (-1.3,0);

\node[below, blue] at (2.5,0.5) {$x_1$};
\node[right, red] at (1.5,2.2) {$y$};
\node[right, blue] at (-2.5,-1) {$x_2$};
\node[right] at (0.9,1.2) {$\theta_1$};
\node[above] at (-0.7,1.1) {$\theta_2$};

\draw (-1.3,-1.3) arc (180:0:1.3);
\filldraw[thick, white] (0,0) circle (0.1cm);
\draw[thick, red] (0,0) circle (0.1cm);
\node[below] at (0,0) {$\vartheta$};


\draw[thick, blue] (3+10,0.5) to[bend right=10] (0+10,0);
\draw[thick, red] (0+10,0) to[bend right=10] (-2.8+10,1.2);
\draw[thick, blue] (1.5+10,2.7) to[bend right=10] (0+10,0);
\draw[thick, dotted, ->] (1.2+10,0.5) to[bend right=60] (-1.2+10,0.8);

\node[below, blue] at (2.5+10,0.5) {$x_2$};
\node[above, red] at (-2.3+10,1.2) {$y$};
\node[right, blue] at (1.5+10,2.2) {$x_1$};
\node[above] at (0.1+10,1.3) {$\theta_3$};

\draw (-1.3+10,-1.3) arc (180:0:1.3);
\filldraw[thick, white] (0+10,0) circle (0.1cm);
\draw[thick, red] (0+10,0) circle (0.1cm);
\node[below] at (0+10,0) {$\vartheta$};

\end{scope}
\end{tikzpicture}
	\caption{Singleton single angle of type III-1(left), III-2(left) and type III-3(right). Where the red hollow circle is an end point of the red one.} 
\label{fig-singleton-single-angle-III}
\end{figure}

\begin{figure}[H]
\centering
\begin{tikzpicture}[scale=0.6]
\begin{scope}[decoration={markings,mark=at position 0.8 with {\arrow{>}}}]

\draw[thick, red] (3,0.5) to[bend right=10] (0,0);
\draw[thick, blue] (1.5,2.7) to[bend right=10] (0,0);
\draw[thick, blue] (0,0) to[bend right=20] (-3,-1);
\draw[thick, dotted, ->] (1.2,0.5) to[bend right=30] (-1.3,0);

\node[below, red] at (2.5,0.5) {$y$};
\node[right, blue] at (1.5,2.2) {$x_1$};
\node[right, blue] at (-2.5,-1) {$x_2$};
\node[above] at (-0.5,0.8) {$\theta_4$};

\draw (-1.3,-1.3) arc (180:0:1.3);
\filldraw[thick, white] (0,0) circle (0.1cm);
\draw[thick, red] (0,0) circle (0.1cm);
\node[below] at (0,0) {$\vartheta$};
\end{scope}
\end{tikzpicture}
	\caption{Singleton single angle of type III-4. Where the red hollow circle is an end point of the red one.} 
\end{figure}
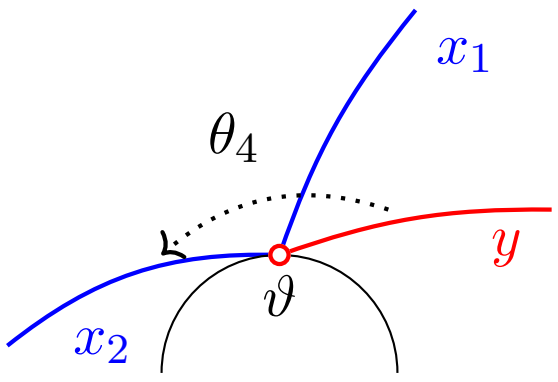

Assume $\tau_1 \tau_2 = (\alpha(x_1)\mathpunct{:}x_1) (x_2\mathpunct{:}\alpha(x_2))$ is a subarc of $\gamma$ and 
$\tau' = (\alpha(y)\mathpunct{:}y)$ is the ending oriented edge of $\gamma'$  such that $\tau'$ and $\tau_1 \tau_2$ intersect at the boundary point 
$$
\vartheta = \pi_{\zeta}(x_1) = \pi_{\zeta}(x_2) = \pi_{\zeta}(y).
$$
Then 
\begin{itemize}
\item[(III.1)] if $x_1 \prec y \prec x_2$ and $\mu(\tau_1) = \mu'(\tau')$, then the induced admissible oriented angle $\theta_1$ is called a {\it singleton single angle of type III-1} from $(\gamma,\mu)$ to $(\gamma',\mu')$;
\item[(III.2)] if $x_1 \prec y \prec x_2$  and $\mu(\tau_2) = \mu'(\tau')$, then the induced admissible oriented angle $\theta_2$ is called a {\it singleton single angle of type III-2} from $(\gamma',\mu')$ to $(\gamma,\mu)$.
\item[(III.3)] if $x_2 \prec x_1 \prec y$, $\mu(\tau_2) = \mu'(\tau')$, and $\tau_2$ is the ending oriented edge of $\gamma$, then the induced admissible oriented angle $\theta_3$ is called a {\it singleton single angle of type III-3} from $(\gamma,\mu)$ to $(\gamma',\mu')$;
\item[(III.4)] if $y \prec x_1 \prec x_2$, $\mu(\tau_2) = \mu'(\tau')$, and $\tau_2$ is the ending oriented edge of $\gamma$, then the induced admissible oriented angle $\theta_4$ is called a {\it singleton single angle of type III-4} from $(\gamma',\mu')$ to $(\gamma,\mu)$.
\end{itemize}

(Type IV)
\begin{figure}[H]
\centering
\begin{tikzpicture}[scale=0.5]
\begin{scope}[decoration={markings,mark=at position 0.8 with {\arrow{>}}}]

\draw[thick, red]  (0,0) to[bend right=8] (3,3);
\draw[thick, blue] (3.5,-2.7) to[bend left=15] (0,0);
\draw (-1.5,1.5) arc (90:-90:1.5);
\draw[thick, dotted, ->] (1,-0.8) to[bend right=60] (1,0.5);
\node[right, red] at (3,2.5) {$y$};
\node[above, blue] at (3.2,-2.3) {$x$};
\node[right] at (1.3,0) {$\theta$};

\filldraw[thick, white] (0,0) circle (0.1cm);
\draw[thick] (0,0) circle (0.1cm);
\node[left] at (0,0) {$\vartheta$};

\end{scope}
\end{tikzpicture}
	\caption{Singleton single angle of type IV. Where the black hollow circle is an end point of both.} 
\label{fig-singleton-single-angle-IV}
\end{figure}
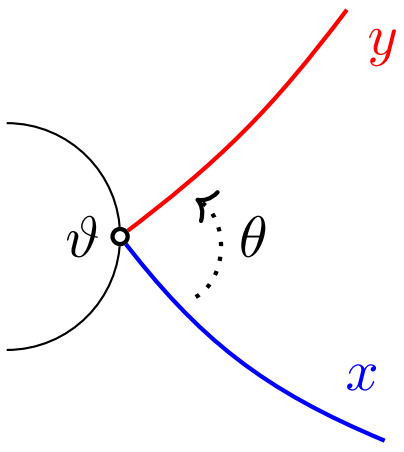
Assume $\tau = (\alpha(x)\mathpunct{:}x)$ is the ending oriented edge of $\gamma$ and 
$\tau' = (\alpha(y)\mathpunct{:}y)$ is the ending oriented edge of $\gamma'$ such that $\tau$ and $\tau'$ intersect at the boundary point
$$
\vartheta = \pi_\zeta(x) = \pi_\zeta(y). 
$$
If $x \prec y$ and $\mu(\tau) = \mu'(\tau')$, then the induced admissible oriented angle $\theta$ is called a {\it singleton single angle of type IV} from $(\gamma,\mu)$ to $(\gamma',\mu')$

\begin{definition}
Let $(\mathcal{A},\eta)$ be a marked map, and let
$(\gamma,\mu)$, $(\gamma', \mu')$ be two graded smooth (finite or infinite) arcs or graded loops. We define the {\it standard angle set} 
$(\gamma,\mu) \overset{\rightarrow}{\cap}_{ang} (\gamma', \mu')$ from $(\gamma,\mu)$ to $(\gamma',\mu')$ to be the set consisting of all singleton single angles, singleton double angles, graph angles and quasi-graph angles from $(\gamma,\mu)$ to $(\gamma',\mu')$. 
\end{definition}

\subsection{The main result about morphisms}

\begin{theorem} \label{thm-morphism-derived-cat}
Let $(\gamma, \mu)$ and $(\gamma', \mu')$ be graded (finite or infinite) arcs or primitive loops in $\mathcal{A}$ 
and let $\mathfrak{B}$ be the standard basis of $\Hom_{\mathsf{D}^b(A)}(X_{(\gamma, \mu)}, X_{(\gamma', \mu')})$.
Let $(\gamma, \mu) \overset{\rightarrow}\cap_{ang} (\gamma', \mu')$ be the standard angle set. Then there is 
an explicit bijection
$$
(\gamma, \mu) \overset{\rightarrow}\cap_{ang} (\gamma', \mu') \to \mathfrak{B}.
$$
\end{theorem}

\begin{proof}
The proofs in the four cases are essentially the same. We therefore give the details only for the singleton double angles case.

Assume there is a singleton double angle from $(\gamma,\mu)$ to $(\gamma',\mu')$, that is, there are subarcs $\tau_1 \tau_2 = (\alpha(x_1)\mathpunct{:}x_1) (x_2\mathpunct{:}\alpha(x_2))$ and 
$\tau'_1\tau'_2 = (\alpha(y_1)\mathpunct{:}y_1) (y_2\mathpunct{:}\alpha(y_2))$ of $\gamma$ and $\gamma'$ intersect at the boundary point 
$$
\vartheta = \pi_{\zeta}(x_1) = \pi_{\zeta}(x_2) = \pi_{\zeta}(y_1) = \pi_{\zeta}(y_2).
$$
The four darts $x_1, x_2, y_1, y_2$ incident to $\vartheta$ satisfying $x_1 \prec y_1 \prec x_2 \prec y_2$, and 
$$
\mu(\tau_1) = \mu'(\tau'_1), \ \mu(\tau_2) = \mu'(\tau'_2), 
$$
thus the pair $(\theta_1, \theta_2)$ is a singleton double angle from $(\gamma,\mu)$ to $(\gamma',\mu')$.

Since the admissible oriented angle $\theta_1$ is given by $x_1\prec y_1$, thus $\theta_1$
can gives rise to a morphism 
$$p=a_{x_1}\cdots a_{\zeta^{-1}(y_1)}:P_{\pi_\alpha(x_1)}\to P_{\pi_\alpha(y_1)}.$$
Similarly,  $\theta_2$ gives rise to a morphism $$q=a_{x_2}\cdots a_{\zeta^{-1}(y_2)}:P_{\pi_\alpha(x_2)}\to P_{\pi_\alpha(y_2)}.$$
On the other hand, as $x_1 \prec y_1 \prec x_2 \prec y_2$, we have 
\begin{align*}
    \Lambda(\tau_1\tau_2)=a_{x_1}\cdots a_{\zeta^{-1}(y_1)}a_{y_1}\cdots a_{\zeta^{-1}(x_2)}=pr,\\
    \Lambda(\tau_1'\tau'_2)=a_{y_1}\cdots a_{\zeta^{-1}(x_2)}a_{x_2}\cdots a_{\zeta^{-1}(y_2)}=rq.
\end{align*}
Thus the singleton double angle $(\theta_1, \theta_2)$ from $(\gamma,\mu)$ to $(\gamma',\mu')$ will gives rise to the following morphism  $X_{(\gamma, \mu)}\to X_{(\gamma', \mu')}$ with $(*)$ commutes:
\[\begin{tikzcd}
\cdots \arrow[r] & P_{\pi_\alpha(x_1)} \arrow[r,"pr"] \arrow[d, "p"] 
& P_{\pi_\alpha(x_2)} \arrow[r] \arrow[d, "q"] & \cdots \\
\cdots \arrow[r] & P_{\pi_\alpha(y_1)} \arrow[r,"rq"] 
& P_{\pi_\alpha(y_2)} \arrow[r] & \cdots
\arrow[phantom, from=1-2, to=2-3, "(*)" description]
\end{tikzcd}\]
Further more, we observe that $p$ is start with $a_{x_1}$, thus $p$ satisfies {(L1)} and {(L2)}. Similarly, $q$ satisfies {(R1)} and {(R2)}. Combine with the definition of singleton double map, we see that the morphism  $X_{(\gamma, \mu)}\to X_{(\gamma', \mu')}$ is exactly a singleton double map. On the contrary, start from a singleton double map, use the same strategy, it will gives rise to a singleton double angle.

The other three cases follow analogously. The corresponding results for all four cases are summarized as follows:
\begin{itemize}
    \item[(1)] graph angle from $(\gamma,\mu)$ to $(\gamma',\mu') \longleftrightarrow$ graph map $X_{(\gamma, \mu)}\to X_{(\gamma', \mu')}$,
    \item[(2)] quasi-graph angle from $(\gamma,\mu)$ to $(\gamma',\mu') \longleftrightarrow$ quasi-graph map $X_{(\gamma, \mu)}\to X_{(\gamma', \mu')}$,
    \item[(3)] singleton double angle from $(\gamma,\mu)$ to $(\gamma',\mu') \longleftrightarrow$ singleton double map $X_{(\gamma, \mu)}\to X_{(\gamma', \mu')}$,
    \item[(4)] singleton single angle from $(\gamma,\mu)$ to $(\gamma',\mu') \longleftrightarrow $ singleton single map $X_{(\gamma, \mu)}\to X_{(\gamma', \mu')}$,  where 
    \begin{itemize}
        \item[(4a)] singleton single angle of type I-1 $\longleftrightarrow $ singleton single map corresponding to diagram $(iv)$ (see Figure \ref{Fig-Single diagram});
        \item[(4b)] singleton single angle of type II-1 and type III-1 $\longleftrightarrow $ singleton single map corresponding to diagram $(ii)$;
        \item[(4c)] singleton single angle of type II-2 and type III-2 $\longleftrightarrow $ singleton single map corresponding to diagram $(iii)$;
        \item[(4d)] singleton single angle of type I-2, type III-3, III-4, and type IV $\longleftrightarrow $ singleton single map corresponding to diagram $(i)$.
    \end{itemize}
\end{itemize}
\end{proof}


\section{Graded marked maps} \label{sec-graded-marked-map}

In this section, $(\mathcal{A},\eta)$ is a graded marked map, 
and $A$ is the associated graded locally gentle algebra.

\subsection{Generalized boundary components} \label{subsec-general-boundary}

The {\it generalized boundary} of $\mathcal{A}$ is defined to be
\[
\mathsf{B}(\mathcal{A}) = (\cyc(\zeta) - V) \bigcup \cyc(\zeta \alpha). 
\]
Let $\Sigma_{\mathcal{A}}$ be the surface with boundary as mentioned in Section \ref{subsub-surface-stop}. Then the elements in $\mathsf{B}(\mathcal{A})$ represent  the boundary components of $\Sigma_{\mathcal{A}}$.

\subsubsection{Combinatorial boundary components}

The following follows \cite[Section 3.1]{LP}.

\begin{definition}
Let $A$ be a locally gentle algebra, and $\mathcal{Q}$ the corresponding locally gentle quiver. 
\begin{itemize}
\item[(1)] A {\it combinatorial boundary component of type I} is an alternating sequence of distinct maximal forbidden paths $\tilde{p}_i$ and maximal permitted paths $p_i$ in $\mathcal{Q}$:
$$
\mathsf{p} = \tilde{p}_1, p_1, \tilde{p}_2, p_2, \dots, \tilde{p}_n, p_n
$$
such that 
\begin{itemize}
\item[(i)] $s(\tilde{p}_i) = s(p_i)$ for $i = 1, \dots, n$, and $t(p_{i}) = t(\tilde{p}_{i+1})$ for $i = 1, \dots, n-1$ and $t(p_{n}) = t(\tilde{p}_1)$.
\item[(ii)] The first arrow of $p_i$ (resp. $p_n$) is different from the first arrow of $\tilde{p}_i$ (resp. $\tilde{p}_n$), and the last arrow of $p_i$ (resp. $p_n$) is different from the last arrow of $\tilde{p}_{i+1}$ (resp. $\tilde{p}_1$) where $i = 1,\dots, n-1 $.
\end{itemize}
\item[(2)] A {\it combinatorial boundary component of type II} is a primitive permitted cycle $c \in \mathfrak{c}(\mathcal{Q})$.
\item[(3)] A {\it combinatorial boundary component of type II'} is a primitive forbidden cycle $\tilde{c} \in \tilde{\mathfrak{c}}(\mathcal{Q})$.
\end{itemize}
\end{definition}

\subsubsection{Alternating boundary-vertex sequences}

\begin{definition}
    Let $\cal{A}$ be a marked map. An {\it alternating boundary-vertex sequence} is an alternating sequence of distinct maximal boundary sequences $\mathbf{x}_i$ and maximal vertex sequences $\mathbf{y}_i$:
    \[\mathbf{x}_1,\mathbf{y}_1,\mathbf{x}_2,\mathbf{y}_2, \dots, \mathbf{x}_m, \mathbf{y}_m\]
    such that 
    \begin{itemize}
        \item[(1)] the first dart in the sequence $\mathbf{x}_i$ is equal to  the first dart in the sequence $\mathbf{y}_i$ for $i=1,\dots,m$,
        \item[(2)] the last dart in $\mathbf{x}_{i+1}$(resp. $\mathbf{x}_{1}$) and the last dart in $\mathbf{y}_{i}$(resp. $\mathbf{y}_{m}$) form a 2-cycle in $\cyc(\alpha)$ for $i=1,\dots,m-1$.
        \end{itemize}
\end{definition}

\begin{remark}\label{Rem: bije}
Let $\cal{A}$ be a marked map, $A$ is the associated locally gentle algebra. It is straightforward to verify that, using the two bijections ${\rm msp_B}$ and $ {\rm msp_V}$ as defined in Section \ref{Sec-lga}, one obtains a bijection
$$
\xymatrix{
\{ \text{alternating boundary-vertex sequence in }\mathcal{A}\} \ar@{<->}[d]^-{1:1}\\
\{ \text{combinatorial boundary components of type I of }A\}, 
}
$$
given by 
$$
\mathbf{x}_1,\mathbf{y}_1, \dots, \mathbf{x}_m, \mathbf{y}_m {\longmapsto} \rm{msp}_B(\mathbf{x}_1),\rm{msp}_V(\mathbf{y}_1),\dots,\rm{msp}_B(\mathbf{x}_m),\rm{msp}_V(\mathbf{y}_m).
$$
\end{remark}

Recall that for a boundary component $b \in \cyc(\zeta\alpha)$, $\mathsf{n}(b)$ is the number of boundary points lying on it.
For each $b \in \cyc(\zeta\alpha)$ such that $\mathsf{n}(b) = m \geq 1$, there are exactly $m$ maximal boundary sequences: $\mathbf{x}_1, \dots, \mathbf{x}_m$. We show there are $m$ maximal vertex sequences: $\mathbf{y}_1, \dots, \mathbf{y}_m$ such that the sequence 
$$
\mathrm{Alt}(b) = \mathbf{x}_1, \mathbf{y}_1, \mathbf{x}_2, \mathbf{y}_2, \dots, \mathbf{x}_m, \mathbf{y}_m
$$
is an alternating boundary-vertex sequence. 

\begin{lemma}\label{Lem: Alt}
Let $\mathcal{A}$ be a marked map, and $A$ the corresponding locally gentle algebra.
There is a one-to-one correspondence 
\begin{align*}
\xymatrix{
\{ \text{boundary components $b$ of }\mathcal{A} \text{ s.t. } \mathsf{n}(b) \geq 1\} \ar@{<->}[d]^-{1:1}\\
\{ \text{combinatorial boundary components of type I of }A\}. 
}
\end{align*}
\end{lemma}

\begin{proof}
    For each $b \in \cyc(\zeta\alpha)$ such that $\mathsf{n}(b) = m \geq 1$, there are $m$ maximal boundary sequences: $\mathbf{x}_1, \dots, \mathbf{x}_m$. Let $\mathbf{x}_i=x_{i,1},\dots,x_{i,\ell_i}$ for $1\leq i\leq m$ such that
    \[b=(\hat{x}_{m,1},\dots,x_{m,\ell_m},\dots,\hat{x}_{i,1},\dots,x_{i,\ell_i},\dots,\hat{x}_{1,1},\dots,x_{1,\ell_1}).\] 
    We claim that there are $m$ maximal vertex sequences $\mathbf{y}_1,\dots,\mathbf{y_m}$ such that $\mathbf{x}_1,\mathbf{y}_1, \dots, \mathbf{x}_m, \mathbf{y}_m$ is an alternating boundary-vertex sequence.
    Since $x_{1,1}\in \mathscr{I}$, there is a maximal vertex sequence $\mathbf{y}_1$ beginning with the dart $x_{1,1}$. Assume the ending dart of $\mathbf{y}_1$ is $y_{1,t_1}$, since $\zeta\alpha(x_{2,\ell_2})=x_{1,1}=\zeta(y_{1,t_1})$, we have $\alpha(x_{2,\ell_2})=y_{1,t_1}$. That implies $\mathbf{x}_2$ is exactly the maximal boundary sequence that follows $\mathbf{y}_1$ in the definition of alternating boundary-vertex sequence. Again from $\mathbf{x}_2$ we can use the same strategy as above to find $\mathbf{y}_2$. Continue to do that, then at last, we get $\mathbf{y}_1,\dots,\mathbf{y}_m$. Assume the ending dart in $\mathbf{y}_m$ is $y_{m,t_m}$, since $\zeta(y_{m,t_m})=x_{m,1}=\zeta\alpha(x_{1,l_1})$, then $y_{m,t_m}=\alpha(x_{1,l_1})$. Combining with $\mathbf{x}_i$ are different from each other, we get that $\mathrm{Alt}(b) := \mathbf{x}_1, \mathbf{y}_1, \mathbf{x}_2, \mathbf{y}_2, \dots, \mathbf{x}_m, \mathbf{y}_m$ is a well-defined alternating boundary-vertex sequence. 

    On the contrary, given an alternating boundary-vertex sequence $\mathbf{x}_1,\mathbf{y}_1, \dots, \mathbf{x}_m, \mathbf{y}_m$ where $\mathbf{x}_i=x_{i,1},\dots,x_{i,\ell_i}$, $\mathbf{y}_i=y_{i,1},\dots,y_{i,t_i}$ for $1\leq i\leq m$. Notice that 
    \[\zeta\alpha(x_{i,\ell_i})=\zeta y_{i-1,t_{i-1}}=y_{i-1,1}=x_{i-1,1} \text{ for } 2\leq i \leq m \text{, and }\zeta\alpha(x_{1,\ell_1})=\zeta y_{m,t_{m}}=y_{m,1}=x_{m,1}.\]
Thus $(\hat{x}_{m,1},\dots,x_{m,\ell_m},\dots,\hat{x}_{i,1},\dots,x_{i,\ell_i},\dots,\hat{x}_{1,1},\dots,x_{1,\ell_1})\in \cyc(\zeta\alpha)$ is a boundary component with $m$ initial darts. Therefore, we have proofed there is a one-to-one correspondence between the set of boundary components $b$ with $\mathsf{n}(b)\geq 1$ initial darts and the set of alternating boundary-vertex sequences. The results followed by Remark \ref{Rem: bije}.  
\end{proof}

\begin{corollary}
For $\mathcal{A}$ and $A$ as in above lemma. We have the following one-to-one correspondence 
$$
\mathsf{B}(\mathcal{A}) \xleftrightarrow{1:1} \{\text{combinatorial boundary components of } A\}. 
$$
\end{corollary}

\subsubsection{Cyclic winding numbers}

We define the cyclic winding number of a generalized boundary component $b \in \mathsf{B}(\mathcal{A})$. There are two cases we need to discuss.
 
(Case 1) $b \in \cyc(\zeta\alpha)$. 
Then there is a smooth boundary pseudo-loop $\widetilde{\gamma_b}$ associated to $b$ (see Section \ref{subsubsec-smooth-boundary-loop}). 
We define the cyclic winding number of $b$ to be $w_\eta^c(b) = w_\eta^c(\widetilde{\gamma_b})$. 

(Case 2) $b \in \cyc(\zeta) - V$. Let $c_b$ be the negative smooth closed curve defined as in Section \ref{subsubsec-additional-smooth-curve}, and the cyclic winding number of $b$ is $w_\eta^c(b) = w^c_\eta(c_b)$. 


The following can be chekced directly. 

\begin{lemma} \label{lem-cyclic-wind-number-generalized-boundary}
Let $(\mathcal{A},\eta)$ be a graded marked map. 
The {\it cyclic winding number of a generalized boundary component} $b \in \mathsf{B}(\mathcal{A})$ is  
$$
w^c_\eta(b) =  
\begin{cases} 
\sum\limits_{i=1}^m (|\mathbf{x}_i| - |\mathbf{y}_i| - (\len(\mathbf{x}_i)-2)) & \text{if } b \in \cyc(\zeta\alpha) \text{ s.t. } \mathsf{n}(b) = m \geq 1 \\
|\mathbf{x}_b| - \len(b)& \text{if } b \in \cyc(\zeta\alpha) \text{ s.t. } \mathsf{n}(b) = 0 \\
- |\mathbf{y}_b| & \text{if } b \in \cyc(\zeta) - V
\end{cases},
$$
where $\mathbf{y}_b$ is a cyclic vertex sequence corresponding to $b$ when $b \in \cyc(\zeta) - V$, $\mathbf{x}_b$ is a cyclic boundary sequence corresponding to $b$ when $b$ is a point-free boundary component, and 
$$
\mathrm{Alt}(b) = \mathbf{x}_1, \mathbf{y}_1, \mathbf{x}_2, \mathbf{y}_2, \dots, \mathbf{x}_m, \mathbf{y}_m
$$
when  $b \in \cyc(\zeta\alpha)$ such that $\mathsf{n}(b) = m \geq 1$.
\end{lemma}

The above lemma tells us that the cyclic winding numbers of generalized boundary components are just the winding numbers of the corresponding combinatorial boundary components defined in \cite{LP}.

\begin{example}
Let $(\mathcal{A},\eta)$ be a graded marked map where $\mathcal{A}$ as defined in Example \ref{exm-iota-embed}. Then 
$$
\zeta = (123)(4\hat{5})(\hat{6}), \ \zeta \alpha = (1\hat{5}3\hat{6})(24).
$$
Thus $\mathsf{B}(\mathcal{A})$ consists of one $\zeta$-cycle: $b_1 = (123)$, and two $\zeta\alpha$-cycles: $b_2 = (24), b_3 = (1\hat{5}3\hat{6})$. By Lemma \ref{lem-cyclic-wind-number-generalized-boundary}, we have
\begin{align*}
w_\eta^c (b_1) &= -\eta(1) - \eta(2) - \eta(3),\\
w_\eta^c (b_2) &= \eta(5) + \eta(1) - 2,
\end{align*} 
and
$$
w_\eta^c (b_3) = |\mathbf{x}_1| - |\mathbf{y}_1| + |\mathbf{x}_2| - |\mathbf{y}_2| - (\len(\mathbf{x}_1) + \len(\mathbf{x}_2) - 4) = 
\eta(2) + \eta(3)  - \eta(5),
$$
where $\mathbf{x}_1 = 5,3$, $\mathbf{x}_2 = 6, 1$ 
are maximal boundary sequences, and $\mathbf{y}_1 = 5,4$, $\mathbf{y}_2 = 6$ are maximal vertex sequences. 
Since $\pi_{\zeta}(6)$ is a boundary point, by Lemma \ref{lem-winding-number-pseudo-loop-and-loop}, we can also calculate $w^c_\eta(b_3)$ by the smooth boundary loop $\gamma^o_{b_3} = (5\mathpunct{:}2) (1\mathpunct{:}4)$:
\begin{align*}
w^c_\eta(b_3) &= w^c_\eta(\gamma^o_{b_3}) 
= w_\eta((5\mathpunct{:}2) (1\mathpunct{:}4)) + w_\eta((1\mathpunct{:}4)(5\mathpunct{:}2)) 
= (\eta(2) + \eta(3) -1) + (-\eta(5) + 1) \\
&= \eta(2) + \eta(3)  - \eta(5). 
\end{align*} 
\end{example}


\subsection{Topological invariants} \label{subsec-topo-invariant}
For two graded marked maps $(\mathcal{A},\eta)$ and $(\mathcal{A}', \eta')$, there are two associated graded surfaces with stops $(\Sigma_{\mathcal{A}},\Lambda, \mathcal{L})$ and $(\Sigma_{\mathcal{A}'},\Lambda', \mathcal{L}')$. We say $(\mathcal{A},\eta)$ and $(\mathcal{A}', \eta')$ are {\it topologically equivalent} if there is an orientation-preserving homeomorphism $\varphi: \Sigma_{\mathcal{A}} \to \Sigma_{\mathcal{A}'}$ such that $\varphi(\Lambda) = \Lambda'$ and the line fields $\varphi^*(\mathcal{L})$ is homotopic to  $\mathcal{L}'$. Denoted by 
$$
(\mathcal{A},\eta) \simeq_{top} (\mathcal{A}', \eta').
$$

Following \cite{LP}, we give the topological invariants---the AG-invariants and the Arf-invariant---which determine the orbit of a line field under the action of the mapping class group $G$ of a ribbon surface with vertices ($G$ fixes the boundary and vertices), and thus determine whether two graded ribbon surfaces are topologically equivalent. 

Let
$
\mathsf{B}(\mathcal{A}) = \{b_1, \dots, b_m \}
$
be the generalized boundary. 
The {\it AG-invariants} of  $(\cal{A},\eta)$ is defined to be 
$$
\mathsf{AG}(\mathcal{A}) : = \{ (\mathsf{n}(b), \mathsf{n}(b) - w_\eta^c(b)) \mid b \in \mathsf{B}(\mathcal{A}) \},
$$
where we set $\mathsf{n}(b) = 0$ when $b \in \cyc(\zeta) - V$. 

\begin{remark} \label{rem-same-AG-invariant-same-genus}
If two graded marked maps $(\mathcal{A},\eta)$ and $(\mathcal{A}',\eta')$ have the same AG-invariants, then their genus $g(\mathcal{A}) = g(\mathcal{A}')$ coincide. Since as mentioned in \cite[Remark 1.9]{LP}, we have
\begin{equation}
4-4g(\mathcal{A}) = \sum_{b \in \mathsf{B}(\mathcal{A})} (w^c_\eta(b) + 2).
\end{equation}
This also implies that $\#(D) = \#(D')$, since
$$
\#(\cyc(\zeta)) - \#(\cyc(\alpha)) + \#(\cyc(\zeta\alpha)) = 2 - 2g(\mathcal{A}),
$$
and 
$$
\#(\mathsf{B}(\mathcal{A})) + \sum_{b \in \mathsf{B}(\mathcal{A})} \mathsf{n}(b) = \#(\mathsf{B}(\mathcal{A})) + \#(V) = \#(\cyc(\zeta)) + \#(\cyc(\zeta\alpha)),
$$ 
and 
$\#(D) = 2 \#(\cyc(\alpha))$. 
\end{remark}

Let $\mathbb{S} = \widehat{\mathbb{S}_{\mathcal{M}}} = \widehat{\mathbb{S}_{\mathcal{A}}}$ which is the quotient of $\Sigma_{\mathcal{A}}$ by the boundary classes. Let $g = g(\mathbb{S})$ be the genus, and  
$$
\mathscr{L} = \{s_1, \dots, s_g, t_1, \dots, t_g \}
$$
a set of loops representing a symplectic basis of the intersection form $\langle?,?\rangle$ on $H_1(\mathbb{S})$. 
By smoothing each loop $\gamma \in \mathscr{L} $, 
we obtain a set of cyclic winding numbers
$$
W_\eta = \{w^c_\eta(b_1), \dots, w^c_\eta(b_m), w^c_\eta(s_1), \dots, w^c_\eta(s_g), w^c_\eta(t_1), \dots, w^c_\eta(t_g) \}.
$$
The parity of $\eta$ is defined to be
$$
\mathsf{p}(\eta) = 
\begin{cases} 
0 & \text{if  all the integers in } W_\eta \text{ are even} \\
1& \text{otherwise}
\end{cases}.
$$

\begin{proposition} [\cite{LP}]
If  $\mathsf{p}(\eta) = 0$ and $w^c_\eta(b) \equiv 2 \pmod 4$ for all $b \in \mathsf{B}(\mathcal{A})$. There is a quadratic form
$$
q_\eta \colon H_1(\mathbb{S}; \mathbb{Z}_2) \to \mathbb{Z}_2
$$
give by 
$$
q_\eta(\gamma) 
\equiv 
\frac{1}{2} w^c_\eta(\tilde{\gamma}) +1 \pmod 2,
$$
where $\gamma$ is a simple loop of $\cal M$ and $\tilde{\gamma}$ is a simple smooth loop of $\mathcal{A}$ associated to $\gamma$ 
($q_\eta(\gamma)$ is independent of the choice of the smoothness of $\tilde{\gamma}$). 
It satisfies 
$$
q_\eta(\delta_1 + \delta_2) \equiv q_\eta(\delta_1) + q_\eta(\delta_2) + \langle \delta_1, \delta_2 \rangle \pmod 2
$$
where $\delta_1, \delta_2$ are loops of $\mathcal{M}$. 
\end{proposition}

When $\mathsf{p}(\eta) = 0$ and $w^c_\eta(b) \equiv 2 \pmod 4$ for all $b \in \mathsf{B}(\mathcal{A})$, the {\it Arf invariant} of $\mathcal{A}$ is defined to be 
$$
\mathsf{Arf}(\eta) \equiv 
\sum_{i=1}^g q_\eta(s_i) q_\eta(t_i)  \pmod 2.
$$
When $g = 1$, we also define
$$
\widetilde{\mathsf{A}}(\eta) = \gcd (w^c_\eta(b_1) + 2, \dots, w^c_\eta(b_m) + 2, w^c_\eta(s_1), w^c_\eta(t_1) ),
$$
which will be called the {\it additional Arf invariant}. 


\begin{theorem}[{\cite[Theorem 1.8]{LP}}]\label{Thm-LP}
For two graded marked maps $(\mathcal{A},\eta)$ and $(\mathcal{A}', \eta')$, they are {\it topologically equivalent } if and only if their AG-invariants coincide, and in addition,
\begin{itemize}
\item if $g(\mathcal{A}) = g(\mathcal{A}') = 1$, then $\widetilde{\mathsf{A}}(\eta) = \widetilde{\mathsf{A}}(\eta')$;
\item if $g(\mathcal{A}) = g(\mathcal{A}') > 1$, then $\mathsf{p}(\eta) = \mathsf{p}(\eta')$, and $\mathsf{Arf}(\eta) = \mathsf{Arf}(\eta')$ whenever the latter two invariants are defined.  
\end{itemize}
\end{theorem}

\begin{example}\label{exa-AG}
Let $(\mathcal{A},\eta)$ be a graded marked map, where
$$\mathcal{A} =(D,\zeta,\alpha,\iota)= (\{1, \dots, 8 \}, (\hat{1}23)(\hat{5}64)(78), (16)(34)(58)(27)).$$ 
Then $g(\mathcal{A}) = 0$. 
Since $\zeta\alpha = (\hat{1}4)(3\hat{5}7)(286)$, the generalized boundary is $$\mathsf{B}(\mathcal{A})=\{b_1=(\hat{1}4), b_2=(\hat{5}73), b_3=(286), b_4=(78)\}.$$
The AG-invariants of $\mathcal{A}$ are given by:
\begin{itemize}
    \item[(1)] For $b_1=(\hat{1}4) \in \cyc(\zeta\alpha)$, $\mathrm{Alt}(b_1)=\mathbf{x}_1,\mathbf{y}_1$, where
    $\mathbf{x}_1=1,4$, and $\mathbf{y}_1=1,2,3$, thus
    \[ w^c_\eta(b_1)=|\mathbf{x}_1|-|\mathbf{y}_1| = \eta(6) - \eta(1) - \eta(2).\]
    \item[(2)] For $b_2=(\hat{5}73) \in \cyc(\zeta\alpha)$, $\mathrm{Alt}(b_2)=\mathbf{x}_2,\mathbf{y}_2$, where
    $\mathbf{x}_2=5,7,3$, and $\mathbf{y}_2=5,6,4$, thus
    $$w^c_\eta(b_2)= |\mathbf{x}_2|-|\mathbf{y}_2|-1 = \eta(8)+\eta(2)-\eta(5)-\eta(6)-1.$$
    \item[(3)] For $b_3=(286)\in \cyc(\zeta\alpha)$, we have $\mathbf{x}_3=2,8,6\in \mathrm{CBS}(\mathcal{A})$, and
    $$
w^c_\eta(b_3)=|\mathbf{x}_3|-3 = \eta(5) + \eta(7) + \eta(1)-3.$$ 
\item[(4)] For $b_4=(78)\in \cyc(\zeta)$, we have $\mathbf{y}_4=7,8 \in \mathrm{CVS}(\mathcal{A})$, and
$$
w^c_\eta(b_4)=- |\mathbf{y}_4| =-\eta(7) -\eta(8).
$$ 
\end{itemize}
Consequently, we have 
$$
\mathsf{AG}(\mathcal{A}) = \{(1, 1-w^c_\eta(b_1)),  (1, 1-w^c_\eta(b_2)), (0,-w^c_\eta(b_3)), (0,-w^c_\eta(b_4))\}. 
$$
\end{example}

\begin{example}\label{Ex-Arf}
Let $(\mathcal{A},\eta)$ be a graded fully-marked map, where
$$
\mathcal{A} = (\{1,\dots,12 \}, (\hat{1},2,3)(\hat{4},5,6,7,8,9)(\hat{10},11,12), (1,4)(3,9)(2,10)(5,7)(6,12)(8,11)).
$$
Then $g(\mathcal{A}) = 2$, and 
\[\zeta\alpha=(\hat 1,5,8,12,7,6,\hat {10},3,\hat 4,2,11,9):=b.\]
Then $w^c_\eta(b) = -6$, and $\mathsf{AG}(\mathcal{A}) = \{(3,9) \}$.
Moreover, use the algorithm given in Appendix \ref{sec-appendix-algorithm}, we obtain a symplectic basis $\{s_1,t_1,s_2,t_2\}$, where
\[
s_1=(7\mathpunct{:}5),\ 
t_1=(8\mathpunct{:}11)(12\mathpunct{:}6), \
s_2=(9\mathpunct{:}3)(1\mathpunct{:}4),\ 
t_2=(4\mathpunct{:}1)(2\mathpunct{:}10)(11\mathpunct{:}8).\]
Their cyclic winding numbers are as follows:
\begin{align*}
w^c_\eta(s_1)&=\eta(5) + \eta(6)-1,\\
w^c_\eta(t_1)&=\eta(6)+\eta(7)+\eta(11)-2,\\
w^c_\eta(s_2)&=-\eta(1)-\eta(2)+\eta(4)+\eta(5)+\eta(6)+\eta(7)+\eta(8),\\ 
w^c_\eta(t_2)&=\eta(1)+\eta(10)-\eta(4)-\eta(5)-\eta(6)-\eta(7)-1.
\end{align*}
We draw the ribbon surface with $\iota$-embedding corresponding to $\cal{A}$ as follows, the surface is of genus $2$ and has one boundary component, see Figure \ref{Fig-exaiemb}.
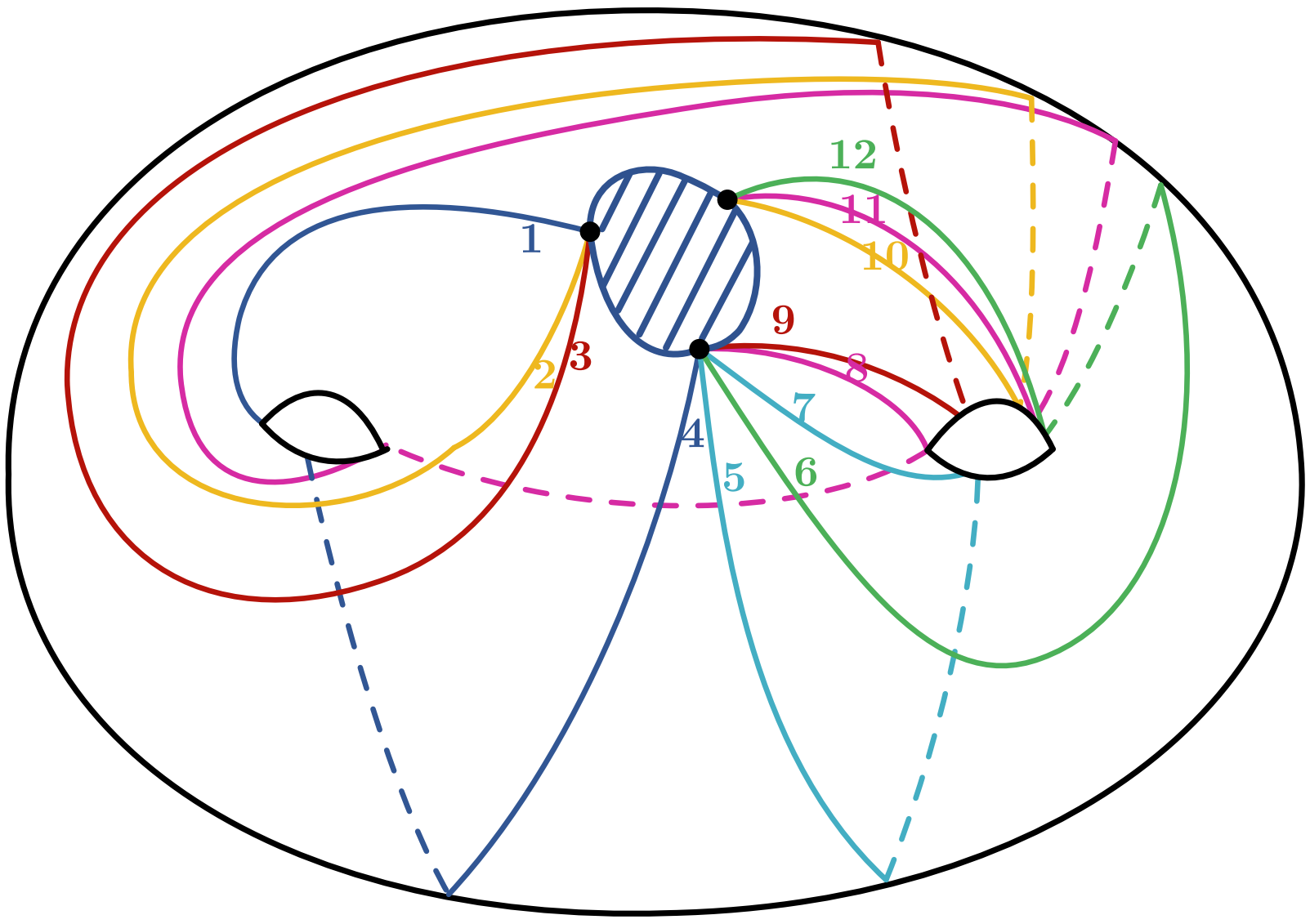
\begin{figure}[H]
\centering
\begin{tikzpicture}[scale=0.9,
  x=0.012cm,
  y=0.012cm,
  line cap=round,
  line join=round,
  surface/.style={draw=black,line width=1.35pt},
  curve/.style={line width=1.25pt},
  hidden/.style={curve,dash pattern=on 5pt off 5pt},
  marklabel/.style={font=\bfseries\small,inner sep=1pt}
]

\coordinate (A) at (462,570);
\coordinate (B) at (565,594);
\coordinate (C) at (544,482);

\path[fill=white]
  (26,388)
  .. controls (20,590) and (220,735) .. (500,736)
  .. controls (780,738) and (980,600) .. (995,400)
  .. controls (1010,230) and (820,65) .. (520,59)
  .. controls (230,50) and (20,190) .. cycle;
\draw[surface]
  (26,388)
  .. controls (20,590) and (220,735) .. (500,736)
  .. controls (780,738) and (980,600) .. (995,400)
  .. controls (1010,230) and (820,65) .. (520,59)
  .. controls (230,50) and (20,190) .. cycle;

\draw[curve,arcmagenta]
  (C) .. controls (620,486) and (700,448) .. (715,406);
\draw[hidden,arcmagenta]
  (715,406) .. controls (630,350) and (440,350) .. (309,410);
\draw[curve,arcmagenta]
  (309,410) .. controls (245,372) and (165,360) .. (155,460)
            .. controls (145,585) and (350,635) .. (550,665)
            .. controls (675,684) and (790,674) .. (856,638);
\draw[hidden,arcmagenta]
  (856,638) .. controls (842,555) and (825,474) .. (795,429);
\draw[curve,arcmagenta]
  (B) .. controls (650,610) and (750,558) .. (795,429);

\draw[curve,arcblue]
  (A) .. controls (340,602) and (225,600) .. (199,505)
      .. controls (190,466) and (197,438) .. (220,424);
\draw[hidden,arcblue]
  (250,401) .. controls (280,260) and (320,135) .. (356,73);
\draw[curve,arcblue]
  (356,73) .. controls (455,180) and (520,350) .. (C);

\draw[curve,arcyellow]
  (A) .. controls (445,505) and (405,430) .. (360,408);
\draw[curve,arcyellow]
   (360,408) .. controls (282,338) and (118,350) .. (118,465)
            .. controls (108,600) and (330,665) .. (540,680)
            .. controls (655,689) and (745,684) .. (793,670);
\draw[hidden,arcyellow]
  (793,670) .. controls (795,585) and (796,495) .. (784,438);
\draw[curve,arcyellow]
  (B) .. controls (650,582) and (742,520) .. (784,438);

\draw[curve,arcred]
  (A) .. controls (452,475) and (418,350) .. (310,310)
      .. controls (185,264) and (78,318) .. (70,455)
      .. controls (65,610) and (285,735) .. (678,712);
\draw[hidden,arcred]
  (678,712) .. controls (694,610) and (720,500) .. (748,425);
\draw[curve,arcred]
  (C) .. controls (615,492) and (690,472) .. (748,425);

\draw[curve,arccyan]
  (C) .. controls (558,365) and (575,185) .. (684,84);
\draw[hidden,arccyan]
  (684,84) .. controls (727,190) and (752,315) .. (753,392);
\draw[curve,arccyan]
  (C) .. controls (615,430) and (690,365) .. (753,392);

\draw[curve,arcgreen]
  (C) .. controls (650,315) and (720,220) .. (800,250)
      .. controls (900,286) and (936,440) .. (890,605);
\draw[hidden,arcgreen]
  (890,605) .. controls (870,540) and (840,465) .. (803,417);
\draw[curve,arcgreen]
  (B) .. controls (660,640) and (760,585) .. (803,417);

\path[fill=white]
  (216,426) .. controls (245,458) and (281,461) .. (306,408)
            .. controls (280,392) and (245,391) .. cycle;
\draw[surface]
  (216,426) .. controls (245,458) and (281,461) .. (306,408);
\draw[surface]
  (216,426) .. controls (245,393) and (280,392) .. (310,407);

\path[fill=white]
  (715,406) .. controls (748,452) and (785,458) .. (809,407)
            .. controls (780,380) and (746,377) .. cycle;
\draw[surface]
  (715,406) .. controls (748,452) and (785,458) .. (809,407);
\draw[surface]
  (715,406) .. controls (746,377) and (780,380) .. (809,407);

\path[fill=white]
  (A) .. controls (460,611) and (500,626) .. (532,611)
      .. controls (547,605) and (558,598) .. (B)
      .. controls (592,570) and (594,525) .. (574,496)
      .. controls (565,486) and (554,482) .. (C)
      .. controls (505,466) and (470,501) .. cycle;
\draw[draw=boundaryblue,line width=1.5pt]
  (A) .. controls (460,611) and (500,626) .. (532,611)
      .. controls (547,605) and (558,598) .. (B)
      .. controls (592,570) and (594,525) .. (574,496)
      .. controls (565,486) and (554,482) .. (C)
      .. controls (505,466) and (470,501) .. cycle;

\draw[draw=boundaryblue,line width=1.5pt] (492,570+44) -- (476-5,538-10+44);
\draw[draw=boundaryblue,line width=1.5pt] (492+22,570+44) -- (476-4,538-8);
\draw[draw=boundaryblue,line width=1.5pt] (510+23,562+46) -- (490-7,525-14);
\draw[draw=boundaryblue,line width=1.5pt] (529+24,552+48) -- (508-9,511-18);
\draw[draw=boundaryblue,line width=1.5pt] (548+23,540+46) -- (527-8,499-16);
\draw[draw=boundaryblue,line width=1.5pt] (566+18,526+36) -- (546,490);

\fill (A) circle[radius=2.6pt];
\fill (B) circle[radius=2.6pt];
\fill (C) circle[radius=2.6pt];

\node[marklabel,text=arcblue]    at (418,565) {1};
\node[marklabel,text=arcyellow]  at (428,463) {2};
\node[marklabel,text=arcred]     at (455,477) {3};

\node[marklabel,text=arcblue]    at (539,419) {4};
\node[marklabel,text=arccyan]    at (570,386) {5};
\node[marklabel,text=arcgreen]   at (624,390) {6};
\node[marklabel,text=arccyan]    at (622,438) {7};
\node[marklabel,text=arcmagenta] at (662,468) {8};
\node[marklabel,text=arcred]     at (607,504) {9};

\node[marklabel,text=arcyellow]  at (683,552) {10};
\node[marklabel,text=arcmagenta] at (667,587) {11};
\node[marklabel,text=arcgreen]   at (659,628) {12};

\end{tikzpicture}
\caption{$\mathbb{S}_{|\mathcal{A}|}$. 
} 
\label{Fig-exaiemb}
\end{figure}

\end{example}

\subsubsection{Perfect derived categories}
Let $A$ be a dg locally gentle algebra, i.e., $A$ is a graded locally gentle algebra with zero differential. 
Recall that $\mathsf{per}(A)$ is the perfect derived category of $A$.
The following excellent result was achieved through the joint efforts of \cite{LP} and \cite{JSW}. 

\begin{theorem}[{\cite{LP,JSW}}] \label{thm-lp-jsw}
Let $(\mathcal{A},\eta)$ and $(\mathcal{A}',\eta')$ be smooth graded marked maps, $A$ and $A'$ the associated graded locally gentle algebras with finite global dimension. 
Then $(\mathcal{A},\eta)\simeq_{top}(\mathcal{A}',\eta')$ if and only if $\per(A) \cong \per(A')$. 
\end{theorem}

\subsection{Graded Koszul duality} \label{subsec-graded-koszul-duality}

Consider a marked map $\mathcal{A}$ and its Koszul dual $\mathcal{A}^!$, by Proposition~\ref{prop-kos-dual-map-alg} the algebra associated to $\mathcal{A}^!$ is the Koszul dual of the algebra associated to $\mathcal{A}$. In this subsection we show that a grading function $\eta$ on $\mathcal{A}$ induces a grading function $\eta^!$ on $\mathcal{A}^!$, and that $(\mathcal{A},\eta)$ and $(\mathcal{A}^!, \eta^!)$ are topologically equivalent. 
Throughout this subsection, for practical reason, instead of using $\mathcal{A}^!$, we use the direct model of the Koszul dual defined in Remark~\ref{rem-koszul-dual-direct}.

\subsubsection{The complementary grading} \label{subsubsec-complementary-grading}

Let $(\mathcal{A}, \eta)$ be a graded marked map with $\mathcal{A} = (D, \zeta, \alpha, \iota)$. 
Then the grading function $\eta$ vanishes on $\zeta^{-1}(\mathscr{I})$ where $\mathscr{I} = \im \iota$. 
We recall the construction of the direct model of Koszul dual $\mathcal{A}^\dagger = (D, \zeta^\dagger, \alpha, \iota^\dagger)$: 
for $\mathrm{BS}(\mathcal{A}) = \{\mathbf{x}_1, \dots, \mathbf{x}_n\}$,
one has
$$
\zeta^\dagger = \vartheta_{\mathbf{x}_n} \cdots \vartheta_{\mathbf{x}_1}, \ 
\text{where }\vartheta_{\mathbf{x}} = (x_\ell, \dots, x_1) \ \text{for } \mathbf{x} = x_1, \dots, x_\ell \in \mathrm{BS}(\mathcal{A}),
$$
and $\iota^\dagger$ sends $\vartheta_{\mathbf{x}}$ to the ending dart of $\mathbf{x}$ if $\mathbf{x} \in \mathrm{MBS}(\mathcal{A})$. Let $\mathscr{I}^\dagger = \im \iota^\dagger$. 

\begin{definition} \label{defn-complementary-grading}
The {\it complementary grading} of $\eta$ is the function $\eta^\dagger: D \to \mathbb{Z}$ defined by
$$
\eta^\dagger(x) =
\begin{cases}
0 & x \in \mathscr{I} \\
1 - \eta(\zeta^{-1}(x)) & x \notin \mathscr{I}
\end{cases}.
$$
\end{definition}

\begin{lemma} \label{lem-dual-grading}
We have
$\mathscr{I}^\dagger = \alpha(\zeta^{-1}(\mathscr{I}))$, and $(\zeta^\dagger)^{-1}(\mathscr{I}^\dagger) = \mathscr{I}$.
In particular, $\eta^\dagger$ is a grading function on $\mathcal{A}^\dagger$. Moreover, for $x \notin \zeta^{-1}(\mathscr{I})$, 
$$
\zeta^\dagger(\zeta(x)) = \alpha(x), \text{ and } \eta(x) + \eta^\dagger(\zeta(x)) = 1.
$$
\end{lemma}

\begin{proof}
Note that $\mathscr{I}^\dagger$ is the set of ending darts of the maximal boundary sequences of $\mathcal{A}$.

We first show $\mathscr{I}^\dagger = \alpha(\zeta^{-1}(\mathscr{I}))$. 
Let $x \in \mathscr{I}^\dagger$. By the definition of a maximal boundary sequence we have $\zeta\alpha(x) \in \mathscr{I}$, so that $x \in \alpha(\zeta^{-1}(\mathscr{I}))$. Thus $\mathscr{I}^\dagger \subset \alpha(\zeta^{-1}(\mathscr{I}))$. 
Conversely, let $y \in \zeta^{-1}(\mathscr{I})$, so that $\zeta(y)\in \mathscr{I}$. 
By the proof in Lemma~\ref{lem-FS-partition}, $y$ is a starting dart of some maximal face sequence, so that $\alpha(y)$ is an ending dart in some maximal boundary sequence by 
Lemma \ref{lem-bij-theta}. Thus $\alpha(\zeta^{-1}(\mathscr{I})) \subset \mathscr{I}^\dagger$.

Next, for $x\in \mathscr{I}^\dagger$, the construction of $\zeta^\dagger$ implies that $(\zeta^\dagger)^{-1}(x) \in \mathscr{I}$, thus $(\zeta^\dagger)^{-1}(\mathscr{I}^\dagger) = \mathscr{I}$.  

Finally, let $x \notin \zeta^{-1}(\mathscr{I})$, so that $\zeta(x) \notin \mathscr{I}$. Since $\zeta\alpha(\alpha(x)) = \zeta(x)$, the darts $\alpha(x)$ and $\zeta(x)$ are consecutive darts of a boundary sequence, and reversing this sequence gives $\zeta^\dagger(\zeta(x)) = \alpha(x)$. Then
\begin{equation*}
\eta^\dagger(\zeta(x)) = 1 - \eta(\zeta^{-1}(\zeta(x))) = 1 - \eta(x). \qedhere
\end{equation*}
\end{proof}

\begin{definition}
For a graded marked map $(\mathcal{A},\eta)$, its {\it (direct model of) graded Koszul dual} is defined to be $(\mathcal{A}^\dagger, \eta^\dagger)$ where $\eta^\dagger$ is the complementary grading. 
\end{definition}

\begin{remark} \label{rem-double-dual-id-A}
As mentioned in Section \ref{subsec-koszul-dual}, we have isomorphisms $\mathcal{A}^! \cong \mathcal{A}^\dagger$ and 
$(\mathcal{A}^!)^! \cong \mathcal{A}$ both given by $x \mapsto \alpha(x)$, and an equation  $(\mathcal{A}^\dagger)^\dagger = (\mathcal{A}^!)^!$. Define $\eta^! := \eta^\dagger \circ \alpha: D \to \mathbb{Z}$ so that $(\mathcal{A}^!,\eta^!)$ is a graded marked map. Then we have isomorphisms $(\mathcal{A}^\dagger, \eta^\dagger) \cong (\mathcal{A}^!, \eta^!)$ and 
$((\mathcal{A}^\dagger)^\dagger, (\eta^\dagger)^\dagger) \cong (\mathcal{A},\eta)$ both given by $x \mapsto \alpha(x)$, and
an equation $((\mathcal{A}^\dagger)^\dagger, (\eta^\dagger)^\dagger) = ((\mathcal{A}^!)^!, (\eta^!)^!)$.
\end{remark}

By the isomorphism $(\mathcal{A}^\dagger)^\dagger \cong \mathcal{A}$ mentioned in above remark, we also have the following result immediately.

\begin{lemma}\label{lem-dual-generalized}
Let $\mathcal{A}$ be a marked map, then there is a bijection 
$$
\theta^\dagger: \mathrm{VS}(\mathcal{A}) \to \mathrm{BS}(\mathcal{A}^\dagger), \ \mathbf{x} \mapsto \alpha(\mathbf{x}^{rev})
$$
which restricts to bijections 
$$
\mathrm{MVS}(\mathcal{A}) \to \mathrm{MBS}(\mathcal{A}^\dagger), \ \mathrm{CVS}(\mathcal{A}) \to \mathrm{CBS}(\mathcal{A}^\dagger).
$$
\end{lemma}

By using the bijection $\theta$ in Lemma \ref{lem-bij-theta}, we obtain the following commutative diagram
\[
\xymatrix{
\mathrm{VS}(\mathcal{A})
\ar[r]^-{\theta^\dagger}
\ar[rd]_-{\id}
& \mathrm{BS}(\mathcal{A}^\dagger) \ar[d]^-{\theta} \\
& \mathrm{FS}(\mathcal{A}^\dagger)
}
\]

\subsubsection{Generalized boundary components under Koszul duality} \label{subsubsec-generalized-boundary-koszul}

\begin{lemma} \label{lem-dual-generalized-boundary}
Let $(\mathcal{A}, \eta)$ be a graded marked map and $(\mathcal{A}^\dagger, \eta^\dagger)$ its graded Koszul dual. Then there is a bijection
$$
\mathsf{B}(\mathcal{A}) \to \mathsf{B}(\mathcal{A}^\dagger), \, b \mapsto b^\dagger,
$$
such that $\mathsf{n}(b^\dagger) = \mathsf{n}(b)$ and $w^c_{\eta^\dagger}(b^\dagger) = w^c_\eta(b)$ for every $b \in \mathsf{B}(\mathcal{A})$.
\end{lemma}

\begin{proof}
We describe the correspondence of generalized boundary components
and compare their winding numbers. There are three cases we need to discuss. 

(Case 1) Let $b$ be a point-free boundary component of $\mathcal A$,
with cyclic boundary sequence 
$$
\mathbf{x}= x_1,\ldots,x_\ell.
$$
By the construction of $\mathcal{A}^\dagger$, the reversed sequence $\mathbf{x}^{rev}$ is a cyclic vertex sequence of $\mathcal{A}^\dagger$ and determines an interior point $b^\dagger=(x_\ell,\dots,x_1)$. Then clearly $\mathsf{n}(b) = \mathsf{n}(b^\dagger) = 0$. 
Note for each dart $x_i$ of $\mathbf{x}$, we have $x_i\notin\mathscr{I}$ and $\zeta^{-1}(x_i) = \alpha(x_{i-1})$, with cyclic indices, together with Lemma \ref{lem-cyclic-wind-number-generalized-boundary}, we obtain 
\begin{align*}
w_{\eta^\dagger}^c(b^\dagger) = -|\mathbf{x}^{rev}|_{\eta^\dagger} = -(\ell - \sum_{i=1}^\ell \eta(\alpha(x_i))) = |\mathbf{x}|_\eta - \len(b) = w^c_\eta(b). 
\end{align*}

(Case 2) Let $b$ be an interior point of $\mathcal A$, with cyclic
vertex sequence 
$$
\mathbf y= y_1,\ldots,y_\ell.
$$
By Lemma~\ref{lem-dual-generalized}, the sequence $\alpha(\mathbf{y}^{\mathrm{rev}})$ is a cyclic
boundary sequence of $\mathcal A^\dagger$ and determines a point-free
boundary component $b^\dagger=(\alpha(y_\ell),\dots,\alpha(y_1))$. Clearly $\mathsf{n}(b) = \mathsf{n}(b^\dagger) = 0$. 
Moreover, by Lemma \ref{lem-cyclic-wind-number-generalized-boundary}, 
$$
w_{\eta^\dagger}^c(b^\dagger) = |\alpha(\mathbf y^{\mathrm{rev}})|_{\eta^\dagger} - \len(b^\dagger) = (\ell-|\mathbf y|_\eta)-\ell = w^c_\eta(b).
$$

(Case 3) Suppose that $b\in \cyc(\zeta\alpha)$ with $\mathsf{n}(b)=m\geq1$, and write
\[
\operatorname{Alt}(b)
=\mathbf x_1,\mathbf y_1,\ldots,\mathbf x_m,\mathbf y_m.
\]
Put $\ell_i=\operatorname{len}(\mathbf x_i)$ and
$k_i=\operatorname{len}(\mathbf y_i)$.
Let $\mathbf Y_i=\mathbf x_i^{\mathrm{rev}}$, 
and $\mathbf X_i=\alpha(\mathbf y_i^{\mathrm{rev}})$ for $1 \leq i \leq m$.
Then the sequence 
\[
\mathbf X_1,\mathbf Y_2,
\mathbf X_2,\mathbf Y_3,\ldots,
\mathbf X_m,\mathbf Y_1,
\]
is an alternating boundary-vertex sequence of $\mathcal{A}^\dagger$. 
By Remark \ref{Rem: bije} and Lemma~\ref{Lem: Alt}, it determines a boundary
component $b^\dagger$ with $\mathsf{n}(b^\dagger)=m$.


Note that the first darts of $\mathbf{x}_i$ and $\mathbf{y}_i$ are both initial for each $i$.
The complementary grading therefore gives
\[
|\mathbf Y_i|_{\eta^\dagger}
=\ell_i-1-|\mathbf x_i|_\eta,
\
|\mathbf X_i|_{\eta^\dagger}
=k_i-1-|\mathbf y_i|_\eta.
\]
Then by Lemma \ref{lem-cyclic-wind-number-generalized-boundary}, we have
\begin{align*}
w_{\eta^\dagger}^c(b^\dagger)
&=\sum_{i=1}^m
\bigl((k_i-1-|\mathbf y_i|_\eta)
      -(\ell_i-1-|\mathbf x_i|_\eta)-(k_i-2)\bigr)\\
&=\sum_{i=1}^m
\bigl(|\mathbf x_i|_\eta-|\mathbf y_i|_\eta-(\ell_i-2)\bigr)\\
&=w_\eta^c(b).
\end{align*}

The three constructions are bijective: the first two interchange
cyclic boundary sequences and cyclic vertex sequences, and the last
interchanges the two kinds of maximal sequences in an alternating
sequence. Their inverses are obtained by applying the same
construction to the dual and using the identification of the double
dual with $\mathcal A$ from Remark~\ref{rem-double-dual-id-A}.
This proves the required bijection and both asserted equalities.
\end{proof}

\begin{corollary} \label{cor-AG-koszul-dual}
For every graded marked map $(\mathcal{A}, \eta)$ one has $\mathsf{AG}(\mathcal{A}) = \mathsf{AG}(\mathcal{A}^\dagger)$. In particular $g(\mathcal{A}) = g(\mathcal{A}^\dagger)$.
\end{corollary}

\begin{example}
   Let $\cal{A}$ be the graded marked map in Example \ref{exa-AG}. Since $\zeta\alpha=(\hat{1}4)(3\hat{5}7)(286)$, the graded  Koszul dual of $(\cal{A},\eta)$ is $(\cal{A}^\dagger,\eta^\dagger)=(D,\zeta^\dagger,\alpha,\iota^\dagger,\eta^\dagger)$, where $\zeta^\dagger=(\hat{4}1)(\hat{3}75)(682)$, $\eta^\dagger$ is the complementary grading. By $\zeta^\dagger\alpha=(\hat{3}18)(52)(\hat{4}76)$, then 
   \[\mathsf{B}(\cal{A}^\dagger)=\{b_1^\dagger=(\hat{4}76),b_2^\dagger=(\hat{3}18),b_3^\dagger=(682),b_4^\dagger=(52)\}.\]
   Their cyclic winding numbers are as follows.
\begin{align*}
w_{\eta^\dagger}^c(b_1^\dagger)&=\eta^\dagger(3)+ \eta^\dagger(2)-\eta^\dagger(4)-1=w_\eta^c(b_1),\\
w_{\eta^\dagger}^c(b_2^\dagger)&=\eta^\dagger(4)+ \eta^\dagger(6)-\eta^\dagger(3)-\eta^\dagger(7)-1=w_\eta^c(b_2),\\
w_{\eta^\dagger}^c(b_3^\dagger)&=-\eta^\dagger(6)- \eta^\dagger(8)-\eta^\dagger(2)=w_\eta^c(b_3),\\
w_{\eta^\dagger}^c(b_4^\dagger)&=\eta^\dagger(8)+ \eta^\dagger(7)-2=w_\eta^c(b_4).\\
\end{align*}
There is a bijection
$$
\mathsf{B}(\mathcal{A}) \to \mathsf{B}(\mathcal{A}^\dagger), \, b_i \mapsto b_i^\dagger,
$$
with $\mathsf{n}(b_i^\dagger) = \mathsf{n}(b_i)$ and $w^c_{\eta^\dagger}(b_i^\dagger) = w^c_\eta(b_i)$ for $i=1,\dots,4$. Thus $\mathsf{AG}(\mathcal{A}^\dagger) = \mathsf{AG}(\mathcal{A})$.
\end{example}

By above result, two surfaces $\Sigma_{\mathcal{A}}$ and $\Sigma_{\mathcal{A}'}$ are homeomorphic. For the rest of this subsection, we simply write $\Sigma$ for the surface with boundary components, and $\mathbb{S} = \widehat{\Sigma}$ the associated closed surface.


\subsubsection{The Arf invariant} \label{subsubsec-arf-koszul-duality}

We compare loops of $\mathcal{A}$ with loops of $\mathcal{A}^\dagger$. Recall that a smooth arc is an arc together with a choice of smoothing at each of its vertices (Section~\ref{subsec-smooth-arc}). 

We introduce an admissible letter word of $\mathcal{A}$ which is useful for characterizing smooth loops. 
We first define elementary letters: 
\begin{enumerate}
    \item For $x \notin \zeta^{-1}(\mathscr{I})$, we call $[x, \zeta(x)]_\zeta$ a {\it step letter} which indicates the curve 
    goes from $x$ to $\zeta(x)$ near the vertex $\pi_\zeta(x)$; its inverse is $[x,\zeta(x)]_\zeta^{-1} = [\zeta(x), x]_{\zeta^{-1}}$ and will be called an {\it inverse step letter}. For a vertex subsequence $\mathbf{v} = x_1, \dots, x_m$ such that $x_i \notin \zeta^{-1}(\mathscr{I})$ for any $i$. Let $x_{m+1} = \zeta(x_m)$, we may assign $\mathbf{v}$ a word of step letters 
    $$
    P = [x_1, x_2]_\zeta [x_2, x_3]_\zeta \cdots [x_m, x_{m+1}]_{\zeta}, 
    $$
    which will be called a {\it direct step word} from $x_1$ to $x_{m+1}$. Its sign is defined as $\sgn(P) = 1$, and its degree is  $|P|_\eta = |\mathbf{v}|_\eta - 1$. Similarly, we have an {\it inverse step word}
    $$
    P^{-1} = [x_{m+1}, x_{m}]_{\zeta^{-1}} \cdots [x_3, x_2]_{\zeta^{-1}} [x_2, x_1]_{\zeta^{-1}}  
    $$
    from $x_{m+1}$ to $x_1$. Its sign is $\sgn(P^{-1}) = -1$ and its degree is $|P^{-1}|_\eta = -|\mathbf{v}|_\eta + 1=-|P|_\eta$. 
    \item For a dart $x \in D$, we call $[x, \alpha(x)]_\alpha$ an {\it edge letter} which indicates the oriented edge from $x$ to $\alpha(x)$; its inverse is $[x, \alpha(x)]_\alpha^{-1} = [\alpha(x),x]_\alpha$.
\end{enumerate}
A {\it letter word} of $\mathcal{A}$ is a word of elementary letters
$$
L_1 L_2 \cdots L_n,
$$
where $L_i = [x_i,y_i]_*$, such that $y_i = x_{i+1}$ for $1 \leq i\leq n-1$, and $y_n = x_1$. 
An {\it admissible letter word} of $\mathcal{A}$ is a rotation of a letter word of the following form
$$
L = E_1 P_1 E_2 P_2 \cdots E_n P_n 
$$
where $E_i$'s are edge letters and $P_i$'s are step words. The total degree of $L$ is defined as
$$
|L|_\eta = \sum_{i=1}^n |P_i|_\eta. 
$$

We also define a {\it redundant word} which is a letter word of the form
$$
E_1 P_1 E_2 \cdots P_{k-1}E_k P_k E_k^{-1}P_{k-1}' \cdots E_2^{-1} P'_1 E_1^{-1}
$$
where $E_i$'s are edge letters, and $P_i$'s and $P'_j$'s are step words. 

Define 
$$
\mathbb{L}(\mathcal{A}) = \{ \text{admissible letter words of }\mathcal{A} \}/\sim^{r}
$$
where $\sim^r$ is the equivalence relation by identifying their rotations of words. 

If $x \notin \zeta^{-1}(\mathscr{I})$, then $\zeta(x) \notin \mathscr{I}$ and Lemma~\ref{lem-dual-grading} gives $\zeta^\dagger(\zeta(x)) = \alpha(x)$; hence $[\zeta(x),\alpha(x)]_{\zeta^\dagger}$ is a step letter of $\mathcal{A}^\dagger$ and $[\alpha(x),\zeta(x)]_{(\zeta^\dagger)^{-1}}$ is its inverse. 
We then define a {\it triangle replacement} $R$ on letter words by
\begin{equation} \label{equ-triangle-replacement}
\begin{aligned}
R\big([x,\alpha(x)]_\alpha\big) &= [x,\alpha(x)]_\alpha, \\
R\big([x,\zeta(x)]_\zeta\big) &= [x,\alpha(x)]_\alpha [\alpha(x),\zeta(x)]_{(\zeta^\dagger)^{-1}}, \\
R\big([\zeta(x),x]_{\zeta^{-1}}\big) &= [\zeta(x),\alpha(x)]_{\zeta^\dagger} [\alpha(x),x]_\alpha.
\end{aligned}
\end{equation}
Thus $R$ is a function mapping letter words of $\mathcal{A}$ to letter words of $\mathcal{A}^\dagger$. Note that for an admissible letter word $L$ of $\mathcal{A}$, $R(L)$ is usually not an admissible letter word of $\mathcal{A}^\dagger$. However, by deleting the consecutive inverse pairs of edge letters in $R(L)$, we obtain an admissible letter word $\mathscr{R}(L)$ of $\mathcal{A}^\dagger$. Thus $R$ induces the following function
$$
\mathscr{R}\colon \mathbb{L}(\mathcal{A}) \to \mathbb{L}(\mathcal{A}^\dagger), \ L \mapsto \mathscr{R}(L). 
$$

\begin{lemma} \label{lem-dual-admissible-word-letter-bijections}
The function $\mathscr{R}$ defined above is a bijection. 
\end{lemma}

\begin{proof}
We construct the inverse of $\mathscr{R}$. We first define a function $K$ on letter words of $\mathcal{A}^\dagger$ by 
\begin{equation} 
\begin{aligned}
K\big([x,\alpha(x)]_\alpha\big) &= [\alpha(x),x]_\alpha, \\
K\big([x,\zeta^\dagger(x)]_{\zeta^\dagger}\big) &= [\alpha(x), x]_\alpha [x,\alpha\zeta^\dagger(x)]_{\zeta^{-1}}, \\
K\big([\zeta^\dagger(x),x]_{(\zeta^\dagger)^{-1}}\big) &=[\alpha\zeta^\dagger(x),x]_{\zeta} [x, \alpha(x)]_\alpha.
\end{aligned}
\end{equation}
Clearly, $K$ maps letter words of $\mathcal{A}^\dagger$ to letter words of $\mathcal{A}$. 
For an admissible letter word $L$ of $\mathcal{A}^\dagger$, we define $\mathscr{K}(L)$ to be the admissible letter word of $\mathcal{A}$ by deleting consecutive inverse pairs of edge letters in $K(L)$. Then $K$ induces the following function 
$$
\mathscr{K}\colon \mathbb{L}(\mathcal{A}^\dagger) \to \mathbb{L}(\mathcal{A}), \ 
L \mapsto \mathscr{K}(L). 
$$
It is a routine to check that $\mathscr{K} \circ \mathscr{L} = \id $ and 
$\mathscr{L} \circ \mathscr{K} = \id $. 
\end{proof}

Let $\gamma = \tau_1 \cdots \tau_n $ be a smooth loop of $\mathcal{A}$ with $\tau_i = (x_i \mathpunct{:} \alpha(x_i))$.
The letter form of $\gamma$ is defined to be the admissible letter word
$$
L_\gamma = E_1 P_1 E_2 P_2 \cdots E_n P_n,
$$
where $E_i = [x_i, \alpha(x_i)]_\alpha$, and $P_i$ is the step word given by the smoothing at the vertex $t(\tau_i)$: it is a direct step word if the smoothing is positive, and an inverse step word if the smoothing is negative. Note that $w^c_\eta(\gamma) = |L_\gamma|_\eta$.


\begin{lemma} \label{lem-rlgamma-degree}
We have
$
w^c_\eta(\gamma) = |\mathscr{R}(L_\gamma)|_{\eta^\dagger}. 
$
\end{lemma}

\begin{proof}
Write $\varepsilon_i = \sgn(P_i)$, and $\mathbf{v}_i$ be the associated vertex subsequence of $P_i$. Then
$$
w^c_\eta(\gamma) = \sum_{i=1}^n \varepsilon_i (|\mathbf{v}_i|_\eta - 1) = |L_\gamma|_\eta.
$$
We compare the above with $|\mathscr{R}(L_\gamma)|_{\eta^\dagger}$.

Let $P$ be a step word, and $\mathbf{v}$ the associated vertex subsequence. If $P = [z_0,z_1]_\zeta \cdots [z_{r-1},z_r]_\zeta$ is direct, then the edge letter immediately following $P$ is of the form $[z_r,\alpha(z_r)]_\alpha$.
By \eqref{equ-triangle-replacement}, 
$$
R(P) = \prod_{k=0}^{r-1} \Big( [z_k, \alpha(z_k)]_\alpha [\alpha(z_k), z_{k+1}]_{(\zeta^\dagger)^{-1}} \Big), \qquad R([z_r,\alpha(z_r)]_\alpha)=[z_r,\alpha(z_r)]_\alpha.
$$
Locally for $0\leq k \leq r-1$ we have 
\[[z_k, \alpha(z_k)]_\alpha [\alpha(z_k), z_{k+1}]_{(\zeta^\dagger)^{-1}} [z_{k+1}, \alpha(z_{k+1})]_\alpha,\]
where $Q_{P,k+1} = [\alpha(z_k), z_{k+1}]_{(\zeta^\dagger)^{-1}}$ is an inverse step word in  $\mathcal{A}^\dagger$ with associated vertex subsequence $z_{k+1}$, thus
$$
|Q_{P,k+1}|_{\eta^\dagger} = - \eta^\dagger(z_{k+1}) + 1 = \eta(z_k).
$$
Adding over $k$, we have a contribution‌ (to $|\mathscr{R}(L_\gamma)|_{\eta^\dagger}$)
$$
\sum_{k=0}^{r-1} |Q_{P,k+1}|_{\eta^\dagger} = \sum_{k=0}^{r-1}\eta(z_k) = |\mathbf{v}|_\eta. 
$$
If $P$ is inverse, 
the same computation with the roles of direct and inverse interchanged gives a contribution $-|\mathbf{v}|_\eta$. 

It remains to distribute the constants coming from the joins. Consider the edge letter 
$$
E := E_{i+1} = [x_{i+1}, \alpha(x_{i+1})]_\alpha
$$ 
lies between $P_i$ and $P_{i+1}$ in $L_{\gamma}$. 
The substitution leaves $E$ unchanged; the letters adjacent to $E$ in $L_\gamma$ depend on the signs $\varepsilon_i$ and $\varepsilon_{i+1}$ and reduce as follows, where $\Delta_i$ denotes the correction to the contribution‌ computed above.
\begin{center}
\begin{tabular}{c|c|p{6.6cm}|c}
\hline
$\varepsilon_i$ & $\varepsilon_{i+1}$ & reduction at the join & $\Delta_i$ \\ \hline
$+1$ & $+1$ & $EE^{-1}$ cancels, the two inverse step words merge & $-1$ \\
$-1$ & $-1$ & $E^{-1}E$ cancels, the two direct step words merge & $+1$ \\
$+1$ & $-1$ & $E$ is kept and still separates the two step words & $0$ \\
$-1$ & $+1$ & $E^{-1}EE^{-1}$ reduces to $E^{-1}$ and still separates the two step words & $0$ \\ \hline
\end{tabular}
\end{center}
For example, if $\varepsilon_i=\varepsilon_{i+1}=+1$, that means $P_i,P_{i+1}$ are both direct step words. Then in $R(L_\gamma)$ we have a subword
\[
\cdots[\zeta^{-1}(x_{i+1}), \alpha\zeta^{-1}(x_{i+1})]_\alpha
[\alpha\zeta^{-1}(x_{i+1}), x_{i+1})]_{(\zeta^\dagger)^{-1}}
E  E^{-1} 
[x_{i+1}, \zeta\alpha(x_{i+1})]_{(\zeta^\dagger)^{-1}}\cdots
\]
After reduction, it becomes 
\[
\cdots[\zeta^{-1}(x_{i+1}), \alpha\zeta^{-1}(x_{i+1})]_\alpha
[\alpha\zeta^{-1}(x_{i+1}), x_{i+1})]_{(\zeta^\dagger)^{-1}}
[x_{i+1}, \zeta\alpha(x_{i+1})]_{(\zeta^\dagger)^{-1}}\cdots
\]
We see that 
$[\alpha\zeta^{-1}(x_{i+1}), x_{i+1})]_{(\zeta^\dagger)^{-1}}$ and $[x_{i+1}, \zeta\alpha(x_{i+1})]_{(\zeta^\dagger)^{-1}}$ merge to a new inverse step word.
Assume the two original‌ inverse step words in $\mathcal{A}^\dagger$ are of degrees $-a+1$ and $-b+1$, after reduction the degree $(-a+1)+(-b+1)$ becomes $-(a+b)+1$, so the correction is $-1$. 
In all four cases the correction is therefore
$$
\Delta_i = - \frac{\varepsilon_i + \varepsilon_{i+1}}{2}.
$$
As the indices are cyclic, $\sum_{i=1}^n \Delta_i = - \sum_{i=1}^n \varepsilon_i$, we have
\begin{equation*}
|\mathscr{R}(L_\gamma)|_{\eta^\dagger} = \sum_{i=1}^n \varepsilon_i|\mathbf{v}_i|_\eta + \sum_{i=1}^n \Delta_i = \sum_{i=1}^n \varepsilon_i |\mathbf{v}_i|_\eta - \sum_{i=1}^n \varepsilon_i = \sum_{i=1}^n \varepsilon_i(|\mathbf{v}_i|_\eta - 1) = w^c_\eta(\gamma). \qedhere
\end{equation*}
\end{proof}

By deleting step letters in $\mathscr{R}(L_\gamma)$, the remaining edge letters form a closed walk $w^\dagger$ of $\mathcal{A}^\dagger$. The following is clear.

\begin{lemma}
The closed walk $w^\dagger$ of $\mathcal{A}^\dagger$ is freely homotopic to $\gamma$ on the surface $\mathbb{S}$. 
\end{lemma}


Note that $w^\dagger$ is a loop if and only if $\mathscr{R}(L_\gamma)$ has no redundant subword (up to rotation).

\begin{lemma}
Suppose $\gamma$ is simple. Let 
$$
W = T_1 Y_1 T_2 \cdots Y_{k-1}T_k Y_k T_k^{-1}Y_{k-1}' \cdots T_2^{-1} Y'_1 T_1^{-1}
$$ 
be a redundant subword of $\mathscr{R}(L_\gamma)$ lying between step words $Y_0$ and $Y'_0$ (up to rotation).
Then the following hold.
\begin{enumerate}
\item For each $0 \leq i \leq k-1$, both $Y_i$ and $Y'_i$ have the same sign as $Y_k$.
\item $\pi_{\zeta^\dagger}(x_i)$ is an interior point, where $T_i = [\alpha(x_i),x_i]_\alpha$ for $1 \leq i \leq k$.
\end{enumerate}
\end{lemma}

\begin{proof}
(1) We show $\sgn(Y_k) = 1$ implies that $\sgn(Y_{k-1}) = \sgn(Y'_{k-1}) = 1$. The other cases are similar. 
Write $T_k = [\alpha(y_1), y_1]_\alpha$, and $Y_k = [y_1, y_2]_{\zeta^\dagger} \cdots [y_n, y_1]_{\zeta^\dagger}$ where $y_1 = x_k$. Then 
$$
K(T_k Y_k T_k^{-1}) = T_k^{-1} T_k [y_1, \alpha(y_2)]_{\zeta^{-1}} [\alpha(y_2),y_2]_\alpha \cdots [\alpha(y_n), y_n]_\alpha [y_n,\alpha(y_1)]_{\zeta^{-1}} T_k.
$$
After reduction, we get
$$
F = [y_1, \alpha(y_2)]_{\zeta^{-1}} [\alpha(y_2),y_2]_\alpha \cdots [\alpha(y_n), y_n]_\alpha [y_n,\alpha(y_1)]_{\zeta^{-1}} T_k.
$$

Assume $Y_{k-1}$ is an inverse step word. Write $Y_{k-1} = [z_1, z_2]_{(\zeta^\dagger)^{-1}} \cdots [z_m, \alpha(y_1)]_{(\zeta^\dagger)^{-1}}$.  Then
$$
K(Y_{k-1}) = [\alpha(z_1),z_2]_\zeta \cdots [z_m, \alpha(z_m)]_\alpha [\alpha(z_m), \alpha(y_1)]_\zeta [\alpha(y_1),y_1]_\alpha
$$
Compare to $F$, we have $\pi_\zeta(\alpha(z_m)) = \pi_\zeta(y_n)$. Then the word $K(Y_{k-1})F$ and Lemma \ref{lem-dual-admissible-word-letter-bijections} implies that $\tau_1 = (\alpha(y_n) \mathpunct{:}y_n)$ and $\tau_2 = (z_m \mathpunct{:} \alpha(z_m))$ are oriented edges appear in $\gamma$. But $t(\tau_1) = t(\tau_2)$ which contradicts that $\gamma$ is simple. Thus $\sgn(Y_{k-1}) = 1$. 

Assume $Y'_{k-1}$ is an inverse step word. Write $Y'_{k-1} = [\alpha(y_1), z'_1]_{(\zeta^\dagger)^{-1}} \cdots [z'_{r-1}, z'_r]_{(\zeta^\dagger)^{-1}}$. Then
$$
K(Y'_{k-1}) = [y_1, z'_1]_\zeta [z'_1, \alpha(z'_1)]_\alpha \cdots [z'_{r}, \alpha(z'_r)]_\alpha. 
$$
Compare to $F$, we have $\pi_\zeta(z'_1) = \pi_\zeta(\alpha(y_2))$. The rest is similar to the above. 

(2) By (1), $Y_i Y'_i$, where  $1\leq i \leq k-1$, and $Y_k$ are step words from $x_i$ to itself. Thus the associated vertex subsequence is a cyclic vertex sequence, i.e., $\pi_\zeta(x_i)$ is an interior point. 
\end{proof}

Assume $\gamma$ is simple. By above lemma, we can define $\sgn(W) = \sgn(Y_k)$. As mentioned in the above poof, $Y_i Y'_i$, where $1 \leq i \leq k-1$, and $Y_k$ are step words such that the associated vertex subsequence $\mathbf{y}_i$, and $\mathbf{y}_k$ are cyclic vertex sequences. Thus there is an associated boundary component $b_{\mathbf{y}_i} \in \mathsf{B}(\mathcal{A}^\dagger)$ such that $w^c_{\eta^\dagger}(b_{\mathbf{y}_i}) = -|\mathbf{y}_i|_{\eta^\dagger}$ for each $i$. Thus 
$$
|Y_i Y'_i|_{\eta^\dagger} = \sgn(Y_i Y'_i) (|\mathbf{y}_i|_{\eta^\dagger} - 1) 
= -\sgn(W) (w^c_{\eta^\dagger}(b_{\mathbf{y}_i}) + 1).
$$
In this case, we define the degree of $W$ as 
$$
|W|_{\eta^\dagger} = (|Y_k|_{\eta^\dagger} - \sgn(W)) + \sum_{i=1}^{k-1} \left(|Y_i Y'_i|_{\eta^\dagger} - \sgn(W)\right)= 
-\sgn(W)\left(\sum_{i=1}^k (w^c_{\eta^\dagger}(b_{\mathbf{y}_i}) + 2)\right).
$$
Also note that $Y_0$ and $Y'_0$ have the same sign as $Y_k$, thus by deleting redundant subwords of $\mathscr{R}(L_\gamma)$ cyclically, we obtain an admissible letter word which is the letter form of some smooth loop $\gamma^\dagger$ of $\mathcal{A}^\dagger$. Let $\mathcal{W}$ be the set consisting of redundant subwords of $\mathscr{R}(L_\gamma)$, we have the following result. 

\begin{lemma} \label{lem-winding-number-dual-gamma}
Keep notations as above. We have 
$$
w^c_{\eta^\dagger}(\gamma^\dagger) + \sum_{W \in \mathcal{W}} |W|_{\eta^\dagger}
= w^c_\eta(\gamma).
$$
In particular, the following hold.
\begin{enumerate}
\item If $w^c_\eta(b) \equiv 0 \pmod 2$ for every $b \in \mathsf{B}(\mathcal{A})$, then
$$
w^c_{\eta^\dagger}(\gamma^\dagger) \equiv w^c_\eta(\gamma) \pmod 2.
$$
\item If $w^c_\eta(b) \equiv 2 \pmod 4$ for every $b \in \mathsf{B}(\mathcal{A})$, then
$$
w^c_{\eta^\dagger}(\gamma^\dagger) \equiv w^c_\eta(\gamma) \pmod 4.
$$
\end{enumerate}
\end{lemma}

\begin{proof}
It is similar to the proof in Lemma \ref{lem-rlgamma-degree}. More precisely, assume 
$$
W = T_1 Y_1 T_2 \cdots Y_{k-1}T_k Y_k T_k^{-1}Y_{k-1}' \cdots T_2^{-1} Y'_1 T_1^{-1}
$$ 
is a redundant subword of $\mathscr{R}(L_\gamma)$ lying between step words $Y_0$ and $Y'_0$ (up to rotation). Based on the above discussion, we have
\[|Y_i|_{\eta^\dagger}+ |Y'_i|_{\eta^\dagger}= |Y_i Y'_i|_{\eta^\dagger} -\sgn(Y_i).\]
Moreover, after deleting $W$ from $\mathscr{R}(L_\gamma)$ cyclically, $Y_0$ and $Y_0'$ will merge to a new longer step word $Y_0Y_0'$, with
$|Y_0|_{\eta^\dagger}+|Y_0'|_{\eta^\dagger}=|Y_0Y_0'|_{\eta^\dagger}-\sgn(Y_0)$ holds. Thus, the total change resulting from deleting one occurrence of $W$ from $\mathscr{R}(L_\gamma)$ is exactly $|W|_{\eta^\dagger}$. The result follows.
\end{proof}

By forgetting the smoothness of $\gamma^\dagger$, it is the loop form of $w^\dagger$. Thus they are homotopic on the closed surface $\mathbb{S}$, which implies that $[\gamma^\dagger] = [\gamma] \in H_1(\mathbb{S})$. Thus the following is clear. 

\begin{corollary} \label{cor-dual-intersection-number}
Let $\gamma,\delta$ be simple smooth  loops of $\mathcal{A}$. Then $\gamma^\dagger, \delta^\dagger$ are freely homotopic to $\gamma,\delta$ on the closed surface $\mathbb{S}$, and 
$
\langle \gamma,\delta\rangle_{\mathcal{M}} = \langle \gamma^\dagger,\delta^\dagger \rangle_{\mathcal{M}^\dagger}.
$
\end{corollary}

Note that although $[\gamma^\dagger] = [\gamma] \in H_1(\mathbb{S})$ for a  simple smooth  loop $\gamma$, the smooth loop $\gamma^\dagger$ maybe not simple on $\Sigma$. Actually, if $\gamma^\dagger$ is not simple, then it has the following form
$$
\gamma^\dagger = \delta_1 \sigma_1 \cdots \delta_{r}\sigma_{r}
$$
where $\delta_1\cdots \delta_{r}$ is a simple smooth  loop, $\sigma_i=(\gamma_{b_{i,1}}^o)^{\varepsilon_{i,1}} \cdots (\gamma_{b_{i,m_i}}^o)^{\varepsilon_{i,m_i}}$ with $\gamma^o_{b_{i,j}}$'s are smooth boundary loops of $\mathcal{A}^\dagger$, and $\varepsilon_{i,j} = \pm1$. Write $\sigma_{i,j}=(\gamma_{b_{i,j}}^o)^{\varepsilon_{i,j}}$ for any $1\leq i \leq r$, $1\leq j\leq m_i$.

\begin{lemma} \label{lem-winding-gamma-dagger-and-its-simple}
Keep notations as above. 
 For each $1\leq i\leq r$, the signs $\varepsilon_{i,1},\ldots,\varepsilon_{i,m_i}$ are uniquely determined and all equal.
 If $\varepsilon_{i,j} = 1$, then the joins of $\sigma_{i,j}\sigma_{i,j+1}$ with cyclic indices are negatively smooth. If $\varepsilon_{i,j} = -1$, then the joins of $\sigma_{i,j}\sigma_{i,j+1}$ with cyclic indices are positively smooth. 
Which implies the following
$$
w^c_{\eta^\dagger} (\gamma^\dagger) =  w^c_{\eta^\dagger} (\delta_1\cdots \delta_r) + \sum_{i=1}^{r} \sum_{j=1}^{m_i}\left(w^c_{\eta^\dagger} (\sigma_{i,j}) +  2 \varepsilon_{i,j}\right).
$$
In particular, if $w^c_\eta(b) \equiv 2 \pmod 4$ for every $b \in \mathsf{B}(\mathcal{A})$, then
$$
w^c_{\eta^\dagger} (\gamma^\dagger) \equiv  w^c_{\eta^\dagger} (\delta_1\cdots \delta_r) \pmod 4.
$$
\end{lemma}
\begin{proof}
We give the proof only for the following two cases, as the remaining cases can be treated similarly.

\textbf{Case 1}: We consider the case that  $\sigma_1=\sigma_{1,1}=(\gamma_{b_{1,1}})^{\varepsilon_{1,1}}$ and $t(\delta_1)=s(\delta_2)$ be a boundary point. Let  $b_{1,1}=(\alpha(y_1),\cdots,\alpha(y_k))$, the last oriented edge of $\delta_1$ is $\tau_0=(\alpha(y_0)\mathpunct{:}y_0)$, and the first oriented edge of $\delta_2$ is $\tau_{k+1}=(\alpha(y_{k+1})\mathpunct{:}y_{k+1})$ and statisfies 
$$\pi_{\zeta^\dagger}(y_0)=\pi_{\zeta^\dagger}(\alpha(y_1))=\pi_{\zeta^\dagger}(\alpha(y_{k+1})).$$ 
Around the boundary point $t(\delta_1)$, there are exactly two possible cases:
\begin{itemize}
    \item [(i)] $\alpha(y_{k+1})\prec y_k\prec \alpha(y_1)\prec y_0$;
    \item [(ii)] $y_0\prec y_k\prec \alpha(y_1)\prec \alpha(y_{k+1})$.
\end{itemize}
We claim that $\varepsilon_{1,1}=+1$ if (i) holds and that $\varepsilon_{1,1}=-1$ if (ii) holds. Since the proofs are analogous, we give the proof only for the first case.

Now we are under the condition (i). 
Assume $\varepsilon_{1,1}=-1$,
 the admissible letter word corresponding to $\tau_1\sigma_{1,1}\tau_{k+1}$ is as follows:
\[W_1=T_0Y_0T_1Y_1\cdots T_{k-1}Y_{k-1}T_k Y_kT_{k+1}. \]
Where the word corresponding to $\sigma_{1,1}$ is 
\[T_1Y_1\cdots T_{k-1}Y_{k-1}T_k=[y_k,\alpha(y_k)]_\alpha[\alpha(y_k),y_{k-1}]_{(\zeta^\dagger)^{-1}}\cdots [y_2,\alpha(y_2)]_\alpha[\alpha(y_{2},y_1)]_{(\zeta^\dagger)^{-1}}[y_1,\alpha(y_1)]_\alpha,\]
and edge letters
$T_0=[\alpha(y_0),y_0]_\alpha$
, $T_{k+1}=[\alpha(y_{k+1}),y_{k+1}]_\alpha$. Moreover, since $\alpha(y_{k+1})\prec y_k\prec \alpha(y_1)\prec y_0$, which implies that
\[Y_0=[y_0,\alpha(y_1)]_{(\zeta^\dagger)^{-1}}[\alpha(y_1),y_k]_{(\zeta^\dagger)^{-1}},\quad Y_k=[\alpha(y_1),y_k]_{(\zeta^\dagger)^{-1}}[y_k,\alpha(y_{k+1})]_{(\zeta^\dagger)^{-1}}.\]
Applying $K$ to $W$ and after reduction, we get
\[F_1=T_0^{-1}[\alpha(y_0),\alpha(y_1)]_\zeta T_k^{-1}[y_1,y_k]_\zeta[y_k,y_{k-1}]_\zeta \cdots [y_2,y_1]_\zeta [y_1,y_k]_\zeta T_1[\alpha(y_k),\alpha(y_{k+1})]_\zeta.\]
We see immediately that $\pi_\zeta(y_1)=\pi_\zeta(y_k)$ is an interior point of $\mathbb{S}$.
Then the word $F_1$ and Lemma \ref{lem-dual-admissible-word-letter-bijections} implies that $(\alpha(y_1)\mathpunct{:}y_1)(y_k\mathpunct{:}\alpha(y_k))$ is a subarc of $\gamma$. But the fact that the step word between $T_k^{-1}=[\alpha(y_1),y_1)]_\alpha$ and $T_1=[y_k,\alpha(y_k)]_\alpha$ is 
\[[y_1,y_k]_\zeta[y_k,y_{k-1}]_\zeta \cdots [y_2,y_1]_\zeta [y_1,y_k]_\zeta,\]
indicates that $\gamma$ is not simple around the vertex $\pi_{\zeta}(y_1)$. Which is a contradiction, thus $\varepsilon_{1,1}=+1$ is uniquely determined.

\textbf{Case 2}: We consider the case in which there are two boundary loops around $t(\delta_1)$, that is, $\sigma_1=\sigma_{1,1}\sigma_{1,2}=(\gamma_{b_{1,1}})^{\varepsilon_{1,1}}(\gamma_{b_{1,2}})^{\varepsilon_{1,2}}$ and $t(\delta_1)=s(\delta_2)$ be a boundary point. Let 
\[b_{1,1}=(\alpha(y_1),\cdots,\alpha(y_k)),\quad  b_{1,2}=(z_\ell,\cdots,z_1),\]
the last oriented edge of $\delta_1$ is $\tau_0=(\alpha(y_0)\mathpunct{:}y_0)$, and the first oriented edge of $\delta_2$ is $\tau_{\ell+1}=(\alpha(y_{\ell+1})\mathpunct{:}y_{\ell+1})$ and statisfies 
$$\pi_{\zeta^\dagger}(y_0)=\pi_{\zeta^\dagger}(\alpha(y_1))= \pi_{\zeta^\dagger}(z_\ell)=\pi_{\zeta^\dagger}(\alpha(y_{\ell+1})).$$
Around the boundary point $t(\delta_1)$, there are exactly two possible cases:
\begin{itemize}
    \item [(iii)] $\alpha(y_{\ell+1})\prec \alpha(z_1)\prec z_\ell \prec y_k\prec \alpha(y_1)\prec y_0$;
    \item [(iv)] $y_0\prec \alpha(z_1)\prec z_\ell \prec y_k\prec \alpha(y_1)\prec \alpha(y_{\ell+1})$.
\end{itemize}
We claim that $\varepsilon_{1,1}=\varepsilon_{1,2}=+1$ if (iii)
holds and that $\varepsilon_{1,1}=\varepsilon_{1,2}=-1$ if (iv) holds. Since the proofs are
analogous, we give the proof only for the case (iii).

Now we are under the condition (iii). Using the same strategy as in $\textbf{Case 1}$, we get $\varepsilon_{1,1}=+1$. Assume $\varepsilon_{1,2}=-1$, the admissible letter word corresponding to $\tau_1\sigma_{1,1}\sigma_{1,2}\tau_{\ell+1}$ is as follows:
\[W_2=T_0Y_0T_1Y_1\cdots T_{k-1}Y_{k-1}T_k Y_kT_1'Y_1'\cdots T_{\ell-1}'Y_{\ell-1}'T_\ell'Y_{\ell}T_{\ell+1}. \]
Where the word corresponding to $\sigma_{1,1}$ is 
\[T_1Y_1\cdots T_{k-1}Y_{k-1}T_k=[\alpha(y_1),y_1]_\alpha[y_1,\alpha(y_2)]_{\zeta^\dagger}\cdots [\alpha(y_{k-1}),y_{k-1}]_\alpha[y_{k-1},\alpha(y_{k})]_{\zeta^\dagger}[\alpha(y_k),y_k]_\alpha,\]
the word corresponding to $\sigma_{1,2}$ is
\[T_1'Y_1'\cdots T_{\ell-1}'Y_{\ell-1}'T_\ell'=[\alpha(z_1),z_1]_\alpha[z_1,\alpha(z_2)]_{(\zeta^\dagger)^{-1}}\cdots [\alpha(z_{\ell-1}),z_{\ell-1}]_\alpha[z_{\ell-1},\alpha(z_{\ell})]_{(\zeta^\dagger)^{-1}}[\alpha(z_\ell),z_\ell]_\alpha.\]
And edge letters $T_0=[\alpha(y_0),y_0]_\alpha, T_{\ell+1}=[\alpha(y_{\ell+1}),y_{\ell+1}]_\alpha$. Moreover, since $\alpha(y_{\ell+1})\prec \alpha(z_1)\prec z_\ell \prec y_k\prec \alpha(y_1)\prec y_0$, which implies that $Y_0, Y_k$ and $Y_\ell$ are both inverse step words as follows:
\[
\begin{cases}
   Y_0=[y_0,\alpha(y_1)]_{(\zeta^\dagger)^{-1}},\\
   Y_k=[y_k,z_\ell]_{(\zeta^\dagger)^{-1}}[z_\ell,\alpha(z_1)]_{(\zeta^\dagger)^{-1}},\\
   Y_\ell=[z_\ell,\alpha(z_1)]_{(\zeta^\dagger)^{-1}}[\alpha(z_1),\alpha(y_{\ell+1})]_{(\zeta^\dagger)^{-1}}.  
\end{cases}
\]
Applying $K$ to them, we get 
\[
\begin{cases}
   K(Y_0)=[\alpha(y_0),\alpha(y_1)]_{\zeta}T_1,\\
   K(Y_k)=[\alpha(y_k),z_\ell]_{\zeta}(T_\ell')^{-1} [\alpha(z_\ell),\alpha(z_1)]_{\zeta}T_1',\\
   K(Y_\ell)=[\alpha(z_\ell),\alpha(z_1)]_{\zeta}T_1' [z_1,\alpha(y_{\ell+1})]_{\zeta}T_{\ell+1}.
\end{cases}
\]
Similarly, applying $K$ to $T_1Y_1\cdots T_{k-1}Y_{k-1}T_k$ and $T_1'Y_1'\cdots T_{\ell-1}'Y_{\ell-1}T_\ell'$ respectively and doing reduction, we have
\[
\begin{cases}
    \mathscr K(T_1Y_1\cdots T_{k-1}Y_{k-1}T_k)=[y_1,y_2]_{\zeta^{-1}}\cdots [y_{k-1},y_k]_{\zeta^{-1}}T_k^{-1},
    \\
    \mathscr K(T_1'Y_1'\cdots T_{\ell-1}'Y_{\ell-1}'T_\ell')=(T_1')^{-1} [\alpha(z_1),\alpha(z_2)]_\zeta\cdots [\alpha(z_{\ell-1}),\alpha(z_\ell)]_\zeta.
\end{cases}
\]
Combining all things together, if we apply $K$ to the word $W_2$ and after reduction, we get
\[F_2=T_0^{-1} [\alpha(y_0),\alpha(y_1)]_{\zeta}T_1[y_1,y_2]_{\zeta^{-1}}\cdots [y_{k-1},y_k]_{\zeta^{-1}}T_k^{-1}[\alpha(y_k),z_\ell]_{\zeta}(T_\ell')^{-1}[\alpha(z_\ell),\alpha(z_1)]_{\zeta}\]
\[[\alpha(z_1),\alpha(z_2)]_\zeta\cdots [\alpha(z_{\ell-1}),\alpha(z_\ell)]_\zeta[\alpha(z_\ell),\alpha(z_1)]_{\zeta}T_1' [z_1,\alpha(y_{\ell+1})]_{\zeta}.\]
We see immediately that $\pi_{\zeta}(\alpha(z_l))=\pi_\zeta(\alpha(z_1))$ is an interior point of $\mathbb{S}$. Then the word $F_2$ and Lemma \ref{lem-dual-admissible-word-letter-bijections} implies that $(z_\ell\mathpunct{:}\alpha(z_\ell))(\alpha(z_1)\mathpunct{:}z_1)$ is a subarc of $\gamma$. But the step word between $(T_\ell')^{-1}=[z_\ell,\alpha(z_\ell)]_\alpha$ and $T_1'=[\alpha(z_1),z_1]_\alpha$ is 
\[[\alpha(z_\ell),\alpha(z_1)]_{\zeta}[\alpha(z_1),\alpha(z_2)]_\zeta\cdots [\alpha(z_{\ell-1}),\alpha(z_\ell)]_\zeta[\alpha(z_\ell),\alpha(z_1)]_{\zeta},\]
which indicates that $\gamma$ is not simple around the vertex $\pi_{\zeta}(\alpha(z_\ell))$. This is a contradiction, thus $\varepsilon_{1,2}=+1$.
\end{proof}

Let $\gamma$ be a loop of $\mathcal{M}$, and $\tilde\gamma$ a smooth loop of $\cal A$ associated to $\gamma$. 
We may write
$$
[\gamma] = [\gamma_1] + \cdots +[\gamma_n] \in H_1(\mathbb{S})
$$
where $\gamma_i$'s are simple loops of $\mathcal{M}$. Then
$$
[\gamma_1] + \cdots +[\gamma_n] = [\gamma_1^\dagger] + \cdots +[\gamma_n^\dagger] \in H_1(\mathbb{S})
$$
where $\gamma_i^\dagger$'s are associated simple loops of $\cal M^\dagger$.  
Denote by $\gamma^\dagger$ the  loop of $\mathcal{M}^\dagger$ such that 
$$
[\gamma^\dagger] = [\gamma_1^\dagger] + \cdots +[\gamma_n^\dagger] \in H_1(\mathbb{S}). 
$$
Let
$
\mathscr{L} = \{s_1, \dots, s_g, t_1, \dots, t_g \}
$
be a set of loops of $\mathcal{M}$ representating a symplectic basis of $H_1(\mathbb{S})$. Then by above corollary, 
$$
\mathscr{L}^\dagger = \{s_1^\dagger, \dots, s_g^\dagger, t_1^\dagger, \dots, t_g^\dagger \}
$$
is a set of loops of $\mathcal{M}^\dagger$ also representating a symplectic basis of $H_1(\mathbb{S})$. 

Although the winding number is not a well-defined function on  the first homology group $H_1(\mathbb{S})$, it is well-defined in the sense of modulo $2$. Thus if $w^c_\eta(b) \equiv 0 \pmod 2$ for every $b \in \mathsf{B}(\mathcal{A})$, then for $\gamma \in \mathscr{L}$, we have
$$
w^c_\eta(\tilde\gamma) \equiv w^c_\eta(\tilde\gamma_1) + \cdots + w^c_\eta(\tilde\gamma_n) \equiv
w^c_{\eta^\dagger}(\tilde\gamma_1^\dagger) + \cdots + w^c_{\eta^\dagger}(\tilde\gamma_n^\dagger) \equiv
w^c_{\eta^\dagger}(\tilde\gamma^\dagger) \pmod 2
$$
where $\tilde\gamma_i^\dagger$'s and $\tilde\gamma^\dagger$ are smooth loops associated to $\gamma_i^\dagger$'s and 
$\gamma^\dagger$ respectively. 

\begin{corollary} \label{cor-parity-dual}
$\mathsf{p}(\eta) = \mathsf{p}(\eta^\dagger)$.
\end{corollary}

\begin{proof}
Follows from the above discussion and Lemma \ref{lem-dual-generalized-boundary}, Lemma \ref{lem-winding-number-dual-gamma}(1).
\end{proof}

\begin{theorem} \label{thm-arf-koszul-dual}
A graded marked map and its graded Koszul dual are topologically equivalent. 
\end{theorem}

\begin{proof}
By Lemma \ref{lem-dual-generalized-boundary}, they have the same AG-invariants, and by Corollary \ref{cor-parity-dual}, they have the same parity. When $g \neq 1$, $\mathsf{p}(\eta) = 0$, and $w^c_\eta(b) \equiv 2 \pmod 4$ for all $b \in \mathsf{B}(\mathcal{A})$. 
For a loop $\gamma \in \mathscr{L}$, write 
$$
[\gamma] = [\gamma_1] + \cdots +[\gamma_n] \in H_1(\mathbb{S})
$$
where $\gamma_i$'s are simple loops of $\mathcal{M}$. 
Then by Lemma \ref{lem-winding-number-dual-gamma}(2), and  Corollary \ref{cor-dual-intersection-number} and Lemma \ref{lem-winding-gamma-dagger-and-its-simple}, we have
\begin{equation*}
\begin{aligned}
q_\eta(\gamma) \equiv& \sum_{i=1}^n q_\eta({\gamma_i}) + \sum_{1 \leq j < k \leq n} \langle \gamma_j, \gamma_k \rangle_{\mathcal{M}} 
\equiv \sum_{i=1}^n \left(\frac{1}{2}w^c_\eta(\tilde\gamma_i) + 1\right) + \sum_{1 \leq j < k \leq n} \langle \gamma_j^\dagger, \gamma_k^\dagger \rangle_{\mathcal{M}^\dagger} \\
\equiv &   \sum_{i=1}^n \left(\frac{1}{2}w^c_{\eta^\dagger}(\tilde\gamma^\dagger_i) + 1\right) + \sum_{1 \leq j < k \leq n} \langle \gamma_j^\dagger, \gamma_k^\dagger \rangle_{\mathcal{M}^\dagger} \\
\equiv &   \sum_{i=1}^n \left(\frac{1}{2}w^c_{\eta^\dagger}(\tilde\delta_i) + 1\right) + \sum_{1 \leq j < k \leq n} \langle \delta_j, \delta_k \rangle_{\mathcal{M}^\dagger} \\
\equiv&  q_{\eta^\dagger}(\gamma^\dagger)  \pmod 2
\end{aligned}
\end{equation*}
where $\delta_i$'s are the associated simple loops of $\gamma^\dagger_i$'s. Which implies that $\mathsf{Arf} (\eta) = \mathsf{Arf}(\eta^\dagger)$.

The case $g = 1$ follows from Lemma \ref{lem-winding-number-dual-gamma} and Lemma \ref{lem-winding-gamma-dagger-and-its-simple}.
\end{proof}

\begin{example}
   Let $\cal{A}$ be the graded marked map in Example \ref{Ex-Arf}. 
Since $$\zeta\alpha=(\hat 1,5,8,12,7,6,\hat {10},3,\hat 4,2,11,9),$$ we have $\zeta^\dagger=(\hat{6},7,12,8,5,1)(\hat{3},10)(\hat{9},11,2,4)$. 
Starting with the symplectic basis $\{s_1,t_1,s_2,t_2\}$ of $\mathbb{S}$, we can get  $\{s_1^\dagger,t_1^\dagger,s_2^\dagger,t_2^\dagger\}$ as follows.

At first, $s_1=(7\mathpunct{:}5)$, thus the letter form of $s_1$ is \[L_{s_1}=[7,5]_\alpha[5,6]_\zeta[6,7]_\zeta,\text{ and } \mathscr{R}(L_{s_1})=[7,6]_{(\zeta^\dagger)^{-1}}[6,12]_\alpha[12,7]_{(\zeta^\dagger)^{-1}}.\]
This gives rise $s_1^\dagger=(6\mathpunct{:}12)$ in $\cal{A}^\dagger$. Similarly, $t_1=(8\mathpunct{:}11)(12\mathpunct{:}6)$, thus the letter form of $t_1$ is \[L_{t_1}=[8,11]_\alpha[11,12]_\zeta[12,6]_\alpha[6,7]_\zeta[7,8]_\zeta,\text{ and } \mathscr{R}(L_{t_1})=[8,12]_{(\zeta^\dagger)^{-1}}[12,7]_{(\zeta^\dagger)^{-1}}[7,5]_\alpha[5,8]_{(\zeta^\dagger)^{-1}}.\]
This gives rise $t_1^\dagger=(7\mathpunct{:}5)$ in $\cal{A}^\dagger$. Applying the same argument to $s_2,t_2$, we obtain 
\[s_2^\dagger=(9\mathpunct{:}3)(10\mathpunct{:}2)(4\mathpunct{:}1)(5\mathpunct{:}7)(6\mathpunct{:}12)(7\mathpunct{:}5)(8\mathpunct{:}11),\]
\[t_2^\dagger=(11\mathpunct{:}8)(5\mathpunct{:}7)(12\mathpunct{:}6)(7\mathpunct{:}5)(1\mathpunct{:}4).\]
Furthermore, a direct calculation shows that 
\[w_\eta^c(s_i)=w_{\eta^\dagger}^c(s_i^\dagger),\, w_\eta^c(t_i)=w_{\eta^\dagger}^c(t_i^\dagger) \text{ for } i=1,2.\]
The reason for above equations is $w_\eta^c(b)=w_{\eta^\dagger}^c(b^\dagger)=-6 \equiv 2 \pmod 4.$

\end{example}

\section{Maximal chord diagrams} \label{sec-max-chord-dia}

\begin{definition}
We say a combinatorial map $\mathcal{M}=(D, \zeta, \alpha)$ is a {\it maximal chord diagram} if 
$$
\#(\cyc(\zeta)) = \#(\cyc(\zeta \alpha)) = 1.
$$ 
\end{definition}

For a maximal chord diagram $\mathcal{M} = (D, \zeta, \alpha)$ of degree $2n$, there are exactly one vertex $\vartheta$ and exactly one boundary component $b$, thus every oriented edge is a loop based at $\vartheta$, and the free group generated by oriented edges coincides with the group $C_{\vartheta}$. In particular, if $E = \{\tau_1, \dots, \tau_n \}$ is a set of distinct oriented edges (up to inverse), then
$$
\pi_1(\mathcal{M}) = \langle \tau_1, \dots, \tau_n \mid \gamma_b = e \rangle
$$
where $\gamma_b$ is a closed walk induced by $b$ which is a composition of loops in $E$ and their inverses. 
It follows that the first homology group $H_1(\mathcal{M})$ is the free abelian group generated by $E$. 

Let $\tau_i = (x\mathpunct{:}\alpha(x))$, $\tau_j = (y\mathpunct{:}\alpha(y)) \in E$ be two loops. 
We say the pair $(\tau_i, \tau_j)$ is {\it entangled} if there is a triple of positive integers $(n_1, n_2, n_3)$ where $1 \leq n_1 < n_2 < n_3 \leq 2n-1$ such that one of the following cases occurs. 
\begin{itemize}
\item[(a)] $\zeta^{n_1}(x) = y$, $\zeta^{n_2}(x) = \alpha(x)$ and $\zeta^{n_3}(x) = \alpha(y)$. In this case, $(\tau_i, \tau_j)$ is said to be {\it positive entangled}. 
\item[(b)] $\zeta^{n_1}(x) = \alpha(y)$, $\zeta^{n_2}(x) = \alpha(x)$ and $\zeta^{n_3}(x) = y$. In this case, $(\tau_i, \tau_j)$ is said to be {\it negative entangled}. 
\end{itemize}
The intersection form  
$$
\langle ? , ? \rangle: H_1(\mathcal{M}) \times H_1(\mathcal{M}) \to \mathbb{Z}
$$
has a simple description defined as 
$$
\langle \tau_i, \tau_j \rangle = 
\begin{cases} 
1 & \text{if } (\tau_i, \tau_j) \text{ is positive entangled} \\
-1 & \text{if } (\tau_i, \tau_j) \text{ is negative entangled} \\
0 & \text{otherwise}
\end{cases}.
$$

\begin{example}
Let 
$$
\mathcal{M} = (\{1, 2,\dots, 8 \}, (12\dots8), (13)(25)(47)(68)).
$$
Then $\zeta\alpha = (14875326)$, so that $\mathcal{M}$ is a maximal chord diagram. Then the following oriented edges 
$$
\tau_1 = (1\mathpunct{:} 3), \tau_2 = (2\mathpunct{:} 5), \tau_3 = (4\mathpunct{:} 7), \tau_4 = (6\mathpunct{:} 8). 
$$
generate $H_1(\mathcal{M})$.
By definition, we have
\begin{align*}
&\langle \tau_1, \tau_2 \rangle = \langle \tau_2, \tau_3 \rangle = \langle \tau_3, \tau_4 \rangle   
= 1, \\
&\langle \tau_1, \tau _3 \rangle = \langle \tau_1, \tau_4 \rangle = \langle \tau_2, \tau_4 \rangle = \langle \tau_i, \tau_i \rangle = 0 \text{ for } i = 1,2,3,4.  
\end{align*}
The intersection part of $\tau_1, \tau_2, \tau_3, \tau_4$ in $\widehat{\mathbb{S}_{|\mathcal{M}|}}$ is depicted in 
Figure \ref{fig-mcdarc4}.
\begin{figure}[H]
	\centering
\begin{tikzpicture}[scale=0.7]
    
\begin{scope}[decoration={markings,mark=at position 0.93 with {\arrow{>}}}]

\draw[green!70!black, thick, postaction={decorate}] (3,0) to[bend right=35] (-1.5,-3);
    \node[right] at (3,0) {{\color{green!70!black}$\tau_1$}};
 
\draw[thick, orange, postaction={decorate}] (0.5,3) to[bend right=10] (1.5,-3);
    \node[below] at (1.5,-3) {{\color{orange}$\tau_2$}};

\draw[blue, thick, postaction={decorate}] (-3,-1.5) to[bend right=20] (2.8,3);
    \node[left] at (-3,-1.5) {{\color{blue}$\tau_3$}};

\draw[red, thick, looseness=1.1, postaction={decorate}]  (-3,-2.8) to[bend right=30] (-0.1,3);
    \node[above] at (-0.2,3) {{\color{red}$\tau_4$}};

\draw[thin, dotted] (-3,3) to (3,3);
\draw[thin, dotted] (-3,3) to (-3,-3);
\draw[thin, dotted] (3,3) to (3,-3);
\draw[thin, dotted] (-3,-3) to (3,-3);

\end{scope}
\end{tikzpicture}
\caption{} 
\label{fig-mcdarc4}
\end{figure}
\end{example}


For simplicity, a fully-marked maximal chord diagram will be called a marked diagram. 

\begin{remark}
Let $A$ be a gentle algebra with finite global dimension, then $\mathsf{D}^b(A)$ has a full exceptional sequence if and only if 
the associated marked map $\mathcal{A}$ is not a marked diagram (see \cite{CS} and \cite{HWY})
\end{remark}

\begin{theorem}\label{Thm-MCD}
Let $\mathcal{A}$ and  $\mathcal{A}'$  be two marked diagrams,  $A = \gtl \mathcal{A}$ and $A' = \gtl \mathcal{A}'$ the associated gentle algebras. 
Then $\mathsf{D}^b(A)\cong \mathsf{D}^b(A')$ if and only if $\#(D) = \#(D')$.
\end{theorem}

\begin{proof}
Let $\cal{A}=(\mathcal{M} = (D,\zeta,\alpha),\iota)$ be a marked diagram. Take any oriented edge $(x\mathpunct{:}\alpha(x))$, we claim that $(x\mathpunct{:}\alpha(x))$ is a non-separating arc in $\widehat{\mathbb{S}_{\mathcal{M}}}$. Set
$\zeta=(y_1,\dots,y_r,x,y_{r+1},\dots,y_t,\alpha(x))$, then we have \[\zeta\alpha=(\alpha(y_r),x,y_1,\zeta\alpha(y_1),\dots,\alpha(y_t),\alpha(x),y_{r+1},\zeta\alpha(y_{r+1}),\dots).\]
By cutting along $\tau:=(x\mathpunct{:}\alpha(x))$ in $\cal{M}$, we obtain a new combinatorial map  $\mathcal{M}\dbackslash \tau=(D', \zeta', \alpha')$ as follows:
$D'=D\cup\{x',\alpha(x)'\}, \alpha'=\alpha(x',\alpha(x)'),$ and
$$\zeta '=(x',y_{r+1},\dots,y_t,\alpha(x)')(\alpha(x),y_1,\dots,y_r,x).$$
By a direct calculation we have 
\[\zeta'\alpha'=(\alpha(y_r),x,y_1,\zeta\alpha(y_1),\dots,\alpha(y_t),\alpha(x)',y_{r+1},\zeta\alpha(y_{r+1}),\dots)(\alpha(x))(x').\]
It is not hard to see that $G=\langle \zeta',\alpha'\rangle$ acts transitively on $D'$. Therefore the closed surface $\widehat{\mathbb{S}_{\mathcal{M}\dbackslash \tau}}$ is a connected surface.
Moreover, we have $2-2g(\cal{M})=2-\#(D)/2$. For the map $\mathcal{M}\dbackslash \tau$, we have 
\[2-2g(\mathcal{M}\dbackslash \tau)=2-(\#(D)/2+1)+3=4-\#(D)/2=2+(2-2g(\cal{M})).\] 
Hence $g(\mathcal{M}\dbackslash \tau)=g(\mathcal{M})-1$. 
Therefore, $(x\mathpunct{:}\alpha(x))$ is indeed a non-separating arc in $\widehat{\mathbb{S}_{\mathcal{M}}}$. Thus there is a symplectic basis $\mathscr{L}$ of the intersection form containing $\tau$. Since $w^c_\eta(\tau)=\pm 1$ which is an odd number, and $g(\cal{M})=\#(D)/4$, the result follows from Theorem \ref{Thm-LP}.
\end{proof}


\section{Appendix I: An algorithm to find a symplectic basis of the intersection form} \label{sec-appendix-algorithm}

\subsection{Operations on combinatorial maps}
In this subsection, we introduce three operations on combinatorial maps $\cal{M}$. A similar procedure can also be found in \cite[Section 2.1.2]{Laz14}.
\begin{definition}
 Let $\cal{M}=(D,\zeta,\alpha)$ be a combinatorial map, take any (unoriented) edge $(x, \alpha(x))\in \pi_\alpha(x)$ in $\mathcal{M}$, there are following two different operations on $\mathcal{M}$.
 \begin{itemize}
    \item [(i)] If $\pi_{\zeta\alpha}(x)\neq \pi_{\zeta\alpha}(\alpha(x))$, the {\it deletion} of $(x, \alpha(x))$ in $\mathcal{M} $ transforms $\cal{M}$ to a combinatorial map \[\mathcal{M}-(x,\alpha(x))=(D', \zeta', \alpha'),\] where
 $D'=D-\{x,\alpha(x)\}, \alpha'=\alpha|_{D'},$ and 
\[\begin{cases}
     \zeta'(y) = \zeta(y) \text{ for any } y \in D'- \{\zeta^{-1}(x),\zeta^{-1}\alpha(x)\},\\
    \zeta'(\zeta^{-1}(x)) = \zeta(x),\\
    \zeta'(\zeta^{-1}\alpha(x)) = \zeta\alpha(x).
\end{cases}\]
The corresponding local transformation of the ribbon graph is illustrated below, while the rest of the graph remains unchanged.
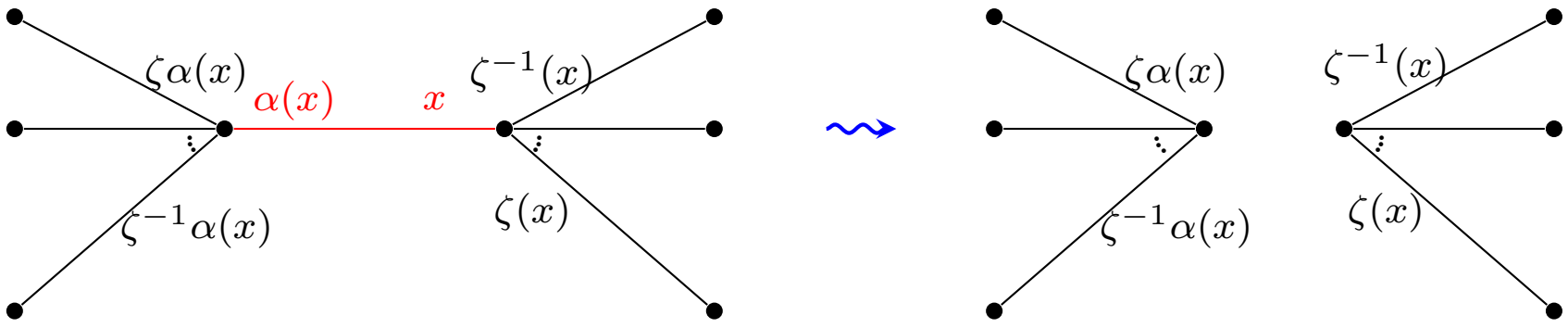
\vspace{0.5cm}
\begin{center}
\begin{tikzpicture}[>=stealth,scale=1,
  every node/.style={circle,fill=black,inner sep=1.2pt}
]
\begin{scope}[shift={(-2,1.5)}]
  \node (kL) at (-1,0) {};
  \node (aL) at (-2.5,0.8) {};
  \node (bL) at (-2.5,0) {};
  \node (cL) at (-2.5,-1.3) {};
  \node (KL) at (1,0) {};
  \node (AL) at (2.5,0.8) {};
  \node (BL) at (2.5,0) {};
  \node (CL) at (2.5,-1.3) {};
  
  \draw[red] (kL) -- (KL);
  \draw (aL) -- (kL);
  \draw (bL) -- (kL);
  \draw (cL) -- (kL);
  \draw (AL) -- (KL);
  \draw (BL) -- (KL);
  \draw (CL) -- (KL);

\node[draw=none, fill=none, inner sep=0pt, font=\scriptsize, overlay] at (-173:3.2em) {.};
\node[draw=none, fill=none, inner sep=0pt, font=\scriptsize, overlay] at (-175:3.25em) {.};
\node[draw=none, fill=none, inner sep=0pt, font=\scriptsize, overlay] at (-177:3.25em) {.};

\node[draw=none, fill=none, inner sep=0pt, font=\scriptsize, overlay] at (-7:3.2em) {.};
\node[draw=none, fill=none, inner sep=0pt, font=\scriptsize, overlay] at (-5:3.25em) {.};
\node[draw=none, fill=none, inner sep=0pt, font=\scriptsize, overlay] at (-3:3.25em) {.};

\node[draw=none,red, fill=none, inner sep=0pt] at (-0.5,0.2) {\scriptsize $\alpha(x)$};
\node[draw=none,red, fill=none, inner sep=0pt] at (0.5,0.2) {\scriptsize $x$};
\node[draw=none, fill=none, inner sep=0pt] at (-1.2,0.4) {\scriptsize $\zeta\alpha(x)$};
\node[draw=none, fill=none, inner sep=0pt] at (1.2,0.4) {\scriptsize $\zeta^{-1}(x)$};
\node[draw=none, fill=none, inner sep=0pt] at (-1.2,-0.7) {\scriptsize $\zeta^{-1}\alpha(x)$};
\node[draw=none, fill=none, inner sep=0pt] at (1.2,-0.6) {\scriptsize $\zeta(x)$};
\end{scope}

\begin{scope}[shift={(4,1.5)}]
  \node (kR) at (0,0) {};
  \node (aR) at (-1.5,0.8) {};
  \node (bR) at (-1.5,0) {};
  \node (cR) at (-1.5,-1.3) {};
  \node (KR) at (1,0) {};
  \node (AR) at (2.5,0.8) {};
  \node (BR) at (2.5,0) {};
  \node (CR) at (2.5,-1.3) {};

  \draw (kR) -- (aR);
  \draw (kR) -- (bR);
  \draw (kR) -- (cR);
  \draw (KR) -- (AR);
  \draw (KR) -- (BR);
  \draw (KR) -- (CR);

\node[draw=none, fill=none, inner sep=0pt, font=\scriptsize, overlay] at (-152:0.85em) {.};
\node[draw=none, fill=none, inner sep=0pt, font=\scriptsize, overlay] at (-160:0.9em) {.};
\node[draw=none, fill=none, inner sep=0pt, font=\scriptsize, overlay] at (-168:0.9em) {.};

\node[draw=none, fill=none, inner sep=0pt, font=\scriptsize, overlay] at (-7:3.25em) {.};
\node[draw=none, fill=none, inner sep=0pt, font=\scriptsize, overlay] at (-5:3.3em) {.};
\node[draw=none, fill=none, inner sep=0pt, font=\scriptsize, overlay] at (-3:3.3em) {.};

\node[draw=none, fill=none, inner sep=0pt] at (-0.2,0.4) {\scriptsize $\zeta\alpha(x)$};
\node[draw=none, fill=none, inner sep=0pt] at (1.3,0.45) {\scriptsize $\zeta^{-1}(x)$};
\node[draw=none, fill=none, inner sep=0pt] at (-0.2,-0.7) {\scriptsize $\zeta^{-1}\alpha(x)$};
\node[draw=none, fill=none, inner sep=0pt] at (1.3,-0.6) {\scriptsize $\zeta(x)$};

\end{scope}

\draw[->, blue, thick, decorate, decoration={snake, amplitude=0.3mm, segment length=2mm}]
  (1.3,1.5) -- (1.8,1.5);

\end{tikzpicture}
\end{center}

\item[(ii)] If $\pi_\zeta(x)\neq \pi_\zeta(\alpha(x))$, the {\it contraction} of $(x, \alpha(x))$ in $\mathcal{M} $ transforms $\cal{M}$ to a combinatorial map \[\mathcal{M}/(x,\alpha(x))=(D', \zeta', \alpha'),\] where
 $D'=D-\{x,\alpha(x)\}, \alpha'=\alpha|_{D'},$ and
\[
\begin{cases}
  \zeta'(y) = \zeta(y) \text{ for any } y \in D'- \{\zeta^{-1}(x),\zeta^{-1}\alpha(x)\},\\
  \zeta'(\zeta^{-1}(x)) = \zeta\alpha (x),\\
\zeta'(\zeta^{-1}\alpha(x)) = \zeta(x).
\end{cases}
\]
The corresponding local transformation of the ribbon graph is illustrated below, while the rest of the graph remains unchanged.
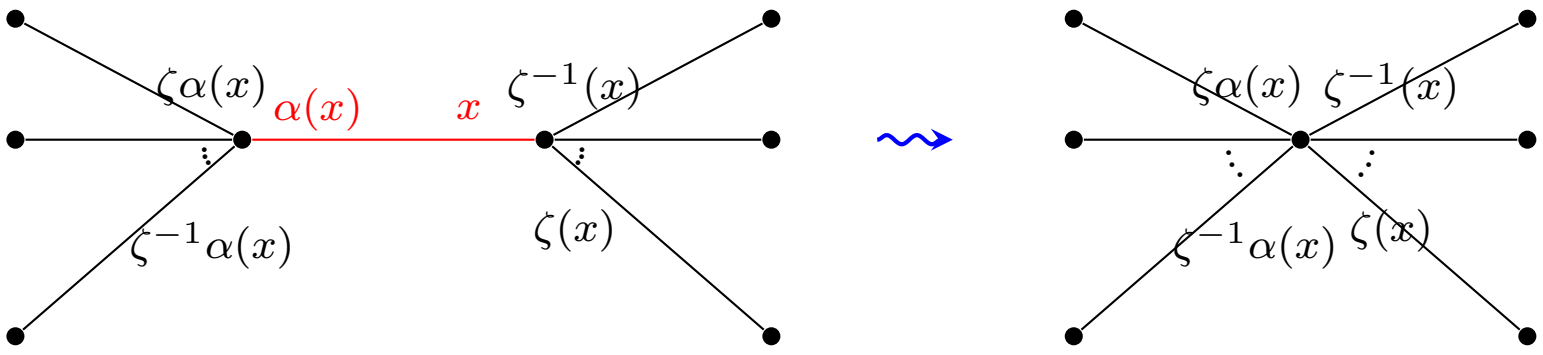
\vspace{0.5cm}
\begin{center}
\begin{tikzpicture}[>=stealth,scale=1,
  every node/.style={circle,fill=black,inner sep=1.2pt}
]
\begin{scope}[shift={(-2,1.5)}]
  \node (kL) at (-1,0) {};
  \node (aL) at (-2.5,0.8) {};
  \node (bL) at (-2.5,0) {};
  \node (cL) at (-2.5,-1.3) {};
  \node (KL) at (1,0) {};
  \node (AL) at (2.5,0.8) {};
  \node (BL) at (2.5,0) {};
  \node (CL) at (2.5,-1.3) {};
  
  \draw[red] (kL) -- (KL);
  \draw (aL) -- (kL);
  \draw (bL) -- (kL);
  \draw (cL) -- (kL);
  \draw (AL) -- (KL);
  \draw (BL) -- (KL);
  \draw (CL) -- (KL);

\node[draw=none, fill=none, inner sep=0pt, font=\scriptsize, overlay] at (-173:3.2em) {.};
\node[draw=none, fill=none, inner sep=0pt, font=\scriptsize, overlay] at (-175:3.25em) {.};
\node[draw=none, fill=none, inner sep=0pt, font=\scriptsize, overlay] at (-177:3.25em) {.};

\node[draw=none, fill=none, inner sep=0pt, font=\scriptsize, overlay] at (-7:3.2em) {.};
\node[draw=none, fill=none, inner sep=0pt, font=\scriptsize, overlay] at (-5:3.25em) {.};
\node[draw=none, fill=none, inner sep=0pt, font=\scriptsize, overlay] at (-3:3.25em) {.};

\node[draw=none, red, fill=none, inner sep=0pt] at (-0.5,0.2) {\scriptsize $\alpha(x)$};
\node[draw=none, red,  fill=none, inner sep=0pt] at (0.5,0.2) {\scriptsize $x$};
\node[draw=none, fill=none, inner sep=0pt] at (-1.2,0.35) {\scriptsize $\zeta\alpha(x)$};
\node[draw=none, fill=none, inner sep=0pt] at (1.2,0.35) {\scriptsize $\zeta^{-1}(x)$};
\node[draw=none, fill=none, inner sep=0pt] at (-1.2,-0.7) {\scriptsize $\zeta^{-1}\alpha(x)$};
\node[draw=none, fill=none, inner sep=0pt] at (1.2,-0.6) {\scriptsize $\zeta(x)$};
\end{scope}

\begin{scope}[shift={(4,1.5)}]
  \node (kR) at (0,0) {};
  \node (aR) at (-1.5,0.8) {};
  \node (bR) at (-1.5,0) {};
  \node (cR) at (-1.5,-1.3) {};
  \node (AR) at (1.5,0.8) {};
  \node (BR) at (1.5,0) {};
  \node (CR) at (1.5,-1.3) {};

  \draw (kR) -- (aR);
  \draw (kR) -- (bR);
  \draw (kR) -- (cR);
  \draw (kR) -- (AR);
  \draw (kR) -- (BR);
  \draw (kR) -- (CR);

\node[draw=none, fill=none, inner sep=0pt, font=\scriptsize, overlay] at (-150:1.2em) {.};
\node[draw=none, fill=none, inner sep=0pt, font=\scriptsize, overlay] at (-160:1.25em) {.};
\node[draw=none, fill=none, inner sep=0pt, font=\scriptsize, overlay] at (-170:1.25em) {.};

\node[draw=none, fill=none, inner sep=0pt, font=\scriptsize, overlay] at (-30:1.2em) {.};
\node[draw=none, fill=none, inner sep=0pt, font=\scriptsize, overlay] at (-20:1.25em) {.};
\node[draw=none, fill=none, inner sep=0pt, font=\scriptsize, overlay] at (-10:1.25em) {.};

\node[draw=none, fill=none, inner sep=0pt] at (-0.35,0.35) {\scriptsize $\zeta\alpha(x)$};
\node[draw=none, fill=none, inner sep=0pt] at (0.6,0.35) {\scriptsize $\zeta^{-1}(x)$};
\node[draw=none, fill=none, inner sep=0pt] at (-0.3,-0.7) {\scriptsize $\zeta^{-1}\alpha(x)$};
\node[draw=none, fill=none, inner sep=0pt] at (0.6,-0.6) {\scriptsize $\zeta(x)$};

\end{scope}

\draw[->, blue, thick, decorate, decoration={snake, amplitude=0.3mm, segment length=2mm}]
  (1.2,1.5) -- (1.7,1.5);
\end{tikzpicture}
\end{center}
 \end{itemize}
\end{definition}

\begin{remark}
    The two operations defined above are all performed on a single edge, but we can also perform the same operation on a set of edges. We only need to operate on one edge at a time and then summarize step by step.
 \end{remark}

\begin{lemma}\label{lem-contract}
Let $\mathcal{M}=(D, \zeta, \alpha)$ be a combinatorial map.
\begin{itemize}
    \item[(i)] Let $x\in D$ be a dart such that
$\pi_{\zeta\alpha}(x)\neq \pi_{\zeta\alpha}(\alpha(x))$. Write 
$\mathcal{M}-(x,\alpha(x))=(D', \zeta', \alpha')$, then 
\[\#\cyc(\zeta')=\#\cyc(\zeta),\quad \#\cyc(\zeta'\alpha')=\#\cyc(\zeta\alpha)-1.\]
In particular, $g(\mathcal{M}-(x,\alpha(x)))=g(\cal{M})$.
\item[(ii)] Let $x\in D$ be a dart such that
$\pi_{\zeta}(x)\neq \pi_{\zeta}(\alpha(x))$. Write
$\mathcal{M}/(x,\alpha(x))=(D', \zeta', \alpha')$, then 
\[\#\cyc(\zeta')=\#\cyc(\zeta)-1,\quad \#\cyc(\zeta'\alpha')=\#\cyc(\zeta\alpha).\]
In particular, $g(\mathcal{M}/(x,\alpha(x)))=g(\cal{M}).$
\end{itemize}
\end{lemma}
\begin{proof}
    (i) By the definition of $\mathcal{M}-(x,\alpha(x))=(D',\zeta',\alpha')$, we see that $\#\cyc(\zeta')=\#\cyc(\zeta)$ immediately. More precisely, except for we delete $x,\alpha(x)$ from $D$,
    the only difference between $\zeta$ and $\zeta'$ are the images over $\zeta^{-1}(x)$ and $\zeta^{-1}\alpha(x)$. Since 
    \[\zeta(x)=\zeta '(\zeta^{-1}(x))=\zeta '\alpha '((\zeta \alpha )^{-1}(x)), \text{ and}\]
    \[\zeta \alpha(x)=\zeta '(\zeta ^{-1}\alpha (x))=\zeta' \alpha'((\zeta \alpha)^{-1}(\alpha(x))).\]
    Thus the deletion of $(x,\alpha(x))$ in $\cal{M}$ will turn the following two cycles in $\cyc(\zeta\alpha)$:
    \[(x,\zeta \alpha(x),\dots,(\zeta \alpha )^{-1}(x)) \text{ and } (\alpha (x),\zeta (x),\dots,(\zeta \alpha)^{-1}(\alpha(x)) )\]
    to the cycle: $$(\zeta \alpha(x),\dots,(\zeta \alpha )^{-1}(x), \zeta (x),\dots,(\zeta \alpha)^{-1}(\alpha(x)) )\in \cyc(\zeta'\alpha').$$ And other cycles in $\cyc(\zeta'\alpha')$ are as the same as cycles in $\cyc(\zeta\alpha)$. Therefore $\#\cyc(\zeta '\alpha ')=\#\cyc(\zeta \alpha)-1.$
    
(ii) The proof is similar to (i). While now since
$\zeta'(\zeta^{-1}(x)) = \zeta\alpha (x)$ and $
\zeta'(\zeta^{-1}(\alpha(x)) = \zeta(x),$
the contraction of $(x,\alpha(x))$ in $\cal{M}$ will turn the two cycles in $\cyc(\zeta)$:
    \[(x,\zeta(x),\dots,\zeta^{-1}(x)) \text{ and } (\alpha (x),\zeta\alpha (x),\dots,\zeta^{-1}\alpha(x))\]
    to the cycle: $$(\zeta(x),\dots,\zeta^{-1}(x), \zeta\alpha (x),\dots,\zeta^{-1}\alpha(x))\in\cyc(\zeta'),$$ and the others remain unchanged. Therefore $\#\cyc(\zeta')=\#\cyc(\zeta)-1$. 
    
\end{proof}

 \begin{lemma}\label{lem-commute}
   Let $\mathcal{M}=(D, \zeta, \alpha)$ be a combinatorial map, $(x,\alpha(x))$ be an edge.
   \begin{itemize}
       \item[(1)] If $\pi_{\zeta}(x)\neq \pi_{\zeta}(\alpha(x))$, then the left diagram commutes, i.e.~we have \[\mathcal{M}^*-(x,\alpha(x))=(\mathcal{M}/(x,\alpha(x)))^*,\]
       \item[(2)] If $\pi_{\zeta\alpha}(x)\neq \pi_{\zeta\alpha}(\alpha(x))$, then the right diagram commutes, i.e.~we have \[(\mathcal{M}-(x,\alpha(x))^*=\mathcal{M}^*/(x,\alpha(x)).\]
   \end{itemize}
\begin{equation*}
 \begin{tikzcd}
\cal{M} \arrow[d] \arrow[r,"(-)^*"] & \cal{M}^* \arrow[d] \\
\cal{M}/(x,\alpha(x)) \arrow[r,"(-)^*"]           & \cal{M}^*-(x,\alpha(x))          
\end{tikzcd}   
\qquad
 \begin{tikzcd}
\cal{M} \arrow[d] \arrow[r,"(-)^*"] & \cal{M}^* \arrow[d] \\
\cal{M}-(x,\alpha(x)) \arrow[r,"(-)^*"]           & \cal{M}^*/(x,\alpha(x))          
\end{tikzcd}
\end{equation*}
 \end{lemma}
 \begin{proof}
  The proofs of the two commute diagrams are similar, here we only prove the first one.
  Let $(x, \alpha(x))$ be an edge such that $\pi_{\zeta}(x)\neq \pi_{\zeta}(\alpha(x))$. Firstly, take its dual combinatorial map $\mathcal{M} ^{*}=(D,\alpha\zeta,\alpha)$, the condition  $\alpha(\pi_{\zeta}(\alpha(x)))=\pi_{\alpha\zeta\alpha}(x)\neq \pi_{\alpha\zeta\alpha}(\alpha(x))=\alpha(\pi_{\zeta}(x))$ holds implies that we can consider the deletion of  $(x, \alpha(x))$ in $\mathcal{M} ^{*}$. Set $\mathcal{M}^{*}-(x,\alpha(x))=(D', \zeta', \alpha')$, by definition we have $D'=D-\{x,\alpha(x)\}, \alpha'=\alpha|_{D'},$ and 
 $$\zeta'(y) = \alpha\zeta (y) \text{ if } y \in D'- \{(\alpha\zeta) ^{-1}(x),(\alpha\zeta)^{-1}(\alpha(x))=\zeta^{-1}(x)\},$$
$$\zeta'((\alpha\zeta) ^{-1}(x)) = \alpha\zeta (x),
\zeta'(\zeta ^{-1}(x)) = \alpha\zeta (\alpha(x))=\alpha\zeta\alpha (x).$$

On the other hand, we consider contract $(x, \alpha(x))$ from $\mathcal{M}$. By the definition we have $\mathcal{M}/(x,\alpha(x))=(D',\zeta '', \alpha ')$ where
\[\zeta''(y) = \zeta(y) \text{ if } y \in D'- \{\zeta^{-1}(x),\zeta^{-1}(\alpha(x))\},\]
\[\zeta''(\zeta^{-1}(x)) = \zeta\alpha (x),
\zeta''(\zeta^{-1}(\alpha(x))) = \zeta(x).\]
 Then $(\mathcal{M}/(x,\alpha(x)))^{*}=(D',\alpha'\zeta'',\alpha '):=(D',\zeta _1, \alpha ')$. 
 To prove the lemma, we only need to show that $\zeta_1=\zeta'$. For any $y \in D'- \{(\alpha\zeta) ^{-1}(x), \zeta^{-1}(x)\}$, we have $\zeta_1(y)=\alpha'\zeta''(y)=\alpha'\zeta(y)=\alpha\zeta(y)=\zeta'(y),$ and 
 \[\zeta_1((\alpha\zeta)^{-1}(x))=\alpha'\zeta''((\alpha\zeta)^{-1}(x))=\alpha'\zeta(x)=\alpha\zeta(x)=\zeta'((\alpha\zeta)^{-1}(x)),\]
 \[\zeta_1(\zeta^{-1}(x))=\alpha'\zeta''(\zeta^{-1}(x))=\alpha'\zeta\alpha(x)=\alpha\zeta\alpha(x)=\zeta'(\zeta^{-1}(x)).\]
 Hence $\mathcal{M}^*-(x,\alpha(x))=(\mathcal{M}/(x,\alpha(x)))^*$.
 \end{proof}

\begin{definition}
Let $\mathcal{M}=(D, \zeta, \alpha)$ be a combinatorial map. Suppose $\gamma=\tau_1\cdots \tau_n$ is a closed arc that passes through each vertex of $\mathcal{M}$ at most once, where $\tau_i=(x_i \mathpunct{:} \alpha(x_i))$.
Then {\it cutting} along $\gamma$ in $\mathcal{M}$ yields a ribbon graph (possibly disconnected, i.e., a disjoint union of several connected ribbon graphs)
$$\mathcal{M}\dbackslash \gamma =(D', \zeta', \alpha'),$$
where
\[D'=D\cup\{x_i',\alpha(x_i)'\mid i=1,\dots,n\}, \quad\alpha'=\alpha(x_1',\alpha(x_1)')\cdots (x_n',\alpha(x_n)').\]
The permutation $\zeta'$ is defined as follows: for any $y\in D$,
\begin{itemize}
\item[(1)] If $x_i,\alpha(x_i)\notin \pi_\zeta(y)$ for any $i=1,\dots,n$, then $\pi_{\zeta'}(y):=\pi_\zeta(y)$,
\item[(2)] If there exists $x_i\in \pi_\zeta(y)$, then $\alpha(x_{i-1})\in \pi_\zeta(y)$, where $\bar i\in \mathbb{Z}/ n\mathbb{Z}$. Write
$$\pi_\zeta(y)=(y,y_1,\dots,y_r,x_i,y_{r+1},\dots,y_t,\alpha(x_{i-1})).$$
Then this cycle splits into the following product of two disjoint cycles in $\zeta'$:
\[(\alpha(x_{i-1}), y,y_1,\dots,y_r,x_i)(x_i',y_{r+1},\dots,y_t,\alpha(x_{i-1})').\]
\end{itemize}
\end{definition}

\begin{remark}
    Note that in the above definition, the ribbon graph $\mathcal{M}\dbackslash \gamma$
may be disconnected, in which case it fails to satisfy the condition (2) in the definition of a combinatorial map.
Nevertheless, for convenience, we continue to use the
terminology and notation of combinatorial maps and write $\mathcal{M}\dbackslash \gamma$ as above, even though it may not be a combinatorial map.
\end{remark}

\subsection{Symplectic basis}

Let $\mathcal{M}$ be a marked map with genus $g = g(\mathcal{M}) \geq 1$. In this subsection, we will give an algorithm to find a set of loops $\{s_1,\dots,s_g,t_1,\dots,t_g\}$ representing
a symplectic basis 
of  the intersection form
$$
\langle ?,?\rangle_\cal{M} : H_1(\mathcal{M}) \times H_1(\mathcal{M}) \to \mathbb{Z}.
$$
Which means we have 
$$
\pi_1({\mathcal{M}}, \vartheta)=\langle s_1,t_1,\dots,s_g,t_g \mid s_1t_1s_1^{-1}t_1^{-1}\cdots s_gt_gs_g^{-1}t_g^{-1} \rangle,
$$ 
where $\vartheta \in \cyc(\zeta)$ is a base point. Since there is only one relation in the free group, we call $t_i$ the partner of $s_i$ for each $1\leq i\leq g$. It is well-known that $s_i,t_i$ are non-separating arcs in the closed surface $\widehat{\mathbb{S}_{\mathcal{M}}}$ for $1\leq i\leq g$. Thus, we may start by choosing any non-separating arc in $\widehat{\mathbb{S}_{\mathcal{M}}}$.

In developing our algorithm, we drew in part on a note by J.~Winspeare~\cite{W}, which brings together results from several earlier works. Winspeare also implemented a related algorithm for  gentle algebras
in the GAP package QPA. Our algorithm incorporates some further refinements and does not require the algebra to be finite-dimensional.

Recall that a spanning tree of graph $\Gamma$ is a connected subgraph $T$ which is a tree such that each vertex of $\Gamma$ is contained in $T$. 
Since $\cal{M}$ is essentially a ribbon graph, we can talk about spanning tree $T$ of $\cal{M}$, which is a set of  unoriented edges of $\cal{M}$ and satisfies the condition we mentioned above. 
The following lemma gives an alternative criterion, in terms of $\zeta$
 and $\alpha$
, for deciding whether $T$
 is a spanning tree of $\cal{M}$.

 \begin{lemma}\label{spanning tree}
    Let $\mathcal{M}=(D, \zeta, \alpha)$ be a combinatorial map with $\#\cyc(\zeta)=s$. Assume  
    $x_1,\dots,x_{s-1}$ are distinct darts such that $\pi_\zeta(x_i)\neq\pi_\zeta(\alpha(x_i))$ for $1\leq i \leq s-1$. 
    Then
    $$T=\{(x_i,\alpha(x_i)) \mid i=1,\dots,s-1\}$$ is a spanning tree of $\mathcal{M}$ if and only if the following two conditions hold. 
\begin{itemize}
    \item[(1)] The group $G = \langle \zeta, \alpha \rangle$ acts transitively on $\{x_i,\alpha(x_i) \mid i=1,\dots,s-1\}$, and
    \item[(2)] $\{\pi_\zeta(x_i), \pi_\zeta(\alpha(x_i)) \mid i=1,\dots, s-1\}=\cyc(\zeta).$
\end{itemize}
 \end{lemma}
 \begin{proof}
    It follows from the fact that a connected graph with $s$ vertices is a tree if and only if it has $s-1$ edges.
 \end{proof}

Let $T$ be a spanning tree of $\cal{M}$. For any darts $x,y\in D$, denoted by $T[\pi_\zeta(x),\pi_\zeta(y)]$ the shortest arc in $T$ starting from the vertex $\pi_\zeta(x)$ and ending at the vertex $\pi_\zeta(y)$
\[T[\pi_\zeta(x),\pi_\zeta(y)]=(x_1\mathpunct{:} \alpha(x_1))\cdots(x_\ell \mathpunct{:}\alpha(x_\ell)),\]  
where $(x_i,\alpha(x_i))\in T$ for $1\leq i \leq \ell$, $\pi_\zeta(x_1)=\pi_\zeta(x),$ and $\pi_\zeta(\alpha(x_\ell))=\pi_\zeta(y)$. By the definition of spanning tree, $T[\pi_\zeta(x),\pi_\zeta(y)]$ exists and is unique. Moreover,
any oriented edge  $\tau=(x \mathpunct{:}\alpha(x))$ of $\cal{M}$ uniquely determines a closed arc based at $\vartheta \in \cyc(\zeta)$
 \[T[\vartheta, (x\mathpunct{:}\alpha(x))]:=T[\vartheta,s(\tau)](x \mathpunct{:}\alpha(x)) T[t(\tau),\vartheta].\]

For any closed arc $\gamma$ that passes through each vertex of $\mathcal{M}$ at most once, since cutting along $\gamma$ in $\cal{M}$ is as the same as the operation cut $\widehat{\mathbb{S}_{\mathcal{M}}}$ along $\gamma$ in $\widehat{\mathbb{S}_{\mathcal{M}}}$, thus $\gamma$ is a non-separating arc in $\widehat{\mathbb{S}_{\mathcal{M}}}$ if $\cal{M}\dbackslash{\gamma}=(D',\zeta',\alpha')$ is indeed a combinatorial map, that is, it satisfies $G=\langle \zeta',\alpha'\rangle$ acts transitively on $D'$. 

Suppose $T=\{(x_i,\alpha(x_i)) \mid i=1,\dots,s-1\}$ is a spanning tree of $\cal{M}$ where $\#\cyc(\zeta)=s$. By the derived characterization in Lemma \ref{spanning tree}, we can 
contract edges of $T$ in $\cal{M}$ one by one to get a new combinatorial map ${\cal{M}}/T$. And Lemma \ref{lem-contract} implies that ${\cal{M}}/T$ has exactly one vertex. Furthermore, 
consider the dual combinatorial map $({\cal{M}}/T)^*$, which therefore has only one boundary component. 
Let $T'$ be a spanning tree of $({\cal{M}}/T)^*$. Contracting $T'$ in $({\cal{M}}/T)^*$ yields the combinatorial map $({\cal{M}}/T)^*/T'$, which again has only one vertex. That means $({\cal{M}}/T)^*/T'$ is a maximal chord diagram. By Lemma \ref{lem-commute} we get 
\[({\cal{M}}/T)^*/T'=({\cal{M}}/T-T')^*.\]
It follows that the combinatorial map ${\cal{M}}':={\cal{M}}/T-T'$ is also a maximal chord diagram.

From the proof of Theorem \ref{Thm-MCD} we know that any edge $(x\mathpunct{:}\alpha(x))$ is a non-separating arc in ${\cal{M}}'$. It is obviously that ${\cal{M}}'$ is a subgraph of ${\cal{M}}/T$ as graphs, thus $(x\mathpunct{:}\alpha(x))$ is a closed arc in ${\cal{M}}/T$. Hence for any base point $\vartheta\in \cyc(\zeta)$, we have $T[\vartheta, (x\mathpunct{:}\alpha(x))]$ is a reduced closed arc in $\cal{M}$. Moreover, it is a non-separating arc in $\widehat{\mathbb{S}_{\mathcal{M}}}$.  

To find the partner $t_1$ of $s_1$, at first we need to cutting along $s_1$ in $\cal{M}$ to get $\cal{M}\dbackslash{s_1}$. There are two vertices $\vartheta'$ and $\vartheta''$ in $\cal{M}\dbackslash{s_1}$ which correspond to the base point $\vartheta$ in $\cal{M}$. Suppose that $\gamma'$ is the shortest arc connecting $\vartheta'$ and $\vartheta''$ in $\cal{M}\dbackslash{s_1}$. 
Then there exists an arc $\gamma$ in $\mathcal{M}$ such that
$\gamma$ and $\gamma'$ correspond to each other under the operation of cutting along $s_1$.
This is exactly $t_1=\gamma$ we were looking for. Again we cutting along $\gamma'$ in $\cal{M}\dbackslash{s_1}$, the new map has a genus that is strictly one level smaller than the original map $\cal{M}$. If the genus of the new map becomes zero at this stage, then we have obtained
the desired symplectic basis. Otherwise, we continue the same inductive
procedure to construct $s_2, t_2$, and so on, until the entire symplectic
basis is obtained. The following is a summary of the algorithm:
\begin{itemize}
    \item[(1)] Find a spanning tree $T$ of $\mathcal{M}$, then contract $T$ in $\mathcal{M}$ to get a new combinatorial map $\mathcal{M}/T$.
    \item[(2)] Find a spanning tree $T'$ of $(\mathcal{M}/T)^*$, then delete $T'$ in $\mathcal{M}/T$ to get a new combinatorial map ${\cal{M}'}:={\cal{M}}/T-T'$. 
    \item[(3)] Take any edge $(x\mathpunct{:}\alpha(x))$ from $\mathcal{M}'$, combine with $T$ we find a non-separating arc $s_1:=T[\vartheta, (x\mathpunct{:}\alpha(x))]$. 
    \item[(4)] Cutting along $s_1$ in $\mathcal{M}$ to get a new combinatorial map $\cal{M}\dbackslash{s_1}$, let $\gamma'$ be the shortest arc in $\cal{M}\dbackslash{s_1}$ which connects the two separated vertices $\vartheta'$ and $\vartheta''$, choose $t_1=\gamma$ in $\cal{M}$ corresponding to $\gamma'$.
    \item[(5)] Cutting along $\gamma'$ in $\cal{M}\dbackslash{s_1}$ again, then calculate the genus of the new combinatorial map. If the genus is greater than 1, we repeat the action (1) again, otherwise we get two non-separating arcs $s_1,t_1$. 
\end{itemize}

\begin{example}
    Let $\mathcal{M}=(D, \zeta, \alpha)$ be a combinatorial map, where 
    \[\cal{M}=(\{1,\dots,12\}, (1,2,3)(4,5,6,7,8,9)(10,11,12),(1,4)(2,9)(3,10)(5,7)(6,12)(8,11)).\]
    It is easy to see that the closed surface  $\widehat{\mathbb{S}_{\mathcal{M}}}$ corresponds $\mathcal{M}$ has genus $1$. 
    To construct a symplectic basis $\{s_1,t_1\}$ of  $\widehat{\mathbb{S}_{\mathcal{M}}}$, we first choose a spanning tree $T=\{(1,4),(8,11)\}$ of $\mathcal{M}$. Contracting $T$ in $\mathcal{M}$ we get $\mathcal{M}/T=(D', \zeta', \alpha' )$ where 
    \[\zeta'=(9,2,3,5,6,7,12,10), \ \alpha'=(2,9)(3,10)(5,7)(6,12), \text{ and } \]
    \[\alpha'\zeta'=(9)(2,10)(3,7,6,5,12).\]
    We may therefore choose
$T'=\{(2,9),(3,10)\}$
as a spanning tree of $(\mathcal{M}/T)^*$. Deleting $T'$ in $\mathcal{M}/T$ we get the maximal chord diagram $\mathcal{M}/T-T'=(D'',\zeta '',\alpha '')$ where
    \[\zeta''=(5,6,7,12),\ \alpha''=(5,7)(6,12). \]
Now choose the edge $(6\mathpunct{:}12)$ and take $
\vartheta=\pi_\zeta(6)
$
as the base point of $\mathcal{M}$. Combining this edge with $T$, we obtain the first non-separating arc
\[
s_1
=
T[\vartheta,(6\mathpunct{:}12)]
=
(6\mathpunct{:}12)(11\mathpunct{:}8).
\]

Cutting along $s_1$ in $\mathcal{M}$ gives
$
\mathcal{M}_1
:=
\mathcal{M}\dbackslash s_1
=
(D_1,\zeta_1,\alpha_1),$
where
$$
D_1
=
D\cup\{6',12',11',8'\},\, 
\alpha_1
=
\alpha(6',12')(11',8'),$$
\[
\zeta_1
=
(1,2,3)(6',7,8)(8',9,4,5,6)(11,12')(12,10,11').
\]
The two vertices $
\pi_{\zeta_1}(6)$ and $
\pi_{\zeta_1}(6')$
of $\mathcal{M}_1$ are the two copies of the original base point
$\vartheta$ created by cutting along $s_1$.
In $\mathcal{M}_1$, we choose the shortest arc $
\gamma'=(5\mathpunct{:}7)$
such that
$s(\gamma')=\pi_{\zeta_1}(6),
\ t(\gamma')=\pi_{\zeta_1}(6').
$
After gluing $\mathcal{M}_1$ along $s_1$ back to $\mathcal{M}$, the arc in $\cal{M}$
corresponding to $\gamma'$ is still $(5\mathpunct{:}7)$. We therefore get $
t_1=(5\mathpunct{:}7).$

Cutting along $\gamma'$ in $\mathcal{M}_1$ further  gives
\[
\mathcal{M}_2
:=
(\mathcal{M}\dbackslash s_1)\dbackslash \gamma'
=
(D_2,\zeta_2,\alpha_2),
\]
where $
D_2
=
D_1\cup\{5',7'\},
\alpha_2
=
\alpha_1(5',7'),$
and
\[
\zeta_2
=
(1,2,3)(6',7)(7',8)(8',9,4,5')(5,6)(11,12')(12,10,11').
\]
A direct computation gives $
\#\cyc(\zeta_2\alpha_2)=3.$
 Hence $g(\mathcal{M}_2)=0$. Therefore, the pair $\{s_1,t_1\}$ form
a symplectic basis of the closed surface
$\widehat{\mathbb{S}_{\mathcal{M}}}$.   
\end{example}

\section{Appendix II: Isomorphism of quivers with monomial relations}


Let $Q$ be a finite quiver. A \emph{relation} $\rho$ in $Q$ is a $\Bbbk$-linear combination $\rho = \sum_i k_i p_i$ where the $p_i \in Q_{\geq 2}$ are paths sharing a common source and target. 
We say $\rho$ is {\it homogeneous} if all $p_i$ have the same length. 
A \emph{quiver with relations} is a pair $(Q,R)$ where $R$ is a set consisting of relations in $Q$, and the associated algebra is $A = \Bbbk Q / (R)$ where $(R) \subset \Bbbk Q$ is the ideal generated by $R$. Then $A$ is a (path length) graded  algebra if and only if $R$ consists of homogeneous relations. 
Throughout this appendix, we require $R$ is a minimal relation set in the sense that if $A = \Bbbk Q/(R) = \Bbbk Q/(R')$, then $R \subset R'$.

We first recall two important results. 

\begin{lemma}[{Gaddis \cite{Ga}}] \label{lem-gaddis}
Let $A = \Bbbk Q/ (R)$ and $A' = \Bbbk Q' / (R')$ be graded algebras.
If $A \cong A'$ as algebras, then $A \cong A'$ as graded algebras. 
\end{lemma}

\begin{lemma}[Hall's marriage theorem] \label{lem-ye-hall}
Let $S, S'$ be two finite nonempty sets, $\mathcal{P}(S')$ the power set of $S'$, and $F: S \to \mathcal{P}(S')$
a function. 
If 
$$
\left|\bigcup_{x \in X} F(x) \right| \geq |X|
$$ 
for every subset $X \subset S$. Then there is an injection $f: S \to S'$ such that $f(s) \in F(s)$, for all $s \in S$. 
\end{lemma}


When $R$ consists of paths in $Q_{\geq 2}$ (monomials), $(Q,R)$ is a \emph{quiver with monomial relations},
and $A = \Bbbk Q/ (R)$ is a \emph{monomial algebra}.

Two quivers with monomoial relations $(Q,R)$ and $(Q',R')$ are said to be isomorphic if there exists a quiver isomorphism $f = (f_0, f_1): Q \to Q'$ 
such that the induced map 
\[
f^\#: Q_{\geq 2} \longrightarrow Q'_{\geq 2}, \
\alpha_1 \cdots \alpha_d \longmapsto f_1(\alpha_1) \cdots f_1(\alpha_d),
\]
restricts to a bijection from $R$ to $R'$. 
We denote this by $(Q,R) \cong (Q',R')$.

From now on, $(Q = (Q_0,Q_1,s,t),R)$ and $(Q' = (Q'_0, Q'_1, s',t'), R') $ are quivers with monomial relations, $A = \Bbbk Q/( R )$ and $A' = \Bbbk Q'/( R')$ are corresponding monomial algebras, and $\varphi: A \to A'$ is an isomorphism of graded algebras. 
For the quiver $Q$, set
\begin{itemize}
\item[(1)] $Q_1^o := \{\text{cycles of length }1\} \subset Q_1$;
\item[(2)] $Q_{1,e}^o := \{ \ell \in Q_1^o \mid s(\ell) = t(\ell) = e\}$, for $e \in Q_0$;
\item[(3)] $Q_1^+ := Q_1 \setminus Q_1^o$;
\item[(4)] $Q_{1,e_1,e_2}^+ := \{\alpha \in Q_1^+ \mid s(\alpha) = e_1,\ t(\alpha) = e_2\}$, for distinct $e_1, e_2 \in Q_0$.
\end{itemize}
The same definitions apply to $Q'$. 
For an integer $d \ge 0$, define the linear map $\varphi_d: A_d \to A'_d$ to be the restriction 
\[
\varphi_d = \varphi|_{A_d}: A_d \to A'_d,
\]
which is an isomorphism of vector spaces. 
Since $A$ is monomial, for every $x \in A_d$, $\varphi_d(x)$ admits a unique presentation  $\varphi_d(x) = \sum_{i=1}^m k_i y_i$ with $k_i \in \Bbbk$ and each $y_i$ a nonzero path of length $d$ in $A'$. The {\it support} of $\varphi_d(x)$ is defined as
\[
\operatorname{supp} \varphi_d(x) := \{ y_i \mid 1 \le i \le m \}.
\]

\begin{lemma} \label{lem-app-0}
$\varphi|_{Q_0}: Q_0 \to Q'_0$ is a bijection.  
\end{lemma}

\begin{proof}
Let $e \in Q_0$, then $f = \varphi (e) \in \Bbbk Q'_0$. From $\varphi(e) = \varphi(e^2) = \varphi(e)^2$ we obtain  $f = f^2$.
Write $f = \sum_{i = 1}^n k_{i} f_{i} $ with $k_{i} \in \Bbbk$ and $f_{i} \in Q'_0$.   Then $f = f^2$ gives 
$$
\sum_{i = 1}^n k_{i} f_{i} = f = f^2 = (\sum_{i = 1}^n k_{i} f_{i})^2 = \sum_{i = 1}^n k^2_{i} f_{i}, 
$$
which implies that $k_i \in \{ 0,1\}$ for $i=1,\dots, n$. Then $\supp \varphi_0(e) = \{ f_i \mid k_i = 1, 1 \leq i \leq n\}$. 

For distinct $e_1, e_2 \in Q_0$, we claim that
$
\supp \varphi_0(e_1) \cap \supp \varphi_0(e_2) = \emptyset.
$
Otherwise, if there is $f' \in \supp \varphi_0(e_1) \cap \supp \varphi_0(e_2)$, then
\begin{align*}
0 = \varphi (e_1 e_2) = \varphi(e_1) \varphi(e_2) = \cdots + f_m + \cdots. 
\end{align*}
Which is a contradiction.  

Since 
$$
\varphi(\sum_{e \in Q_0} e) = \varphi(1) = 1 = \sum_{f \in Q'_0} f,
$$
we have $ \bigcup\limits_{e \in Q_0} \supp \varphi_0(e) =  Q'_0$.   Thus $\{\supp \varphi_0(e)\}_{e \in Q_0}$ is a partition of $Q'_0$. 
Similarly, we can show $\{ \supp \varphi^{-1}_0(f) \}_{f \in Q'_0} $ is a partition of $Q_0$. 
Thus we conclude that $|Q_0| = |Q'_0|$, and $|\supp \varphi_0(e)| = 1$ for every $e \in Q_0$. The result follows.  
\end{proof}

\begin{lemma} \label{lem-app-1}
The restrictions 
$$
{\varphi}|_{\Bbbk Q_1^+}: \Bbbk Q_1^+ \cong \Bbbk {Q'_1}^+, \ {\varphi}|_{\Bbbk Q_1^o}: \Bbbk Q_1^o \cong \Bbbk {Q'_1}^o
$$ 
are isomorphisms of vector spaces.
\end{lemma}

\begin{proof}
If suffices to show that $\varphi(Q_1^+) \subset \Bbbk {Q'_1}^+$.
Let $\alpha \in Q_1^+$, and write $\varphi(\alpha) = h + \beta$ with $h \in \Bbbk{Q'_1}^o$ and $\beta \in \Bbbk{Q'_1}^+$. 
If $h$ is nonzero, then there is $f \in Q'_0$ such that $f h f$ is nonzero. By Lemma \ref{lem-app-0}, there is $e \in Q_0$ such that $\varphi(e) = f$. Then
\[
0 = \varphi(e\alpha e) = \varphi(e)\varphi(\alpha)\varphi(e) = f(h + \beta)f = fhf.
\]
Which is a contradiction.
\end{proof}

\begin{lemma} \label{lem-app-2}
For distinct $e_1, e_2 \in Q_0$, and $f_1 = \varphi_0(e_1), f_2 = \varphi_0(e_2) \in Q'_0$, the restriction
$$
\varphi|_{\Bbbk Q^{+}_{1,e_1,e_2}}: \Bbbk Q^{+}_{1,e_1,e_2} \cong \Bbbk Q'^{+}_{1,f_1,f_2}
$$ 
is an isomorphism of vector spaces.
\end{lemma}

\begin{proof}
Let $\alpha \in Q^{+}_{1,e_1,e_2}$. By Lemma \ref{lem-app-1}, we may write $\varphi (\alpha)  = \sum_{i=1}^n k_i \beta_i$ where $k_i \in \Bbbk$ and $\supp  \varphi_1 (\alpha) = \{\beta_i \mid 1 \leq i \leq n\} \subset Q'^+_1$. Then $\varphi(\alpha) = \varphi(e_1 \alpha) = \varphi(e_1) \varphi(\alpha)$ implies that
$$
\sum_{i=1}^n k_i \beta_i = \sum_{i=1}^n k_i f_1 \beta_i.
$$
Thus the source $s'(\beta_i) = f_1$ for $1 \leq i \leq n$. Similarly, we can show the target $t'(\beta_i) = f_2$ for $1 \leq i \leq n$. Therefore $\varphi(\alpha) \in \Bbbk Q'^{+}_{1,f_1,f_2}$. 
\end{proof}

\begin{lemma} \label{lem-app-3}
For $e \in Q_0$ and $f = \varphi(e)$, the restriction
$$
\varphi|_{\Bbbk Q^o_{1,e}}: \Bbbk Q^o_{1,e} \cong \Bbbk Q'^o_{1,f}
$$
is an isomorphism of vector spaces. 
\end{lemma}

\begin{proof} 
Let $\ell \in Q^o_{1,e}$, and $h = \varphi(\ell) \in \Bbbk Q'^o_1$.
Then 
$$
h = \varphi(\ell) = \varphi(e \ell) = \varphi(e) \varphi(\ell) = fh
$$ 
implies that $h \in \Bbbk Q'^o_{1,f}$. 
\end{proof}

\begin{lemma} \label{lem-app-4}
There is an induced quiver isomorphism 
$$
\tilde{\varphi} = (\tilde{\varphi}_0, \tilde{\varphi}_1): Q \cong Q'
$$ 
such that $\tilde{\varphi}_0(e) = \varphi(e)$ for $e \in Q_0$,
and $\tilde{\varphi}_1(\alpha) \in  \supp \varphi_1(\alpha)$ 
for $\alpha \in Q_1$. 
\end{lemma}

\begin{proof}
We define $\tilde{\varphi}_0 := \varphi|_{Q_0}: Q_0 \to Q'_0$ which is a bijection by Lemma \ref{lem-app-0}.

Consider the function 
$$
F: Q_1 \to \mathcal{P}(Q'_1), \; \alpha \mapsto \supp \varphi_1(\alpha).
$$
Since
$
\varphi_1: \Bbbk Q_1 \cong \Bbbk Q'_1 
$
as vector spaces. 
Thus $F(\alpha) \neq \emptyset$ for any $\alpha \in Q_1$, and $|F[X]| \geq |X|$ for any subset $X \subset Q_1$. Thus by Lemma \ref{lem-ye-hall}, there is an injection $\tilde{\varphi}_1 : Q_1 \to Q'_1$ such that $\tilde{\varphi}_1(\alpha) \in F(\alpha)$ for any $\alpha \in Q_1$.  
For $\alpha \in Q_1$, the equations 
$$
s' \circ \tilde{\varphi}_1 (\alpha) = \tilde{\varphi}_0 \circ s(\alpha), \ 
t' \circ \tilde{\varphi}_1 (\alpha) = \tilde{\varphi}_0 \circ t(\alpha)
$$ 
hold by Lemma \ref{lem-app-2} if $\alpha \in Q^+_1$, and by Lemma \ref{lem-app-3} if $\alpha \in Q^o_1$.
\end{proof}


\begin{theorem}
Let $A = \Bbbk Q/(R)$ and $A' = \Bbbk Q'/( R')$ be monomial algebras. If $\varphi: A \cong A'$ is an  isomorphism of graded algebras, then there is $\tilde{\varphi}: (Q,R) \cong (Q', R')$.  
\end{theorem}

\begin{proof}
Let $\tilde{\varphi}: Q \to Q'$ be the quiver isomorphism from Lemma \ref{lem-app-4}, and define 
$$
\tilde{\varphi}^\#: Q_d \to Q'_d, \; \alpha_1 \cdots \alpha_d \mapsto \tilde{\varphi}_1(\alpha_1) \cdots \tilde{\varphi}_1(\alpha_d).
$$
It suffices to show $\tilde{\varphi}^\# (R) \subset R'$.
Let $\alpha_1, \dots, \alpha_d \in Q_1$ such that $\alpha = \alpha_1 \cdots \alpha_d \in R$. 
Consider supports
$$
\supp \varphi_1(\alpha_i) = \{\beta_{ij} \mid 1 \leq j \leq m_i  \} \subset Q'_1
$$
for $1 \leq i \leq d$. 
Then $\varphi (\alpha_1 \cdots \alpha_d) = 0$ in $A'$ implies that
$$
\beta_{1j_1} \cdots \beta_{dj_d} \in R'
$$
where $1 \leq j_i \leq m_i$ for $i = 1, \dots, d$. So we conclude that $\tilde{\varphi}^\#(\alpha_1 \cdots \alpha_d) \in  R'$. 
\end{proof}

By above result and Lemma \ref{lem-gaddis}, we obtain folowing corollary. 

\begin{corollary} \label{cor-quiver-mono-rela}
For monomial algebras $A = \Bbbk Q/(R), A' = \Bbbk Q'/(R')$, the following are equivalent:
\begin{itemize}
\item[(1)] $A \cong A'$ as algebras;
\item[(2)] $A \cong A'$ as graded algebras;
\item[(3)] $(Q,R) \cong (Q', R')$ as quivers with monomial relations.
\end{itemize}
\end{corollary}


\end{document}